\documentclass[reqno,english]{amsart}
\usepackage{amsfonts,amsmath,amssymb,amsthm,latexsym,amscd,mathrsfs,array}
\usepackage{mathtools,empheq,mleftright,enumitem,cite}
\usepackage[hidelinks]{hyperref}
\mleftright
\allowdisplaybreaks[1]
\numberwithin{equation}{section}
\newtheorem{theorem}{Theorem}[section]
\newtheorem{corollary}{Corollary}[section]
\newtheorem{lemma}{Lemma}[section]
\newtheorem{proposition}{Proposition}[section]
\newtheorem{remark}{Remark}[section]

\newtheorem{example}{Example}[section]

\begin{document}

\title[The three-dimensional Brezis--Nirenberg problem]{Construction of bubbling solutions of the three-dimensional Brezis--Nirenberg problem}

\author[F. Li]{Fengliu Li}
\address{School of Mathematics, China University of Mining and Technology, Xuzhou~221116,~China}
\email{lifengliu@cumt.edu.cn}

\author[G. Vaira]{Giusi Vaira}
\address{Dipartimento di Matematica, Universit\`a degli Studi di Bari Aldo Moro, Via~Edoardo~Orabona~4, 70125~Bari,~Italy}
\email{giusi.vaira@uniba.it}

\author[J. Wei]{Juncheng Wei}
\address{Department of Mathematics, Chinese University of Hong Kong, Shatin, Hong~Kong,~China}
\email{wei@math.cuhk.edu.hk}

\author[Y. Wu]{Yuanze Wu}
\address{School of Mathematics, Yunnan Normal University, Kunming 650500, China}
\address{Yunnan Key Laboratory of Modern Analytical Mathematics and Applications, Kunming~650500,~China}
\email{yuanze.wu@ynnu.edu.cn}

\begin{abstract}
In this paper, we consider the Brezis--Nirenberg problem
\begin{equation*}
 \left\{\begin{aligned}
  &-\Delta u=\lambda u+u^5,\quad\text{in }\Omega,\\
  &u=0,\quad\text{on }\partial\Omega,
 \end{aligned}\right.
\end{equation*}
where $\Omega$ is a smooth bounded domain in $\mathbb R^3$. By a finite-dimensional reduction, we construct sign-changing solutions which develop $k$ positive bubbles at $k$ distinct points of $\Omega$ as $\lambda$ decreases to some $\lambda_*$ above the first Dirichlet eigenvalue. Here $\lambda_*$ may itself be a Dirichlet eigenvalue.
The dependence of the blow-up rates on $\Omega$ differs from what we found in dimensions four, five and six~\cite{LVWW,LVWW1}. In fact, writing $\mu_j$ for the scales of the bubbles, we have to balance the quadratic form of the Green matrix in $\sqrt{\mu_1},\ldots,\sqrt{\mu_k}$ with the fourth-order term $\frac{\lambda}{8}\sum_{j=1}^k\mu_j^2$.
For each $k\geq2$, we give examples on perforated domains both at and away from resonance. For this purpose, we extend the perturbation results of Gladiali, Grossi, Luo and Yan~\cite{GGLY2025,GGLY2026} for the Robin and Kirchhoff--Routh functions to the Green matrix and, at resonance, to the restricted Hilbert--Green matrix.
\par\vspace{3mm}\noindent\textbf{Keywords.} Brezis--Nirenberg problem, sign-changing solutions, concentration, Green function, perforated domains.

\vspace{3mm}\noindent\textbf{2020 Mathematics Subject Classification.}
Primary 35J61. Secondary 35B33, 35B44, 35J25.
\end{abstract}

\date{}
\maketitle
\tableofcontents

\section{Introduction}\label{sec:introduction}
\subsection{Background}\label{sec:background}
We are interested in the concentration of sign-changing solutions of the three-dimensional Brezis--Nirenberg problem
\begin{equation}\label{bn}
 \left\{\begin{aligned}
  &-\Delta u=\lambda u+u^5\quad\text{in }\Omega,\\
  &u=0\quad\text{on }\partial\Omega
 \end{aligned}\right.
\end{equation}
as $\lambda$ varies. Here $\Omega$ is a smooth bounded connected domain in $\mathbb R^3$. Problem \eqref{bn} was introduced by Brezis and Nirenberg~\cite{BN} in connection with the Yamabe problem and the loss of compactness in the critical Sobolev embedding. For the corresponding problem in higher dimensions, we refer the reader to the introductions of~\cite{IV,LVWW,LVWW1}.

\vskip0.12in

{\bf Notation.}\quad We denote the distinct Dirichlet eigenvalues of $-\Delta$ on $\Omega$ by $0<\lambda_1\left[\Omega\right]<\lambda_2\left[\Omega\right]<\cdots$ and set $\sigma\left(-\Delta_\Omega\right)=\left\{\lambda_\kappa\left[\Omega\right]\right\}_{\kappa\geq1}$. For each $\kappa\geq1$, let
\begin{equation}\label{eigenspace}
 \Xi_\kappa=\ker\left(-\Delta_\Omega-\lambda_\kappa\left[\Omega\right]\right)
 =\bigoplus_{j=1}^{m_\kappa}\mathbb R e_{\kappa,j},
\end{equation}
where $m_\kappa$ is the multiplicity of $\lambda_\kappa\left[\Omega\right]$ and $\left\{e_{\kappa,j}\right\}_{j=1}^{m_\kappa}$ is an orthonormal basis of $\Xi_\kappa$ in $L^2\left(\Omega\right)$. Since $\lambda_1\left[\Omega\right]$ is simple, we take $e_{1,1}>0$ in $\Omega$. We write $\lambda_\kappa$ for $\lambda_\kappa\left[\Omega\right]$ when there is no ambiguity.

\medskip

We write $a\lesssim b$ if $a\leq Cb$ for some $C$ independent of the small parameters, and $a\sim b$ if $a\lesssim b$ and $b\lesssim a$. For $u,v\in H_0^1\left(\Omega\right)$, we use
\begin{equation*}
 \left\langle u,v\right\rangle=\int_\Omega\nabla u\cdot\nabla v\,dx,\quad
 \left\|u\right\|=\left\langle u,u\right\rangle^{1/2}
 \quad\text{and}\quad
 \left\langle u,v\right\rangle_{L^2}=\int_\Omega uv\,dx.
\end{equation*}
For $1\leq p\leq\infty$, the $L^p$ norm is taken over $\Omega$ unless otherwise indicated. On a subdomain $A$, we denote the Dirichlet norm and the $L^p$ norm by $\left\|u\right\|_A$ and $\left\|u\right\|_{L^p,A}$, respectively.

\medskip
\subsubsection{Concentration of positive minimizers.}
Brezis and Nirenberg~\cite{BN} proved that in dimension three
\begin{equation}\label{cv}
 \lambda_0\left[\Omega\right]=\inf\left\{\lambda>0\mid S_\lambda\left[\Omega\right]<S\right\}\in\left(0,\lambda_1\left[\Omega\right]\right)
\end{equation}
and that, for any $\lambda\in\left(\lambda_0,\lambda_1\right)$,
\begin{equation}\label{vf-1}
 S_\lambda\left[\Omega\right]=\inf_{u\in H^1_0\left(\Omega\right)\setminus\left\{0\right\}}
 \frac{\displaystyle\int_\Omega \left(\left|\nabla u\right|^2-\lambda u^2\right)\,dx}
      {\displaystyle\left(\int_\Omega \left|u\right|^6\,dx\right)^{1/3}}
\end{equation}
is attained. Up to multiplication by a constant, each minimizer is a positive solution of \eqref{bn}. Here $S$ is the best constant in the Sobolev inequality $S\left\|u\right\|_{L^6\left(\mathbb R^3\right)}^2\leq\left\|\nabla u\right\|_{L^2\left(\mathbb R^3\right)}^2$.

\medskip

If $\Omega$ is a ball, Brezis and Nirenberg~\cite{BN} also proved that $\lambda_0=\lambda_1/4$ and that \eqref{bn} admits a positive solution if and only if $\lambda_1/4<\lambda<\lambda_1$. For a general bounded domain $\Omega$, Brezis~\cite{B1986} proved that $S_\lambda<S$ provided the Robin function $g_{\lambda,\Omega}$ defined below is negative somewhere in $\Omega$. Later, Druet~\cite{D2002} and Esposito~\cite{E2004} showed that, for $0<\lambda<\lambda_1$,
\begin{equation*}
 S_\lambda\text{ is attained}
 \quad\Longleftrightarrow\quad S_\lambda<S
 \quad\Longleftrightarrow\quad \min_\Omega g_{\lambda,\Omega}<0,
\end{equation*}
where $g_{\lambda,\Omega}\left(x\right)=H_{\lambda,\Omega}\left(x,x\right)$ is the Robin function and
\begin{equation*}
H_{\lambda,\Omega}\left(x,y\right)=\Gamma\left(x-y\right)-G_{\lambda,\Omega}\left(x,y\right)
\end{equation*}
is the regular part of the Dirichlet Green function $G_{\lambda,\Omega}$ of $-\Delta-\lambda$ for $\lambda\notin\sigma\left(-\Delta_\Omega\right)$. Here $\Gamma\left(z\right)=1/\left(4\pi\left|z\right|\right)$ and, for each $y\in\Omega$,
\begin{equation*}
 \left\{\begin{aligned}
  &\left(\Delta_x+\lambda\right)H_{\lambda,\Omega}\left(x,y\right)=\lambda\Gamma\left(x-y\right)\quad\text{in }\Omega,\\
  &H_{\lambda,\Omega}\left(x,y\right)=\Gamma\left(x-y\right)\quad\text{on }\partial\Omega.
 \end{aligned}\right.
\end{equation*}
In particular, $S_{\lambda_0}\left[\Omega\right]=S$ is not attained and $\min_\Omega g_{\lambda_0,\Omega}=0$.

\medskip

The concentration of positive solutions which almost minimize the Sobolev quotient is closely related to the Brezis--Peletier conjecture. Frank, K\"onig and Kova\v{r}\'ik~\cite{FKK2021,FKK2024} obtained a second-order energy expansion and, under a nondegeneracy assumption, proved the conjecture for slightly subcritical exponents as well as the corresponding result for perturbations of the potential. In particular, as $\lambda\downarrow\lambda_0$, positive minimizers of \eqref{vf-1} develop a single bubble at an interior minimum of $g_{\lambda_0,\Omega}$, up to a subsequence.

\medskip
\subsubsection{Concentration of general positive solutions.}
Positive solutions of \eqref{bn} which do not minimize \eqref{vf-1} may blow up at several points. To recall the results in this case, we first introduce some notation.

\medskip

We denote the Aubin--Talenti bubbles~\cite{A,T,CGS} by
\begin{equation}\label{talenti}
 \mathcal U_{\mu,\xi}\left(x\right)=\alpha_3
 \left(\frac{\mu}{\mu^2+\left|x-\xi\right|^2}\right)^{1/2}
 =\mu^{-1/2}\mathcal U_{1,0}\left(\frac{x-\xi}{\mu}\right)
 \quad\text{with}\quad\alpha_3=3^{1/4}.
\end{equation}
For $k\geq1$, we set
\begin{equation*}
\Omega_k^*=\left\{\boldsymbol\xi=\left(\xi_1,\ldots,\xi_k\right)\in\Omega^k\mid\xi_i\ne\xi_j\text{ for }i\ne j\right\}.
\end{equation*}
For $\boldsymbol\xi\in\Omega_k^*$ and $\lambda\notin\sigma\left(-\Delta_\Omega\right)$, the Green matrix $M_\lambda\left(\boldsymbol\xi\right)$ is given by
\begin{equation}\label{green-matrix}
 \left(M_\lambda\left(\boldsymbol\xi\right)\right)_{ij}=
 \left\{\begin{aligned}
  &g_{\lambda,\Omega}\left(\xi_i\right)\quad\text{if}\quad i=j,\\
  &-G_{\lambda,\Omega}\left(\xi_i,\xi_j\right)\quad\text{if}\quad i\ne j.
 \end{aligned}\right.
\end{equation}
We denote its least eigenvalue by $\sigma_1\left(\lambda,\boldsymbol\xi\right)$. Since $G_{\lambda,\Omega}\left(x,y\right)>0$ for $x\ne y$ and $\lambda<\lambda_1$, in this case $\sigma_1\left(\lambda,\boldsymbol\xi\right)$ is simple and we can take the corresponding unit eigenvector $v_\lambda\left(\boldsymbol\xi\right)\in\left(0,\infty\right)^k$.

\medskip

For $k=1$, del Pino, Dolbeault and Musso~\cite{DDM2004} constructed positive solutions of \eqref{bn} concentrating at a nondegenerate critical zero of $g_{\lambda_*,\Omega}$ or near a set of minima satisfying $0=\min_D g_{\lambda_*,\Omega}<\min_{\partial D}g_{\lambda_*,\Omega}$ for some open set $D\Subset\Omega$. These solutions need not minimize \eqref{vf-1}. For $k\geq2$, Musso and Salazar~\cite{MS2018} constructed positive solutions concentrating at $\xi_1,\ldots,\xi_k$ provided that $M_{\lambda_*}\left(\boldsymbol\xi\right)$ is positive semidefinite, $\boldsymbol\xi$ is a nondegenerate critical zero of $\det M_{\lambda_*}$ and $\left.\partial_\lambda\det M_\lambda\left(\boldsymbol\xi\right)\right|_{\lambda=\lambda_*}<0$. Their examples on thin annuli~\cite[Section~7]{MS2018} show that several bubbles may occur even for $\lambda_*<\lambda_0$.

\medskip

K\"onig and Laurain~\cite{KL2022-1} obtained the following necessary conditions for the blow-up of positive solutions. Let $\left\{u_n\right\}$ be a sequence of positive solutions of \eqref{bn} with $\lambda=\lambda_n\downarrow\lambda_*\in\left(0,\lambda_1\right)$ and $\left\|u_n\right\|_{L^\infty}\to\infty$. Then, up to a subsequence, there exist $k\geq1$ local maxima $\xi_{j,n}$ of $u_n$ such that $\xi_{j,n}\to\xi_j$ with $\boldsymbol\xi\in\Omega_k^*$. Setting $\mu_{j,n}=\sqrt3\,u_n\left(\xi_{j,n}\right)^{-2}$, we have $\mu_{j,n}\to0$,
\begin{equation*}
\sqrt{\mu_{j,n}}\,u_n\left(\xi_{j,n}+\mu_{j,n}y\right)\to\mathcal U_{1,0}\left(y\right)
 \quad\text{in }C^2_{\mathrm{loc}}\left(\mathbb R^3\right)
\end{equation*}
and
\begin{equation*}
\frac{u_n}{\sqrt{\mu_{1,n}}}\to
 4\pi\alpha_3\sum_{j=1}^k
 \frac{v_{\lambda_*,j}\left(\boldsymbol\xi\right)}{v_{\lambda_*,1}\left(\boldsymbol\xi\right)}
 G_{\lambda_*,\Omega}\left(\cdot,\xi_j\right)
 \quad\text{locally uniformly in }\Omega\setminus\left\{\xi_1,\ldots,\xi_k\right\}.
\end{equation*}
Moreover,
\begin{equation*}
 \sigma_1\left(\lambda_*,\boldsymbol\xi\right)=0,\quad
 \nabla_{\boldsymbol\xi}\sigma_1\left(\lambda_*,\boldsymbol\xi\right)=0
 \quad\text{and}\quad
 \frac{\mu_{j,n}}{\mu_{1,n}}\to\frac{v_{\lambda_*,j}\left(\boldsymbol\xi\right)^2}{v_{\lambda_*,1}\left(\boldsymbol\xi\right)^2}.
\end{equation*}

\medskip
\subsubsection{Concentration of sign-changing minimizers.}
Testing \eqref{bn} with $e_{1,1}$, we see that every nontrivial solution changes sign if $\lambda\geq\lambda_1$. In this case, to find a least-energy sign-changing solution, it suffices to minimize $\mathscr E\left(u\right)=\int_\Omega\left|u\right|^6\,dx$ among all nontrivial solutions of \eqref{bn}. For each spectral gap $I_i=\left(\lambda_i,\lambda_{i+1}\right)$, $i\geq1$, Cheikh Ali and Premoselli~\cite{CP2025} introduced the thresholds
\begin{equation*}
 \lambda_{i,*}=\inf\left\{\lambda\in I_i\mid\min_\Omega g_{\lambda,\Omega}<0\right\}
\end{equation*}
and
\begin{equation*}
 \hat\lambda_i=\inf\left\{\lambda\in I_i\mid \mathscr E\left(u\right)<S^{3/2}\text{ for some nontrivial solution }u\text{ of \eqref{bn}}\right\},
\end{equation*}
and showed that $\lambda_i\leq\hat\lambda_i\leq\lambda_{i,*}<\lambda_{i+1}$. For every $\lambda\in\left(\hat\lambda_i,\lambda_{i+1}\right)$, there exists a least-energy solution $u_\lambda$ with $\mathscr E\left(u_\lambda\right)<S^{3/2}$. Moreover, if $\hat\lambda_i>\lambda_i$, then $\hat\lambda_i=\lambda_{i,*}$ and $\mathscr E\left(u_\lambda\right)\to S^{3/2}$ as $\lambda\downarrow\lambda_{i,*}$. In this case, up to a change of sign and passage to a subsequence, $u_\lambda$ develops a single positive bubble at a point $\xi_*\in\Omega$ satisfying
\begin{equation*}
g_{\lambda_{i,*},\Omega}\left(\xi_*\right)=\min_\Omega g_{\lambda_{i,*},\Omega}=0.
\end{equation*}

\medskip

For $\lambda<\lambda_1$, Ben Ayed, El Mehdi and Pacella~\cite{BEP2006-2} studied sign-changing solutions with $\mathscr E\left(u\right)\leq2S^{3/2}$. Let $\lambda_{\rm nod}$ denote the infimum of the positive values of $\lambda$ for which \eqref{bn} admits such a solution. If $\lambda_{\rm nod}<\lambda_1$ and a family of sign-changing solutions satisfies
\begin{equation*}
 u_\lambda\rightharpoonup0\quad\text{in }H^1_0\left(\Omega\right)
 \quad\text{and}\quad
 \int_\Omega\left|\nabla u_\lambda\right|^2\,dx\to2S^{3/2}
\end{equation*}
as $\lambda\to\lambda_{\rm nod}$, then the positive and negative parts concentrate at two distinct interior points with comparable rates.

\medskip
\subsubsection{Concentration of radial sign-changing solutions.}
On the unit ball $B_1$, let $u_\lambda$ be a radial solution of \eqref{bn} with $m\geq2$ nodal domains and $u_\lambda\left(0\right)>0$. By studying the corresponding ordinary differential equation, Atkinson, Brezis and Peletier~\cite{ABP88,ABP} proved that
\begin{equation*}
 \lambda\to\Lambda_m:=\left(\frac{\left(2m-1\right)\pi}{2}\right)^2
 \quad\text{as }u_\lambda\left(0\right)\to+\infty.
\end{equation*}
For $m=2$, Iacopetti and Pacella~\cite{IP2015} proved that the nodal radius tends to $1/3$, while the positive part concentrates at the origin and the negative part tends uniformly to zero.
For every $m\geq2$, Amadori, Gladiali, Grossi, Pistoia and Vaira~\cite{AGGPV} proved that $\lambda\downarrow\Lambda_m$ as $u_\lambda\left(0\right)\to+\infty$, and that only one bubble occurs at the origin. Moreover, the first nodal radius tends to $r_m=1/\left(2m-1\right)$. Up to constant multiples, the limit of $u_\lambda/\sqrt{\lambda-\Lambda_m}$ is the Green function of $-\Delta-\Lambda_m$ with pole at the origin in $B_{r_m}$ and a radial Dirichlet eigenfunction associated with $\Lambda_m$ in $B_1\setminus\overline{B_{r_m}}$. The convergence is local in each domain away from the origin.

\vskip0.12in

In~\cite{AGGPV}, the limit $\Lambda_m$ is a Dirichlet eigenvalue on the annulus $B_1\setminus\overline{B_{r_m}}$. In~\cite{CP2025}, if $\hat\lambda_i>\lambda_i$, the limiting parameter is determined by the Robin function on the whole domain. To compare these two results, we observe that
\begin{equation*}
 G_{\Lambda_m,B_1}\left(x,0\right)=\frac{\cos\left(\sqrt{\Lambda_m}\left|x\right|\right)}{4\pi\left|x\right|}=\frac{1}{4\pi\left|x\right|}+\frac{\cos\left(\sqrt{\Lambda_m}\left|x\right|\right)-1}{4\pi\left|x\right|}.
\end{equation*}
In fact, $\Lambda_m\notin\sigma\left(-\Delta_{B_1}\right)$ for $m\geq2$ (see Appendix~\ref{sec:hilbert-app}).
Expanding the cosine at $0$ and using the radial symmetry of $g_{\Lambda_m,B_1}$, we obtain
\begin{equation*}
 g_{\Lambda_m,B_1}\left(0\right)=0\quad\text{and}\quad \nabla g_{\Lambda_m,B_1}\left(0\right)=0.
\end{equation*}
The nodal spheres of $G_{\Lambda_m,B_1}\left(\cdot,0\right)$ have radii $\left(2j-1\right)/\left(2m-1\right)$ for $1\leq j\leq m-1$. The innermost sphere bounds the ball $B_{r_m}$, for which Brezis and Nirenberg~\cite{BN} proved that
\begin{equation*}
 \lambda_0\left[B_{r_m}\right]=\tfrac14\lambda_1\left[B_{r_m}\right]
      =\frac{\pi^2}{4r_m^2}=\Lambda_m.
\end{equation*}
On the annulus $A_m=B_1\setminus\overline{B_{r_m}}$, we also have
\begin{equation*}
 \left\{\begin{aligned}
  &-\Delta e_m=\Lambda_m e_m\quad\text{in }A_m,\\
  &e_m=0\quad\text{on }\partial A_m,
 \end{aligned}\right.
\end{equation*}
where
\begin{equation*}
 e_m\left(x\right)=\sqrt{\frac{2m-1}{4\pi\left(m-1\right)}}\,
          \frac{\sin\left(\sqrt{\Lambda_m}\left(\left|x\right|-r_m\right)\right)}{\left|x\right|}.
\end{equation*}
Here $\left\|e_m\right\|_{L^2\left(A_m\right)}=1$.
Since $\sqrt{\Lambda_m}r_m=\pi/2$, we have $\sin\left(\sqrt{\Lambda_m}\left(\left|x\right|-r_m\right)\right)=-\cos\left(\sqrt{\Lambda_m}\left|x\right|\right)$.
Thus, by the uniqueness of the Green function in $B_{r_m}$, we obtain
\begin{equation*}
 G_{\Lambda_m,B_1}\left(x,0\right)=
 \left\{\begin{aligned}
  &G_{\Lambda_m,B_{r_m}}\left(x,0\right)\quad\text{for}\quad 0<\left|x\right|<r_m,\\[2pt]
  &-\sqrt{\frac{m-1}{4\pi\left(2m-1\right)}}\,e_m\left(x\right)\quad\text{for}\quad r_m<\left|x\right|<1.
 \end{aligned}\right.
\end{equation*}

\medskip

Thus, the two limits obtained in~\cite{AGGPV} are, up to constant multiples, the restrictions of the same Green function. If $\hat\lambda_i>\lambda_i$, the least-energy solutions in~\cite{CP2025} concentrate at a minimum of the Robin function, as do the positive minimizers in~\cite{D2002,E2004,FKK2021,FKK2024}. In view of~\cite{MS2018,KL2022-1}, it is natural to ask whether a sign-changing solution of \eqref{bn} can develop several positive bubbles. If so, how can we determine the limiting value of $\lambda$, the blow-up points and the blow-up rates?

\subsection{Main results}\label{sec:main}
Let us first consider the case $k=1$. In view of the radial solutions in~\cite{AGGPV}, one may try to find a subdomain $D\Subset\Omega$ such that
\begin{equation*}
 \lambda_*=\lambda_0\left[D\right]=\lambda_\kappa\left[A\right],\qquad A=\Omega\setminus\overline D,
\end{equation*}
and glue a bubble in $D$ to a small multiple of an eigenfunction in $A$. The difficulty is to match their normal derivatives on $\partial D$.

\medskip

On the other hand, the result of Cheikh Ali and Premoselli~\cite{CP2025} suggests that we project the bubble on the whole domain $\Omega$. More precisely, for $\lambda$ close to $\lambda_*\notin\sigma\left(-\Delta_\Omega\right)$, let $\mathcal W_{\mu,\xi}$ be the solution of
\begin{equation}\label{global-proj}
\left\{\begin{aligned}
  &\left(-\Delta-\lambda\right)\mathcal W_{\mu,\xi}=\mathcal U_{\mu,\xi}^5\quad\text{in }\Omega,\\
  &\mathcal W_{\mu,\xi}=0\quad\text{on }\partial\Omega.
 \end{aligned}\right.
\end{equation}
Then $\mathcal W_{\mu,\xi}=\mathcal U_{\mu,\xi}+\pi_{\mu,\xi}$, where $\pi_{\mu,\xi}$ is given by \eqref{pi-eqn1}. We shall see in Section~\ref{sec:gluing} that, once the jump of the normal derivative is corrected, the two approximations agree to leading order. The advantage of \eqref{global-proj} for $k\geq2$ is that we need not find the nodal domains beforehand.

\medskip

For $i\geq2$, it is still open whether $\lambda_{i,*}>\lambda_i$ in general. This leads us to consider also the case $\lambda_*=\lambda_\kappa$, independently of the least-energy problem. As in~\cite{IV,LVWW}, we use the fact that $\left(-\Delta-\lambda\right)^{-1}$ is uniformly bounded on $\Xi_\kappa^\perp$ for $\lambda$ close to $\lambda_\kappa$. Projecting onto $\Xi_\kappa^\perp$ and leaving the coefficients of the eigenfunctions undetermined, we take as an approximation for one bubble
\begin{equation*}
\mathcal U_{\mu,\xi}+\pi_{\mu,\xi}^\perp
       +\sum_{\ell=1}^{m_\kappa}\tau_\ell e_{\kappa,\ell},
\end{equation*}
where $\pi_{\mu,\xi}^\perp$ is given by \eqref{pi-eqn2} for $\lambda=\lambda_\kappa+\varepsilon$.

\medskip
\subsubsection{The nonresonant case.}
For $\lambda>\lambda_1$ outside the Dirichlet spectrum, $G_{\lambda,\Omega}$ changes sign. Thus, for $k\geq2$, the simplicity of $\sigma_1$ and the positivity of the corresponding eigenvector no longer follow from \eqref{green-matrix}.
\begin{theorem}\label{thm1}
Let $k\geq1$ and $\lambda_*>0$ with $\lambda_*\notin\sigma\left(-\Delta_\Omega\right)$.
Assume that one of the following two conditions holds.
\begin{enumerate}
\item[$\left(i\right)$] $k\geq2$, $\boldsymbol\xi_0\in\Omega_k^*$,
$\sigma_1\left(\lambda_*,\boldsymbol\xi_0\right)=0$ is simple, with a strictly positive unit eigenvector $v_{\lambda_*}\left(\boldsymbol\xi_0\right)$, and
\begin{equation}\label{s6Nass}
 \nabla_{\boldsymbol\xi}\sigma_1\left(\lambda_*,\boldsymbol\xi_0\right)=0
 \quad\text{and}\quad \det D_{\boldsymbol\xi}^2\sigma_1\left(\lambda_*,\boldsymbol\xi_0\right)\ne0.
\end{equation}
\item[$\left(ii\right)$] $k=1$ and $K\subset\Omega$ is a compact $C^1$-stable critical set of $\sigma_1\left(\lambda_*,\cdot\right)=g_{\lambda_*,\Omega}$ at level zero in the sense of~\cite[Definition~0.1]{L1997}.
\end{enumerate}
Then, for every sufficiently small $\varepsilon=\lambda-\lambda_*>0$, problem \eqref{bn} admits a solution of the form
\begin{equation*}
 u_\varepsilon=\sum_{j=1}^k\left(\mathcal U_{\mu_j,\xi_j}+\pi_{\mu_j,\xi_j}\right)+\phi_\varepsilon,
\end{equation*}
where $\pi_{\mu_j,\xi_j}$ is given by \eqref{pi-eqn1}. The solution changes sign if $\lambda_*>\lambda_1$. Moreover, as $\varepsilon\to0^+$, we have $\left\|\phi_\varepsilon\right\|\to0$ and
$\boldsymbol\xi\to\boldsymbol\xi_0$ in case $\left(i\right)$ or $\operatorname{dist}\left(\xi_\varepsilon,K\right)\to0$ in case $\left(ii\right)$, where $\xi_\varepsilon=\xi_1$ for $k=1$. In case $\left(i\right)$, the scales satisfy
\begin{equation*}
 \mu_j=-\frac{4\,\partial_\lambda\sigma_1\left(\lambda_*,\boldsymbol\xi_0\right)}
                {\lambda_*\sum_{i=1}^k v_{\lambda_*,i}\left(\boldsymbol\xi_0\right)^4}\,v_{\lambda_*,j}\left(\boldsymbol\xi_0\right)^2\varepsilon+\mathcal O\left(\varepsilon^{3/2}\right).
\end{equation*}
In case $\left(ii\right)$, along every subsequence for which $\xi_\varepsilon\to\xi_0\in K$, the same formula holds with $k=1$, $\boldsymbol\xi_0=\xi_0$, $v_{\lambda_*,1}=1$ and $o\left(\varepsilon\right)$ in place of $\mathcal O\left(\varepsilon^{3/2}\right)$.
\end{theorem}

By the simplicity of $\sigma_1$ and Lemma~\ref{lem61}, we have
\begin{equation*}
 \begin{aligned}
 -\partial_\lambda\sigma_1\left(\lambda_*,\boldsymbol\xi_0\right)
 &=-v_{\lambda_*}\left(\boldsymbol\xi_0\right)^T\left.\partial_\lambda M_\lambda\left(\boldsymbol\xi_0\right)\right|_{\lambda=\lambda_*}v_{\lambda_*}\left(\boldsymbol\xi_0\right)\\
 &=\int_\Omega\left(\sum_{j=1}^k v_{\lambda_*,j}\left(\boldsymbol\xi_0\right)G_{\lambda_*,\Omega}\left(x,\xi_{j,0}\right)\right)^2\,dx>0.
 \end{aligned}
\end{equation*}
Hence, the coefficient of $\varepsilon$ in the expansion of $\mu_j$ is positive.

\medskip

In the proof of Theorem~\ref{thm1}, we follow del Pino, Dolbeault and Musso~\cite{DDM2004} and Musso and Salazar~\cite{MS2018} in expanding the projected bubbles up to order four in $\sqrt{\mu_j}$. The difficulty for $\lambda>\lambda_1$ is that $-\Delta-\lambda$ is no longer coercive. To prove the invertibility of the projected linearized operator, we estimate the solutions near the blow-up points and away from them separately, as in~\cite{IV,LVWW,LVWW1}.

\medskip

For $k=1$ and $\lambda_*=\lambda_{1,*}$, the assumption in Theorem~\ref{thm1}$\left(ii\right)$ is always satisfied. Indeed, by Cheikh Ali and Premoselli~\cite{CP2025}, $\lambda_1<\lambda_{1,*}<\lambda_2$. Hence, $\min_\Omega g_{\lambda_{1,*},\Omega}=0$ and
\begin{equation*}
 K_{1,*}=\operatorname*{arg\,min}_{x\in\Omega}g_{\lambda_{1,*},\Omega}\left(x\right)
\end{equation*}
is a compact $C^1$-stable critical set of $g_{\lambda_{1,*},\Omega}$. We thus have the following corollary.

\begin{corollary}\label{thm3}
For every sufficiently small $\varepsilon=\lambda-\lambda_{1,*}>0$, there exists a one-bubble sign-changing solution of \eqref{bn} with $\operatorname{dist}\left(\xi_\varepsilon,K_{1,*}\right)\to0$ as $\varepsilon\to0^+$. Moreover, along any subsequence such that $\xi_\varepsilon\to\xi_*\in K_{1,*}$, we have
\begin{equation*}
 \mu_\varepsilon=\frac{4\varepsilon}{\lambda_{1,*}}
       \int_\Omega G_{\lambda_{1,*},\Omega}\left(\xi_*,y\right)^2\,dy+o\left(\varepsilon\right).
\end{equation*}
\end{corollary}

Corollary~\ref{thm3} holds even if $\hat\lambda_1=\lambda_1$. We do not claim that the solutions so obtained have least energy.

\medskip

For $i\geq2$, the same argument applies if $\lambda_{i,*}>\lambda_i$. If $\lambda_{i,*}=\lambda_i$, we cannot define the Robin function at $\lambda_{i,*}$. In either case, by~\cite{CP2025}, for any $\lambda_*\in\left(\lambda_i,\lambda_{i+1}\right)$ with $\lambda_*\geq\lambda_{i,*}$, the set $\mathcal N_{\lambda_*}=\left\{x\in\Omega\mid g_{\lambda_*,\Omega}\left(x\right)=0\right\}$ is nonempty.
Thus, the idea is to follow Gladiali, Grossi, Luo and Yan~\cite{GGLY2025} to create a nondegenerate critical point by removing a small ball centered at a regular zero of $g_{\lambda_*,\Omega}$. The Robin function of the resulting domain has a nondegenerate critical point near the hole. By varying $\lambda$ slightly, we can make the critical value zero.

\begin{corollary}\label{corollary1}
Let $i\geq2$, $\lambda_*\in\left(\lambda_i,\lambda_{i+1}\right)$ with $\lambda_*\geq\lambda_{i,*}$ and $P\in\mathcal N_{\lambda_*}$. For every neighborhood $U$ of $P$ in $\Omega$ and every open interval $I\subset\left(\lambda_i,\lambda_{i+1}\right)$ containing $\lambda_*$, there exist $Q\in U$ and $\bar\lambda\in I$ with the following property. For all sufficiently small $\delta>0$, there exist $\xi_\delta\in\Omega_{\delta,Q}:=\Omega\setminus\overline{B_\delta\left(Q\right)}$ and $\lambda_\delta\notin\sigma\left(-\Delta_{\Omega_{\delta,Q}}\right)$ such that
\begin{equation*}
 \lambda_\delta=\bar\lambda+\mathcal O\left(\delta^{1/3}\right)\quad\text{and}\quad
 \xi_\delta=Q+\mathcal O\left(\delta^{1/3}\right).
\end{equation*}
Problem \eqref{bn} on $\Omega_{\delta,Q}$ admits a family of one-bubble sign-changing solutions concentrating at $\xi_\delta$ as $\lambda\downarrow\lambda_\delta$. If $\nabla g_{\lambda_*,\Omega}\left(P\right)\ne0$, one can take $Q=P$ and $\bar\lambda=\lambda_*$.
\end{corollary}

For $k\geq2$, we can prescribe any $\bar\lambda>\lambda_1$ outside the Dirichlet spectrum of $\Omega$. Inspired by Musso and Pistoia~\cite{MP2003}, we first find a regular zero of $\sigma_1\left(\bar\lambda,\cdot\right)$ with all the $k$ points close to $\partial\Omega$. Again, we remove a small ball near each point to obtain a nondegenerate critical point of the least eigenvalue. Since $\bar\lambda$ is fixed, we move the $k$ balls together in the inward normal direction to make the critical value zero.

\begin{theorem}\label{thm10}
Let $\Omega\subset\mathbb R^3$ be a smooth bounded domain, $k\geq2$ and $\bar\lambda>\lambda_1\left[\Omega\right]$ with $\bar\lambda\notin\sigma\left(-\Delta_\Omega\right)$.
Then there exist $k$ distinct points $P_1^0,\ldots,P_k^0\in\Omega$, a unit vector $\nu\in\mathbb R^3$ and $\delta_0>0$ with the following property.
For $0<\delta<\delta_0$, there exist $q_\delta\in\mathbb R$ and $z_{i,\delta}\in\mathbb R^3$, with $q_\delta\to q_*>0$ and $z_{i,\delta}\to z_i^*\ne0$ as $\delta\to0$, such that the points
\begin{equation*}
 P_{i,\delta}=P_i^0+\delta^{1/3} q_\delta\nu\quad\text{and}\quad
 \xi_{i,\delta}=P_{i,\delta}+\delta^{1/3} z_{i,\delta}
\end{equation*}
and the domain $\Omega_{\delta,q_\delta}=\Omega\setminus\bigcup_{i=1}^k\overline{B_\delta\left(P_{i,\delta}\right)}$ satisfy
\begin{equation*}
 \bar\lambda>\lambda_1\left[\Omega_{\delta,q_\delta}\right]\quad\text{and}\quad
 \bar\lambda\notin\sigma\left(-\Delta_{\Omega_{\delta,q_\delta}}\right).
\end{equation*}
Moreover, the smallest eigenvalue $\sigma_1\left(\bar\lambda,\Omega_{\delta,q_\delta},\boldsymbol\xi_\delta\right)$ is simple and equal to zero with a strictly positive unit eigenvector $v_\delta$, and
\begin{equation*}
 D_{\boldsymbol\xi}\sigma_1\left(\bar\lambda,\Omega_{\delta,q_\delta},\boldsymbol\xi_\delta\right)=0
 \quad\text{and}\quad
 \det D_{\boldsymbol\xi}^2\sigma_1\left(\bar\lambda,\Omega_{\delta,q_\delta},\boldsymbol\xi_\delta\right)\ne0.
\end{equation*}
\end{theorem}

Combining Theorems~\ref{thm1}$\left(i\right)$ and~\ref{thm10}, we obtain the following corollary.
\begin{corollary}\label{coro-k-holes}
Let $k\geq2$ and $\bar\lambda>\lambda_1\left[\Omega\right]$ with $\bar\lambda\notin\sigma\left(-\Delta_\Omega\right)$. For each sufficiently small $\delta>0$, let $\Omega_{\delta,q_\delta}$ and $\xi_{1,\delta},\ldots,\xi_{k,\delta}$ be as in Theorem~\ref{thm10}. Then problem \eqref{bn} on $\Omega_{\delta,q_\delta}$ admits a family of $k$-bubble sign-changing solutions concentrating at $\xi_{1,\delta},\ldots,\xi_{k,\delta}$ as $\lambda\downarrow\bar\lambda$.
\end{corollary}

\medskip
\subsubsection{The resonant case.}
Let $\lambda_*=\lambda_\kappa$. In this case, to avoid the singularity of $G_{\lambda,\Omega}$ at $\lambda_\kappa$, we use the Hilbert--Green function $G_{\lambda,\Omega}^\perp$ defined by
\begin{equation}\label{hilbert-green}
 \left\{\begin{aligned}
  &\left(-\Delta_y-\lambda\right)G_{\lambda,\Omega}^\perp\left(x,y\right)
 =\delta_x\left(y\right)-\sum_{\ell=1}^{m_\kappa}e_{\kappa,\ell}\left(x\right)e_{\kappa,\ell}\left(y\right)
   \quad\text{in }\Omega,\\
  &G_{\lambda,\Omega}^\perp\left(x,y\right)=0 \quad\text{on }\partial\Omega,\\
  &\int_\Omega G_{\lambda,\Omega}^\perp\left(x,y\right)e_{\kappa,\ell}\left(y\right)\,dy=0
   \quad\text{for}\quad 1\leq\ell\leq m_\kappa.
 \end{aligned}\right.
\end{equation}
As in \eqref{green-matrix}, with $H_{\lambda,\Omega}^\perp\left(x,y\right)=\Gamma\left(x-y\right)-G_{\lambda,\Omega}^\perp\left(x,y\right)$ and $g_{\lambda,\Omega}^\perp\left(x\right)=H_{\lambda,\Omega}^\perp\left(x,x\right)$, we define the Hilbert--Green matrix by
\begin{equation}\label{hg-matrix}
 \left(M_\lambda^\perp\left(\boldsymbol\xi\right)\right)_{ij}=
 \left\{\begin{aligned}
  &g_{\lambda,\Omega}^\perp\left(\xi_i\right)\quad\text{if}\quad i=j,\\
  &-G_{\lambda,\Omega}^\perp\left(\xi_i,\xi_j\right)\quad\text{if}\quad i\ne j.
 \end{aligned}\right.
\end{equation}
For a fixed $\kappa$, let
\begin{equation}\label{mixed-term}
 E\left(\boldsymbol\xi\right)=\left(e_{\kappa,\ell}\left(\xi_j\right)\right)_{
  1\leq\ell\leq m_\kappa,\;1\leq j\leq k}.
\end{equation}
For $\kappa\geq2$ and $k>m_\kappa$, suppose that $E_*=E\left(\boldsymbol\xi_*\right)$ has rank $m_\kappa$ at some $\boldsymbol\xi_*\in\Omega_k^*$.
Since the rank is constant in a neighborhood of $\boldsymbol\xi_*$, we can choose a smooth $k\times\left(k-m_\kappa\right)$ matrix $Z\left(\boldsymbol\xi\right)$ whose columns form an orthonormal basis of $\ker E\left(\boldsymbol\xi\right)$. Let
\begin{equation}\label{MQ}
 Q_{\lambda_\kappa}\left(\boldsymbol\xi\right)
 =Z\left(\boldsymbol\xi\right)^TM_{\lambda_\kappa}^\perp\left(\boldsymbol\xi\right)Z\left(\boldsymbol\xi\right).
\end{equation}
Since any two such matrices $Q_{\lambda_\kappa}\left(\boldsymbol\xi\right)$ are orthogonally similar, their eigenvalues are independent of the choice of $Z\left(\boldsymbol\xi\right)$. If $0$ is a simple eigenvalue of $Q_{\lambda_\kappa}\left(\boldsymbol\xi_*\right)$, we denote by $\sigma_{\lambda_\kappa}\left(\boldsymbol\xi\right)$ its continuation for $\boldsymbol\xi$ close to $\boldsymbol\xi_*$.
\begin{theorem}\label{thm2}
Let $\kappa\geq2$, $k>m_\kappa$ and $\boldsymbol\xi_*\in\Omega_k^*$.
Assume that $\operatorname{rank}E_*=m_\kappa$ and that
$Q_{\lambda_\kappa}\left(\boldsymbol\xi_*\right)$ has a simple zero eigenvalue $\sigma_{\lambda_\kappa}\left(\boldsymbol\xi_*\right)$
with an eigenvector $p_{\lambda_\kappa}\left(\boldsymbol\xi_*\right)$ such that $a_{\lambda_\kappa}\left(\boldsymbol\xi_*\right):=Z\left(\boldsymbol\xi_*\right)p_{\lambda_\kappa}\left(\boldsymbol\xi_*\right)\in\left(0,\infty\right)^k$, and assume that
\begin{equation*}
 D_{\boldsymbol\xi}\sigma_{\lambda_\kappa}\left(\boldsymbol\xi_*\right)=0\quad\text{and}\quad
 \det D_{\boldsymbol\xi}^2\sigma_{\lambda_\kappa}\left(\boldsymbol\xi_*\right)\ne0.
\end{equation*}
Then, for every sufficiently small $\varepsilon=\lambda-\lambda_\kappa>0$, problem \eqref{bn} admits a sign-changing solution
\begin{equation*}
 u_\varepsilon=\sum_{j=1}^k \left(\mathcal U_{\mu_j,\xi_j}+\pi^\perp_{\mu_j,\xi_j}\right)
   +\sum_{\ell=1}^{m_\kappa}\tau_\ell e_{\kappa,\ell}+\phi_\varepsilon,
\end{equation*}
where $\pi^\perp_{\mu_j,\xi_j}$ is defined by \eqref{pi-eqn2}, $\xi_j\to\xi_{j,*}$ and $\left\|\phi_\varepsilon\right\|\to0$ as $\varepsilon\to0^+$.
Moreover,
\begin{equation}\label{Wu01}
 \mu_j=\varepsilon \varsigma_{\lambda_\kappa}\left(\boldsymbol\xi_*\right)^2 a_{\lambda_\kappa,j}\left(\boldsymbol\xi_*\right)^2+\mathcal O\left(\varepsilon^{3/2}\right)
 \quad\text{and}\quad
 \boldsymbol\tau=\varepsilon^{1/2}\varsigma_{\lambda_\kappa}\left(\boldsymbol\xi_*\right)b_{\lambda_\kappa}\left(\boldsymbol\xi_*\right)+\mathcal O\left(\varepsilon\right)
\end{equation}
for $1\leq j\leq k$, where
\begin{equation*}
\left\{\begin{aligned}
  &b_{\lambda_\kappa}\left(\boldsymbol\xi_*\right)=4\pi\alpha_3\left(E_*E_*^T\right)^{-1}E_*M_{\lambda_\kappa}^\perp\left(\boldsymbol\xi_*\right)a_{\lambda_\kappa}\left(\boldsymbol\xi_*\right),\\
  &\gamma_{\lambda_\kappa}\left(\boldsymbol\xi_*\right)=-a_{\lambda_\kappa}\left(\boldsymbol\xi_*\right)^T\left.\partial_\lambda M_\lambda^\perp\left(\boldsymbol\xi_*\right)\right|_{\lambda=\lambda_\kappa}a_{\lambda_\kappa}\left(\boldsymbol\xi_*\right)>0,\\
  &\varsigma_{\lambda_\kappa}\left(\boldsymbol\xi_*\right)=
 \sqrt{\frac{4\left(\gamma_{\lambda_\kappa}\left(\boldsymbol\xi_*\right)+\left|b_{\lambda_\kappa}\left(\boldsymbol\xi_*\right)\right|^2/\left(4\pi\alpha_3\right)^2\right)}
      {\lambda_\kappa\sum_{j=1}^k a_{\lambda_\kappa,j}\left(\boldsymbol\xi_*\right)^4}}.
 \end{aligned}\right.
\end{equation*}
\end{theorem}

As in Theorem~\ref{thm1}, we have $\lambda\downarrow\lambda_*$.
By the choice of $Z\left(\boldsymbol\xi_*\right)$, we have $E_*a_{\lambda_\kappa}\left(\boldsymbol\xi_*\right)=0$, i.e.,
\begin{equation}\label{Wu02}
 \sum_{j=1}^k a_{\lambda_\kappa,j}\left(\boldsymbol\xi_*\right)e\left(\xi_{j,*}\right)=0
 \qquad\text{for all}\qquad e\in\Xi_\kappa.
\end{equation}
For $\kappa=1$, no positive weights can satisfy \eqref{Wu02}, since $e_{1,1}>0$ in $\Omega$.

\medskip

To see why we impose \eqref{Wu02}, let us consider the Green matrix for $\lambda=\lambda_\kappa+\varepsilon$ with $\varepsilon>0$ small.
By Lemma~\ref{lemA4}, we have
\begin{equation*}
 G_{\lambda,\Omega}\left(x,y\right)
 =G_{\lambda,\Omega}^\perp\left(x,y\right)
 -\frac1\varepsilon\sum_{\ell=1}^{m_\kappa}e_{\kappa,\ell}\left(x\right)e_{\kappa,\ell}\left(y\right).
\end{equation*}
It follows from \eqref{green-matrix} and \eqref{hg-matrix} that, for any $a\in\mathbb R^k$,
\begin{equation}\label{Wu03}
 M_\lambda\left(\boldsymbol\xi\right)a
 =M_\lambda^\perp\left(\boldsymbol\xi\right)a
 +\frac1\varepsilon E\left(\boldsymbol\xi\right)^T E\left(\boldsymbol\xi\right)a.
\end{equation}
Since $\ker\left(E\left(\boldsymbol\xi\right)^TE\left(\boldsymbol\xi\right)\right)=\ker E\left(\boldsymbol\xi\right)$, for fixed $\boldsymbol\xi$ and $a$ the left-hand side of \eqref{Wu03} stays bounded as $\lambda\downarrow\lambda_\kappa$ if and only if $E\left(\boldsymbol\xi\right)a=0$.

\medskip

Since $E\left(\boldsymbol\xi\right)Z\left(\boldsymbol\xi\right)=0$, it follows from \eqref{Wu03} that $Z\left(\boldsymbol\xi\right)^TM_\lambda\left(\boldsymbol\xi\right)Z\left(\boldsymbol\xi\right)\to Q_{\lambda_\kappa}\left(\boldsymbol\xi\right)$ as $\lambda\downarrow\lambda_\kappa$. By Kato's perturbation theory~\cite{Kato1995}, the $k-m_\kappa$ bounded eigenvalues of $M_\lambda\left(\boldsymbol\xi\right)$ converge to those of $Q_{\lambda_\kappa}\left(\boldsymbol\xi\right)$. At $\boldsymbol\xi=\boldsymbol\xi_*$, only one of them tends to zero. Its first-order expansion determines the coefficient in the formula for $\mu_j$ in \eqref{Wu01}.

\medskip

As in~\cite{LVWW}, we require $\phi_\varepsilon$ to be orthogonal to $\Xi_\kappa$. In dimension five the linear and nonlinear terms involving the eigenfunction cancel to leading order, so that we can determine its coefficient independently of the bubbles. In dimension three, projecting the equation onto $\Xi_\kappa$, we find that the projections of $\mathcal U_{\mu_j,\xi_j}^5$, $1\leq j\leq k$, have to cancel each other to leading order. This is precisely \eqref{Wu02}.

\medskip

If $\lambda_\kappa$ is simple, \eqref{Wu02} reduces to a single equation. Since all the weights are positive, we choose the $k$ points on both sides of the nodal set of $e_{\kappa,1}$ near a regular zero. To obtain a critical point of the least eigenvalue of the restricted matrix, we again remove two small balls symmetrically about each point. It remains to choose their common radius so that the critical value is zero. Here the limiting parameter is an eigenvalue of the perforated domain.

\begin{theorem}\label{thm11}
Let $k,\kappa\geq2$ and suppose that $\lambda_\kappa\left[\Omega\right]$ is simple. Let $J$ be a sufficiently small closed interval centered at $\lambda_\kappa\left[\Omega\right]$, as in \eqref{def-J}. There exists a configuration $\boldsymbol P^0\in\Omega_k^*$ at which $\operatorname{rank}E\left(\boldsymbol P^0\right)=1$ and the smallest eigenvalue $\sigma_0$ of $Q_{\lambda_\kappa}\left(\boldsymbol P^0\right)$ is negative and simple.
The corresponding unit eigenvector $p_0$ can be chosen so that $Z\left(\boldsymbol P^0\right)p_0\in\left(0,\infty\right)^k$.
Fix any unit vector $\nu\in\mathbb R^3$. For all sufficiently small $s>0$, we can choose $t_s>0$ and $z_{i,s}\in\mathbb R^3$, $1\leq i\leq k$, with $t_s\to t_*>0$ and $z_{i,s}\to0$ as $s\to0$, such that the following assertions hold for $\delta=t_s s^2$, $\xi_{i,s}=P_i^0+s z_{i,s}$ and
\begin{equation*}
 \Omega_{\delta,s}=\Omega\setminus
 \bigcup_{i=1}^k\left(\overline{B_\delta\left(P_i^0+s\nu\right)}\cup\overline{B_\delta\left(P_i^0-s\nu\right)}\right).
\end{equation*}
\begin{enumerate}
 \item[$\left(a\right)$] The unique Dirichlet eigenvalue $\lambda_\delta\left(s\right)$ of $\Omega_{\delta,s}$ in $J$ is simple and converges to $\lambda_\kappa\left[\Omega\right]$ as $s\to0$.
 \item[$\left(b\right)$] For an $L^2$-normalized eigenfunction $e_s$ associated with $\lambda_\delta\left(s\right)$, the row $E_s\left(\boldsymbol\xi\right)=\left(e_s\left(\xi_1\right),\ldots,e_s\left(\xi_k\right)\right)$ has rank one at $\boldsymbol\xi_s$.
 \item[$\left(c\right)$] Let the columns of $Z_s\left(\boldsymbol\xi\right)$ form an orthonormal basis of $\ker E_s\left(\boldsymbol\xi\right)$ near $\boldsymbol\xi_s$. The smallest eigenvalue $\sigma_s\left(\boldsymbol\xi\right)$ of the restricted matrix
 \begin{equation*}
 Q_s\left(\boldsymbol\xi\right)=Z_s\left(\boldsymbol\xi\right)^T M^\perp_{\lambda_\delta\left(s\right),\Omega_{\delta,s}}\left(\boldsymbol\xi\right)Z_s\left(\boldsymbol\xi\right)
 \end{equation*}
 is simple at $\boldsymbol\xi_s$ and satisfies
 \begin{equation*}
 \sigma_s\left(\boldsymbol\xi_s\right)=0,\qquad D_{\boldsymbol\xi}\sigma_s\left(\boldsymbol\xi_s\right)=0
 \quad\text{and}\quad \det D_{\boldsymbol\xi}^2\sigma_s\left(\boldsymbol\xi_s\right)\ne0.
 \end{equation*}
 The corresponding unit eigenvector $p_s$ can be chosen so that $Z_s\left(\boldsymbol\xi_s\right)p_s\in\left(0,\infty\right)^k$.
\end{enumerate}
\end{theorem}

\medskip
We recall that the Dirichlet spectrum is simple for generic domains~\cite{M1973,M1976,U1976}. Theorems~\ref{thm2} and~\ref{thm11} give the following corollary.

\begin{corollary}\label{coro-res-k-holes}
Let $k,\kappa\geq2$ and suppose that the Dirichlet spectrum of $\Omega$ is simple. For any fixed unit vector $\nu\in\mathbb R^3$ and all sufficiently small $s>0$, let $\Omega_{\delta,s}$ and $\xi_{1,s},\ldots,\xi_{k,s}$ be as in Theorem~\ref{thm11}. Then $\lambda_\kappa\left[\Omega_{\delta,s}\right]$ is simple and converges to $\lambda_\kappa\left[\Omega\right]$ as $s\to0$. For each such $s$, problem \eqref{bn} on $\Omega_{\delta,s}$ admits a family of $k$-bubble sign-changing solutions concentrating at $\xi_{1,s},\ldots,\xi_{k,s}$ as $\lambda\downarrow\lambda_\kappa\left[\Omega_{\delta,s}\right]$.
\end{corollary}

\subsection{Structure of the paper}
In Section~\ref{sec:setup}, we compare the two approximations and expand the projected bubbles. We solve the projected problem in Section~\ref{sec:projected} and derive the equations for the parameters in Section~\ref{sec:finite}. Section~\ref{sec:reduced} is devoted to the proofs of Theorems~\ref{thm1} and~\ref{thm2} and Corollary~\ref{thm3}. We study the nonresonant and resonant cases on perforated domains in Sections~\ref{sec:nonres-holes} and~\ref{sec:res-holes}, respectively. The properties of the Hilbert--Green function and the estimates on perforated domains and near the boundary are given in Appendices~\ref{sec:hilbert-app}--\ref{sec:half-app}.

\section{The approximate solution}\label{sec:setup}
\subsection{Gluing and projection}\label{sec:gluing}
Let us compare the two approximations in Section~\ref{sec:main}. As in the radial case, suppose that
\begin{equation*}
\lambda_*=\lambda_0\left[D\right]=\lambda_\kappa\left[A\right]
 \quad\text{and}\quad \lambda_*\notin\sigma\left(-\Delta_\Omega\right)
\end{equation*}
for some smooth domain $D\Subset\Omega$ and $A=\Omega\setminus\overline D$. To vary the common boundary of $D$ and $A$, let $\Phi^t$ be a smooth family of diffeomorphisms of $\overline\Omega$ with $\Phi^0=\mathrm{id}$ and set
\begin{equation}\label{domain2}
 D_t=\Phi^t\left(D\right),\quad A_t=\Omega\setminus\overline{D_t}\quad\text{and}\quad
 \Sigma_t=\partial D_t.
\end{equation}
Let $\lambda=\lambda_*+\varepsilon$ with $\varepsilon>0$ small. We take $\xi\in D_t$ with $\operatorname{dist}\left(\xi,\Sigma_t\right)\geq d>0$ independently of $t$.
Since $\lambda_*<\lambda_1\left[D\right]$, for $\left|t\right|$ and $\varepsilon$ small the inner projection $W_t$ of~\cite{DDM2004} is uniquely determined by
\begin{equation}\label{inner-equ}
\left\{\begin{aligned}
  &\left(-\Delta-\lambda\right) W_t=\mathcal U_{\mu,\xi}^5\quad\text{in }D_t,\\
  &W_t=0\quad\text{on }\Sigma_t.
 \end{aligned}\right.
\end{equation}
Suppose that $\lambda_\kappa\left[A\right]$ is simple. For $\left|t\right|$ small, we denote by $\lambda_\kappa\left[A_t\right]$ the continuation of this simple eigenvalue to $A_t$.
Let $e_t$ be a solution of
\begin{equation}\label{eigen-pre}
\left\{\begin{aligned}
  &-\Delta e_t=\lambda_\kappa\left[A_t\right] e_t\quad\text{in }A_t,\\
  &e_t=0\quad\text{on }\partial A_t
 \end{aligned}\right.
\end{equation}
with $\left\|e_t\right\|_{L^2\left(A_t\right)}=1$.
By~\cite{GS1952,H2005,BW2023}, $\lambda_\kappa\left[A_t\right]$ depends smoothly on $t$ and hence $\lambda_\kappa\left[A_t\right]=\lambda_*+\mathcal O\left(t\right)$. We extend $W_t$ and $e_t$ by zero to $\Omega$ and set $w_0=W_t-\tau_{\rm out}e_t$. Then $w_0$ is continuous across $\Sigma_t$. We take
\begin{equation}\label{regime1}
 \mu\sim\varepsilon,\quad \tau_{\rm out}\sim\sqrt\varepsilon\quad\text{and}\quad \left|t\right|\leq C\varepsilon.
\end{equation}
It follows that
\begin{equation}\label{outer-est}
 \lambda-\lambda_\kappa\left[A_t\right]=\varepsilon+\lambda_\kappa\left[A\right]-\lambda_\kappa\left[A_t\right]=\mathcal O\left(\varepsilon\right)
\end{equation}
and $\tau_{\rm out}$ is of the same order as $\mathcal U_{\mu,\xi}$ away from $\xi$.

Denote by $n_t$ the outer unit normal to $D_t$. The jump of the normal derivative of $w_0$ on $\Sigma_t$ is $\mathcal J_t=\partial_{n_t}W_t+\tau_{\rm out}\partial_{n_t}e_t$, where the derivatives are taken from $D_t$ and $A_t$, respectively. Integrating by parts in $D_t$ and $A_t$ and noticing that the outer unit normal to $A_t$ on $\Sigma_t$ is $-n_t$, we obtain, for any $\phi\in H_0^1\left(\Omega\right)$,
{\small\begin{equation}\label{pieceidentity}
 \begin{aligned}
 \int_\Omega\left(\nabla w_0\cdot\nabla\phi-\lambda w_0\phi\right)\,dx
 =\int_{D_t}\mathcal U_{\mu,\xi}^5\phi\,dx+\tau_{\rm out}\left(\lambda-\lambda_\kappa\left[A_t\right]\right)\int_{A_t}e_t\phi\,dx
  +\int_{\Sigma_t}\mathcal J_t\phi\,dS.
 \end{aligned}
\end{equation}}
By \eqref{regime1} and \eqref{outer-est}, $\tau_{\rm out}\left(\lambda-\lambda_\kappa\left[A_t\right]\right)=\mathcal O\left(\varepsilon^{3/2}\right)$. For the last term in \eqref{pieceidentity}, using the boundary estimates away from $\xi$ and the trace inequality, we only obtain
\begin{equation*}
 \left|\int_{\Sigma_t}\mathcal J_t\phi\,dS\right|
 \leq C\left(\sqrt\mu+\left|\tau_{\rm out}\right|\right)\left\|\nabla\phi\right\|_{L^2\left(\Omega\right)}
 =\mathcal O\left(\sqrt\varepsilon\right)\left\|\nabla\phi\right\|_{L^2\left(\Omega\right)}.
\end{equation*}
We first remove this term. By the Riesz representation theorem, there exists $\psi_t\in H_0^1\left(\Omega\right)$ such that
\begin{equation}\label{psi-global}
 \int_\Omega\nabla\psi_t\cdot\nabla\phi\,dx
 =-\int_{\Sigma_t}\mathcal J_t\phi\,dS\qquad\text{for all}\qquad\phi\in H_0^1\left(\Omega\right).
\end{equation}
On replacing $w_0$ by $w_0+\psi_t$ in \eqref{pieceidentity}, the last term becomes $-\lambda\int_\Omega\psi_t\phi\,dx$. Since $\lambda_*\notin\sigma\left(-\Delta_\Omega\right)$, we can further take $\varphi_t$ satisfying
\begin{equation}\label{varphi-global}
\left\{\begin{aligned}
  &\left(-\Delta-\lambda\right)\varphi_t=\lambda\psi_t\quad\text{in }\Omega,\\
  &\varphi_t=0\quad\text{on }\partial\Omega.
 \end{aligned}\right.
\end{equation}
It follows from \eqref{pieceidentity}--\eqref{varphi-global} that
\begin{equation}\label{ansatz-initial}
 \mathfrak w_1=W_t-\tau_{\rm out}e_t+\psi_t+\varphi_t
\end{equation}
satisfies
\begin{equation}\label{w-global}
 \left\{\begin{aligned}
  &\left(-\Delta-\lambda\right)\mathfrak w_1
 =\mathcal U_{\mu,\xi}^5\chi_{D_t}+\tau_{\rm out}\left(\lambda-\lambda_\kappa\left[A_t\right]\right)e_t
 \quad\text{in }\Omega,\\
  &\mathfrak w_1=0\quad\text{on }\partial\Omega,
 \end{aligned}\right.
\end{equation}
where $\chi_{D_t}$ is the characteristic function of $D_t$. Subtracting \eqref{global-proj} from \eqref{w-global}, we obtain
\begin{equation}\label{gluing-proj-equ}
\left\{\begin{aligned}
  &\left(-\Delta-\lambda\right)\left(\mathfrak w_1-\mathcal W_{\mu,\xi}\right)=\tau_{\rm out}\left(\lambda-\lambda_\kappa\left[A_t\right]\right)e_t-\mathcal U_{\mu,\xi}^5\chi_{A_t}\quad\text{in }\Omega,\\
  &\mathfrak w_1-\mathcal W_{\mu,\xi}=0\quad\text{on }\partial\Omega.
 \end{aligned}\right.
\end{equation}
Since $\left|x-\xi\right|\geq d$ in $A_t$ and $\left\|e_t\right\|_{L^2}=1$, the two terms on the right-hand side of \eqref{gluing-proj-equ} are $\mathcal O\left(\varepsilon^{3/2}\right)$ and $\mathcal O\left(\mu^{5/2}\right)$ in $L^2\left(\Omega\right)$, respectively. For $\lambda$ close to $\lambda_*$, $\left(-\Delta-\lambda\right)^{-1}$ is uniformly bounded from $L^2\left(\Omega\right)$ to $H^2\left(\Omega\right)\cap H^1_0\left(\Omega\right)$. Thus, by the Sobolev embedding $H^2\left(\Omega\right)\hookrightarrow L^\infty\left(\Omega\right)$, we have
\begin{equation}\label{gluing-proj-est}
 \left\|\mathfrak w_1-\mathcal W_{\mu,\xi}\right\|_{L^\infty\left(\Omega\right)}
 \leq C\left(\varepsilon\left|\tau_{\rm out}\right|+\mu^{5/2}\right)
 =\mathcal O\left(\varepsilon^{3/2}\right).
\end{equation}
In particular, under \eqref{regime1}, the choice of $\Sigma_t$ and $\tau_{\rm out}$ does not affect the leading term of $\mathfrak w_1$.

\subsection{The kernel of the linearized equation}
For the derivatives of $\mathcal U_{\mu,\xi}$ we use the orthogonal projection onto $H_0^1\left(\Omega\right)$. For $\mathcal U_{\mu,\xi}$ itself we use $-\Delta-\lambda$, restricted to $\Xi_\kappa^\perp$ when $\lambda\to\lambda_\kappa$.

By the nondegeneracy of the bubble $\mathcal U_{\mu,\xi}$ in \eqref{talenti}, every solution in $D^{1,2}\left(\mathbb R^3\right)$ of the linearized equation
\begin{equation}\label{projpsi-eqn}
 -\Delta\Psi_{\mu,\xi}=5\mathcal U_{\mu,\xi}^4\Psi_{\mu,\xi}
 \quad\text{in }\mathbb R^3
\end{equation}
is a linear combination of the four functions
\begin{empheq}[left=\empheqlbrace]{align}
 &\Psi_{\mu,\xi}^0\left(x\right)=\partial_\mu\mathcal U_{\mu,\xi}\left(x\right)
 =\frac{\alpha_3}{2\sqrt\mu}\frac{\left|x-\xi\right|^2-\mu^2}{\left(\mu^2+\left|x-\xi\right|^2\right)^{3/2}},\label{psi0}\\
 &\Psi_{\mu,\xi}^i\left(x\right)=\partial_{\xi_i}\mathcal U_{\mu,\xi}\left(x\right)
 =\alpha_3\sqrt\mu\,\frac{x_i-\xi_i}{\left(\mu^2+\left|x-\xi\right|^2\right)^{3/2}}
 \quad\text{for}\quad 1\leq i\leq3.\label{psi}
\end{empheq}
For $0\leq i\leq3$, the projection $\mathcal Z_{\mu,\xi}^i$ of $\Psi_{\mu,\xi}^i$ onto $H_0^1\left(\Omega\right)$ satisfies
\begin{equation*}
 \left\{\begin{aligned}
  &-\Delta\mathcal Z_{\mu,\xi}^i=5\mathcal U_{\mu,\xi}^4\Psi_{\mu,\xi}^i\quad\text{in }\Omega,\\
  &\mathcal Z_{\mu,\xi}^i=0\quad\text{on }\partial\Omega.
 \end{aligned}\right.
\end{equation*}
Both $\Psi_{\mu,\xi}^i-\mathcal Z_{\mu,\xi}^i$ and $H_{0,\Omega}\left(\cdot,\xi\right)$ are harmonic in $\Omega$, with boundary values $\Psi_{\mu,\xi}^i$ and $\Gamma\left(\cdot-\xi\right)$, respectively. Expanding \eqref{psi0} and \eqref{psi} on $\partial\Omega$ and using the maximum principle, we obtain
\begin{empheq}[left=\empheqlbrace]{align}
 &\mathcal Z_{\mu,\xi}^0\left(x\right)=\Psi_{\mu,\xi}^0\left(x\right)-2\pi\alpha_3\mu^{-1/2}H_{0,\Omega}\left(x,\xi\right)
 +\mathcal O\left(\mu^{3/2}\right),\label{projpsi0}\\
 &\mathcal Z_{\mu,\xi}^i\left(x\right)=\Psi_{\mu,\xi}^i\left(x\right)-4\pi\alpha_3\mu^{1/2}\partial_{\xi_i}H_{0,\Omega}\left(x,\xi\right)
 +\mathcal O\left(\mu^{5/2}\right)\label{projpsi}
\end{empheq}
for $1\leq i\leq3$, uniformly for $x\in\Omega$ and $\xi$ in any compact subset of $\Omega$.

\subsection{Expansion of the projected bubbles}
For $\lambda=\lambda_*+\varepsilon$ as in Theorem~\ref{thm1}, recall that $\mathcal W_{\mu,\xi}$ solves \eqref{global-proj}. Since $-\Delta\mathcal U_{\mu,\xi}=\mathcal U_{\mu,\xi}^5$, the correction $\pi_{\mu,\xi}=\mathcal W_{\mu,\xi}-\mathcal U_{\mu,\xi}$ satisfies
\begin{equation}\label{pi-eqn1}
 \left\{\begin{aligned}
  &-\Delta\pi_{\mu,\xi}=\lambda\pi_{\mu,\xi}+\lambda\mathcal U_{\mu,\xi}\quad\text{in }\Omega,\\
  &\pi_{\mu,\xi}=-\mathcal U_{\mu,\xi}\quad\text{on }\partial\Omega.
 \end{aligned}\right.
\end{equation}
When $\lambda=\lambda_\kappa+\varepsilon$, the inverse of $-\Delta-\lambda$ acts on $\Xi_\kappa$ by multiplication by $-1/\varepsilon$. Following~\cite{LVWW}, we first solve the equation on $\Xi_\kappa^\perp$ and leave the coefficients of the eigenfunctions as free parameters. Thus, we take $\mathcal W_{\mu,\xi}^\perp=\mathcal U_{\mu,\xi}+\pi_{\mu,\xi}^\perp$, where
\begin{equation}\label{pi-eqn2}
 \left\{\begin{aligned}
  &-\Delta\pi_{\mu,\xi}^\perp=\lambda\pi_{\mu,\xi}^\perp+\lambda\mathcal U_{\mu,\xi}
 -\sum_{\ell=1}^{m_\kappa}\mathfrak b_{\mu,\xi,\ell}e_{\kappa,\ell}\quad\text{in }\Omega,\\
  &\pi_{\mu,\xi}^\perp=-\mathcal U_{\mu,\xi}\quad\text{on }\partial\Omega,\\
  &\left\langle\mathcal U_{\mu,\xi}+\pi_{\mu,\xi}^\perp,e_{\kappa,\ell}\right\rangle_{L^2}=0\quad\text{for}\quad 1\leq\ell\leq m_\kappa.
 \end{aligned}\right.
\end{equation}
Testing the equation for $\mathcal W_{\mu,\xi}^\perp$ with $e_{\kappa,\ell}$, we obtain
\begin{equation*}
 \mathfrak b_{\mu,\xi,\ell}=\left\langle\mathcal U_{\mu,\xi}^5,e_{\kappa,\ell}\right\rangle_{L^2}.
\end{equation*}
Thus, by Lemma~\ref{lemA4} applied to $\mathcal U_{\mu,\xi}^5$, the solution of \eqref{global-proj} for $\lambda=\lambda_\kappa+\varepsilon$ satisfies
\begin{equation*}
 \mathcal W_{\mu,\xi}=\mathcal W_{\mu,\xi}^\perp
 -\frac1\varepsilon\sum_{\ell=1}^{m_\kappa}\mathfrak b_{\mu,\xi,\ell}e_{\kappa,\ell}.
\end{equation*}

In the expansions of $\pi_{\mu,\xi}$ and $\pi_{\mu,\xi}^\perp$, the first terms involve $H_{\lambda,\Omega}$ and $H_{\lambda,\Omega}^\perp$, respectively. When these terms cancel in the equations for the scales, we need the next term, which is the same in both expansions. Following~\cite{DDM2004,MS2018}, let $\mathcal D_0$ be the radial solution of
\begin{equation}\label{ap01}
 \left\{\begin{aligned}
  &\Delta\mathcal D_0=-\lambda\alpha_3\left(\frac1{\sqrt{1+\left|z\right|^2}}-\frac1{\left|z\right|}\right)\quad\text{in }\mathbb R^3,\\
  &\mathcal D_0\left(z\right)\to0\quad\text{as }\left|z\right|\to\infty.
 \end{aligned}\right.
\end{equation}
Setting $r=\left|z\right|$ and integrating \eqref{ap01}, we have
\begin{equation*}
 r^2\mathcal D_0'\left(r\right)=\lambda\alpha_3\int_0^r\left(t-\frac{t^2}{\sqrt{1+t^2}}\right)\,dt.
\end{equation*}
Thus, $\mathcal D_0$ is Lipschitz continuous and
\begin{equation*}
 \mathcal D_0\left(r\right)=-\frac{\lambda\alpha_3}{2}\frac{\log r}{r}+\mathcal O\left(r^{-1}\right)
 \quad\text{as }r\to\infty.
\end{equation*}
In particular, $\mathcal D_0\left(\left(x-\xi\right)/\mu\right)=\mathcal O\left(\mu\left|\log\mu\right|\right)$ uniformly away from $\xi$.

\begin{lemma}\label{pi}
Let $\lambda=\lambda_*+\varepsilon$ in \eqref{pi-eqn1} with $\lambda_*\notin\sigma\left(-\Delta_\Omega\right)$, and $\lambda=\lambda_\kappa+\varepsilon$ in \eqref{pi-eqn2}. For every $\iota>0$, as $\mu\to0$, we have
\begin{empheq}[left=\empheqlbrace]{align}
 &\mu^{-1/2}\pi_{\mu,\xi}\left(x\right)=-4\pi\alpha_3H_{\lambda,\Omega}\left(x,\xi\right)
 +\mu\mathcal D_0\left(\frac{x-\xi}{\mu}\right)+\mu^{2-\iota}\theta\left(\mu,x,\xi\right),\label{pi-exp0}\\
 &\mu^{-1/2}\pi_{\mu,\xi}^\perp\left(x\right)=-4\pi\alpha_3H_{\lambda,\Omega}^\perp\left(x,\xi\right)
 +\mu\mathcal D_0\left(\frac{x-\xi}{\mu}\right)+\mu^{2-\iota}\theta^\perp\left(\mu,x,\xi\right).\label{pi-exp}
\end{empheq}
For $m\in\left\{0,1\right\}$ and $n\in\left\{0,1,2\right\}$ with $m+n\leq2$, both $\mu^n\partial_\xi^m\partial_\mu^n\theta$ and $\mu^n\partial_\xi^m\partial_\mu^n\theta^\perp$ are uniformly bounded for $x\in\Omega$, $\mu$ and $\varepsilon$ small and $\xi$ in any compact subset of $\Omega$.
\end{lemma}
\begin{proof}
We follow~\cite[Lemma~2.2]{DDM2004} and prove \eqref{pi-exp} first, since we also have to estimate the component of the remainder in $\Xi_\kappa$. Let
\begin{equation*}
 S_2\left(y\right)=\mu^{-1/2}\pi_{\mu,\xi}^\perp\left(y\right)+4\pi\alpha_3H_{\lambda,\Omega}^\perp\left(y,\xi\right)
 -\mu\mathcal D_0\left(\frac{y-\xi}{\mu}\right).
\end{equation*}

By \eqref{hilbert-green}, we have
\begin{equation}\label{regular-green}
 \left\{\begin{aligned}
  &\left(-\Delta_y-\lambda\right)H_{\lambda,\Omega}^\perp\left(x,y\right)
 =-\lambda\Gamma\left(x-y\right)+\sum_{\ell=1}^{m_\kappa}e_{\kappa,\ell}\left(x\right)e_{\kappa,\ell}\left(y\right)\quad\text{in }\Omega,\\
  &H_{\lambda,\Omega}^\perp\left(x,y\right)=\Gamma\left(x-y\right)\quad\text{on }\partial\Omega.
 \end{aligned}\right.
\end{equation}
It follows from \eqref{ap01}, \eqref{pi-eqn2} and \eqref{regular-green} that the terms involving $\Gamma$ cancel and
\begin{equation}\label{equ2004}
 \left\{\begin{aligned}
  &\left(-\Delta-\lambda\right)S_2
 =\lambda\mu\mathcal D_0\left(\frac{y-\xi}{\mu}\right)\\
  &\qquad+\sum_{\ell=1}^{m_\kappa}
 \left(4\pi\alpha_3 e_{\kappa,\ell}\left(\xi\right)-\mu^{-1/2}\mathfrak b_{\mu,\xi,\ell}\right)e_{\kappa,\ell}\quad\text{in }\Omega,\\
  &S_2=\alpha_3\left(\frac1{\left|y-\xi\right|}-\frac1{\sqrt{\mu^2+\left|y-\xi\right|^2}}\right)-\mu\mathcal D_0\left(\frac{y-\xi}{\mu}\right)\quad\text{on }\partial\Omega.
 \end{aligned}\right.
\end{equation}
We denote by $P_\kappa$ the $L^2$-orthogonal projection onto $\Xi_\kappa$. Since $P_\kappa\mathcal W_{\mu,\xi}^\perp=P_\kappa G_{\lambda,\Omega}^\perp\left(\cdot,\xi\right)=0$, we have
\begin{equation*}
 P_\kappa S_2=P_\kappa\left[\alpha_3\left(\frac1{\left|y-\xi\right|}-\frac1{\sqrt{\mu^2+\left|y-\xi\right|^2}}\right)-\mu\mathcal D_0\left(\frac{y-\xi}{\mu}\right)\right].
\end{equation*}
For $r=\left|y-\xi\right|$, we have
\begin{equation*}
 0\leq\frac1r-\frac1{\sqrt{\mu^2+r^2}}\lesssim\min\left\{r^{-1},\mu^2r^{-3}\right\}
\end{equation*}
and
\begin{equation*}
 \mu\left|\mathcal D_0\left(\frac{y-\xi}{\mu}\right)\right|\lesssim\frac{\mu^2}{\mu+r}\log\left(2+\frac r\mu\right).
\end{equation*}
Integrating separately over $r<\mu$ and $r\geq\mu$ and using the boundedness of the eigenfunctions, we obtain $\left\|P_\kappa S_2\right\|_{L^\infty}\lesssim\mu^2\left|\log\mu\right|$. For $y\in\partial\Omega$, since $r$ is bounded away from zero, we have
\begin{equation}\label{equ2003}
 \frac1{\left|y-\xi\right|}-\frac1{\sqrt{\mu^2+\left|y-\xi\right|^2}}=\mathcal O\left(\mu^2\right)
 \quad\text{and}\quad \mu\mathcal D_0\left(\frac{y-\xi}{\mu}\right)=\mathcal O\left(\mu^2\left|\log\mu\right|\right).
\end{equation}
These estimates hold also for the tangential derivatives up to order two.

Take $B_{2\rho}\left(\xi\right)\subset\Omega$ and expand $e_{\kappa,\ell}$ at $\xi$ in $B_\rho\left(\xi\right)$. By symmetry, the linear term vanishes upon integration and only the trace of the Hessian enters the integral of the quadratic term. Noticing that $\Delta e_{\kappa,\ell}\left(\xi\right)=-\lambda_\kappa e_{\kappa,\ell}\left(\xi\right)$ and
\begin{equation*}
 \int_{B_R\left(0\right)}\left|y\right|^2\mathcal U_{1,0}^5\,dy
 =12\pi\alpha_3\log R+\mathcal O\left(1\right)\quad\text{as }R\to\infty,
\end{equation*}
we obtain
\begin{equation}\label{b-exp}
 \begin{aligned}
 \mathfrak b_{\mu,\xi,\ell}
 &=\left\langle\mathcal U_{\mu,\xi}^{5},e_{\kappa,\ell}\right\rangle_{L^2}\\
 &=\mu^{1/2}e_{\kappa,\ell}\left(\xi\right)\int_{\mathbb R^3}\mathcal U_{1,0}^5\,dy-\frac{\mu^{5/2}}6\lambda_\kappa e_{\kappa,\ell}\left(\xi\right)
 \int_{B_{\rho/\mu}\left(0\right)}\left|y\right|^2\mathcal U_{1,0}^5\,dy\\
 &\quad+\mathcal O\left(\mu^{5/2}\right)\\
 &=4\pi\alpha_3\mu^{1/2}e_{\kappa,\ell}\left(\xi\right)
 -2\pi\alpha_3\lambda_\kappa\mu^{5/2}e_{\kappa,\ell}\left(\xi\right)\left|\log\mu\right|+\mathcal O\left(\mu^{5/2}\right).
 \end{aligned}
\end{equation}
Here both the integral over $\Omega\setminus B_\rho\left(\xi\right)$ and that of the Taylor remainder are $\mathcal O\left(\mu^{5/2}\right)$.

The estimates of $P_\kappa S_2$ and of the boundary data still hold after applying $\partial_\xi^m\left(\mu\partial_\mu\right)^n$ for $m,n$ as in the lemma. Indeed, applying $\mu\partial_\mu$ once or twice does not change the bounds for the two radial functions. For $\partial_{\xi_i}P_\kappa S_2$, we use $\partial_{\xi_i}=-\partial_{y_i}$ on these functions and integrate by parts, since $e_{\kappa,\ell}=0$ on $\partial\Omega$. Similarly, to estimate $\partial_{\xi_i}\mathfrak b_{\mu,\xi,\ell}$ we replace $e_{\kappa,\ell}$ by $\partial_i e_{\kappa,\ell}$ in \eqref{b-exp}. For $n=1,2$, $\left(\mu\partial_\mu\right)^n\left(\mu^{-1/2}\mathcal U_{\mu,\xi}^5\right)$ has zero integral on $\mathbb R^3$ and is bounded in absolute value by $C\mu^{-1/2}\mathcal U_{\mu,\xi}^5$. Thus, arguing as in \eqref{b-exp}, we obtain
\begin{equation*}
 \left|\partial_\xi^m\left(\mu\partial_\mu\right)^n\left(4\pi\alpha_3 e_{\kappa,\ell}\left(\xi\right)-\mu^{-1/2}\mathfrak b_{\mu,\xi,\ell}\right)\right|
 \lesssim\mu^2\left|\log\mu\right|.
\end{equation*}
Moreover, by \eqref{ap01}, for $3/2<p<3$ we have
\begin{equation*}
 \left\|\left(\mu\partial_\mu\right)^n\left[\mu\mathcal D_0\left(\frac{y-\xi}{\mu}\right)\right]\right\|_{L^p}
 \lesssim\mu^2\left|\log\mu\right|\quad\text{for}\quad 0\leq n\leq2
\end{equation*}
and
\begin{equation*}
 \left\|\partial_\xi\left(\mu\partial_\mu\right)^n\left[\mu\mathcal D_0\left(\frac{y-\xi}{\mu}\right)\right]\right\|_{L^p}
 \lesssim\mu^{3/p}\quad\text{for}\quad 0\leq n\leq1.
\end{equation*}
Indeed, in the second estimate the absolute value of the derivative is bounded by $C\left(1+r/\mu\right)^{-2}\log\left(2+r/\mu\right)$. Take $p>3/2$ so close to $3/2$ that $3/p>2-\iota$.

By \eqref{equ2003}, the boundary values in \eqref{equ2004} admit an extension to $\Omega$ with $W^{2,p}$ norm bounded by $C\mu^2\left|\log\mu\right|$, also after differentiation. We subtract this extension from $S_2$. Since $\left(-\Delta-\lambda\right)^{-1}$ is uniformly bounded on $\Xi_\kappa^\perp$ as $\lambda\to\lambda_\kappa$, by the $W^{2,p}$ estimate on $\Xi_\kappa^\perp$ and the estimate of $P_\kappa S_2$, we obtain
\begin{equation*}
 \left\|\partial_\xi^m\left(\mu\partial_\mu\right)^n S_2\right\|_{L^\infty}
 \lesssim \mu^2\left|\log\mu\right|+\mu^{3/p}=\mathcal O\left(\mu^{2-\iota}\right),
\end{equation*}
where we have used $W^{2,p}\left(\Omega\right)\hookrightarrow L^\infty\left(\Omega\right)$. Since $\mu^2\partial_{\mu\mu}=\left(\mu\partial_\mu\right)^2-\mu\partial_\mu$, this proves \eqref{pi-exp}. To prove \eqref{pi-exp0}, we omit the sum in \eqref{equ2004} and apply the same estimate directly, since $\lambda_*\notin\sigma\left(-\Delta_\Omega\right)$ even if $\lambda_*>\lambda_1$.
\end{proof}

Away from $\xi$, we have
\begin{equation*}
 \mu^{-1/2}\mathcal U_{\mu,\xi}\left(x\right)=4\pi\alpha_3\Gamma\left(x-\xi\right)+\mathcal O\left(\mu^2\right)
 \quad\text{and}\quad
 \mu\mathcal D_0\left(\frac{x-\xi}{\mu}\right)=\mathcal O\left(\mu^2\left|\log\mu\right|\right).
\end{equation*}
The same estimates hold for the remainders after differentiation as in Lemma~\ref{pi}. Thus, by \eqref{pi-exp0} and \eqref{pi-exp}, we have the following lemma (cf.~\cite[Lemma~2.3]{MS2018}).

\begin{lemma}\label{green-exp}
Let $\lambda$ be as in Lemma~\ref{pi}. For every $\rho>0$ and $\iota>0$, as $\mu\to0$, we have
\begin{empheq}[left=\empheqlbrace]{align}
 &\mu^{-1/2}\mathcal W_{\mu,\xi}\left(x\right)=4\pi\alpha_3G_{\lambda,\Omega}\left(x,\xi\right)
 +\mu^{2-\iota}\hat\theta\left(\mu,x,\xi\right),\label{w-exp}\\
 &\mu^{-1/2}\mathcal W_{\mu,\xi}^\perp\left(x\right)=4\pi\alpha_3G_{\lambda,\Omega}^\perp\left(x,\xi\right)
 +\mu^{2-\iota}\hat\theta^\perp\left(\mu,x,\xi\right).\label{wp-exp}
\end{empheq}
For $m\in\left\{0,1\right\}$ and $n\in\left\{0,1,2\right\}$ with $m+n\leq2$, both $\mu^n\partial_\xi^m\partial_\mu^n\hat\theta$ and $\mu^n\partial_\xi^m\partial_\mu^n\hat\theta^\perp$ are uniformly bounded for $x\in\Omega\setminus B_\rho\left(\xi\right)$, $\mu$ and $\varepsilon$ small and $\xi$ in any compact subset of $\Omega$.
\end{lemma}

\subsection{The ansatz}
For $\lambda=\lambda_*+\varepsilon$ with $\varepsilon>0$ small, we look for a solution of \eqref{bn} of the form
\begin{equation}\label{ansatz}
 u_\varepsilon=\mathfrak w_\varepsilon+\phi_\varepsilon=
 \left\{\begin{aligned}
  &\sum_{j=1}^k\mathcal W_{\mu_j,\xi_j}+\phi_\varepsilon\quad\text{if}\quad \lambda_*\notin\sigma\left(-\Delta_\Omega\right),\\
  &\sum_{j=1}^k\mathcal W_{\mu_j,\xi_j}^\perp+\sum_{\ell=1}^{m_\kappa}\tau_{\ell} e_{\kappa,\ell}+\phi_\varepsilon\quad\text{if}\quad \lambda_*=\lambda_\kappa.
 \end{aligned}\right.
\end{equation}
In view of Theorems~\ref{thm1} and~\ref{thm2}, we take
\begin{equation}\label{tau+mu}
 \mu_j=\left(\mu_{j,0}+o\left(1\right)\right)\varepsilon
 \quad\text{and}\quad
 \tau_{\ell}=\left(\tau_{\ell,0}+o\left(1\right)\right)\varepsilon^{1/2},
\end{equation}
where $\mu_{j,0}>0$ for $1\leq j\leq k$ and $\tau_{\ell,0}\in\mathbb R$ for $1\leq\ell\leq m_\kappa$. We shall determine $\boldsymbol\mu$ and, for $\lambda_*=\lambda_\kappa$, $\boldsymbol\tau$ in Section~\ref{sec:reduced}. All the estimates are uniform for $\mu_j/\varepsilon$ in a fixed compact subset of $\left(0,\infty\right)$ and $\boldsymbol\tau/\sqrt\varepsilon$ bounded. For $\rho>0$ small and fixed, we take $\boldsymbol\xi$ in
\begin{equation}\label{omegarho}
 \mathcal O_\rho=\left\{\boldsymbol\xi\in\Omega^k\mid
 \operatorname{dist}\left(\xi_i,\partial\Omega\right)\geq2\rho\ \text{for all }i
 \ \text{and}\ \left|\xi_i-\xi_j\right|\geq2\rho\ \text{for }i\ne j\right\}.
\end{equation}

For $v\in L^{6/5}\left(\Omega\right)$, we denote by $u=\left(-\Delta\right)^{-1}v$ the weak solution of $-\Delta u=v$ in $\Omega$ with zero Dirichlet boundary data. Testing this equation with $u$ and using H\"older's inequality and the Sobolev inequality, we obtain
\begin{equation*}
 \left\|u\right\|^2=\int_\Omega vu\,dx\leq\left\|v\right\|_{L^{6/5}}\left\|u\right\|_{L^6}
 \leq C\left\|v\right\|_{L^{6/5}}\left\|u\right\|.
\end{equation*}
Thus, $\left(-\Delta\right)^{-1}$ maps $L^{6/5}\left(\Omega\right)$ continuously into $H_0^1\left(\Omega\right)$, and we can write \eqref{bn} in the form
\begin{equation*}
 u=\left(-\Delta\right)^{-1}\left[f\left(u\right)+\lambda u\right]\quad\text{with}\quad
 u\in H_0^1\left(\Omega\right)\quad\text{and}\quad f\left(u\right)=\left|u\right|^4u.
\end{equation*}

In the resonant case, we also require $\phi_\varepsilon$ to be orthogonal to $\Xi_\kappa$. Thus, in view of \eqref{psi0} and \eqref{psi}, we set
\begin{equation*}
 \mathcal K_{1,\varepsilon}=\operatorname{span}\left\{\mathcal Z_{\mu_j,\xi_j}^i\mid 1\leq j\leq k\ \text{and}\ 0\leq i\leq3\right\}
 \quad\text{and}\quad
 \mathcal K_{2,\varepsilon}=\mathcal K_{1,\varepsilon}+\Xi_\kappa.
\end{equation*}
The orthogonal complements in $H_0^1\left(\Omega\right)$ are given by
\begin{empheq}[left=\empheqlbrace]{align}
 &\mathcal K_{1,\varepsilon}^\perp=\left\{\varphi\in H_0^1\left(\Omega\right)\mid
 \left\langle\varphi,\mathcal Z_{\mu_j,\xi_j}^i\right\rangle=0\quad\text{for all}\quad i,j\right\},\label{kbot1}\\
 &\mathcal K_{2,\varepsilon}^\perp=\left\{\varphi\in\mathcal K_{1,\varepsilon}^\perp\mid
 \left\langle\varphi,e_{\kappa,\ell}\right\rangle=0\quad\text{for}\quad 1\leq\ell\leq m_\kappa\right\}.\label{kbot2}
\end{empheq}
We take $s=1$ if $\lambda_*\notin\sigma\left(-\Delta_\Omega\right)$ and $s=2$ if $\lambda_*=\lambda_\kappa$. We require $\phi_\varepsilon\in\mathcal K_{s,\varepsilon}^\perp$ and denote by $\Pi_{s,\varepsilon}$ and $\Pi_{s,\varepsilon}^\perp$ the orthogonal projections onto $\mathcal K_{s,\varepsilon}$ and $\mathcal K_{s,\varepsilon}^\perp$, respectively. Thus, \eqref{bn} is equivalent to
\begin{empheq}[left=\empheqlbrace]{align}
 &\Pi_{s,\varepsilon}^\perp\left\{u_\varepsilon-\left(-\Delta\right)^{-1}\left[f\left(u_\varepsilon\right)+\lambda u_\varepsilon\right]\right\}=0,\label{ort1}\\
 &\Pi_{s,\varepsilon}\left\{u_\varepsilon-\left(-\Delta\right)^{-1}\left[f\left(u_\varepsilon\right)+\lambda u_\varepsilon\right]\right\}=0.\label{bif1}
\end{empheq}

We first solve \eqref{ort1} for fixed $\boldsymbol\mu$, $\boldsymbol\xi$ and, in the resonant case, $\boldsymbol\tau$. Let
\begin{equation*}
 \mathcal W_{1,\varepsilon}=\sum_{j=1}^k\mathcal W_{\mu_j,\xi_j}
 \quad\text{and}\quad
 \mathcal W_{2,\varepsilon}=\sum_{j=1}^k\mathcal W_{\mu_j,\xi_j}^\perp.
\end{equation*}
For $s=2$ we linearize at $\mathcal W_{2,\varepsilon}$, leaving the terms involving $\boldsymbol\tau$ in the error and the remainder. More precisely, we write \eqref{ort1} as
\begin{equation}\label{ort11}
 \mathcal L_{s,\varepsilon}\left(\phi_\varepsilon\right)+\mathcal R_{s,\varepsilon}+\mathcal N_{s,\varepsilon}\left(\phi_\varepsilon\right)=0,
\end{equation}
where
\begin{empheq}[left=\empheqlbrace]{align}
 &\mathcal L_{s,\varepsilon}\left(\phi\right)=\Pi_{s,\varepsilon}^\perp\left\{\phi-\left(-\Delta\right)^{-1}
 \left[f'\left(\mathcal W_{s,\varepsilon}\right)\phi+\lambda\phi\right]\right\},\label{lin1}\\
 &\mathcal R_{s,\varepsilon}=\Pi_{s,\varepsilon}^\perp\left\{\mathfrak w_\varepsilon-\left(-\Delta\right)^{-1}
 \left[f\left(\mathfrak w_\varepsilon\right)+\lambda\mathfrak w_\varepsilon\right]\right\},\label{error1}
\end{empheq}
and
\begin{equation*}
 \mathcal N_{s,\varepsilon}\left(\phi\right)=-\Pi_{s,\varepsilon}^\perp\left(-\Delta\right)^{-1}
 \left[f\left(\mathfrak w_\varepsilon+\phi\right)-f\left(\mathfrak w_\varepsilon\right)-f'\left(\mathcal W_{s,\varepsilon}\right)\phi\right].
\end{equation*}
In particular, for $s=2$, the expression in brackets contains the linear term
$\left[f'\left(\mathfrak w_\varepsilon\right)-f'\left(\mathcal W_{2,\varepsilon}\right)\right]\phi$, since $\mathfrak w_\varepsilon-\mathcal W_{2,\varepsilon}=\sum_{\ell=1}^{m_\kappa}\tau_{\ell} e_{\kappa,\ell}$.

If $\phi_\varepsilon$ solves \eqref{ort1}, then $u_\varepsilon-\left(-\Delta\right)^{-1}\left[f\left(u_\varepsilon\right)+\lambda u_\varepsilon\right]\in\mathcal K_{s,\varepsilon}$. Applying $-\Delta$ and using \eqref{projpsi-eqn}, we obtain
\begin{equation}\label{nonlin}
 -\Delta u_\varepsilon-f\left(u_\varepsilon\right)-\left(\lambda_*+\varepsilon\right)u_\varepsilon
 =\sum_{j=1}^k\sum_{i=0}^3\mathfrak c_j^i\mathcal U_{\mu_j,\xi_j}^4\Psi_{\mu_j,\xi_j}^i
 +\mathbf 1_{\left\{\lambda_*=\lambda_\kappa\right\}}\sum_{\ell=1}^{m_\kappa}\mathfrak d_{\ell} e_{\kappa,\ell}.
\end{equation}
Here the factors $5$ and $\lambda_\kappa$ are included in $\mathfrak c_j^i$ and $\mathfrak d_{\ell}$, respectively. Thus, to solve \eqref{bif1} for $\varepsilon>0$ small, it suffices to choose the parameters so that $\mathfrak c_j^i=0$ and, for $\lambda_*=\lambda_\kappa$, $\mathfrak d_{\ell}=0$ for all $i,j,\ell$.

\section{The nonlinear projected problem}\label{sec:projected}
\subsection{Estimate of the error}
Near $\xi_j$, the regular part of the $j$-th bubble, the other bubbles and, for $\lambda_*=\lambda_\kappa$, the terms $\tau_\ell e_{\kappa,\ell}$ in \eqref{ansatz} are all $\mathcal O\left(\sqrt\varepsilon\right)$. We keep their sum in the estimate of \eqref{error1} since the cancellation of these terms will improve the estimate of $\phi_\varepsilon$ in Section~\ref{sec:reduced}.

\begin{lemma}\label{errore}
Let $\rho>0$ be sufficiently small and assume \eqref{tau+mu} and \eqref{omegarho}. For all sufficiently small $\varepsilon>0$, we have
\begin{equation*}
 \left\|\mathcal R_{1,\varepsilon}\right\|\lesssim\varepsilon^{1/2}\left|M_\lambda\left(\boldsymbol\xi\right)\boldsymbol\mu^{1/2}\right|+\varepsilon^2
\end{equation*}
and
\begin{equation*}
 \left\|\mathcal R_{2,\varepsilon}\right\|\lesssim\varepsilon^{1/2}\left|A_\varepsilon\left(\boldsymbol\xi,\boldsymbol\mu,\boldsymbol\tau\right)\right|+\varepsilon^2,
\end{equation*}
where $\boldsymbol\mu^{1/2}=\left(\sqrt{\mu_1},\ldots,\sqrt{\mu_k}\right)^T$ and
\begin{equation}\label{A-res}
 A_\varepsilon\left(\boldsymbol\xi,\boldsymbol\mu,\boldsymbol\tau\right)
 =-4\pi\alpha_3M_\lambda^\perp\left(\boldsymbol\xi\right)\boldsymbol\mu^{1/2}+E\left(\boldsymbol\xi\right)^T\boldsymbol\tau.
\end{equation}
The matrices $M_\lambda$, $M_\lambda^\perp$ and $E$ are defined in \eqref{green-matrix}, \eqref{hg-matrix} and \eqref{mixed-term}, respectively.
\end{lemma}
\begin{proof}
Let us first consider $\lambda_*=\lambda_\kappa$. Noticing that $\left(-\Delta\right)^{-1}e_{\kappa,\ell}=\lambda_\kappa^{-1}e_{\kappa,\ell}$, by \eqref{kbot2} we have
\begin{equation*}
 \Pi_{2,\varepsilon}^\perp\left(-\Delta\right)^{-1}\left[
 \sum_{\ell=1}^{m_\kappa}\left(\left(\lambda_\kappa-\lambda\right)\tau_{\ell}
 -\sum_{j=1}^k\mathfrak b_{\mu_j,\xi_j,\ell}\right)e_{\kappa,\ell}\right]=0.
\end{equation*}
Thus, by \eqref{pi-eqn2} and \eqref{error1},
\begin{equation}\label{equ3001}
 \mathcal R_{2,\varepsilon}=\Pi_{2,\varepsilon}^\perp\left(-\Delta\right)^{-1}
 \left[\sum_{j=1}^k\mathcal U_{\mu_j,\xi_j}^5-\mathfrak w_\varepsilon^5\right].
\end{equation}
By the continuity of $\left(-\Delta\right)^{-1}$ from $L^{6/5}\left(\Omega\right)$ to $H_0^1\left(\Omega\right)$, we obtain
\begin{equation}\label{equ3002}
 \left\|\mathcal R_{2,\varepsilon}\right\|\lesssim
 \left\|\sum_{j=1}^k\mathcal U_{\mu_j,\xi_j}^5-\mathfrak w_\varepsilon^5\right\|_{L^{6/5}}.
\end{equation}
In $B_\rho\left(\xi_j\right)$, by Taylor's formula, we have
\begin{equation}\label{equ3003}
 \begin{aligned}
 \mathfrak w_\varepsilon^5-\sum_{i=1}^k\mathcal U_{\mu_i,\xi_i}^5
 &=5\mathcal U_{\mu_j,\xi_j}^4\left(\mathfrak w_\varepsilon-\mathcal U_{\mu_j,\xi_j}\right)
 +\mathcal O\left(\mathcal U_{\mu_j,\xi_j}^3\left|\mathfrak w_\varepsilon-\mathcal U_{\mu_j,\xi_j}\right|^2\right)\\
 &\quad+\mathcal O\left(\left|\mathfrak w_\varepsilon-\mathcal U_{\mu_j,\xi_j}\right|^5\right)
 -\sum_{i\ne j}\mathcal U_{\mu_i,\xi_i}^5.
 \end{aligned}
\end{equation}
Using \eqref{pi-exp} for the $j$-th bubble and \eqref{wp-exp} for $i\ne j$, we find that the constant term of order $\sqrt\varepsilon$ in $\mathfrak w_\varepsilon-\mathcal U_{\mu_j,\xi_j}$ is
\begin{equation*}
 -4\pi\alpha_3\sqrt{\mu_j}\,g_{\lambda,\Omega}^\perp\left(\xi_j\right)
 +4\pi\alpha_3\sum_{i\ne j}\sqrt{\mu_i}\,G_{\lambda,\Omega}^\perp\left(\xi_j,\xi_i\right)
 +\sum_{\ell=1}^{m_\kappa}\tau_{\ell} e_{\kappa,\ell}\left(\xi_j\right)=A_{\varepsilon,j},
\end{equation*}
where $A_{\varepsilon,j}$ is the $j$-th component of \eqref{A-res}. By Lemma~\ref{lemA2}, $H_{\lambda,\Omega}^\perp\left(\cdot,\xi_j\right)$ is Lipschitz near $\xi_j$. Since $\mathcal D_0$ is bounded, we obtain
\begin{equation}\label{equ3004}
 \mathfrak w_\varepsilon\left(x\right)-\mathcal U_{\mu_j,\xi_j}\left(x\right)
 =A_{\varepsilon,j}+\mathcal O\left(\sqrt\varepsilon\,\left(\left|x-\xi_j\right|+\varepsilon\right)\right).
\end{equation}
By the change of variables $x=\xi_j+\mu_j y$, we have
\begin{equation*}
 \left\|\mathcal U_{\mu_j,\xi_j}^4\right\|_{L^{6/5}}\lesssim\mu_j^{1/2},\quad
 \left\|\left|x-\xi_j\right|\mathcal U_{\mu_j,\xi_j}^4\right\|_{L^{6/5}}\lesssim\mu_j^{3/2}
 \quad\text{and}\quad \left\|\mathcal U_{\mu_j,\xi_j}^3\right\|_{L^{6/5}}\lesssim\mu_j.
\end{equation*}
Since $\left|A_{\varepsilon,j}\right|\lesssim\sqrt\varepsilon$, the quadratic term in \eqref{equ3003} is bounded in $L^{6/5}\left(B_\rho\left(\xi_j\right)\right)$ by $C\varepsilon\mu_j$. Moreover, $\mathcal U_{\mu_i,\xi_i}=\mathcal O\left(\sqrt\varepsilon\right)$ in this ball for $i\ne j$. Thus, by \eqref{equ3004},
\begin{equation}\label{equ3005}
 \left\|\mathfrak w_\varepsilon^5-\sum_{i=1}^k\mathcal U_{\mu_i,\xi_i}^5\right\|_{L^{6/5}\left(B_\rho\left(\xi_j\right)\right)}
 \lesssim\sqrt{\mu_j}\,\left|A_{\varepsilon,j}\right|+\varepsilon^2.
\end{equation}
In $\Omega\setminus\bigcup_j B_\rho\left(\xi_j\right)$, we have $\left|\mathfrak w_\varepsilon\right|+\sum_j\mathcal U_{\mu_j,\xi_j}\lesssim\sqrt\varepsilon$. Thus, on this set the $L^{6/5}$ norm of $\mathfrak w_\varepsilon^5-\sum_j\mathcal U_{\mu_j,\xi_j}^5$ is $\mathcal O\left(\varepsilon^{5/2}\right)$, which, together with \eqref{equ3002} and \eqref{equ3005}, proves the second inequality.
For $\lambda_*\notin\sigma\left(-\Delta_\Omega\right)$, by \eqref{pi-exp0} and \eqref{w-exp} we replace $A_{\varepsilon,j}$ in \eqref{equ3004} by $-4\pi\alpha_3\left(M_\lambda\left(\boldsymbol\xi\right)\boldsymbol\mu^{1/2}\right)_j$. The first inequality follows in the same way.
\end{proof}

By \eqref{tau+mu} and \eqref{omegarho}, $\left|M_\lambda\left(\boldsymbol\xi\right)\boldsymbol\mu^{1/2}\right|\lesssim\sqrt\varepsilon$ for $s=1$ and $\left|A_\varepsilon\left(\boldsymbol\xi,\boldsymbol\mu,\boldsymbol\tau\right)\right|\lesssim\sqrt\varepsilon$ for $s=2$. In particular, by Lemma~\ref{errore},
\begin{equation}\label{rough-est}
 \left\|\mathcal R_{s,\varepsilon}\right\|\lesssim\varepsilon\quad\text{for}\quad s\in\left\{1,2\right\}.
\end{equation}
This estimate suffices to solve \eqref{ort1} by contraction.

\subsection{The linearized problem}
Since $G_{\lambda,\Omega}$ changes sign for $\lambda>\lambda_1$, we cannot use its positivity away from the bubbles. Following~\cite{IV,LVWW,LVWW1}, we first pass to the limit in $\Omega$ and then rescale about each $\xi_j$. In the resonant case we shall use \eqref{kbot2} to show that the weak limit in $\Omega$ is zero.

\begin{proposition}\label{lininv}
Fix $\rho>0$ sufficiently small and assume \eqref{tau+mu} and \eqref{omegarho}. There exists $\varepsilon_0>0$ such that, for $0<\varepsilon<\varepsilon_0$ and $s=1,2$, $\mathcal L_{s,\varepsilon}$ defined by \eqref{lin1} is invertible on $\mathcal K_{s,\varepsilon}^\perp$. Moreover,
\begin{equation*}
 \left\|\phi\right\|\lesssim\left\|\mathcal L_{s,\varepsilon}\left(\phi\right)\right\|
 \quad\text{for any}\quad \phi\in\mathcal K_{s,\varepsilon}^\perp,
\end{equation*}
uniformly in $\varepsilon$ and the above parameters.
\end{proposition}
\begin{proof}
For each $\varepsilon>0$, $f'\left(\mathcal W_{s,\varepsilon}\right)\in L^\infty\left(\Omega\right)$. By the compact embedding of $H_0^1\left(\Omega\right)$ into $L^2\left(\Omega\right)$, $I-\mathcal L_{s,\varepsilon}$ is compact on $\mathcal K_{s,\varepsilon}^\perp$. Thus, by the Fredholm alternative, we need only prove the above estimate.

We first consider $s=2$ and argue by contradiction as in~\cite[Proposition~3.1]{LVWW}. Suppose that for some $\varepsilon_n\to0^+$ and parameters satisfying \eqref{tau+mu} and \eqref{omegarho}, there exist $\phi_n\in\mathcal K_{2,\varepsilon_n}^\perp$ such that
\begin{equation*}
 \left\|\phi_n\right\|=1\quad\text{and}\quad
 q_n=\mathcal L_{2,\varepsilon_n}\left(\phi_n\right)\to0\quad\text{in }H_0^1\left(\Omega\right).
\end{equation*}
Let $\lambda_n=\lambda_\kappa+\varepsilon_n$. Passing to a subsequence, we may assume that $\xi_{j,n}\to\xi_{j,0}$ for $1\leq j\leq k$. By \eqref{lin1},
\begin{equation}\label{Red0005}
 \phi_n-\left(-\Delta\right)^{-1}\left[f'\left(\mathcal W_{2,\varepsilon_n}\right)\phi_n+\lambda_n\phi_n\right]
 =q_n+\omega_n
\end{equation}
with
\begin{equation*}
 \omega_n=\sum_{j=1}^k\sum_{h=0}^3\mathfrak c_{j,n}^h\mathcal Z_{\mu_{j,n},\xi_{j,n}}^h
 +\sum_{\ell=1}^{m_\kappa}\mathfrak d_{\ell,n}e_{\kappa,\ell}.
\end{equation*}

We claim that $\left\|\omega_n\right\|\to0$. To estimate $\mathfrak c_{j,n}^h$ and $\mathfrak d_{\ell,n}$, let
\begin{equation*}
 T_{j,n}^h=\mu_{j,n}\mathcal Z_{\mu_{j,n},\xi_{j,n}}^h\quad\text{for}\quad
 1\leq j\leq k\quad\text{and}\quad 0\leq h\leq3.
\end{equation*}
Since $\mu_{j,n}\sim\varepsilon_n$, it follows from \eqref{projpsi0} and \eqref{projpsi} that
\begin{equation*}
 \left\|T_{j,n}^h-\mu_{j,n}\Psi_{\mu_{j,n},\xi_{j,n}}^h\right\|_{L^\infty}
 +\left\|T_{j,n}^h\right\|_{L^{6/5}}
 \lesssim\left\{\begin{aligned}
  &\varepsilon_n^{1/2}\quad\text{for}\quad h=0,\\
  &\varepsilon_n^{3/2}\quad\text{for}\quad 1\leq h\leq3.
 \end{aligned}\right.
\end{equation*}
Here, to estimate $\left\|T_{j,n}^h\right\|_{L^{6/5}}$, we have used
\begin{equation*}
\left|\mu_{j,n}\Psi_{\mu_{j,n},\xi_{j,n}}^0\right|\lesssim\sqrt{\varepsilon_n}/\left|x-\xi_{j,n}\right|
\end{equation*}
and
\begin{equation*}
\left|\mu_{j,n}\Psi_{\mu_{j,n},\xi_{j,n}}^h\right|\lesssim\varepsilon_n^{3/2}/\left|x-\xi_{j,n}\right|^2
\end{equation*}
for $h\geq1$.

Testing the equation for $T_{j,n}^h$ with $T_{i,n}^t$ as in \cite[Proposition~3.1]{LVWW1}, we obtain
\begin{equation*}
 \left\langle T_{j,n}^h,T_{i,n}^t\right\rangle
 =5\delta_{ji}\delta_{ht}\mathfrak a+\mathcal O\left(\varepsilon_n\right)
 \quad\text{with}\quad
 \mathfrak a=\int_{\mathbb R^3}\mathcal U_{1,0}^4\left(\Psi_{1,0}^0\right)^2\,dy
 =\frac{3\sqrt3\pi^2}{64}.
\end{equation*}
Indeed, for $i=j$, setting $x=\xi_{j,n}+\mu_{j,n}y$ and using \eqref{psi0} and \eqref{psi}, we obtain $5\int_{\mathbb R^3}\mathcal U_{1,0}^4\Psi_{1,0}^h\Psi_{1,0}^t\,dy=5\delta_{ht}\mathfrak a$ for the leading term. The error due to the projection is $\mathcal O\left(\varepsilon_n\right)$ since $\int_\Omega \mathcal U_{\mu_{j,n},\xi_{j,n}}^4\left|\mu_{j,n}\Psi_{\mu_{j,n},\xi_{j,n}}^h\right|\,dx\lesssim\sqrt{\varepsilon_n}$. For $i\ne j$, we use $\left|T_{i,n}^t\right|\lesssim\sqrt{\varepsilon_n}$ in $B_\rho\left(\xi_{j,n}\right)$ and $\mathcal U_{\mu_{j,n},\xi_{j,n}}^4\left|\mu_{j,n}\Psi_{\mu_{j,n},\xi_{j,n}}^h\right|\lesssim\varepsilon_n^{5/2}$ outside this ball. Moreover,
\begin{equation*}
 \left\langle T_{j,n}^h,e_{\kappa,\ell}\right\rangle
 =\lambda_\kappa\int_\Omega T_{j,n}^h e_{\kappa,\ell}\,dx
 =\left\{\begin{aligned}
  &\left(2\pi\alpha_3e_{\kappa,\ell}\left(\xi_{j,0}\right)+o\left(1\right)\right)\sqrt{\mu_{j,n}}\quad\text{for}\quad h=0,\\
  &\mathcal O\left(\varepsilon_n^{3/2}\right)\quad\text{for}\quad 1\leq h\leq3,
 \end{aligned}\right.
\end{equation*}
where for $h=0$ we used $\left\langle T_{j,n}^0,e_{\kappa,\ell}\right\rangle=\mu_{j,n}\partial_\mu\mathfrak b_{\mu_{j,n},\xi_{j,n},\ell}$ and the weighted derivative estimate following \eqref{b-exp}. Thus, the Gram matrix of the $T_{j,n}^h$ and $e_{\kappa,\ell}$ converges to $\operatorname{diag}\left(5\mathfrak a I_{4k},\lambda_\kappa I_{m_\kappa}\right)$. We shall use the same scalar products in Lemma~\ref{cs}.

Testing \eqref{Red0005} with $T_{j,n}^h$ and using $\left\langle q_n,T_{j,n}^h\right\rangle=\left\langle\phi_n,T_{j,n}^h\right\rangle=0$ and the equation for $T_{j,n}^h$, we obtain
\begin{equation*}
 \begin{aligned}
 \left\langle\omega_n,T_{j,n}^h\right\rangle
 &=5\int_\Omega\left(\mathcal U_{\mu_{j,n},\xi_{j,n}}^4\mu_{j,n}\Psi_{\mu_{j,n},\xi_{j,n}}^h
 -\mathcal W_{2,\varepsilon_n}^4T_{j,n}^h\right)\phi_n\,dx\\
 &\quad-\lambda_n\int_\Omega T_{j,n}^h\phi_n\,dx.
 \end{aligned}
\end{equation*}
In $B_\rho\left(\xi_{j,n}\right)$, both $\left|\mathcal W_{2,\varepsilon_n}-\mathcal U_{\mu_{j,n},\xi_{j,n}}\right|$ and $\left|T_{j,n}^h-\mu_{j,n}\Psi_{\mu_{j,n},\xi_{j,n}}^h\right|$ are bounded by $C\sqrt{\varepsilon_n}$. Since $\left|\mu_{j,n}\Psi_{\mu_{j,n},\xi_{j,n}}^h\right|\lesssim \mathcal U_{\mu_{j,n},\xi_{j,n}}$, the absolute value of the difference in parentheses is at most $C\sqrt{\varepsilon_n}\left(\mathcal U_{\mu_{j,n},\xi_{j,n}}^4+\varepsilon_n^2\right)$ in this ball. Outside the ball, $\left|T_{j,n}^h\right|\lesssim\sqrt{\varepsilon_n}$ and $\left\|\mathcal W_{2,\varepsilon_n}^4\right\|_{L^{6/5}}\lesssim\sqrt{\varepsilon_n}$. Thus, the first integral is $\mathcal O\left(\varepsilon_n\right)$. Testing also with $e_{\kappa,\ell}$ and using $\int_\Omega\phi_n e_{\kappa,\ell}\,dx=0$, we deduce that
\begin{equation*}
 \left|\left\langle\omega_n,T_{j,n}^h\right\rangle\right|\lesssim\varepsilon_n+\left\|T_{j,n}^h\right\|_{L^{6/5}}
\end{equation*}
and
\begin{equation*}
 \left|\left\langle\omega_n,e_{\kappa,\ell}\right\rangle\right|=5\left|\int_\Omega\mathcal W_{2,\varepsilon_n}^4\phi_n e_{\kappa,\ell}\,dx\right|\lesssim\sqrt{\varepsilon_n}.
\end{equation*}
Since the Gram matrix is uniformly invertible, $\left|\mathfrak c_{j,n}^h\right|/\mu_{j,n}+\left|\mathfrak d_{\ell,n}\right|\lesssim\sqrt{\varepsilon_n}$. For $1\leq h\leq3$, substituting these estimates into the equations for $\left\langle\omega_n,T_{j,n}^h\right\rangle$, we further obtain $\left|\mathfrak c_{j,n}^h\right|/\mu_{j,n}\lesssim\varepsilon_n$. Consequently,
\begin{equation*}
 \mathfrak c_{j,n}^0=\mathcal O\left(\varepsilon_n^{3/2}\right),\quad
 \mathfrak c_{j,n}^h=\mathcal O\left(\varepsilon_n^2\right)\quad\text{for}\quad 1\leq h\leq3
 \quad\text{and}\quad
 \mathfrak d_{\ell,n}=\mathcal O\left(\varepsilon_n^{1/2}\right),
\end{equation*}
which implies $\left\|\omega_n\right\|\to0$.

Up to a subsequence, $\phi_n\rightharpoonup\phi$ in $H_0^1\left(\Omega\right)$ and $\phi_n\to\phi$ in $L^2\left(\Omega\right)$. For $v\in C_c^\infty\left(\Omega\right)$, we have
\begin{equation*}
 \left|\int_\Omega\mathcal W_{2,\varepsilon_n}^4\phi_n v\,dx\right|
 \leq\left\|\mathcal W_{2,\varepsilon_n}^4\right\|_{L^{6/5}}\left\|\phi_n\right\|_{L^6}\left\|v\right\|_{L^\infty}\to0.
\end{equation*}
Passing to the limit in \eqref{Red0005}, we obtain $-\Delta\phi=\lambda_\kappa\phi$ in $\Omega$. Thus, by \eqref{kbot2}, $\phi\in\Xi_\kappa\cap\Xi_\kappa^\perp=\left\{0\right\}$ and hence $\phi_n\to0$ in $L^2\left(\Omega\right)$.

For each $1\leq j\leq k$, as in~\cite[Proposition~3.1]{LVWW}, let
\begin{equation*}
 \widetilde\phi_{j,n}\left(y\right)=\sqrt{\mu_{j,n}}\,\phi_n\left(\xi_{j,n}+\mu_{j,n}y\right),
\end{equation*}
where we extend $\phi_n$ by zero outside $\Omega$. Since $\left\|\nabla\widetilde\phi_{j,n}\right\|_{L^2\left(\mathbb R^3\right)}=1$, up to a subsequence, we have
\begin{equation*}
 \widetilde\phi_{j,n}\rightharpoonup\widetilde\phi_j\quad\text{in }D^{1,2}\left(\mathbb R^3\right)
 \quad\text{and}\quad
 \widetilde\phi_{j,n}\to\widetilde\phi_j\quad\text{in }L^2_{\mathrm{loc}}\left(\mathbb R^3\right).
\end{equation*}
On the other hand, it follows from Lemmas~\ref{pi} and~\ref{green-exp} that
\begin{equation*}
 \sqrt{\mu_{j,n}}\,\mathcal W_{2,\varepsilon_n}\left(\xi_{j,n}+\mu_{j,n}y\right)\to\mathcal U_{1,0}\left(y\right)
\end{equation*}
uniformly on compact subsets of $\mathbb R^3$. For any $v\in C_c^\infty\left(\mathbb R^3\right)$, we test \eqref{Red0005} with $\mu_{j,n}^{-1/2}v\left(\left(x-\xi_{j,n}\right)/\mu_{j,n}\right)$. Letting $n\to\infty$, we obtain
\begin{equation*}
 -\Delta\widetilde\phi_j=5\mathcal U_{1,0}^4\widetilde\phi_j\quad\text{in }\mathbb R^3.
\end{equation*}
Indeed, the Dirichlet norm of the test function is $\left\|\nabla v\right\|_{L^2\left(\mathbb R^3\right)}$ for $n$ large and $\lambda_n\mu_{j,n}^2\int_{\mathbb R^3}\widetilde\phi_{j,n}v\,dy\to0$. Moreover, for $0\leq h\leq3$, we have
\begin{equation*}
 0=\left\langle\phi_n,T_{j,n}^h\right\rangle
 =5\int_{\mathbb R^3}\mathcal U_{1,0}^4\Psi_{1,0}^h\widetilde\phi_{j,n}\,dy
 \to5\int_{\mathbb R^3}\mathcal U_{1,0}^4\Psi_{1,0}^h\widetilde\phi_j\,dy,
\end{equation*}
since $\mathcal U_{1,0}^4\Psi_{1,0}^h\in L^{6/5}\left(\mathbb R^3\right)$. By \eqref{projpsi-eqn}--\eqref{psi}, we have $\widetilde\phi_j=0$.

For $R>0$, applying H\"older's inequality outside $B_{R\mu_{j,n}}\left(\xi_{j,n}\right)$, we obtain
\begin{equation*}
 \int_\Omega\mathcal U_{\mu_{j,n},\xi_{j,n}}^4\phi_n^2\,dx
 \leq\int_{B_R\left(0\right)}\mathcal U_{1,0}^4\widetilde\phi_{j,n}^2\,dy
 +C\left(\int_{\mathbb R^3\setminus B_R\left(0\right)}\mathcal U_{1,0}^6\,dy\right)^{2/3}.
\end{equation*}
Letting first $n\to\infty$ and then $R\to\infty$, by the local $L^2$ convergence we have $\int_\Omega\mathcal U_{\mu_{j,n},\xi_{j,n}}^4\phi_n^2\,dx\to0$. Moreover, by Lemma~\ref{pi},
\begin{equation*}
 \left|\mathcal W_{2,\varepsilon_n}\right|^4\lesssim
 \sum_{j=1}^k\mathcal U_{\mu_{j,n},\xi_{j,n}}^4+\varepsilon_n^2.
\end{equation*}
Thus, $\int_\Omega\mathcal W_{2,\varepsilon_n}^4\phi_n^2\,dx\to0$. Testing \eqref{Red0005} with $\phi_n$ and using $\left\langle\omega_n,\phi_n\right\rangle=0$ and $\phi_n\to0$ in $L^2\left(\Omega\right)$, we obtain
\begin{equation*}
 1=5\int_\Omega\mathcal W_{2,\varepsilon_n}^4\phi_n^2\,dx
 +\lambda_n\left\|\phi_n\right\|_{L^2}^2+\left\langle q_n,\phi_n\right\rangle\to0,
\end{equation*}
a contradiction.

For $s=1$ we omit the eigenfunctions $e_{\kappa,\ell}$ from the Gram matrix and the last sum from $\omega_n$. Since $\lambda_*\notin\sigma\left(-\Delta_\Omega\right)$, the only solution of $-\Delta\phi=\lambda_*\phi$ in $H_0^1\left(\Omega\right)$ is $\phi=0$. Rescaling at each $\xi_{j,n}$ and testing with $\phi_n$ as above, we again reach a contradiction.
\end{proof}

\subsection{Solution of the projected equation}
\begin{proposition}\label{fixedpoint}
Let $\rho>0$ be small and assume \eqref{tau+mu} and \eqref{omegarho}. Then, for $\varepsilon>0$ sufficiently small, there exists a unique $\phi_\varepsilon\in\mathcal K_{s,\varepsilon}^\perp$ in a fixed neighborhood of zero satisfying \eqref{ort1}. Moreover, $\phi_\varepsilon$ depends smoothly on the parameters and
\begin{equation*}
 \left\|\phi_\varepsilon\right\|\lesssim
 \left\{\begin{aligned}
  &\varepsilon^{1/2}\left|M_\lambda\left(\boldsymbol\xi\right)\boldsymbol\mu^{1/2}\right|+\varepsilon^2\quad\text{if}\quad \lambda_*\notin\sigma\left(-\Delta_\Omega\right),\\
  &\varepsilon^{1/2}\left|A_\varepsilon\left(\boldsymbol\xi,\boldsymbol\mu,\boldsymbol\tau\right)\right|+\varepsilon^2\quad\text{if}\quad \lambda_*=\lambda_\kappa.
 \end{aligned}\right.
\end{equation*}
\end{proposition}
\begin{proof}
Following~\cite[Proposition~4.3]{IV}, we write \eqref{ort11} in the form $\phi=\mathcal T_{s,\varepsilon}\left(\phi\right)$, where
$\mathcal T_{s,\varepsilon}\left(\phi\right)=-\mathcal L_{s,\varepsilon}^{-1}\left(\mathcal R_{s,\varepsilon}+\mathcal N_{s,\varepsilon}\left(\phi\right)\right)$.
By \eqref{ansatz} and \eqref{tau+mu}, we have $\left\|\mathfrak w_\varepsilon\right\|_{L^6}\lesssim1$ and $\left\|\mathfrak w_\varepsilon-\mathcal W_{s,\varepsilon}\right\|_{L^6}\lesssim\sqrt\varepsilon$. Since $f'\left(u\right)=5u^4$, H\"older's inequality gives
\begin{equation*}
 \left\|f'\left(\mathfrak w_\varepsilon+\psi\right)-f'\left(\mathcal W_{s,\varepsilon}\right)\right\|_{L^{3/2}}
 \lesssim\sqrt\varepsilon+r\quad\text{for}\quad \left\|\psi\right\|\leq r\leq1.
\end{equation*}
For $\phi_1,\phi_2\in\mathcal K_{s,\varepsilon}^\perp$ with $\left\|\phi_i\right\|\leq r$, integrating along the segment joining $\phi_1$ and $\phi_2$ and using Proposition~\ref{lininv}, we obtain
\begin{equation*}
 \left\|\mathcal T_{s,\varepsilon}\left(\phi_1\right)-\mathcal T_{s,\varepsilon}\left(\phi_2\right)\right\|
 \leq C\left(\sqrt\varepsilon+r\right)\left\|\phi_1-\phi_2\right\|.
\end{equation*}
Fix $r>0$ small enough. By \eqref{rough-est}, for $\varepsilon>0$ sufficiently small, $C\left(\sqrt\varepsilon+r\right)\leq1/2$ and $\left\|\mathcal T_{s,\varepsilon}\left(0\right)\right\|\leq r/2$. Thus, $\mathcal T_{s,\varepsilon}$ is a contraction on the closed ball of radius $r$ centered at zero in $\mathcal K_{s,\varepsilon}^\perp$. Its unique fixed point satisfies $\left\|\phi_\varepsilon\right\|\leq2\left\|\mathcal T_{s,\varepsilon}\left(0\right)\right\|\lesssim\left\|\mathcal R_{s,\varepsilon}\right\|$, which, together with Lemma~\ref{errore}, proves the estimate.

For fixed $\varepsilon>0$, the Gram matrix in the proof of Proposition~\ref{lininv} is invertible. Thus, $\Pi_{s,\varepsilon}^\perp$ depends smoothly on the parameters. Fixing the parameters at a point and restricting the nearby projections to $\mathcal K_{s,\varepsilon}^\perp$ at this point, we obtain isomorphisms onto the corresponding orthogonal complements. Since $\left\|D_\phi\mathcal T_{s,\varepsilon}\left(\phi_\varepsilon\right)\right\|\leq1/2$, the smooth dependence of $\phi_\varepsilon$ follows from the implicit function theorem.
\end{proof}

\section{The finite-dimensional problem}\label{sec:finite}
Having solved \eqref{ort1} for $\phi_\varepsilon$ in Proposition~\ref{fixedpoint}, we shall choose the parameters in \eqref{ansatz} so that all the Lagrange multipliers in \eqref{nonlin} vanish. For this purpose we test \eqref{nonlin} with $\mathcal Z_{\mu_j,\xi_j}^i$ and, if $\lambda_*=\lambda_\kappa$, also with $e_{\kappa,\ell}$ in \eqref{eigenspace}. The leading terms in the latter equations yield \eqref{Wu02}.

When the leading interaction vanishes, the term $2\sqrt3\pi^2\lambda\mu_n$ determines the scale $\mu_n$. It comes from the radial correction in Lemma~\ref{pi} and the expansion of the regular part of the Green function at the diagonal. For $\xi_n$, the estimate $\left\|\phi_\varepsilon\right\|\lesssim\varepsilon$ alone does not suffice. Indeed, $\varepsilon^{-1}\left\|\phi_\varepsilon\right\|^2$ may be of the same order as the interaction of two bubbles. We therefore keep $\left\|\phi_\varepsilon\right\|$ in the error terms until we apply Proposition~\ref{fixedpoint} in Section~\ref{sec:reduced}.

In what follows, we assume \eqref{tau+mu} and \eqref{omegarho}. Integrals against functions in $H_0^1\left(\Omega\right)$ are understood by duality when necessary.

\subsection{The Lagrange multipliers}
\begin{lemma}\label{cs}
Let $\rho>0$ be fixed and sufficiently small. Then the following assertions hold for all sufficiently small $\varepsilon>0$.

If $\lambda_*\notin\sigma\left(-\Delta_\Omega\right)$ and
\begin{equation}\label{c2}
  \left\langle -\Delta u_\varepsilon -f\left(u_\varepsilon\right)-\lambda u_\varepsilon, \mathcal Z_{\mu_j,\xi_j}^i\right\rangle_{L^2}=0
\end{equation}
for $1\leq j\leq k$ and $0\leq i\leq3$,
then $\mathfrak c_j^i=0$ for all $j$ and $i$.

If $\lambda_*=\lambda_\kappa$ and
\begin{equation}\label{c1}
\left\{\begin{aligned}
  &\left\langle -\Delta u_\varepsilon -f\left(u_\varepsilon\right)-\lambda u_\varepsilon, \mathcal Z_{\mu_j,\xi_j}^i\right\rangle_{L^2}=0,\\
  &\left\langle -\Delta u_\varepsilon -f\left(u_\varepsilon\right)-\lambda u_\varepsilon, e_{\kappa,\ell}\right\rangle_{L^2}=0
 \end{aligned}\right.
\end{equation}
for $1\leq j\leq k$, $0\leq i\leq3$ and $1\leq\ell\leq m_\kappa$,
then $\mathfrak c_j^i=\mathfrak d_{\ell}=0$ for all $j$, $i$ and $\ell$.
\end{lemma}

\begin{proof}
We first consider $\lambda_*=\lambda_\kappa$. Taking $\mathcal Z_{\mu_n,\xi_n}^h$ as a test function in \eqref{nonlin} and using the first equation in \eqref{c1}, we obtain, for $1\leq n\leq k$ and $0\leq h\leq3$,
\begin{equation}\label{c1p}
\sum_{j=1}^{k}\sum_{i=0}^{3}\mathfrak c_j^i\left\langle \mathcal U_{\mu_j,\xi_j}^{4}\Psi^i_{\mu_j, \xi_j},\mathcal Z_{\mu_n,\xi_n}^h\right\rangle_{L^2}+ \sum_{\ell=1}^{m_\kappa}\mathfrak d_{\ell} \left\langle e_{\kappa,\ell},\mathcal Z_{\mu_n,\xi_n}^h\right\rangle_{L^2}=0.
\end{equation}
For $j=n$, taking $x=\xi_n+\mu_n y$, we have
\begin{equation*}
 \int_\Omega\mathcal U_{\mu_n,\xi_n}^4\Psi_{\mu_n,\xi_n}^i\Psi_{\mu_n,\xi_n}^h\,dx
 =\mu_n^{-2}\int_{\left(\Omega-\xi_n\right)/\mu_n}\mathcal U_{1,0}^4\Psi_{1,0}^i\Psi_{1,0}^h\,dy .
\end{equation*}
As in the proof of Proposition~\ref{lininv}, by \eqref{psi0} and \eqref{psi} the integral in $y$ over $\mathbb R^3$ is $\delta_{ih}\mathfrak a$ with $\mathfrak a=3\sqrt3\pi^2/64$. Since the integrand is $\mathcal O\left(\left|y\right|^{-6}\right)$ at infinity, the integral over $\mathbb R^3\setminus\left(\left(\Omega-\xi_n\right)/\mu_n\right)$ is $\mathcal O\left(\mu_n^3\right)$.
By \eqref{projpsi0}, \eqref{projpsi} and $\left\|\mathcal U_{\mu_n,\xi_n}^4\Psi_{\mu_n,\xi_n}^i\right\|_{L^1}\lesssim\mu_n^{-1/2}$, replacing $\Psi_{\mu_n,\xi_n}^h$ by $\mathcal Z_{\mu_n,\xi_n}^h$ in the integral over $\Omega$ introduces an error of $\mathcal O\left(\mu_n^{-1}\right)$.
For $j\ne n$, we use $\left|\mathcal Z_{\mu_n,\xi_n}^h\right|\lesssim\mu_n^{-1/2}$ in $B_\rho\left(\xi_j\right)$ and $\left|\mathcal U_{\mu_j,\xi_j}^4\Psi_{\mu_j,\xi_j}^i\right|\lesssim\mu_j^{3/2}$ outside this ball.
Thus,
\begin{equation}\label{prodh1}
 \left\langle\mathcal U_{\mu_j,\xi_j}^{4}\Psi^i_{\mu_j,\xi_j},\mathcal Z^h_{\mu_n,\xi_n}\right\rangle_{L^2}
 =\left\{\begin{aligned}
  &\mu_n^{-2}\mathfrak a+\mathcal O\left(\mu_n^{-1}\right)\quad\text{for}\quad \left(j,i\right)=\left(n,h\right),\\
  &\mathcal O\left(\mu_n^{-1}\right)\quad\text{for}\quad \left(j,i\right)\ne\left(n,h\right).
 \end{aligned}\right.
\end{equation}
On the other hand, multiplying the equation for $\mathcal Z_{\mu_n,\xi_n}^h$ by $e_{\kappa,\ell}$ and integrating by parts, we obtain
\begin{equation*}
 \lambda_\kappa\left\langle e_{\kappa,\ell},\mathcal Z_{\mu_n,\xi_n}^h\right\rangle_{L^2}
 =5\int_\Omega \mathcal U_{\mu_n,\xi_n}^4\Psi_{\mu_n,\xi_n}^h e_{\kappa,\ell}\,dx.
\end{equation*}
For $h=0$, we expand $e_{\kappa,\ell}$ at $\xi_n$. The constant term yields $2\pi\alpha_3\mu_n^{-1/2}e_{\kappa,\ell}\left(\xi_n\right)$ to leading order, and the integral of the linear term over $B_\rho\left(\xi_n\right)$ vanishes by symmetry.
For $1\leq h\leq3$, noticing that $5\mathcal U_{\mu_n,\xi_n}^4\Psi_{\mu_n,\xi_n}^h=-\partial_{x_h}\mathcal U_{\mu_n,\xi_n}^5$ and $e_{\kappa,\ell}=0$ on $\partial\Omega$, we integrate by parts to obtain
$\int_\Omega\mathcal U_{\mu_n,\xi_n}^5\partial_h e_{\kappa,\ell}\,dx$.
Applying Taylor's formula to $e_{\kappa,\ell}$ and $\partial_h e_{\kappa,\ell}$ as in \eqref{b-exp}, we deduce that
\begin{equation}\label{equ5001}
 \left\langle e_{\kappa,\ell},\mathcal Z_{\mu_n,\xi_n}^h\right\rangle_{L^2}
 =\left\{\begin{aligned}
  &\frac{2\pi \alpha_3}{\lambda_\kappa}\mu_n^{-\frac12}e_{\kappa,\ell}\left(\xi_n\right)
       +\mathcal O\left(\mu_n^{\frac32}\left|\log\mu_n\right|\right)\quad\text{for}\quad h=0,\\
  &\frac{4\pi \alpha_3}{\lambda_\kappa}\mu_n^{\frac12}\partial_h e_{\kappa,\ell}\left(\xi_n\right)
       +\mathcal O\left(\mu_n^{\frac52}\left|\log\mu_n\right|\right)\quad\text{for}\quad 1\leq h\leq3.
 \end{aligned}\right.
\end{equation}
Dividing \eqref{c1p} by the diagonal entry in \eqref{prodh1} and using \eqref{equ5001}, we have
\begin{equation}\label{equ5002}
 \mathfrak c_n^h+
 \sum_{\left(j,i\right)\ne\left(n,h\right)}\mathcal O\left(\mu_n\right)\mathfrak c_j^i
 +\sum_{\ell=1}^{m_\kappa}\mathcal O\left(\mu_n^{3/2}\right)\mathfrak d_{\ell}=0.
\end{equation}
Similarly, by the second equation in \eqref{c1},
\begin{equation}\label{c2p}
\sum_{j=1}^{k}\sum_{i=0}^{3}\mathfrak c_j^i\left\langle \mathcal U_{\mu_j,\xi_j}^{4}\Psi^i_{\mu_j, \xi_j},e_{\kappa,\ell}\right\rangle_{L^2}+ \sum_{\ell'=1}^{m_\kappa}\mathfrak d_{\ell'} \left\langle e_{\kappa,\ell'},e_{\kappa,\ell}\right\rangle_{L^2}=0.
\end{equation}
Since $\left\langle e_{\kappa,\ell'},e_{\kappa,\ell}\right\rangle_{L^2}=\delta_{\ell'\ell}$ and
\begin{equation*}
  \left\langle \mathcal U_{\mu_j,\xi_j}^{4}\Psi^i_{\mu_j, \xi_j},e_{\kappa,\ell}\right\rangle_{L^2}=\frac{\lambda_\kappa}{5} \left\langle  \mathcal Z_{\mu_j,\xi_j}^i, e_{\kappa,\ell}\right\rangle_{L^2},
\end{equation*}
it follows from \eqref{equ5001} and \eqref{c2p} that
\begin{equation}\label{equ5003}
\begin{aligned}
 0&=5 \mathfrak d_{\ell}
   +\sum_{j=1}^k\mathfrak c_j^0
       \left[2\pi\alpha_3\mu_j^{-\frac12}e_{\kappa,\ell}\left(\xi_j\right)
             +\mathcal O\left(\mu_j^{3/2}\left|\log\mu_j\right|\right)\right]\\
 &\quad+\sum_{j=1}^k\sum_{i=1}^3\mathfrak c_j^i
       \left[4\pi\alpha_3\mu_j^{\frac{1}{2}}\partial_i e_{\kappa,\ell}\left(\xi_j\right)
             +\mathcal O\left(\mu_j^{\frac52}\left|\log\mu_j\right|\right)\right]
 \end{aligned}
\end{equation}
for $1\leq\ell\leq m_\kappa$.
In particular, $\max_{\ell}\left|\mathfrak d_{\ell}\right|\lesssim\varepsilon^{-1/2}\max_{j,i}\left|\mathfrak c_j^i\right|$.
Since $\mu_n\sim\varepsilon$, we deduce from \eqref{equ5002} that
$\max_{n,h}\left|\mathfrak c_n^h\right|\lesssim\varepsilon\max_{j,i}\left|\mathfrak c_j^i\right|$.
Hence, for $\varepsilon>0$ sufficiently small,
\begin{equation}\label{equ5004}
  \mathfrak c_{j}^i=0\quad\text{for}\quad 1\leq j\leq k\quad\text{and}\quad 0\leq i\leq3.
\end{equation}
Substituting \eqref{equ5004} into \eqref{equ5003}, we obtain
\begin{equation}\label{equ5005}
  \mathfrak d_{\ell}=0\quad\text{for}\quad 1\leq\ell\leq m_\kappa.
\end{equation}
If $\lambda_*\notin\sigma\left(-\Delta_\Omega\right)$, the last sum in \eqref{equ5002} is absent and \eqref{equ5004} follows directly.
\end{proof}

\subsection{The equations for the scales and centers}
Recall from the proof of Lemma~\ref{errore} that the constant term in the expansion of $\mathfrak w_\varepsilon-\mathcal U_{\mu_j,\xi_j}$ about $\xi_j$ is, to leading order,
\begin{equation*}
 -4\pi\alpha_3\left(M_\lambda\left(\boldsymbol\xi\right)\boldsymbol\mu^{1/2}\right)_j
\end{equation*}
in the nonresonant case and $A_{\varepsilon,j}$ in \eqref{A-res} in the resonant case. We give the details for $\lambda_*=\lambda_\kappa$, since in this case we also have to project $\mathcal U_{\mu_j,\xi_j}^5$ onto $\Xi_\kappa$.

\begin{lemma}\label{c21}
Suppose that $\lambda_*=\lambda_\kappa$. For $0<\iota<1$ and $1\leq n\leq k$, we have
\begin{equation*}
\begin{aligned}
 &\left\langle-\Delta u_\varepsilon-f\left(u_\varepsilon\right)-\lambda u_\varepsilon,
                   \mathcal Z_{\mu_n,\xi_n}^{0}\right\rangle_{L^2}\\
 &=-2\pi\alpha_3\mu_n^{-\frac{1}{2}}
       A_{\varepsilon,n}+2\sqrt{3}\pi^2\lambda\mu_n\\
 &\quad-\frac{2\pi\alpha_3}{\lambda_\kappa}\mu_n^{-\frac{1}{2}}
        \sum_{\ell=1}^{m_\kappa}
        \left(\varepsilon\tau_{\ell}+4\pi\alpha_3\sum_{j=1}^{k}\mu_j^{\frac12}e_{\kappa,\ell}\left(\xi_j\right)\right)
                        e_{\kappa,\ell}\left(\xi_n\right)\\
 &\quad+\mathcal O\left(\varepsilon^{\frac{1}{2}} \left|A_{\varepsilon}\right|
          +\varepsilon^{2-\iota}+ \left\|\phi_\varepsilon\right\|\right)
\end{aligned}
\end{equation*}
and, for $1\leq h\leq3$,
\begin{align*}
 &\left\langle-\Delta u_\varepsilon-f\left(u_\varepsilon\right)-\lambda u_\varepsilon,
                   \mathcal Z_{\mu_n,\xi_n}^{h}\right\rangle_{L^2}\notag\\
 &=-4\pi\alpha_3\mu_n^{\frac{1}{2}}
       \left[-2\pi\alpha_3\mu_n^{\frac{1}{2}}
                    \partial_{\xi_{n,h}}g_{\lambda,\Omega}^{\perp}\left(\xi_n\right)
       +4\pi\alpha_3\sum_{j\ne n}\mu_j^{\frac{1}{2}}
                    \partial_{\xi_{n,h}}G_{\lambda,\Omega}^{\perp}\left(\xi_n,\xi_j\right)\right.\notag\\
 &\quad\left.+\sum_{\ell=1}^{m_\kappa}\tau_{\ell}
                    \partial_{\xi_{n,h}}e_{\kappa,\ell}\left(\xi_n\right)\right]\notag\\
 &\quad-\frac{4\pi\alpha_3}{\lambda_\kappa}\mu_n^{\frac{1}{2}}
       \sum_{\ell=1}^{m_\kappa}
       \left(\varepsilon\tau_{\ell}+4\pi\alpha_3\sum_{j=1}^{k}\mu_j^{\frac12}e_{\kappa,\ell}\left(\xi_j\right)\right)
                    \partial_{\xi_{n,h}}e_{\kappa,\ell}\left(\xi_n\right)\notag\\
&\quad +\mathcal O\left(\varepsilon^{2-\iota}
              +\left(\varepsilon+\varepsilon^{-\frac12}\left|A_{\varepsilon,n}\right|\right)\left\|\phi_\varepsilon\right\|
              +\varepsilon^{-1}\left(\left\|\phi_\varepsilon\right\|^2+\left\|\phi_\varepsilon\right\|^5\right)\right).
\end{align*}
In the nonresonant case, we omit the sums over $\ell$, take $A_\varepsilon=-4\pi\alpha_3M_\lambda\left(\boldsymbol\xi\right)\boldsymbol\mu^{1/2}$ and replace $g_{\lambda,\Omega}^\perp$ and $G_{\lambda,\Omega}^\perp$ by $g_{\lambda,\Omega}$ and $G_{\lambda,\Omega}$, respectively.
\end{lemma}

\begin{proof}
Recall that $\Psi_{1,0}^0$ is radial and $\Psi_{1,0}^h$ is odd in $y_h$ for $1\leq h\leq3$. Hence the constant and radial terms in the expansion at $\xi_n$ enter the equation for $\mu_n$, and the linear term enters the equations for $\xi_n$.

By \eqref{ansatz} and $\left\langle\phi_\varepsilon,\mathcal Z_{\mu_n,\xi_n}^h\right\rangle=0$, we have
\begin{equation}\label{c21b}
\begin{aligned}
 &\left\langle-\Delta u_\varepsilon-f\left(u_\varepsilon\right)-\lambda u_\varepsilon,
                 \mathcal Z_{\mu_n,\xi_n}^{h}\right\rangle_{L^2}\\
 &=-\underbrace{\left\langle
       \Delta\mathfrak w_\varepsilon+\lambda\mathfrak w_\varepsilon+f\left(\mathfrak w_\varepsilon\right),
                 \mathcal Z_{\mu_n,\xi_n}^{h}\right\rangle_{L^2}}_{\left(A\right)}\\
 &\quad-\underbrace{\left\langle
       f\left(\mathfrak w_\varepsilon+\phi_\varepsilon\right)-f\left(\mathfrak w_\varepsilon\right),
                 \mathcal Z_{\mu_n,\xi_n}^{h}\right\rangle_{L^2}}_{\left(B\right)}
       -\underbrace{\lambda\left\langle\phi_\varepsilon,
                 \mathcal Z_{\mu_n,\xi_n}^{h}\right\rangle_{L^2}}_{\left(C\right)} .
\end{aligned}
\end{equation}
\medskip
We first compute $\left(A\right)$. By \eqref{pi-eqn2} and $-\Delta e_{\kappa,\ell}=\lambda_\kappa e_{\kappa,\ell}$, we have
\begin{equation}\label{equ5007}
\begin{aligned}
 \left(A\right)&=\underbrace{\left\langle
       f\left(\mathfrak w_\varepsilon\right)-\sum_{j=1}^{k}\mathcal U_{\mu_j,\xi_j}^{5},
                      \mathcal Z_{\mu_n,\xi_n}^{h}\right\rangle_{L^2}}_{\left(I\right)}
                      \\
 &\quad+\underbrace{\sum_{\ell=1}^{m_\kappa}
       \left(\varepsilon\tau_{\ell}+\sum_{j=1}^{k}\mathfrak b_{\mu_j,\xi_j,\ell}\right)
       \left\langle e_{\kappa,\ell},
                      \mathcal Z_{\mu_n,\xi_n}^{h}\right\rangle_{L^2}}_{\left(II\right)} .
\end{aligned}
\end{equation}

Denote by $\left(I\right)_j$ the integral in $\left(I\right)$ over $B_\rho\left(\xi_j\right)$. By Taylor's formula at $\mathcal U_{\mu_j,\xi_j}$,
\begin{equation}\label{equ5008}
\begin{aligned}
 \left(I\right)_j &=5\underbrace{\left\langle\mathcal U_{\mu_j,\xi_j}^{4}
          \left(\mathfrak w_\varepsilon-\mathcal U_{\mu_j,\xi_j}\right),
          \mathcal Z_{\mu_n,\xi_n}^{h}
                     \right\rangle_{L^2,B_\rho\left(\xi_j\right)}}_{\left(I_1\right)_j}\\
 &\quad+\underbrace{\left\langle f\left(\mathfrak w_\varepsilon\right)-\mathcal U_{\mu_j,\xi_j}^{5}
       -5\mathcal U_{\mu_j,\xi_j}^{4}
                       \left(\mathfrak w_\varepsilon-\mathcal U_{\mu_j,\xi_j}\right),
       \mathcal Z_{\mu_n,\xi_n}^{h}\right\rangle_{L^2,B_\rho\left(\xi_j\right)}}_{\left(I_2\right)_j}\\
 &\quad-\underbrace{\sum_{i\ne j}
       \left\langle\mathcal U_{\mu_{i},\xi_{i}}^{5},
          \mathcal Z_{\mu_n,\xi_n}^{h}\right\rangle_{L^2,B_\rho\left(\xi_j\right)}}_{\left(I_3\right)_j}.
\end{aligned}
\end{equation}
For $\left(I_1\right)_j$, we expand $H_{\lambda,\Omega}^\perp$ at the diagonal. Since $\cos\left(\sqrt\lambda\left|x-\xi\right|\right)/\left(4\pi\left|x-\xi\right|\right)$ is a fundamental solution of $-\Delta-\lambda$, the function
\begin{equation*}
 H_{\lambda,\Omega}^\perp\left(x,\xi\right)
 -\frac{1-\cos\left(\sqrt\lambda\left|x-\xi\right|\right)}{4\pi\left|x-\xi\right|}
\end{equation*}
is smooth and symmetric near the diagonal. Its restriction to the diagonal is $g_{\lambda,\Omega}^\perp$. Thus, at $\left(\xi,\xi\right)$ its gradient with respect to $x$ is $\frac12\nabla g_{\lambda,\Omega}^\perp\left(\xi\right)$. Noticing that $\left(1-\cos\left(\sqrt\lambda r\right)\right)/\left(4\pi r\right)=\lambda r/\left(8\pi\right)+\mathcal O\left(r^3\right)$,
we deduce from \eqref{pi-exp} and \eqref{wp-exp} that, for $y\in B_{\rho/\mu_j}\left(0\right)$,
\begin{equation}\label{equ5011}
\begin{aligned}
 &\left(\mathfrak w_\varepsilon-\mathcal U_{\mu_j,\xi_j}\right)\left(\xi_j+\mu_j y\right)\\
 &=A_{\varepsilon,j}+\mu_j
       \left[-2\pi\alpha_3\mu_j^{\frac{1}{2}}
                      \nabla g_{\lambda,\Omega}^{\perp}\left(\xi_j\right)\right.\\
 &\qquad\left.{}+4\pi\alpha_3\sum_{i\ne j}\mu_{i}^{\frac{1}{2}}
                      \nabla_x G_{\lambda,\Omega}^\perp \left(\xi_j,\xi_{i}\right)
          +\sum_{\ell=1}^{m_\kappa}\tau_{\ell}\nabla e_{\kappa,\ell}\left(\xi_j\right)\right]\cdot y\\
 &\quad+\mu_j^{\frac{3}{2}}
       \left[\mathcal D_0\left(y\right)-\frac{\lambda\alpha_3}{2}\left|y\right|\right]
       +\mathcal O \left(\varepsilon^{\frac{1}{2}}\mu_j^2\left|y\right|^2+\varepsilon^{\frac{5}{2}-\iota}\right).
\end{aligned}
\end{equation}
In particular,
\begin{equation*}
 \left(\mathfrak w_\varepsilon-\mathcal U_{\mu_j,\xi_j}\right)\left(\xi_j\right)
 =A_{\varepsilon,j}+\mu_j^{3/2}\mathcal D_0\left(0\right)+\mathcal O\left(\varepsilon^{5/2-\iota}\right)
 =A_{\varepsilon,j}+\mathcal O\left(\varepsilon^{3/2}\right).
\end{equation*}

\medskip
We first take $j=n$. Writing $\mathcal Z_{\mu_n,\xi_n}^h$ as the sum of $\Psi_{\mu_n,\xi_n}^h$ and its harmonic correction, we have
\begin{equation}\label{equ5009}
\begin{aligned}
 \left(I_1\right)_n
 &=\underbrace{\left\langle\mathcal U_{\mu_n,\xi_n}^{4}
       \left(\mathfrak w_\varepsilon-\mathcal U_{\mu_n,\xi_n}\right),
       \Psi_{\mu_n,\xi_n}^{h}\right\rangle_{L^2,B_\rho\left(\xi_n\right)}}_{\left(I_{11}\right)_n}\\
 &\quad+\underbrace{\left\langle\mathcal U_{\mu_n,\xi_n}^{4}
       \left(\mathfrak w_\varepsilon-\mathcal U_{\mu_n,\xi_n}\right),
       \mathcal Z_{\mu_n,\xi_n}^{h}-\Psi_{\mu_n,\xi_n}^{h}
                    \right\rangle_{L^2,B_\rho\left(\xi_n\right)}}_{\left(I_{12}\right)_n}.
\end{aligned}
\end{equation}
Let $h=0$. Taking $x=\xi_n+\mu_n y$ and noticing that the linear term in \eqref{equ5011} is odd in $y$, we obtain
\begin{align*}
 \left(I_{11}\right)_n
 &=\mu_n^{-\frac{1}{2}} \int_{B_{\frac{\rho}{\mu_n}}\left(0\right)}\mathcal U_{1,0}^4\left(y\right)\Psi_{1,0}^0\left(y\right)
       \left(\mathfrak w_\varepsilon-\mathcal U_{\mu_n,\xi_n}\right)\left(\xi_n+\mu_n y\right)\,dy\\
 &=\mu_n^{-\frac{1}{2}} A_{\varepsilon,n}\int_{\mathbb R^3}\mathcal U_{1,0}^4\left(y\right)\Psi_{1,0}^0\left(y\right)\,dy\\
 &\quad+\mu_n\int_{\mathbb R^3} \mathcal U_{1,0}^4\left(y\right)\Psi_{1,0}^0\left(y\right)\left[\mathcal D_0\left(y\right)-\frac{\lambda \alpha_3}{2}\left|y\right|\right]\,dy+\mathcal O\left(\mu_n^2\right)\\
 &\quad+\mathcal O\left(\varepsilon^{\frac{1}{2}}\mu_n^{\frac{3}{2}}
       \int_{B_{\frac{\rho}{\mu_n}}\left(0\right)}\mathcal U_{1,0}^4\left(y\right)\left|\Psi_{1,0}^0\left(y\right)\right|\left|y\right|^2\,dy\right)\\
 &\quad+\mathcal O\left(\mu_n^{-\frac{1}{2}}\varepsilon^{\frac{5}{2}-\iota}
       \int_{B_{\frac{\rho}{\mu_n}}\left(0\right)}\mathcal U_{1,0}^4\left(y\right)\left|\Psi_{1,0}^0\left(y\right)\right|\,dy\right).
\end{align*}
Integrating by parts and using \eqref{ap01} and $-\Delta\Psi_{1,0}^0=5\mathcal U_{1,0}^4\Psi_{1,0}^0$, we have
\begin{equation}\label{equ5013}
\begin{aligned}
 \int_{\mathbb R^3}\mathcal U_{1,0}^4\Psi_{1,0}^0\mathcal D_0\left(y\right)\,dy
   &=\frac{1}{5}\int_{\mathbb R^3}\left(-\Delta\Psi_{1,0}^0\right)\mathcal D_0\left(y\right)\,dy\\
   &=\frac{1}{5}\int_{\mathbb R^3}\Psi_{1,0}^0\left(-\Delta\mathcal D_0\left(y\right)\right)\,dy\\
   &=-\frac{\alpha_3\lambda}{5}\int_{\mathbb R^3}\Psi_{1,0}^0
       \left[\frac{1}{\left|y\right|}-\frac{1}{\sqrt{1+\left|y\right|^2}}\right]\,dy .
\end{aligned}
\end{equation}
Indeed, we may first integrate over $B_R\left(0\right)\setminus B_r\left(0\right)$. Since $\mathcal D_0$ is Lipschitz and $\Psi_{1,0}^0$ is smooth, the integrals over $\partial B_r\left(0\right)$ tend to zero as $r\to0$. By \eqref{ap01}, $\mathcal D_0\left(R\right)=\mathcal O\left(R^{-1}\log R\right)$ and $\mathcal D_0'\left(R\right)=\mathcal O\left(R^{-2}\log R\right)$. Thus, the integrals over $\partial B_R\left(0\right)$ are $\mathcal O\left(R^{-1}\log R\right)$ as $R\to\infty$.
By \eqref{psi0}, the last integral in \eqref{equ5013} divided by $2\pi\alpha_3$ is
\begin{equation*}
 \begin{aligned}
 &\int_0^\infty\frac{r^2-1}{\left(1+r^2\right)^{3/2}}
        \left(r-\frac{r^2}{\sqrt{1+r^2}}\right)\,dr\\
 &=\lim_{R\to\infty}
 \left[\sqrt{1+R^2}+\frac{2}{\sqrt{1+R^2}}-3-R+2\arctan R-\frac{R}{1+R^2}\right]\\
 &=\pi-3.
 \end{aligned}
\end{equation*}
To calculate the remaining integrals, we use
\begin{equation*}
  \int_{0}^{\infty}\left(\frac{r}{1+r^2}\right)^q\frac{dr}{r^{\alpha+1}}=\frac12\mathrm B\left(\frac{q-\alpha}{2},\frac{q+\alpha}{2}\right)
\end{equation*}
for $q>\left|\alpha\right|$. It follows from \eqref{psi0} and \eqref{equ5013} that
\begin{equation}\label{equ5014}
\begin{aligned}
 &\int_{\mathbb R^3}\mathcal U_{1,0}^4\Psi_{1,0}^0
       \left[\mathcal D_0\left(y\right)-\frac{\lambda\alpha_3}{2}\left|y\right|\right]\,dy\\
&\quad=\int_{\mathbb R^3}\mathcal U_{1,0}^4\Psi_{1,0}^0\mathcal D_0\left(y\right)\,dy
             -\frac{\lambda\alpha_3}{2}
                   \int_{\mathbb R^3}\mathcal U_{1,0}^4\Psi_{1,0}^0\left|y\right|\,dy\\
&\quad=-\frac{2\pi\alpha_3^2\lambda}{5}\left(\pi-3\right)
             -\frac{2\pi\alpha_3^6\lambda}{5}\\
       &\quad=-\frac{2}{5}\sqrt3\pi^2\lambda
\end{aligned}
\end{equation}
and
\begin{equation}\label{equ5015-moment}
  \int_{\mathbb R^3}\mathcal U_{1,0}^4\Psi_{1,0}^0\,dy =\frac{2\pi \alpha_3}{5}.
\end{equation}
Since $\mathcal U_{1,0}^4\left|\Psi_{1,0}^0\right|=\mathcal O\left(\left|y\right|^{-5}\right)$ as $\left|y\right|\to\infty$, we have
\begin{equation*}
 \varepsilon^{\frac{1}{2}}\mu_n^{\frac{3}{2}}
       \int_{B_{\frac{\rho}{\mu_n}}\left(0\right)}
                 \mathcal U_{1,0}^4\left|\Psi_{1,0}^0\right|\left|y\right|^2\,dy
                  =\mathcal O\left(\varepsilon^2\left(1+\left|\log\varepsilon\right|\right)\right)
\end{equation*}
and
\begin{equation*}
 \mu_n^{-\frac{1}{2}}\varepsilon^{\frac{5}{2}-\iota}
       \int_{B_{\frac{\rho}{\mu_n}}\left(0\right)}\mathcal U_{1,0}^4\left|\Psi_{1,0}^0\right|\,dy
                  =\mathcal O\left(\varepsilon^{2-\iota}\right).
\end{equation*}
Substituting these estimates and \eqref{equ5014}--\eqref{equ5015-moment} into the expansion of $\left(I_{11}\right)_n$, we obtain
\begin{equation}\label{equ5015}
 \left(I_{11}\right)_n=\frac{2\pi\alpha_3}{5}\mu_n^{-\frac{1}{2}}
       A_{\varepsilon,n}-\frac{2}{5}\sqrt3\pi^2\lambda\mu_n+\mathcal O\left(\varepsilon^{2-\iota}\right),
\end{equation}
and by \eqref{projpsi0} and $\int_{\mathbb R^3}\mathcal U_{1,0}^4\,dy=3\pi^2$,
\begin{align}\label{equ5017}
 \left(I_{12}\right)_n
 &=-2\pi\alpha_3\mu_n^{-\frac{1}{2}}
     \left\langle\mathcal U_{\mu_n,\xi_n}^{4}
       \left(\mathfrak w_\varepsilon-\mathcal U_{\mu_n,\xi_n}\right),
                       H_{0,\Omega}\left(x,\xi_n\right)\right\rangle_{L^2,B_\rho\left(\xi_n\right)}
       +\mathcal O\left(\varepsilon^3\right)\notag \\
 &=-6\pi^3\alpha_3\mu_n^{\frac{1}{2}}H_{0,\Omega}\left(\xi_n,\xi_n\right)
       A_{\varepsilon,n}+\mathcal O\left(\varepsilon^2\left(1+\left|\log\varepsilon\right|\right)\right).
\end{align}
For $1\leq h\leq3$, the integrals of the radial terms in \eqref{equ5011} against $\Psi_{1,0}^h$ vanish.
Integrating by parts and using $5\mathcal U_{1,0}^4\Psi_{1,0}^h=-\partial_h\mathcal U_{1,0}^5$, we obtain
\begin{equation*}
 5\int_{\mathbb R^3}y_i\mathcal U_{1,0}^4\Psi_{1,0}^h\,dy
 =\delta_{ih}\int_{\mathbb R^3}\mathcal U_{1,0}^5\,dy
 =4\pi\alpha_3\delta_{ih}.
\end{equation*}
Thus, by \eqref{equ5011} and \eqref{projpsi}, we have
\begin{samepage}
\begin{align}\label{equ5020}
 \left(I_{11}\right)_n&=\frac{4\pi\alpha_3}{5}\mu_n^{\frac{1}{2}}
       \left[-2\pi\alpha_3\mu_n^{\frac{1}{2}}
                    \partial_{\xi_{n,h}} g_{\lambda,\Omega}^{\perp}\left(\xi_n\right)\right.\notag\\
 &\qquad\left.{}+4\pi\alpha_3\sum_{j\ne n}\mu_j^{\frac{1}{2}}
                    \partial_{\xi_{n,h}}G_{\lambda,\Omega}^\perp\left(\xi_n,\xi_j\right)
          +\sum_{\ell=1}^{m_\kappa}\tau_{\ell}\partial_{\xi_{n,h}} e_{\kappa,\ell}\left(\xi_n\right)\right]\notag\\
 &\quad+\mathcal O\left(\varepsilon^{2-\iota}\right)
\end{align}
and
\begin{equation*}
   \left|\left(I_{12}\right)_n\right|\lesssim \mu_n^{\frac{1}{2}}\varepsilon^{\frac{1}{2}}
 \left\|\mathcal U_{\mu_n,\xi_n}^{4}\right\|_{L^1,B_\rho\left(\xi_n\right)}=\mathcal O\left(\varepsilon^2\right).
\end{equation*}
\end{samepage}

We next estimate $\left(I_2\right)_n$. By the binomial formula,
\begin{equation*}
 \left(I_2\right)_n =\sum_{q=2}^{5}\binom{5}{q}
 \left\langle \mathcal U_{\mu_n,\xi_n}^{5-q}
   \left(\mathfrak w_\varepsilon-\mathcal U_{\mu_n,\xi_n}\right)^q, \mathcal Z_{\mu_n,\xi_n}^{h}
 \right\rangle_{L^2,B_\rho\left(\xi_n\right)}.
\end{equation*}
By \eqref{equ3004}, for $x\in B_\rho\left(\xi_n\right)$,
\begin{equation*}
 \left|\mathfrak w_\varepsilon-\mathcal U_{\mu_n,\xi_n}-A_{\varepsilon,n}\right|
 \lesssim\sqrt\varepsilon\left(\left|x-\xi_n\right|+\varepsilon\right)
\end{equation*}
and
\begin{equation*}
 \left|\mathfrak w_\varepsilon-\mathcal U_{\mu_n,\xi_n}\right|+\left|A_{\varepsilon,n}\right|
 \lesssim\sqrt\varepsilon\lesssim\mathcal U_{\mu_n,\xi_n}.
\end{equation*}
Hence, for $2\leq q\leq5$,
\begin{equation*}
 \begin{aligned}
 &\mathcal U_{\mu_n,\xi_n}^{5-q}
 \left|\left(\mathfrak w_\varepsilon-\mathcal U_{\mu_n,\xi_n}\right)^q-A_{\varepsilon,n}^q\right|\\
 &\lesssim\mathcal U_{\mu_n,\xi_n}^3
 \left(\sqrt\varepsilon\,\left|A_{\varepsilon,n}\right|\left(\left|x-\xi_n\right|+\varepsilon\right)+\varepsilon\left(\left|x-\xi_n\right|+\varepsilon\right)^2\right).
 \end{aligned}
\end{equation*}
For $1\leq h\leq3$, the integral of $\mathcal U_{\mu_n,\xi_n}^{5-q}A_{\varepsilon,n}^q\Psi_{\mu_n,\xi_n}^h$ over $B_\rho\left(\xi_n\right)$ vanishes by oddness. Taking $x=\xi_n+\mu_n y$, we deduce from \eqref{psi0} and \eqref{psi} that
\begin{equation*}
 \begin{aligned}
 &\int_{B_\rho\left(\xi_n\right)}\mathcal U_{\mu_n,\xi_n}^3
        \left|\Psi_{\mu_n,\xi_n}^h\right|\left(\left|x-\xi_n\right|+\varepsilon\right)^p\,dx
\\
 &\lesssim
 \left\{\begin{aligned}
  &1\quad\text{for}\quad h=0\quad\text{and}\quad p=0,\\
  &\varepsilon\quad\text{for}\quad h=0\quad\text{and}\quad p=2,\\
  &\varepsilon\quad\text{for}\quad 1\leq h\leq3\quad\text{and}\quad p=1,\\
  &\varepsilon^2\left(1+\left|\log\varepsilon\right|\right)\quad\text{for}\quad 1\leq h\leq3\quad\text{and}\quad p=2.
 \end{aligned}\right.
 \end{aligned}
\end{equation*}
For $h=0$, we use
\begin{equation*}
 \left|\mathfrak w_\varepsilon-\mathcal U_{\mu_n,\xi_n}\right|^2
 \lesssim \left|A_{\varepsilon,n}\right|^2+\varepsilon\left(\left|x-\xi_n\right|+\varepsilon\right)^2.
\end{equation*}
For the part of $\left(I_2\right)_n$ containing $\mathcal Z_{\mu_n,\xi_n}^h-\Psi_{\mu_n,\xi_n}^h$, we have the bound
\begin{equation*}
 C\left\|\mathcal Z_{\mu_n,\xi_n}^h-\Psi_{\mu_n,\xi_n}^h\right\|_\infty
 \int_{B_\rho\left(\xi_n\right)}\mathcal U_{\mu_n,\xi_n}^3
 \left|\mathfrak w_\varepsilon-\mathcal U_{\mu_n,\xi_n}\right|^2\,dx.
\end{equation*}
Using the preceding bound for $h=0$ and $\left|\mathfrak w_\varepsilon-\mathcal U_{\mu_n,\xi_n}\right|^2\lesssim\varepsilon$ for $1\leq h\leq3$, we deduce from \eqref{projpsi0} and \eqref{projpsi} that
\begin{equation}\label{equ5021}
 \left|\left(I_2\right)_n\right|\lesssim
 \left\{\begin{aligned}
  &\left|A_{\varepsilon,n}\right|^2+\varepsilon^2\quad\text{for}\quad h=0,\\
  &\varepsilon^{\frac{3}{2}}\left|A_{\varepsilon,n}\right| +\varepsilon^{3-\iota}\lesssim\varepsilon^{2-\iota}\quad\text{for}\quad 1\leq h\leq3.
 \end{aligned}\right.
\end{equation}
For $i\ne n$, we have $\mathcal U_{\mu_{i},\xi_{i}}=\mathcal O\left(\sqrt\varepsilon\right)$ in $B_\rho\left(\xi_n\right)$.
Since $\left\|\mathcal Z_{\mu_n,\xi_n}^0\right\|_{L^1}\lesssim\mu_n^{-1/2}$ and
$\left\|\mathcal Z_{\mu_n,\xi_n}^h\right\|_{L^1}\lesssim\mu_n^{1/2}$ for $1\leq h\leq3$, it follows that
\begin{equation*}
 \left(I_3\right)_n=\left\{\begin{aligned}
  &\mathcal O\left(\varepsilon^2\right)\quad\text{for}\quad h=0,\\
  &\mathcal O\left(\varepsilon^3\right)\quad\text{for}\quad 1\leq h\leq3.
 \end{aligned}\right.
\end{equation*}
\medskip
We next take $j\ne n$. By \eqref{projpsi0} and \eqref{projpsi}, uniformly for $x\in B_\rho\left(\xi_j\right)$,
\begin{align}\label{equ5018}
 \mathcal Z_{\mu_n,\xi_n}^{h}\left(x\right)=\left\{\begin{aligned}
  &2\pi\alpha_3\mu_n^{-\frac{1}{2}}G_{0,\Omega}\left(x,\xi_n\right)+\mathcal O\left(\mu_n^{\frac{3}{2}}\right)
       \quad\text{for}\quad h=0,\\
  &4\pi\alpha_3\mu_n^{\frac{1}{2}}
             \partial_{\xi_{n,h}}G_{0,\Omega}\left(x,\xi_n\right)+\mathcal O\left(\mu_n^{\frac{5}{2}}\right)
       \quad\text{for}\quad 1\leq h\leq3.
 \end{aligned}\right.
\end{align}
Moreover, a change of variables yields
\begin{equation*}
 \int_{B_\rho\left(\xi_j\right)}\mathcal U_{\mu_j,\xi_j}^4\left|x-\xi_j\right|\,dx
 \lesssim\mu_j^2\left(1+\left|\log\mu_j\right|\right)
\end{equation*}
and
\begin{equation*}
 \left\|\mathcal U_{\mu_j,\xi_j}^3\right\|_{L^1\left(B_\rho\left(\xi_j\right)\right)}
 \lesssim\mu_j^{3/2}\left(1+\left|\log\mu_j\right|\right).
\end{equation*}
It follows from these estimates, \eqref{equ3004} and \eqref{equ5018} that
\begin{equation*}
 \left|\left(I_1\right)_j\right|\lesssim \left\{\begin{aligned}
  &\varepsilon^{\frac{1}{2}}\left|A_{\varepsilon,j}\right|
       +\varepsilon^2\left(1+\left|\log\varepsilon\right|\right)\quad\text{for}\quad h=0,\\
  &\varepsilon^{\frac{3}{2}}\left|A_{\varepsilon,j}\right|
       +\varepsilon^3\left(1+\left|\log\varepsilon\right|\right)\quad\text{for}\quad 1\leq h\leq3
 \end{aligned}\right.
\end{equation*}
and
\begin{equation*}
  \left|\left(I_2\right)_j\right|\lesssim \left\{\begin{aligned}
  &\mu_n^{-\frac{1}{2}}
       \left(\varepsilon\left\|\mathcal U_{\mu_j,\xi_j}^{3}\right\|_{L^1,B_\rho\left(\xi_j\right)}
                    +\varepsilon^{\frac{5}{2}}\right)
       \lesssim\varepsilon^2\left|\log\varepsilon\right|\quad\text{for}\quad h=0,\\
  &\mu_n^{\frac{1}{2}}
       \left(\varepsilon\left\|\mathcal U_{\mu_j,\xi_j}^{3}\right\|_{L^1,B_\rho\left(\xi_j\right)}
                    +\varepsilon^{\frac{5}{2}}\right)
       \lesssim\varepsilon^3\left|\log\varepsilon\right|\quad\text{for}\quad 1\leq h\leq3.
 \end{aligned}\right.
\end{equation*}
Since $\mathcal U_{\mu_{i},\xi_{i}}=\mathcal O\left(\sqrt\varepsilon\right)$ in $B_\rho\left(\xi_j\right)$ for $i\ne j$, we also deduce from \eqref{equ5008} that
\begin{equation*}
 \left(I_3\right)_j=
 \left\{\begin{aligned}
  &\mathcal O\left(\varepsilon^2\right)\quad\text{for}\quad h=0,\\
  &\mathcal O\left(\varepsilon^3\right)\quad\text{for}\quad 1\leq h\leq3.
 \end{aligned}\right.
\end{equation*}
On $\Omega\setminus\bigcup_{j=1}^k B_\rho\left(\xi_j\right)$, we have
\begin{equation*}
 \left|\mathfrak w_\varepsilon\right|+\sum_{i=1}^{k}\mathcal U_{\mu_{i},\xi_{i}}
       \lesssim \varepsilon^{\frac{1}{2}},\qquad
 \left|\mathcal Z_{\mu_n,\xi_n}^{0}\right|\lesssim \mu_n^{-\frac{1}{2}}\quad\text{and}\quad
 \left|\mathcal Z_{\mu_n,\xi_n}^{h}\right|\lesssim \mu_n^{\frac{1}{2}}
\end{equation*}
for $1\leq h\leq3$.
Hence,
\begin{align*}
 \left|\left(I\right)_{\Omega\setminus\bigcup_{j=1}^{k}B_\rho\left(\xi_j\right)}\right|
 \lesssim
 \left\{\begin{aligned}
  &\varepsilon^2\quad\text{for}\quad h=0,\\
  &\varepsilon^3\quad\text{for}\quad 1\leq h\leq3.
 \end{aligned}\right.
\end{align*}
\medskip
We now calculate $\left(II\right)$ in \eqref{equ5007}. This term occurs only for $\lambda_*=\lambda_\kappa$. By \eqref{b-exp}, we have
\begin{equation*}
 \varepsilon\tau_{\ell}+\sum_{j=1}^k\mathfrak b_{\mu_j,\xi_j,\ell}=\mathcal O\left(\sqrt\varepsilon\right).
\end{equation*}
It follows from \eqref{equ5001} that
\begin{equation}\label{equ5023}
\left(II\right)=
\left\{\begin{aligned}
  &\frac{2\pi\alpha_3}{\lambda_\kappa}\mu_n^{-1/2}
 \sum_{\ell=1}^{m_\kappa}\left(\varepsilon\tau_{\ell}+\sum_{j=1}^k\mathfrak b_{\mu_j,\xi_j,\ell}\right)
 e_{\kappa,\ell}\left(\xi_n\right)\\
  &\qquad+\mathcal O\left(\varepsilon^2\left|\log\varepsilon\right|\right)
       \quad\text{for}\quad h=0,\\
  &\frac{4\pi\alpha_3}{\lambda_\kappa}\mu_n^{1/2}
 \sum_{\ell=1}^{m_\kappa}\left(\varepsilon\tau_{\ell}+\sum_{j=1}^k\mathfrak b_{\mu_j,\xi_j,\ell}\right)
 \partial_{\xi_{n,h}}e_{\kappa,\ell}\left(\xi_n\right)\\
  &\qquad+\mathcal O\left(\varepsilon^3\left|\log\varepsilon\right|\right)
       \quad\text{for}\quad 1\leq h\leq3.
 \end{aligned}\right.
\end{equation}
By \eqref{b-exp}, we may replace $\mathfrak b_{\mu_j,\xi_j,\ell}$ by $4\pi\alpha_3\mu_j^{1/2}e_{\kappa,\ell}\left(\xi_j\right)$ in \eqref{equ5023} without changing the orders of the remainders. Thus, by the estimates for $\left(I\right)$, we have, for $h=0$,
\begin{equation}\label{equ5024}
\begin{aligned}
 \left(A\right) &=2\pi\alpha_3\mu_n^{-\frac12}
       A_{\varepsilon,n}-2\sqrt{3}\pi^2\lambda\mu_n\\
 &\quad+\frac{2\pi\alpha_3}{\lambda_\kappa}\mu_n^{-\frac{1}{2}}
          \sum_{\ell=1}^{m_\kappa}
          \left(\varepsilon\tau_{\ell}+4\pi\alpha_3\sum_{j=1}^{k}\mu_j^{\frac{1}{2}}e_{\kappa,\ell}\left(\xi_j\right)\right)
                         e_{\kappa,\ell}\left(\xi_n\right)\\
 &\quad+\mathcal O\left(\varepsilon^{\frac{1}{2}}\sum_{j=1}^{k}\left|A_{\varepsilon,j}\right|
           +\left|A_{\varepsilon,n}\right|^2+\varepsilon^{2-\iota}\right),
\end{aligned}
\end{equation}
and, for $1\leq h\leq3$,
\begin{align}\label{equ5025}
 \left(A\right)&=4\pi\alpha_3\mu_n^{\frac{1}{2}}
       \left[-2\pi\alpha_3\mu_n^{\frac{1}{2}}
                         \partial_{\xi_{n,h}}g_{\lambda,\Omega}^{\perp}\left(\xi_n\right)\right.\notag\\
 &\qquad\left.{}+4\pi\alpha_3\sum_{j\ne n}\mu_j^{\frac{1}{2}}
                         \partial_{\xi_{n,h}}G_{\lambda,\Omega}^{\perp}\left(\xi_n,\xi_j\right)
          +\sum_{\ell=1}^{m_\kappa}\tau_{\ell}\partial_{\xi_{n,h}}e_{\kappa,\ell}\left(\xi_n\right)\right]\notag\\
 &\quad+\frac{4\pi\alpha_3}{\lambda_\kappa}\mu_n^{\frac{1}{2}}
          \sum_{\ell=1}^{m_\kappa}
          \left(\varepsilon\tau_{\ell}+4\pi\alpha_3\sum_{j=1}^{k}\mu_j^{\frac{1}{2}}e_{\kappa,\ell}\left(\xi_j\right)\right)
                         \partial_{\xi_{n,h}}e_{\kappa,\ell}\left(\xi_n\right)\notag\\
 &\quad+\mathcal O\left(\varepsilon^{2-\iota}\right).
\end{align}

\medskip
We next estimate $\left(B\right)$. By the orthogonality of $\phi_\varepsilon$ to $\mathcal Z_{\mu_n,\xi_n}^h$,
\begin{equation*}
   0=\left\langle\phi_\varepsilon,\mathcal Z_{\mu_n,\xi_n}^{h}\right\rangle
   =5\left\langle
       \mathcal U_{\mu_n,\xi_n}^{4}\Psi_{\mu_n,\xi_n}^{h},
       \phi_\varepsilon\right\rangle_{L^2}.
\end{equation*}
Using this identity in the linear term of Taylor's formula, we obtain
\begin{equation}\label{equ5034}
\begin{aligned}
 \left(B\right)&=5\underbrace{\left\langle
        \mathfrak w_\varepsilon^{4}-\mathcal U_{\mu_n,\xi_n}^4,\mathcal Z_{\mu_n,\xi_n}^{h}
       \phi_\varepsilon\right\rangle_{L^2}}_{\left(B_1\right)}+5\left\langle  \mathcal U_{\mu_n,\xi_n}^{4}\phi_\varepsilon, \mathcal Z_{\mu_n,\xi_n}^h-\Psi_{\mu_n,\xi_n}^{h} \right\rangle_{L^2}\\
 &\quad+\left\langle
       f\left(\mathfrak w_\varepsilon+\phi_\varepsilon\right)-f\left(\mathfrak w_\varepsilon\right)
           -5\mathfrak w_\varepsilon^{4}\phi_\varepsilon,
       \mathcal Z_{\mu_n,\xi_n}^{h}\right\rangle_{L^2}.
\end{aligned}
\end{equation}
For $\left(B_1\right)$, we first notice that
\begin{equation*}
 \left\|\mathcal U_{\mu_n,\xi_n}^3\mathcal Z_{\mu_n,\xi_n}^h\right\|_{L^{6/5}\left(B_\rho\left(\xi_n\right)\right)}
 \lesssim\mu_n^{-1/2}
\end{equation*}
and
\begin{equation*}
 \left\|\left|x-\xi_n\right|\mathcal U_{\mu_n,\xi_n}^3\mathcal Z_{\mu_n,\xi_n}^h\right\|_{L^{6/5}\left(B_\rho\left(\xi_n\right)\right)}
 \lesssim\mu_n^{1/2},
\end{equation*}
by \eqref{psi0}--\eqref{projpsi} and a change of variables.
Thus, by \eqref{equ3004} and H\"older's inequality, we have
\begin{equation}\label{equ5037}
\begin{aligned}
 &\left|\left\langle
      \mathfrak w_\varepsilon^{4}-\mathcal U_{\mu_n,\xi_n}^{4},
      \mathcal Z_{\mu_n,\xi_n}^{h}\phi_\varepsilon
                         \right\rangle_{L^2,B_\rho\left(\xi_n\right)}\right|\\
 &\lesssim \left\|\phi_\varepsilon\right\|_{L^6,B_\rho\left(\xi_n\right)}
       \left(\left\|\mathcal U_{\mu_n,\xi_n}^{3}
                 \left(\mathfrak w_\varepsilon-\mathcal U_{\mu_n,\xi_n}\right)
                  \mathcal Z_{\mu_n,\xi_n}^{h}
                         \right\|_{L^{\frac{6}{5}},B_\rho\left(\xi_n\right)}
              +\varepsilon^2\left\|\mathcal Z_{\mu_n,\xi_n}^{h}
                         \right\|_{L^{\frac{6}{5}},B_\rho\left(\xi_n\right)}\right)\\
 &\lesssim \left(\varepsilon+\varepsilon^{-\frac{1}{2}}\left|A_{\varepsilon,n}\right|\right)\left\|\phi_\varepsilon\right\|.
\end{aligned}
\end{equation}
For $j\ne n$, it follows from \eqref{equ5018} and $\left\|\mathcal U_{\mu_j,\xi_j}^4\right\|_{L^{6/5}}\lesssim\mu_j^{1/2}$ that
\begin{equation}\label{equ5038}
\begin{aligned}
 &\left|\left\langle
      \mathfrak w_\varepsilon^{4}-\mathcal U_{\mu_n,\xi_n}^{4},
      \mathcal Z_{\mu_n,\xi_n}^{h}\phi_\varepsilon
                         \right\rangle_{L^2,B_\rho\left(\xi_j\right)}\right|\\
 &\lesssim \left\|\phi_\varepsilon\right\|_{L^6,B_\rho\left(\xi_j\right)}
       \left\|\mathcal Z_{\mu_n,\xi_n}^{h}\right\|_{L^\infty,B_\rho\left(\xi_j\right)}
       \left(\left\|\mathcal U_{\mu_j,\xi_j}^{4}
                         \right\|_{L^{\frac{6}{5}},B_\rho\left(\xi_j\right)}+\varepsilon^2\right)\\
       &\lesssim
       \left\{\begin{aligned}
  &\left\|\phi_\varepsilon\right\|\quad\text{for}\quad h=0,\\
  &\varepsilon\left\|\phi_\varepsilon\right\|\quad\text{for}\quad 1\leq h\leq3.
 \end{aligned}\right.
\end{aligned}
\end{equation}
Outside these balls, both $\mathfrak w_\varepsilon^4$ and $\mathcal U_{\mu_n,\xi_n}^4$ are $\mathcal O\left(\varepsilon^2\right)$. Hence,
\begin{equation*}
  \begin{aligned}
 \left|\left\langle
      \mathfrak w_\varepsilon^{4}-\mathcal U_{\mu_n,\xi_n}^{4},
      \mathcal Z_{\mu_n,\xi_n}^{h}\phi_\varepsilon
             \right\rangle_{L^2,\Omega\setminus\bigcup_jB_\rho\left(\xi_j\right)}\right|  &\lesssim \varepsilon^2\left\|\phi_\varepsilon\right\|_{L^6}
       \left\|\mathcal Z_{\mu_n,\xi_n}^{h}
             \right\|_{L^{\frac{6}{5}},\Omega\setminus\bigcup_jB_\rho\left(\xi_j\right)}\\
       &\lesssim
       \left\{\begin{aligned}
  &\varepsilon^{\frac{3}{2}}\left\|\phi_\varepsilon\right\|\quad\text{for}\quad h=0,\\
  &\varepsilon^{\frac{5}{2}}\left\|\phi_\varepsilon\right\|\quad\text{for}\quad 1\leq h\leq3.
 \end{aligned}\right.
  \end{aligned}
\end{equation*}
For the second term in \eqref{equ5034}, we deduce from \eqref{projpsi0} and \eqref{projpsi} that
\begin{equation*}
\begin{aligned}
 &5\left\langle\mathcal U_{\mu_n,\xi_n}^{4}\phi_\varepsilon,
        \mathcal Z_{\mu_n,\xi_n}^{0}-\Psi_{\mu_n,\xi_n}^{0}
                                          \right\rangle_{L^2}\\
&=-10\pi\alpha_3\mu_n^{-\frac{1}{2}}
       \left\langle\mathcal U_{\mu_n,\xi_n}^{4}\phi_\varepsilon,
                         H_{0,\Omega}\left(x,\xi_n\right)\right\rangle_{L^2}
       +\mathcal O\left(\mu_n^2\left\|\phi_\varepsilon\right\|\right)\\
       &=\mathcal O\left(\left\|\phi_\varepsilon\right\|\right)
\end{aligned}
\end{equation*}
and
\begin{equation*}
\begin{aligned}
 &5\left\langle\mathcal U_{\mu_n,\xi_n}^{4}\phi_\varepsilon,
        \mathcal Z_{\mu_n,\xi_n}^{h}-\Psi_{\mu_n,\xi_n}^{h}
                                          \right\rangle_{L^2}\\
&=-20\pi\alpha_3\mu_n^{\frac{1}{2}}
       \left\langle\mathcal U_{\mu_n,\xi_n}^{4}\phi_\varepsilon,
                \partial_{\xi_{n,h}}H_{0,\Omega}\left(x,\xi_n\right)\right\rangle_{L^2}
       +\mathcal O\left(\mu_n^3\left\|\phi_\varepsilon\right\|\right)\\
       &=\mathcal O\left(\varepsilon\left\|\phi_\varepsilon\right\|\right)
\end{aligned}
\end{equation*}
for $1\leq h\leq3$.
Since $\left\|\mathfrak w_\varepsilon\right\|_{L^6}\lesssim1$ and $\left\|\mathcal Z_{\mu_n,\xi_n}^h\right\|_{L^6}\lesssim\mu_n^{-1}$, by H\"older's inequality the last term in \eqref{equ5034} satisfies
\begin{equation*}
\begin{aligned}
 &\left|\left\langle
       f\left(\mathfrak w_\varepsilon+\phi_\varepsilon\right)-f\left(\mathfrak w_\varepsilon\right)
           -5\mathfrak w_\varepsilon^{4}\phi_\varepsilon,
       \mathcal Z_{\mu_n,\xi_n}^{h}\right\rangle_{L^2}\right|\\
&\lesssim
       \left\|\left|\mathfrak w_\varepsilon\right|^3\mathcal Z_{\mu_n,\xi_n}^{h}
                           \right\|_{L^{\frac{3}{2}}}\left\|\phi_\varepsilon\right\|_{L^6}^{2}
       +\left\|\mathcal Z_{\mu_n,\xi_n}^{h}\right\|_{L^6}\left\|\phi_\varepsilon\right\|_{L^6}^{5}\\
&\lesssim \varepsilon^{-1}\left(\left\|\phi_\varepsilon\right\|^2+\left\|\phi_\varepsilon\right\|^5\right).
\end{aligned}
\end{equation*}
For $h=0$ we use $\left|A_{\varepsilon,n}\right|\lesssim\varepsilon^{1/2}$ in \eqref{equ5037}, whereas for $1\leq h\leq3$ we keep $\left|A_{\varepsilon,n}\right|$.
Thus,
\begin{equation}\label{equ5040}
 \left|\left(B\right)\right|\lesssim
       \left\{\begin{aligned}
  &\left\|\phi_\varepsilon\right\|+\varepsilon^{-1}\left(\left\|\phi_\varepsilon\right\|^2+\left\|\phi_\varepsilon\right\|^5\right)\quad\text{for}\quad h=0,\\
  &\left(\varepsilon+\varepsilon^{-\frac12}\left|A_{\varepsilon,n}\right|\right)\left\|\phi_\varepsilon\right\|
        +\varepsilon^{-1}\left(\left\|\phi_\varepsilon\right\|^2+\left\|\phi_\varepsilon\right\|^5\right)\quad\text{for}\quad 1\leq h\leq3.
 \end{aligned}\right.
\end{equation}

\medskip
For $\left(C\right)$, a direct application of H\"older's inequality yields $\mathcal O\left(\varepsilon^{-1/2}\left\|\phi_\varepsilon\right\|\right)$ for $h=0$ and $\mathcal O\left(\varepsilon^{1/2}\left\|\phi_\varepsilon\right\|\right)$ for $1\leq h\leq3$. To improve both estimates by a factor of $\sqrt\varepsilon$, we differentiate \eqref{pi-eqn2} with respect to $\mu_n$ and use $-\Delta\mathcal Z_{\mu_n,\xi_n}^0=\partial_{\mu_n}\mathcal U_{\mu_n,\xi_n}^5$. It follows that
\begin{equation*}
 \left(-\Delta-\lambda\right)
 \left(\partial_{\mu_n}\mathcal W_{\mu_n,\xi_n}^\perp-\mathcal Z_{\mu_n,\xi_n}^0\right)
 =\lambda\mathcal Z_{\mu_n,\xi_n}^0-
   \sum_{\ell=1}^{m_\kappa}\left(\partial_{\mu_n}\mathfrak b_{\mu_n,\xi_n,\ell}\right)e_{\kappa,\ell}.
\end{equation*}
For $1\leq h\leq3$, the same equality holds with $\partial_{\mu_n}$ and $\mathcal Z_{\mu_n,\xi_n}^0$ replaced by $\partial_{\xi_{n,h}}$ and $\mathcal Z_{\mu_n,\xi_n}^h$, respectively. Multiplying by $\phi_\varepsilon$, integrating by parts and using $\phi_\varepsilon\perp\Xi_\kappa$ in $L^2\left(\Omega\right)$, we obtain
\begin{equation*}
 \left(C\right)=\left\{\begin{aligned}
  &\left\langle\left(-\Delta-\lambda\right)\phi_\varepsilon,
    \partial_{\mu_n}\mathcal W_{\mu_n,\xi_n}^\perp-\mathcal Z_{\mu_n,\xi_n}^0\right\rangle_{L^2}\quad\text{for}\quad h=0,\\
  &\left\langle\left(-\Delta-\lambda\right)\phi_\varepsilon,
    \partial_{\xi_{n,h}}\mathcal W_{\mu_n,\xi_n}^\perp-\mathcal Z_{\mu_n,\xi_n}^h\right\rangle_{L^2}\quad\text{for}\quad 1\leq h\leq3.
 \end{aligned}\right.
\end{equation*}
In both cases the derivatives of $\mathcal U_{\mu_n,\xi_n}$ cancel. Hence, by \eqref{projpsi0}, \eqref{projpsi} and \eqref{pi-exp},
\begin{equation*}
 \left\|\partial_{\mu_n}\mathcal W_{\mu_n,\xi_n}^\perp-\mathcal Z_{\mu_n,\xi_n}^0\right\|_{L^\infty}
 \lesssim\mu_n^{-1/2}
\end{equation*}
and
\begin{equation*}
 \left\|\partial_{\xi_{n,h}}\mathcal W_{\mu_n,\xi_n}^\perp-\mathcal Z_{\mu_n,\xi_n}^h\right\|_{L^\infty}
 \lesssim\mu_n^{1/2}\quad\text{for}\quad 1\leq h\leq3.
\end{equation*}
It suffices now to estimate $\left(-\Delta-\lambda\right)\phi_\varepsilon$ in $L^1\left(\Omega\right)$. Applying $I-P_\kappa$ to \eqref{nonlin}, we deduce from \eqref{pi-eqn2} that
\begin{equation*}
 \left(-\Delta-\lambda\right)\phi_\varepsilon
 =\left(I-P_\kappa\right)
 \left[f\left(u_\varepsilon\right)-\sum_{j=1}^k\mathcal U_{\mu_j,\xi_j}^5
 +\sum_{j=1}^k\sum_{i=0}^3
    \mathfrak c_j^i\mathcal U_{\mu_j,\xi_j}^4\Psi_{\mu_j,\xi_j}^i\right].
\end{equation*}
We first estimate $\mathfrak c_j^i$. Since $u_\varepsilon=\mathfrak w_\varepsilon+\phi_\varepsilon$, it follows from \eqref{equ3005}, Proposition~\ref{fixedpoint} and the Sobolev inequality that
\begin{equation*}
 \left\|f\left(u_\varepsilon\right)-\sum_{j=1}^k\mathcal U_{\mu_j,\xi_j}^5\right\|_{L^{6/5}}
 \lesssim\left\|\phi_\varepsilon\right\|+\sqrt\varepsilon\,\left|A_\varepsilon\right|+\varepsilon^2.
\end{equation*}
Taking $\mu_n^2\mathcal Z_{\mu_n,\xi_n}^h$ as a test function in the equation for $\phi_\varepsilon$, we obtain a linear system for $\mathfrak c_j^i$. By \eqref{equ5001}, the terms containing $P_\kappa$ in the coefficient matrix are $\mathcal O\left(\mu_n^2\varepsilon^{-1}\right)=\mathcal O\left(\varepsilon\right)$. Thus, by \eqref{prodh1}, the matrix is $\mathfrak a I+\mathcal O\left(\varepsilon\right)$. Noticing that $\left\|\mu_n^2\mathcal Z_{\mu_n,\xi_n}^h\right\|\lesssim\varepsilon$, we obtain
\begin{equation*}
 \max_{j,i}\left|\mathfrak c_j^i\right|
 \lesssim\varepsilon\left(\left\|\phi_\varepsilon\right\|+\sqrt\varepsilon\,\left|A_\varepsilon\right|+\varepsilon^2\right).
\end{equation*}
For the $L^1$ estimate, applying \eqref{equ3003} and \eqref{equ3004} in each $B_\rho\left(\xi_j\right)$, we have
\begin{equation*}
 \begin{aligned}
 \left\|f\left(\mathfrak w_\varepsilon\right)-\sum_{j=1}^k\mathcal U_{\mu_j,\xi_j}^5\right\|_{L^1}
 &\lesssim\sum_{j=1}^k\int_{B_\rho\left(\xi_j\right)}
 \mathcal U_{\mu_j,\xi_j}^4\left(\left|A_{\varepsilon,j}\right|+\sqrt\varepsilon\,\left(\left|x-\xi_j\right|+\varepsilon\right)\right)\,dx\\
 &\quad+\varepsilon\sum_{j=1}^k\left\|\mathcal U_{\mu_j,\xi_j}^3\right\|_{L^1}+\varepsilon^{5/2}\\
 &\lesssim\varepsilon \left|A_\varepsilon\right|+\varepsilon^{5/2}\left|\log\varepsilon\right|.
 \end{aligned}
\end{equation*}
Moreover, since $\left\|\mathfrak w_\varepsilon^4\right\|_{L^{6/5}}\lesssim\sqrt\varepsilon$ and $\left\|\phi_\varepsilon\right\|\lesssim\varepsilon$, we have
\begin{equation*}
 \left\|f\left(\mathfrak w_\varepsilon+\phi_\varepsilon\right)-f\left(\mathfrak w_\varepsilon\right)\right\|_{L^1}
 \lesssim\sqrt\varepsilon\,\left\|\phi_\varepsilon\right\|+\left\|\phi_\varepsilon\right\|^5.
\end{equation*}
Since $P_\kappa$ is bounded on $L^1\left(\Omega\right)$ and
$\left\|\mathcal U_{\mu_j,\xi_j}^4\Psi_{\mu_j,\xi_j}^i\right\|_{L^1}\lesssim\varepsilon^{-1/2}$, we deduce that
\begin{equation*}
 \left\|\left(-\Delta-\lambda\right)\phi_\varepsilon\right\|_{L^1}
 \lesssim\sqrt\varepsilon\,\left\|\phi_\varepsilon\right\|+\varepsilon \left|A_\varepsilon\right|+\varepsilon^{5/2}\left|\log\varepsilon\right|.
\end{equation*}
Applying the above $L^\infty$ estimates to the two expressions for $\left(C\right)$, we obtain
\begin{equation}\label{equ5044}
 \left|\left(C\right)\right|\lesssim\left\{\begin{aligned}
  &\left\|\phi_\varepsilon\right\|+\varepsilon^{\frac12}\left|A_\varepsilon\right|+\varepsilon^2 \left|\log\varepsilon \right|\quad\text{for}\quad h=0,\\
  &\varepsilon\left\|\phi_\varepsilon\right\|+\varepsilon^{\frac32}\left|A_\varepsilon\right|+\varepsilon^3 \left|\log\varepsilon\right|\quad\text{for}\quad 1\leq h\leq3.
 \end{aligned}\right.
\end{equation}
\medskip
By Proposition~\ref{fixedpoint}, we have $\varepsilon^{-1}\left(\left\|\phi_\varepsilon\right\|^2+\left\|\phi_\varepsilon\right\|^5\right)\lesssim\left\|\phi_\varepsilon\right\|$.
Moreover, $\left|A_\varepsilon\right|\lesssim\sqrt\varepsilon$ implies $\left|A_{\varepsilon,n}\right|^2\lesssim\sqrt\varepsilon\,\left|A_\varepsilon\right|$ and $\varepsilon^{3/2}\left|A_\varepsilon\right|\lesssim\varepsilon^2$.
Thus, the two expansions follow from \eqref{c21b}, \eqref{equ5024}, \eqref{equ5025}, \eqref{equ5040} and \eqref{equ5044}.

In the nonresonant case, we take $P_\kappa=0$ and omit the sums over $\ell$. Using \eqref{pi-exp0} and \eqref{w-exp} in place of \eqref{pi-exp} and \eqref{wp-exp}, we obtain $-4\pi\alpha_3\left(M_\lambda\left(\boldsymbol\xi\right)\boldsymbol\mu^{1/2}\right)_j$ in place of $A_{\varepsilon,j}$ in \eqref{equ5011}. The rest of the proof is the same.
\end{proof}

\subsection{The equations for the resonant modes}
Let $\lambda_*=\lambda_\kappa$. Since $\tau_\ell=\mathcal O\left(\sqrt\varepsilon\right)$, we have $\varepsilon\tau_\ell=\mathcal O\left(\varepsilon^{3/2}\right)$. On the other hand, by \eqref{b-exp}, $\mathfrak b_{\mu_j,\xi_j,\ell}$ is of order $\sqrt\varepsilon$ whenever $\left|e_{\kappa,\ell}\left(\xi_j\right)\right|$ is bounded away from zero. Hence in the second equation of \eqref{c1} the terms of order $\sqrt\varepsilon$ must cancel. We shall calculate the terms of order $\varepsilon^{3/2}$.

\begin{lemma}\label{c31}
Suppose that $\lambda_*=\lambda_\kappa$. For $1\leq\ell\leq m_\kappa$, we have
\begin{equation*}
\begin{aligned}
 &\left\langle-\Delta u_\varepsilon-f\left(u_\varepsilon\right)-\lambda u_\varepsilon,
                         e_{\kappa,\ell}\right\rangle_{L^2}\\
 &=-4\pi\alpha_3\sum_{j=1}^{k}\mu_j^{\frac{1}{2}}
                                      e_{\kappa,\ell}\left(\xi_j\right)-\varepsilon\tau_\ell
      -15\pi^2\sum_{j=1}^{k}\mu_j e_{\kappa,\ell}\left(\xi_j\right)
       A_{\varepsilon,j}\\
 &\quad+\mathcal O\left(\varepsilon^{\frac{5}{2}}\left|\log\varepsilon\right|
       +\varepsilon^{\frac{1}{2}}\sum_{j=1}^{k}\left|e_{\kappa,\ell}\left(\xi_j\right)\right|
                                      \left\|\phi_\varepsilon\right\|
       +\varepsilon^{\frac{3}{2}}\left\|\phi_\varepsilon\right\|\right).
\end{aligned}
\end{equation*}
\end{lemma}
\begin{proof}
By \eqref{kbot2} and the equation for $e_{\kappa,\ell}$, we have
\begin{equation}\label{equ5060}
 \left\langle-\Delta\phi_\varepsilon,e_{\kappa,\ell}\right\rangle_{L^2}
 =\left\langle\phi_\varepsilon,e_{\kappa,\ell}\right\rangle
 =\lambda_\kappa\left\langle\phi_\varepsilon,e_{\kappa,\ell}\right\rangle_{L^2}
 =0.
\end{equation}
Since $\mathcal W_{\mu_j,\xi_j}^\perp$ is orthogonal to $\Xi_\kappa$ for each $j$ and the eigenfunctions are orthonormal in $L^2\left(\Omega\right)$, we deduce from \eqref{ansatz} that
\begin{equation}\label{c31b}
\begin{aligned}
 \left\langle-\Delta u_\varepsilon-f\left(u_\varepsilon\right)-\lambda u_\varepsilon,
                 e_{\kappa,\ell}\right\rangle_{L^2}&=-\varepsilon\tau_\ell-\left\langle f\left(\mathfrak w_\varepsilon\right),e_{\kappa,\ell}\right\rangle_{L^2}\\
 &\quad-\left\langle f\left(u_\varepsilon\right)
 -f\left(\mathfrak w_\varepsilon\right),e_{\kappa,\ell}\right\rangle_{L^2}.
\end{aligned}
\end{equation}
By the definition of $\mathfrak b_{\mu_j,\xi_j,\ell}$,
\begin{equation}\label{equ5049}
\begin{aligned}
 \left\langle f\left(\mathfrak w_\varepsilon\right),e_{\kappa,\ell}\right\rangle_{L^2}=\left\langle f\left(\mathfrak w_\varepsilon\right)-\sum_{j=1}^{k}\mathcal U_{\mu_j,\xi_j}^{5},
                         e_{\kappa,\ell}\right\rangle_{L^2}
       +\sum_{j=1}^{k}\mathfrak b_{\mu_j,\xi_j,\ell}.
\end{aligned}
\end{equation}
As in \eqref{equ5008}, on $B_\rho\left(\xi_j\right)$ we write
\begin{equation}\label{equ5050}
\begin{aligned}
 &\left\langle f\left(\mathfrak w_\varepsilon\right)-\sum_{i=1}^k\mathcal U_{\mu_{i},\xi_{i}}^5,
 e_{\kappa,\ell}\right\rangle_{L^2,B_\rho\left(\xi_j\right)}\\
 &=5\underbrace{\left\langle
       \mathcal U_{\mu_j,\xi_j}^{4}
                  \left(\mathfrak w_\varepsilon-\mathcal U_{\mu_j,\xi_j}\right),
                    e_{\kappa,\ell}
                    \right\rangle_{L^2,B_\rho\left(\xi_j\right)}}_{\left(I_1\right)_j}\\
 &\quad+\underbrace{\left\langle
       f\left(\mathfrak w_\varepsilon\right)-\mathcal U_{\mu_j,\xi_j}^{5}
          -5\mathcal U_{\mu_j,\xi_j}^{4}
                  \left(\mathfrak w_\varepsilon-\mathcal U_{\mu_j,\xi_j}\right),
                    e_{\kappa,\ell}
                    \right\rangle_{L^2,B_\rho\left(\xi_j\right)}}_{\left(I_2\right)_j}\\
 &\quad-\underbrace{\sum_{i\ne j}\left\langle
       \mathcal U_{\mu_{i},\xi_{i}}^{5},e_{\kappa,\ell}
                    \right\rangle_{L^2,B_\rho\left(\xi_j\right)}}_{\left(I_3\right)_j}.
\end{aligned}
\end{equation}
Taking $x=\xi_j+\mu_j y$ in $\left(I_1\right)_j$, we expand $e_{\kappa,\ell}$ at $\xi_j$ and use \eqref{equ5011}.
Since $\mathcal U_{1,0}$ is radial, the integrals of the linear terms in $y$ vanish. Hence,
\begin{equation*}
\begin{aligned}
 \left(I_1\right)_j&=\mu_j e_{\kappa,\ell}\left(\xi_j\right)
       A_{\varepsilon,j}
       \int_{B_{\frac{\rho}{\mu_j}}\left(0\right)}\mathcal U_{1,0}^4\,dy\\
 &\quad+\mu_j^{\frac{5}{2}}e_{\kappa,\ell}\left(\xi_j\right)
       \int_{B_{\frac{\rho}{\mu_j}}\left(0\right)}\mathcal U_{1,0}^4
              \left[\mathcal D_0\left(y\right)-\frac{\lambda\alpha_3}{2}\left|y\right|\right]\,dy
       +\mathcal O\left(\varepsilon^{\frac{5}{2}}\right).
\end{aligned}
\end{equation*}
Indeed, for the quadratic terms and the remainder in \eqref{equ5011}, we have
\begin{equation*}
 \varepsilon^{\frac{1}{2}}\mu_j^3
       \int_{B_{\frac{\rho}{\mu_j}}\left(0\right)}\left|y\right|^2\mathcal U_{1,0}^4\,dy
       =\mathcal O\left(\varepsilon^{\frac{5}{2}}\right),\qquad
 \mu_j\varepsilon^{\frac{5}{2}-\iota}
       \int_{B_{\frac{\rho}{\mu_j}}\left(0\right)}\mathcal U_{1,0}^4\,dy
       =\mathcal O\left(\varepsilon^{\frac{7}{2}-\iota}\right)
\end{equation*}
and
\begin{equation*}
 \mu_j^{\frac{7}{2}}
       \int_{B_{\frac{\rho}{\mu_j}}\left(0\right)}
          \left|y\right|\mathcal U_{1,0}^4
          \left|\mathcal D_0\left(y\right)-\frac{\lambda\alpha_3}{2}\left|y\right|\right|\,dy
       =\mathcal O\left(\varepsilon^{\frac{5}{2}}\right).
\end{equation*}
Moreover, by \eqref{talenti} and the decay of $\mathcal D_0$,
\begin{gather*}
 \int_{B_{\frac{\rho}{\mu_j}}\left(0\right)}\mathcal U_{1,0}^4\,dy
       =12\pi\int_0^{\frac{\rho}{\mu_j}}
                     \frac{r^2}{\left(1+r^2\right)^2}\,dr
       =3\pi^2+\mathcal O\left(\mu_j\right),\\
 \int_{B_{\frac{\rho}{\mu_j}}\left(0\right)}\mathcal U_{1,0}^4\left|y\right|\,dy
       =12\pi\int_0^{\frac{\rho}{\mu_j}}
                     \frac{r^3}{\left(1+r^2\right)^2}\,dr
       =12\pi\log\frac{\rho}{\mu_j}+\mathcal O\left(1\right)
\end{gather*}
and
\begin{equation*}
 \left|\int_{B_{\frac{\rho}{\mu_j}}\left(0\right)}
                  \mathcal U_{1,0}^4\mathcal D_0\left(y\right)\,dy\right|
       \leq\int_{\mathbb R^3}\mathcal U_{1,0}^4\left|\mathcal D_0\left(y\right)\right|\,dy
       \lesssim1.
\end{equation*}
Substituting into the expansion of $\left(I_1\right)_j$, we obtain
\begin{equation}\label{equ5053}
 \left(I_1\right)_j=3\pi^2\mu_j e_{\kappa,\ell}\left(\xi_j\right) A_{\varepsilon,j}
       -6\pi\alpha_3\lambda\mu_j^{\frac{5}{2}}e_{\kappa,\ell}\left(\xi_j\right)\log\frac{\rho}{\mu_j}
       +\mathcal O\left(\varepsilon^{\frac{5}{2}}\right).
\end{equation}
Since $\mathfrak w_\varepsilon-\mathcal U_{\mu_j,\xi_j}=\mathcal O\left(\sqrt\varepsilon\right)$ in $B_\rho\left(\xi_j\right)$, the two remaining terms in \eqref{equ5050} satisfy
\begin{equation}\label{equ5054}
\begin{aligned}
 \left|\left(I_2\right)_j\right|
 &\lesssim
       \left\langle\mathcal U_{\mu_j,\xi_j}^{3}
                    \left|\mathfrak w_\varepsilon-\mathcal U_{\mu_j,\xi_j}\right|^2
                  +\left|\mathfrak w_\varepsilon-\mathcal U_{\mu_j,\xi_j}\right|^5,
                    \left|e_{\kappa,\ell}\right|
                         \right\rangle_{L^2,B_\rho\left(\xi_j\right)}\\
 &\lesssim\varepsilon\left\|\mathcal U_{\mu_j,\xi_j}^{3}\right\|_{L^1,B_\rho\left(\xi_j\right)}
                +\varepsilon^{\frac{5}{2}}
       \lesssim\varepsilon^{\frac{5}{2}}\left(1+\left|\log\varepsilon\right|\right)
\end{aligned}
\end{equation}
and
\begin{equation}\label{equ5055}
   \left|\left(I_3\right)_j\right|
 \lesssim\sum_{i\ne j}
       \left\|\mathcal U_{\mu_i,\xi_i}^{5}\right\|_{L^1,B_\rho\left(\xi_j\right)}
       \lesssim\varepsilon^{\frac{5}{2}}.
\end{equation}
Outside the balls, $\left|\mathfrak w_\varepsilon\right|+\sum_j\mathcal U_{\mu_j,\xi_j}\lesssim\sqrt\varepsilon$, so
\begin{equation*}\begin{aligned}
 &\left|\left\langle f\left(\mathfrak w_\varepsilon\right)-\sum_{j=1}^k\mathcal U_{\mu_j,\xi_j}^5,
 e_{\kappa,\ell}\right\rangle_{L^2,\Omega\setminus\bigcup_{j=1}^k B_\rho\left(\xi_j\right)}\right|
 \\ &\lesssim \left\langle\left|\mathfrak w_\varepsilon\right|^5
                   +\sum_{j=1}^{k}\mathcal U_{\mu_j,\xi_j}^{5},
                      \left|e_{\kappa,\ell}\right|
                \right\rangle_{L^2,\Omega\setminus\bigcup_{j=1}^k B_\rho\left(\xi_j\right)}\\
       &\lesssim\varepsilon^{\frac{5}{2}}.
\end{aligned}\end{equation*}
By \eqref{b-exp}, we also have
{\small\begin{equation}\label{equ5056}
\begin{aligned}
 \sum_{j=1}^k\mathfrak b_{\mu_j,\xi_j,\ell} &=
       4\pi\alpha_3\sum_{j=1}^{k}\mu_j^{\frac{1}{2}}
                                           e_{\kappa,\ell}\left(\xi_j\right)-2\pi\alpha_3\lambda_\kappa
       \sum_{j=1}^{k}\mu_j^{\frac{5}{2}}
                         e_{\kappa,\ell}\left(\xi_j\right)\log\frac{1}{\mu_j}
       +\mathcal O\left(\varepsilon^{\frac{5}{2}}\right).
\end{aligned}
\end{equation}}
It remains to estimate the last term in \eqref{c31b}. By Taylor's formula,
\begin{equation*}
\begin{aligned}
 &\left\langle f\left(u_\varepsilon\right)-f\left(\mathfrak w_\varepsilon\right),e_{\kappa,\ell}\right\rangle_{L^2}\\
 &=5\sum_{j=1}^{k} \left\langle\mathcal U_{\mu_j,\xi_j}^{4} e_{\kappa,\ell},
                                      \phi_\varepsilon\right\rangle_{L^2}
 +5\left\langle\left(\mathfrak w_\varepsilon^4-\sum_{j=1}^{k}\mathcal U_{\mu_j,\xi_j}^{4}\right)
      e_{\kappa,\ell},\phi_\varepsilon\right\rangle_{L^2}\\
 &\quad+\left\langle f\left(\mathfrak w_\varepsilon+\phi_\varepsilon\right)-f\left(\mathfrak w_\varepsilon\right)
  -5\mathfrak w_\varepsilon^4\phi_\varepsilon, e_{\kappa,\ell}\right\rangle_{L^2}.
\end{aligned}
\end{equation*}
In the $j$th integral of the first sum we add and subtract $e_{\kappa,\ell}\left(\xi_j\right)$. By \eqref{talenti} and H\"older's inequality, we have
\begin{equation*}
\begin{aligned}
 \left|\left\langle\mathcal U_{\mu_j,\xi_j}^4,\phi_\varepsilon\right\rangle_{L^2}\right|
 &\leq\left\|\mathcal U_{\mu_j,\xi_j}^4\right\|_{L^{6/5}}\left\|\phi_\varepsilon\right\|_{L^6}\\
 &\lesssim\mu_j^{1/2}\left\|\phi_\varepsilon\right\|
\end{aligned}
\end{equation*}
and
\begin{equation*}
\begin{aligned}
\left|\left\langle\mathcal U_{\mu_j,\xi_j}^4\left(e_{\kappa,\ell}-e_{\kappa,\ell}\left(\xi_j\right)\right),\phi_\varepsilon\right\rangle_{L^2}\right|&\lesssim\left\|\left|x-\xi_j\right|\mathcal U_{\mu_j,\xi_j}^4\right\|_{L^{6/5}}\left\|\phi_\varepsilon\right\|_{L^6}\\
 &\lesssim\mu_j^{3/2}\left\|\phi_\varepsilon\right\|.
\end{aligned}
\end{equation*}
In $B_\rho\left(\xi_j\right)$ we have $\left|\mathfrak w_\varepsilon^4-\sum_{i=1}^k\mathcal U_{\mu_i,\xi_i}^4\right|\lesssim\sqrt\varepsilon\,\mathcal U_{\mu_j,\xi_j}^3+\varepsilon^2$.
Outside these balls the left hand side is $\mathcal O\left(\varepsilon^2\right)$. Hence,
\begin{equation*}
 \begin{aligned}
 &\left|\left\langle\left(\mathfrak w_\varepsilon^4-\sum_{j=1}^k\mathcal U_{\mu_j,\xi_j}^4\right)
   e_{\kappa,\ell},\phi_\varepsilon\right\rangle_{L^2}\right|\\
 &\lesssim\left(\sqrt\varepsilon\sum_{j=1}^k
     \left\|\mathcal U_{\mu_j,\xi_j}^3\right\|_{L^{6/5}\left(B_\rho\left(\xi_j\right)\right)}+\varepsilon^2\right)\left\|\phi_\varepsilon\right\|\\
 &\lesssim\varepsilon^{3/2}\left\|\phi_\varepsilon\right\|.
 \end{aligned}
\end{equation*}
Finally, since $\left\|\left|\mathfrak w_\varepsilon\right|^3\right\|_{L^{3/2}}\lesssim\sqrt\varepsilon$, we obtain
\begin{equation*}
 \begin{aligned}
 &\left|\left\langle f\left(\mathfrak w_\varepsilon+\phi_\varepsilon\right)-f\left(\mathfrak w_\varepsilon\right)
       -5\mathfrak w_\varepsilon^4\phi_\varepsilon,e_{\kappa,\ell}\right\rangle_{L^2}\right|\\
 &\lesssim\left\|\left|\mathfrak w_\varepsilon\right|^3 e_{\kappa,\ell}\right\|_{L^{3/2}}\left\|\phi_\varepsilon\right\|^2
      +\left\|e_{\kappa,\ell}\right\|_{L^6}\left\|\phi_\varepsilon\right\|^5\\
 &\lesssim\varepsilon^{1/2}\left\|\phi_\varepsilon\right\|^2+\left\|\phi_\varepsilon\right\|^5.
 \end{aligned}
\end{equation*}
Thus,
\begin{equation}\label{equ5059}
\begin{aligned}
 \left|\left\langle f\left(u_\varepsilon\right)-f\left(\mathfrak w_\varepsilon\right),e_{\kappa,\ell}\right\rangle_{L^2}\right|
 &\lesssim\varepsilon^{\frac{1}{2}}\sum_{j=1}^{k}\left|e_{\kappa,\ell}\left(\xi_j\right)\right| \left\|\phi_\varepsilon\right\|
       +\varepsilon^{\frac{3}{2}}\left\|\phi_\varepsilon\right\|\\
       &\quad+\varepsilon^{\frac{1}{2}}\left\|\phi_\varepsilon\right\|^2+\left\|\phi_\varepsilon\right\|^5.
\end{aligned}
\end{equation}
Since $\left\|\phi_\varepsilon\right\|\lesssim\varepsilon$, the last two terms in \eqref{equ5059} are $\mathcal O\left(\varepsilon^{3/2}\left\|\phi_\varepsilon\right\|\right)$. Noticing that $5\int_{\mathbb R^3}\mathcal U_{1,0}^4\,dy=15\pi^2$, we deduce from \eqref{equ5050} and \eqref{equ5053} that the coefficient of $\mu_j e_{\kappa,\ell}\left(\xi_j\right)A_{\varepsilon,j}$ in \eqref{equ5049} is $15\pi^2$. The conclusion follows by substituting \eqref{equ5049}, \eqref{equ5053}--\eqref{equ5056} and \eqref{equ5059} into \eqref{c31b}.
\end{proof}

\section{Proofs of Theorems~\ref{thm1} and~\ref{thm2}}\label{sec:reduced}
Let $\phi_\varepsilon$ be the solution of \eqref{ort1} given by Proposition~\ref{fixedpoint} for the parameters in \eqref{tau+mu} and \eqref{omegarho}. It remains to solve \eqref{bif1}. By \eqref{rough-est} and Proposition~\ref{fixedpoint}, we have $\left\|\phi_\varepsilon\right\|=\mathcal O\left(\varepsilon\right)$ and so
\begin{equation*}
 \varepsilon^{-1}\left\|\phi_\varepsilon\right\|^2=\mathcal O\left(\varepsilon\right).
\end{equation*}
In Lemma~\ref{c21}, the terms involving the derivatives of the Green and Robin functions are also of order $\varepsilon$. By Lemma~\ref{errore}, we can improve the estimate of $\phi_\varepsilon$ by choosing the ratios $\mu_i/\mu_j$ so that the leading term of $M_\lambda\left(\boldsymbol\xi\right)\boldsymbol\mu^{1/2}$ vanishes. At resonance we must also choose $\boldsymbol\tau$ to have the same cancellation in \eqref{A-res}.

\subsection{The nonresonant case}
Let $\lambda=\lambda_*+\varepsilon$ with $\lambda_*\notin\sigma\left(-\Delta_\Omega\right)$. We set
\begin{equation}\label{equ6001}
 r_j=\sqrt{\mu_j}\quad\text{and}\quad \boldsymbol r=\left(r_1,\ldots,r_k\right)^T,
\end{equation}
and consider
\begin{equation}\label{red-functional1}
 \mathcal F_\lambda\left(\boldsymbol\xi,\boldsymbol r\right)
 =\boldsymbol r^TM_\lambda\left(\boldsymbol\xi\right)\boldsymbol r+\frac{\lambda}{8}\sum_{j=1}^kr_j^4 .
\end{equation}
Since $\partial_{\mu_n}=\left(2r_n\right)^{-1}\partial_{r_n}$ and $G_{\lambda,\Omega}$ is symmetric, we have
\begin{equation}\label{red-matrix1}
 \left\{\begin{aligned}
  &\partial_{\mu_n}\mathcal F_\lambda
 =\frac1{r_n}\left(M_\lambda\left(\boldsymbol\xi\right)\boldsymbol r\right)_n+\frac{\lambda}4r_n^2,\\
  &\partial_{\xi_{n,h}}\mathcal F_\lambda
 =r_n^2\partial_{\xi_{n,h}}g_{\lambda,\Omega}\left(\xi_n\right)
 -2r_n\sum_{j\ne n}r_j\partial_{\xi_{n,h}}G_{\lambda,\Omega}\left(\xi_n,\xi_j\right).
 \end{aligned}\right.
\end{equation}
Thus, by Lemmas~\ref{cs} and~\ref{c21}, the $4k$ equations in \eqref{c2} take the form
\begin{equation}\label{red1}
 \left\{\begin{aligned}
  &0=8\sqrt3\pi^2\partial_{\mu_n}\mathcal F_\lambda
 +\mathcal O\left(\varepsilon^{1/2}\left|M_\lambda\boldsymbol r\right|+\varepsilon^{2-\iota}+\left\|\phi_\varepsilon\right\|\right),\\
  &0=8\sqrt3\pi^2\partial_{\xi_{n,h}}\mathcal F_\lambda+\mathcal O\left(\varepsilon^{2-\iota}+\varepsilon^{-1}\left\|\phi_\varepsilon\right\|^2\right)\\
  &\qquad+\mathcal O\left(\left(\varepsilon+\varepsilon^{-1/2}\left|\left(M_\lambda\boldsymbol r\right)_n\right|\right)\left\|\phi_\varepsilon\right\|\right),
 \end{aligned}\right.
\end{equation}
where $1\leq n\leq k$ and $1\leq h\leq3$. By Proposition~\ref{fixedpoint}, the remainders in \eqref{red1} and in the corresponding equations at resonance are continuous in the parameters. Once the ratios $\mu_i/\mu_j$ are fixed, the last term in \eqref{red-functional1} determines the common scale.

We first prove the following monotonicity property of $M_\lambda$ in each spectral gap.
\begin{lemma}\label{lem61}
Let $\lambda\notin\sigma\left(-\Delta_\Omega\right)$. For every $\boldsymbol\xi\in\Omega_k^*$ and every $u\in\mathbb R^k\setminus\left\{0\right\}$, we have
\begin{equation*}
 u^T\partial_\lambda M_\lambda\left(\boldsymbol\xi\right)u
 =-\int_\Omega\left(\sum_{j=1}^ku_jG_{\lambda,\Omega}\left(x,\xi_j\right)\right)^2\,dx<0.
\end{equation*}
\end{lemma}
\begin{proof}
As in the proof of Lemma~\ref{lemA3}, it follows from the resolvent identity that
\begin{equation*}
 \partial_\lambda\left(M_\lambda\right)_{ij}
 =-\int_\Omega G_{\lambda,\Omega}\left(z,\xi_i\right)G_{\lambda,\Omega}\left(z,\xi_j\right)\,dz.
\end{equation*}
Since $\Gamma$ is independent of $\lambda$, the equality for $i=j$ follows by passing to the limit on the diagonal. Multiplying by $u_i u_j$ and summing over $i,j$, we obtain the desired identity. Take $j$ such that $u_j\ne0$. Since the $\xi_i$ are distinct, the singular part of the sum at $\xi_j$ is $u_j\Gamma\left(\cdot-\xi_j\right)$ and hence the integral is positive.
\end{proof}

\begin{proof}[Proof of Theorem~\ref{thm1}$\left(i\right)$]
For $0<\lambda<\lambda_1$, the simplicity of $\sigma_1$ and the positivity of a corresponding eigenvector follow from $G_{\lambda,\Omega}>0$ off the diagonal. For $\lambda>\lambda_1$ outside the spectrum, $G_{\lambda,\Omega}$ changes sign and we need the two assumptions in Theorem~\ref{thm1}$\left(i\right)$.
In either case, for $\left(\lambda,\boldsymbol\xi\right)$ near $\left(\lambda_*,\boldsymbol\xi_0\right)$, we can choose a smooth unit vector $v_\lambda\left(\boldsymbol\xi\right)$ such that
\begin{equation*}
 M_\lambda\left(\boldsymbol\xi\right)v_\lambda\left(\boldsymbol\xi\right)
 =\sigma_1\left(\lambda,\boldsymbol\xi\right)v_\lambda\left(\boldsymbol\xi\right)
 \quad\text{and}\quad v_\lambda\left(\boldsymbol\xi\right)>0.
\end{equation*}
Following \cite[Section~6]{MS2018}, we choose an orthonormal basis of $v_{\lambda_*}\left(\boldsymbol\xi_0\right)^\perp$ consisting of eigenvectors of $M_{\lambda_*}\left(\boldsymbol\xi_0\right)$. Denoting by $P_*$ the matrix with these columns, we set
\begin{equation*}
 P=\left(I-v_\lambda v_\lambda^T\right)P_*,\qquad V=\left(v_\lambda,P\right)\quad\text{and}\quad
 Q_{\rm tr}=P^TM_\lambda\left(\boldsymbol\xi\right)P.
\end{equation*}
Since $V\left(\lambda_*,\boldsymbol\xi_0\right)$ is orthogonal, $V$ is invertible near $\left(\lambda_*,\boldsymbol\xi_0\right)$. By $v_\lambda^TP=0$ and the symmetry of $M_\lambda$, we have
\begin{equation*}
 V^TM_\lambda\left(\boldsymbol\xi\right)V
 =\begin{pmatrix}\sigma_1&0\\0&Q_{\rm tr}\end{pmatrix}.
\end{equation*}
Differentiating the eigenvalue equation and using Lemma~\ref{lem61}, we obtain
\begin{equation*}
 \partial_\lambda\sigma_1\left(\lambda_*,\boldsymbol\xi_0\right)
 =v_{\lambda_*}\left(\boldsymbol\xi_0\right)^T\left.\partial_\lambda M_\lambda\left(\boldsymbol\xi_0\right)\right|_{\lambda=\lambda_*}v_{\lambda_*}\left(\boldsymbol\xi_0\right)<0.
\end{equation*}
By \eqref{s6Nass} and Taylor's formula, the difference between $\sigma_1\left(\lambda,\boldsymbol\xi\right)$ and $\varepsilon\partial_\lambda\sigma_1\left(\lambda_*,\boldsymbol\xi_0\right)$ is bounded by $C\left(\varepsilon^2+\left|\boldsymbol\xi-\boldsymbol\xi_0\right|^2\right)$. Taking $c_0,\varepsilon_0>0$ sufficiently small, we obtain
\begin{equation}\label{equ6002}
  \sigma_1\left(\lambda,\boldsymbol\xi\right)<0\quad\text{for}\quad \varepsilon\in\left(0,\varepsilon_0\right)\quad\text{and}\quad \boldsymbol\xi\in B_{c_0\sqrt{\varepsilon}}\left(\boldsymbol\xi_0\right).
\end{equation}
In this region, we write $\bar v=\left(\bar v_1,\bar v'\right)$ with $\bar v'=\left(\bar v_2,\ldots,\bar v_k\right)^T$ and set
\begin{equation}\label{decomp}
 \boldsymbol r=\sqrt{-\sigma_1}\,V\bar v
 =\sqrt{-\sigma_1}\left(v_\lambda\bar v_1+P\bar v'\right).
\end{equation}
With this choice of $\boldsymbol r$, both terms in \eqref{red-functional1} are of order $\sigma_1^2$ along $v_\lambda$. Indeed,
\begin{equation}\label{equ6003}
 \boldsymbol r^TM_\lambda\left(\boldsymbol\xi\right)\boldsymbol r
 =-\sigma_1^2\bar v_1^2-\sigma_1\left(\bar v'\right)^TQ_{\rm tr}\bar v'.
\end{equation}
For fixed $\lambda$, the change of variables \eqref{decomp} is invertible when $V\bar v>0$. By \eqref{red-matrix1}, the leading terms in \eqref{red1} vanish if and only if $\left(\boldsymbol\xi,\bar v\right)$ is a critical point of $\mathcal F_\lambda\left(\boldsymbol\xi,\sqrt{-\sigma_1}\,V\bar v\right)$. Differentiating in $\boldsymbol\xi$ with $\bar v$ fixed, we have
\begin{equation}\label{equ6005}
\begin{aligned}
 D_{\boldsymbol\xi}\mathcal F_\lambda
 &=-2\sigma_1\bar v_1^2D_{\boldsymbol\xi}\sigma_1
     -\left(\left(\bar v'\right)^TQ_{\rm tr}\bar v'\right)
                         D_{\boldsymbol\xi}\sigma_1-\sigma_1\left(\bar v'\right)^T
                         \left(D_{\boldsymbol\xi}Q_{\rm tr}\right)\bar v'\\
    &\quad+\frac{\lambda}{4}\sigma_1D_{\boldsymbol\xi}\sigma_1
          \sum_{i=1}^k\left(V\bar v\right)_i^4+\frac{\lambda}{2}\sigma_1^2
          \sum_{i=1}^k\left(V\bar v\right)_i^3
          \left(\left(D_{\boldsymbol\xi}V\right)\bar v\right)_i.
\end{aligned}
\end{equation}
Since the first column of $V$ is $v_\lambda$, we also have
\begin{equation}\label{equ6006}
 \frac{\partial\mathcal F_\lambda}{\partial\bar v_1}
 =-2\sigma_1^2\bar v_1
   +\frac{\lambda}{2}\sigma_1^2
       \sum_{i=1}^k\left(V\bar v\right)_i^3V_{i1},
\end{equation}
and, for $2\leq\ell\leq k$,
\begin{equation}\label{equ6007}
\begin{aligned}
 \frac{\partial\mathcal F_\lambda}{\partial\bar v_\ell}
 &=-2\sigma_1
                \sum_{j=2}^k\left(Q_{\rm tr}\right)_{\ell-1,j-1}\bar v_j+\frac{\lambda}{2}\sigma_1^2
       \sum_{i=1}^k\left(V\bar v\right)_i^3V_{i\ell}.
\end{aligned}
\end{equation}
At $\left(\lambda_*,\boldsymbol\xi_0\right)$ we have $Q_{\rm tr}=\operatorname{diag}\left(\sigma_2,\ldots,\sigma_k\right)$, where $\sigma_2,\ldots,\sigma_k$ are the remaining eigenvalues of $M_{\lambda_*}\left(\boldsymbol\xi_0\right)$. Dividing \eqref{equ6006} by $\sigma_1^2$ and \eqref{equ6007} by $\sigma_1$ and letting $\left(\lambda,\boldsymbol\xi\right)\to\left(\lambda_*,\boldsymbol\xi_0\right)$ in the region \eqref{equ6002}, we obtain the limiting system
\begin{equation*}
 \left\{\begin{aligned}
  &0=-2\sigma_\ell\bar v_\ell\quad\text{for}\quad 2\leq\ell\leq k,\\
  &0=-2\bar v_1+\frac{\lambda_*}{2}\sum_{i=1}^k\left(V\left(\lambda_*,\boldsymbol\xi_0\right)\bar v\right)_i^3v_{\lambda_*,i}\left(\boldsymbol\xi_0\right).
 \end{aligned}\right.
\end{equation*}
Since $\sigma_\ell>0$ for $\ell\geq2$, we have $\bar v'=0$. The last equation has only one solution with $V\left(\lambda_*,\boldsymbol\xi_0\right)\bar v>0$, namely,
\begin{equation*}
 \bar v_{1,*}=\frac{2}{\sqrt{\lambda_*\sum_{i=1}^kv_{\lambda_*,i}\left(\boldsymbol\xi_0\right)^4}}
 \quad\text{and}\quad \bar v_*'=0 .
\end{equation*}
As $v_{\lambda_*}\left(\boldsymbol\xi_0\right)>0$, all $r_j$ in \eqref{decomp} are positive near this solution.

We now solve \eqref{red1}. For $0<\iota<1/4$, let
\begin{equation*}
 \mathcal B
 =\left\{\left(\boldsymbol\xi,\bar v\right)\in\mathbb R^{3k}\times\mathbb R^k\mid
   \left|\left(\boldsymbol\xi-\boldsymbol\xi_0,\bar v'\right)\right|<\varepsilon^{\frac34}\quad\text{and}\quad
   \left|\bar v_1-\bar v_{1,*}\right|<\varepsilon^{\frac14}\right\}.
\end{equation*}
By \eqref{s6Nass} and Taylor's formula, uniformly on $\overline{\mathcal B}$, we have
\begin{equation*}
 \sigma_1\left(\lambda,\boldsymbol\xi\right)  =\varepsilon\,\partial_\lambda\sigma_1\left(\lambda_*,\boldsymbol\xi_0\right)
   +\mathcal O\left(\varepsilon^{\frac32}\right).
\end{equation*}
Thus, $-\sigma_1\sim\varepsilon$ and $r_j\sim\sqrt\varepsilon$ for every $j$. By \eqref{decomp} and $M_\lambda v_\lambda=\sigma_1v_\lambda$, we obtain
\begin{equation*}
 \varepsilon^{-1/2}\left|M_\lambda\left(\boldsymbol\xi\right)\boldsymbol r\right|
 \lesssim \left|\sigma_1\right|\left|\bar v_1\right|+\left|\bar v'\right|\lesssim\varepsilon+\left|\bar v'\right|.
\end{equation*}
Hence, by Lemma~\ref{errore} and Propositions~\ref{lininv} and~\ref{fixedpoint}, we have
\begin{equation*}
 \left\|\phi_\varepsilon\right\|\lesssim\varepsilon^{1/2}\left|M_\lambda\left(\boldsymbol\xi\right)\boldsymbol r\right|+\varepsilon^2
 \lesssim\varepsilon\left(\varepsilon+\left|\bar v'\right|\right).
\end{equation*}
In particular, the terms involving $\phi_\varepsilon$ in the second equation of \eqref{red1} are bounded by $C\varepsilon\left(\varepsilon+\left|\bar v'\right|\right)^2\leq C\varepsilon^{5/2}$. Thus, the remainders in the two equations are $\mathcal O\left(\varepsilon^{2-\iota}+\varepsilon\left|\bar v'\right|\right)$ and $\mathcal O\left(\varepsilon^{2-\iota}\right)$, respectively.

With $X=V\bar v$, we multiply the $n$-th scale equation in \eqref{red1} by $r_n/\left(8\sqrt3\pi^2\sqrt{-\sigma_1}\right)$ and obtain
\begin{equation*}
 0=M_\lambda X-\frac{\lambda}{4}\sigma_1 \left(X_1^3,\ldots,X_k^3\right)^T
   +\mathcal O\left(\varepsilon^{2-\iota}+\varepsilon\left|\bar v'\right|\right).
\end{equation*}
Multiplication by $P^T$ gives $Q_{\rm tr}\bar v'+\mathcal O\left(\varepsilon\right)=0$. Taking the scalar product with $-v_\lambda/\sigma_1$, we obtain
\begin{equation*}
 0=-\bar v_1+\frac{\lambda}{4}\sum_{j=1}^k v_{\lambda,j}\left(\boldsymbol\xi\right)X_j^3
     +\mathcal O\left(\varepsilon^{1-\iota}+\left|\bar v'\right|\right).
\end{equation*}
Differentiating the first two terms with respect to $\bar v_1$ at $\left(\lambda_*,\boldsymbol\xi_0,\bar v_*\right)$, we obtain
\begin{equation*}
 -1+\frac{3\lambda_*}{4}\bar v_{1,*}^2\sum_{j=1}^k v_{\lambda_*,j}\left(\boldsymbol\xi_0\right)^4=2.
\end{equation*}
Since $\left|\bar v_1-\bar v_{1,*}\right|^2\leq\varepsilon^{1/2}$, the remainder in Taylor's formula is $\mathcal O\left(\varepsilon^{1/2}\right)$.

Dividing the position equations by $-8\sqrt3\pi^2\sigma_1$, we obtain
\begin{equation*}
 \begin{aligned}
 0&=X^T\left(D_{\boldsymbol\xi}M_\lambda\right)X+\mathcal O\left(\varepsilon^{1-\iota}\right)\\
  &=\bar v_1^2D_{\boldsymbol\xi}\sigma_1+\mathcal O\left(\varepsilon^{1-\iota}+\left|\bar v'\right|\right),
 \end{aligned}
\end{equation*}
where we used $v_\lambda^T\left(D_{\boldsymbol\xi}M_\lambda\right)v_\lambda=D_{\boldsymbol\xi}\sigma_1$. Since $\left|\bar v_1-\bar v_{1,*}\right|\left|\boldsymbol\xi-\boldsymbol\xi_0\right|\leq\varepsilon$, we deduce from Taylor's formula that the full system on $\overline{\mathcal B}$ can be written as
\begin{equation}\label{equ6008}
 \left\{\begin{aligned}
  &0=Q_{\rm tr}\left(\lambda_*,\boldsymbol\xi_0\right)\bar v'  +\mathcal O\left(\varepsilon\right),\\
  &0=\bar v_{1,*}^{2}D_{\boldsymbol\xi}^2\sigma_1\left(\lambda_*,\boldsymbol\xi_0\right)
     \left(\boldsymbol\xi-\boldsymbol\xi_0\right)+\mathcal O\left(\varepsilon^{1-\iota}+\left|\bar v'\right|\right),\\
  &0=2\left(\bar v_1-\bar v_{1,*}\right)+\mathcal O\left(\varepsilon^{1/2}\right).
 \end{aligned}\right.
\end{equation}
Multiplying the remainders in \eqref{equ6008} by $t\in\left[0,1\right]$, we claim that the resulting system has no solution on $\partial\mathcal B$. Indeed, for any solution in $\overline{\mathcal B}$, we have $\left|\bar v'\right|=\mathcal O\left(\varepsilon\right)$ by the first equation and the invertibility of $Q_{\rm tr}\left(\lambda_*,\boldsymbol\xi_0\right)$. Using \eqref{s6Nass} in the remaining equations, we obtain
\begin{equation*}
 \left|\left(\boldsymbol\xi-\boldsymbol\xi_0,\bar v'\right)\right|
 =\mathcal O\left(\varepsilon^{1-\iota}\right)=o\left(\varepsilon^{\frac34}\right)
 \quad\text{and}\quad
 \left|\bar v_1-\bar v_{1,*}\right|
 =\mathcal O\left(\varepsilon^{\frac12}\right)=o\left(\varepsilon^{\frac14}\right).
\end{equation*}
This proves the claim. Since the linear part of \eqref{equ6008} is invertible, its Brouwer degree in $\mathcal B$ is $\pm1$. By homotopy invariance, \eqref{red1} has a solution in $\mathcal B$. It follows from Lemma~\ref{cs} that all the Lagrange multipliers vanish and hence $u_\varepsilon$ in \eqref{ansatz} solves \eqref{bn}.

At this solution, $V\bar v=\bar v_{1,*}v_{\lambda_*}\left(\boldsymbol\xi_0\right)+\mathcal O\left(\varepsilon^{1/2}\right)$. By \eqref{decomp} and the expansion of $\sigma_1$ above, we have
\begin{equation*}
 \mu_j=r_j^2 =-\frac{4\partial_\lambda\sigma_1\left(\lambda_*,\boldsymbol\xi_0\right)}
         {\lambda_*\sum_i v_{\lambda_*,i}\left(\boldsymbol\xi_0\right)^4}\,v_{\lambda_*,j}\left(\boldsymbol\xi_0\right)^2\varepsilon  +\mathcal O\left(\varepsilon^{\frac32}\right).
\end{equation*}
For $\lambda_*>\lambda_1$, testing \eqref{bn} with the positive first eigenfunction $e_{1,1}$, we obtain
\begin{equation*}
 \int_\Omega u_\varepsilon^5 e_{1,1}\,dx
 =\left(\lambda_1-\lambda\right)\int_\Omega u_\varepsilon e_{1,1}\,dx .
\end{equation*}
Since $\lambda_1-\lambda<0$, $u_\varepsilon$ must change sign.
\end{proof}

\begin{proof}[Proof of Theorem~\ref{thm1}$\left(ii\right)$]
The critical points of $g_{\lambda_*,\Omega}$ in $K$ need not be isolated. We first solve the equation for $\mu$. As the leading term of the resulting energy is proportional to $-g_{\lambda,\Omega}^2$, we shall take a square root and extend it to a fixed neighborhood of $K$ to apply~\cite[Definition~0.1]{L1997}.

Let $K\subset \mathcal V\Subset\Omega$ with $\mathcal V$ open. By Lemma~\ref{lem61} and the resolvent identity, we have $\partial_\lambda g_{\lambda_*,\Omega}<0$ and
\begin{equation*}
 g_{\lambda,\Omega}=g_{\lambda_*,\Omega}
   +\varepsilon\partial_\lambda g_{\lambda_*,\Omega}+\mathcal O\left(\varepsilon^2\right)
 \quad\text{in }C^1\left(\overline{\mathcal V}\right).
\end{equation*}
For $0<2c<\min_{\overline{\mathcal V}}\left(-\partial_\lambda g_{\lambda_*,\Omega}\right)$, we set
\begin{equation*}
 \mathcal B_\varepsilon=\left\{\xi\in \mathcal V\mid \left|g_{\lambda_*,\Omega}\left(\xi\right)\right|<2c\varepsilon\right\}.
\end{equation*}
For $\xi\in\mathcal B_\varepsilon$, by the choice of $c$, we have $c_1\varepsilon\leq-g_{\lambda,\Omega}\left(\xi\right)\leq c_2\varepsilon$ for some $c_1,c_2>0$ independent of $\varepsilon$. In what follows we take $\mu/\varepsilon$ in a fixed compact subinterval of $\left(0,\infty\right)$. Since $M_\lambda\left(\xi\right)=\left(g_{\lambda,\Omega}\left(\xi\right)\right)$, we deduce from Lemma~\ref{errore} and Proposition~\ref{fixedpoint} that
\begin{equation*}
 \left\|\phi_\varepsilon\right\|\lesssim\sqrt{\varepsilon\mu}\,\left|g_{\lambda,\Omega}\left(\xi\right)\right|+\varepsilon^2\lesssim\mu^2 .
\end{equation*}
Let $I_\lambda\left(u\right)=\frac12\int_\Omega\left(\left|\nabla u\right|^2-\lambda u^2\right)\,dx-\frac16\int_\Omega u^6\,dx$. We write
\begin{equation*}
 \begin{aligned}
 \widetilde I_\varepsilon\left(\mu,\xi\right)
 &=I_\lambda\left(\mathcal W_{\mu,\xi}+\phi_\varepsilon\right)-\frac13\int_{\mathbb R^3}\mathcal U_{1,0}^6\,dx\\
 &=8\sqrt3\pi^2\mu g_{\lambda,\Omega}\left(\xi\right)+\sqrt3\pi^2\lambda\mu^2+\rho_\varepsilon\left(\mu,\xi\right).
 \end{aligned}
\end{equation*}
We first estimate the contribution of $\phi_\varepsilon$ to $\rho_\varepsilon$. Noticing that $\left|g_{\lambda,\Omega}\left(\xi\right)\right|\lesssim\mu$ in $\mathcal B_\varepsilon$, by \eqref{pi-exp0} and the expansion of $H_{\lambda,\Omega}$ at $x=\xi$, we obtain
\begin{equation*}
 \left|\pi_{\mu,\xi}\left(x\right)\right|\lesssim\mu^{1/2}\left(\mu+\left|x-\xi\right|\right)
 \quad\text{and}\quad
 \left\|\mathcal U_{\mu,\xi}^4\pi_{\mu,\xi}\right\|_{L^{6/5}\left(\Omega\right)}\lesssim\mu^2 .
\end{equation*}
Applying $\mu\partial_\mu$, $\mu^2\partial_{\mu\mu}$ and $\mu\partial_{\xi_i}$ to $\pi_{\mu,\xi}$ and $\mathcal U_{\mu,\xi}^4\pi_{\mu,\xi}$ leaves both bounds unchanged. Indeed, the corresponding derivatives of $\mathcal U_{\mu,\xi}$ are bounded by $C\mathcal U_{\mu,\xi}$ and $\mu\left|\partial_{\xi_i}H_{\lambda,\Omega}\left(x,\xi\right)\right|\lesssim\mu$ for $x\ne\xi$. The terms with higher powers of $\pi_{\mu,\xi}$ satisfy the same $L^{6/5}$ bound. By \eqref{prodh1}, the Gram matrix of the functions $\mu\mathcal Z_{\mu,\xi}^h$ is uniformly invertible. Since these functions and their weighted derivatives are bounded in $H_0^1\left(\Omega\right)$, we have $\mathcal R_{1,\varepsilon}=\mathcal O\left(\mu^2\right)$ in \eqref{ort11}, also after the above differentiations. Differentiating \eqref{ort11} and the orthogonality conditions and applying Proposition~\ref{lininv}, we obtain
\begin{equation*}
 \mu\left\|\partial_\mu\phi_\varepsilon\right\|+\mu^2\left\|\partial_{\mu\mu}\phi_\varepsilon\right\|
       +\mu\sum_{i=1}^3\left\|\partial_{\xi_i}\phi_\varepsilon\right\|\lesssim\mu^2 .
\end{equation*}
Here the terms arising from $\mathcal N_{1,\varepsilon}$ that are linear in the derivatives of $\phi_\varepsilon$ can be absorbed since $\left\|\phi_\varepsilon\right\|\lesssim\mu^2$. Taylor's formula now gives $I_\lambda\left(\mathcal W_{\mu,\xi}+\phi_\varepsilon\right)-I_\lambda\left(\mathcal W_{\mu,\xi}\right)=\mathcal O\left(\mu^4\right)$ with the same bound for its weighted derivatives, as in~\cite[Lemma~5.2]{MS2018}.

As in~\cite[Lemma~2.4]{MS2018}, using $\left(-\Delta-\lambda\right)\mathcal W_{\mu,\xi}=\mathcal U_{\mu,\xi}^5$, $\int_\Omega\mathcal U_{\mu,\xi}^4\pi_{\mu,\xi}^2\,dx=\mathcal O\left(\mu^3\right)$ and \eqref{pi-exp0}, we obtain
\begin{equation*}
 \begin{aligned}
 I_\lambda\left(\mathcal W_{\mu,\xi}\right)-\frac13\int_{\mathbb R^3}\mathcal U_{1,0}^6\,dx
 &=-\frac12\int_\Omega\mathcal U_{\mu,\xi}^5\pi_{\mu,\xi}\,dx+\mathcal O\left(\mu^3\right)\\
 &=8\sqrt3\pi^2\mu g_{\lambda,\Omega}\left(\xi\right)+\sqrt3\pi^2\lambda\mu^2+\mathcal O\left(\mu^{3-\iota}\right).
 \end{aligned}
\end{equation*}
Indeed, after the change of variables $x=\xi+\mu y$, the coefficient of $\mu g_{\lambda,\Omega}\left(\xi\right)$ is $\left(4\pi\alpha_3\right)^2/2=8\sqrt3\pi^2$. Integrating by parts and using \eqref{ap01} and $-\Delta\mathcal U_{1,0}=\mathcal U_{1,0}^5$, we have $\int_{\mathbb R^3}\mathcal U_{1,0}^5\mathcal D_0\,dy=4\pi\lambda\alpha_3^2\left(1-\pi/2\right)$. Since $\int_{\mathbb R^3}\left|y\right|\mathcal U_{1,0}^5\,dy=8\pi\alpha_3$ and the linear term in $y$ integrates to zero on balls centered at the origin, the coefficient of $\mu^2$ is
\begin{equation*}
 -\frac12\int_{\mathbb R^3}\mathcal U_{1,0}^5\left(y\right)
 \left(\mathcal D_0\left(y\right)-\frac{\lambda\alpha_3}{2}\left|y\right|\right)\,dy
 =\sqrt3\pi^2\lambda .
\end{equation*}
Since $\int_{\left|y\right|<1/\mu}\left|y\right|^2\mathcal U_{1,0}^5\,dy=\mathcal O\left(1+\left|\log\mu\right|\right)$, the contribution of the quadratic remainder in the expansion of $H_{\lambda,\Omega}$ is bounded by $C\mu^3\left(1+\left|\log\mu\right|\right)$. Applying \eqref{pi-exp0} also to the weighted derivatives, we conclude that for any $0<\iota<1/2$,
\begin{equation*}
 \left|\rho_\varepsilon\right|+\mu\left|\partial_\mu\rho_\varepsilon\right|+\mu^2\left|\partial_{\mu\mu}\rho_\varepsilon\right|
                 +\mu\left|\nabla_\xi\rho_\varepsilon\right|\lesssim\varepsilon^{3-\iota}.
\end{equation*}
It follows that
\begin{equation*}
 \partial_\mu \widetilde I_\varepsilon=8\sqrt3\pi^2 g_{\lambda,\Omega}\left(\xi\right)+2\sqrt3\pi^2\lambda\mu+\mathcal O\left(\varepsilon^{2-\iota}\right)
\end{equation*}
and
\begin{equation*}
 \partial_{\mu\mu}\widetilde I_\varepsilon=2\sqrt3\pi^2\lambda+\mathcal O\left(\varepsilon^{1-\iota}\right).
\end{equation*}
Since $c_1\varepsilon\leq-g_{\lambda,\Omega}\leq c_2\varepsilon$, we can choose $0<a<b$ independently of $\xi\in\mathcal B_\varepsilon$ such that $\partial_\mu\widetilde I_\varepsilon\left(a\varepsilon,\xi\right)<0<\partial_\mu\widetilde I_\varepsilon\left(b\varepsilon,\xi\right)$. For $\varepsilon>0$ small, $\partial_{\mu\mu}\widetilde I_\varepsilon>0$ on $\left[a\varepsilon,b\varepsilon\right]$. Hence, by the implicit function theorem, there exists a unique $\mu_\varepsilon\in C^1\left(\mathcal B_\varepsilon,\left(a\varepsilon,b\varepsilon\right)\right)$ such that
\begin{equation}\label{one-scale}
 \partial_\mu \widetilde I_\varepsilon\left(\mu_\varepsilon\left(\xi\right),\xi\right)=0\quad\text{and}\quad
 \mu_\varepsilon\left(\xi\right)=-\frac4\lambda g_{\lambda,\Omega}\left(\xi\right)+\mathcal O\left(\varepsilon^{2-\iota}\right).
\end{equation}

Substituting \eqref{one-scale} into the expansion of $\widetilde I_\varepsilon$, we obtain
\begin{equation*}
 \widetilde I_\varepsilon^{\mathrm{red}}\left(\xi\right):=\widetilde I_\varepsilon\left(\mu_\varepsilon\left(\xi\right),\xi\right)
 =-\frac{16\sqrt3\pi^2}{\lambda}g_{\lambda,\Omega}\left(\xi\right)^2+\mathcal O\left(\varepsilon^{3-\iota}\right)<0 .
\end{equation*}
As $g_{\lambda,\Omega}<0$ on $\mathcal B_\varepsilon$, we take the negative square root
\begin{equation*}
 h_\varepsilon\left(\xi\right)=-\sqrt{-\frac{\lambda}{16\sqrt3\pi^2}\widetilde I_\varepsilon^{\mathrm{red}}\left(\xi\right)} .
\end{equation*}
By \eqref{one-scale}, we have $\nabla \widetilde I_\varepsilon^{\mathrm{red}}\left(\xi\right)=\nabla_\xi \widetilde I_\varepsilon\left(\mu_\varepsilon\left(\xi\right),\xi\right)$. Thus, by $\left|g_{\lambda,\Omega}\right|\geq c_1\varepsilon$,
\begin{equation*}
 h_\varepsilon=g_{\lambda,\Omega}+\mathcal O\left(\varepsilon^{2-\iota}\right)
 \quad\text{and}\quad
 \nabla h_\varepsilon=\left(1+\mathcal O\left(\varepsilon^{1-\iota}\right)\right)\nabla g_{\lambda,\Omega}+\mathcal O\left(\varepsilon^{1-\iota}\right).
\end{equation*}
Take $\chi\in C_c^\infty\left(\left(-2c,2c\right)\right)$ with $\chi=1$ on $\left[-c,c\right]$. For $\xi\in\mathcal V$, let
\begin{equation*}
 H_\varepsilon\left(\xi\right)=g_{\lambda,\Omega}\left(\xi\right)
 +\chi\left(\frac{g_{\lambda_*,\Omega}\left(\xi\right)}{\varepsilon}\right)\left(h_\varepsilon\left(\xi\right)-g_{\lambda,\Omega}\left(\xi\right)\right),
\end{equation*}
where the second term is taken to be zero outside $\mathcal B_\varepsilon$. Differentiating $\chi$ contributes at most $C\varepsilon^{-1}\left|h_\varepsilon-g_{\lambda,\Omega}\right|\left|\nabla g_{\lambda_*,\Omega}\right|$. Thus, uniformly in $\mathcal V$, we have
\begin{equation*}
 \left|H_\varepsilon-g_{\lambda_*,\Omega}\right|\leq C\varepsilon
 \quad\text{and}\quad
 \left|\nabla H_\varepsilon-\nabla g_{\lambda_*,\Omega}\right|\leq C\varepsilon^{1-\iota}\left(1+\left|\nabla g_{\lambda_*,\Omega}\right|\right).
\end{equation*}
Thus, $H_\varepsilon\to g_{\lambda_*,\Omega}$ in $C^1\left(\overline{\mathcal V}\right)$. By~\cite[Definition~0.1]{L1997}, applied in successively smaller fixed neighborhoods of $K$, we can choose critical points $\xi_\varepsilon$ of $H_\varepsilon$ such that $\operatorname{dist}\left(\xi_\varepsilon,K\right)\to0$.

We now show that $H_\varepsilon=h_\varepsilon$ near $\xi_\varepsilon$. Since $g_{\lambda_*,\Omega}$ is real analytic and vanishes on the compact set $K$, by the \L{}ojasiewicz gradient inequality~\cite{Loj1963} and a finite covering of $K$, we have $\left|g_{\lambda_*,\Omega}\right|^\theta\leq C\left|\nabla g_{\lambda_*,\Omega}\right|$ near $K$ for some $\theta\in\left(0,1\right)$. On the other hand, since $\nabla H_\varepsilon\left(\xi_\varepsilon\right)=0$,
\begin{equation*}
 \left(1-C\varepsilon^{1-\iota}\right)\left|\nabla g_{\lambda_*,\Omega}\left(\xi_\varepsilon\right)\right|\leq C\varepsilon^{1-\iota}.
\end{equation*}
For $0<\iota<\min\left\{1/2,1-\theta\right\}$, it follows that
\begin{equation*}
 \left|g_{\lambda_*,\Omega}\left(\xi_\varepsilon\right)\right|\lesssim\varepsilon^{\left(1-\iota\right)/\theta}=o\left(\varepsilon\right).
\end{equation*}
Hence, $\chi\left(g_{\lambda_*,\Omega}/\varepsilon\right)=1$ near $\xi_\varepsilon$ and $\nabla\widetilde I_\varepsilon^{\mathrm{red}}\left(\xi_\varepsilon\right)=0$. By \eqref{one-scale}, $\left(\mu_\varepsilon\left(\xi_\varepsilon\right),\xi_\varepsilon\right)$ is a critical point of $\widetilde I_\varepsilon$.

Write $\xi=\left(\xi_1,\xi_2,\xi_3\right)$. As in~\cite[Lemma~5.1]{MS2018}, at this critical point we have, for $q\in\left\{\mu,\xi_1,\xi_2,\xi_3\right\}$,
\begin{equation*}
 0=\partial_q \widetilde I_\varepsilon
 =\sum_{h=0}^3\mathfrak c_1^h\int_\Omega\mathcal U_{\mu,\xi}^4\Psi_{\mu,\xi}^h
   \partial_q\left(\mathcal W_{\mu,\xi}+\phi_\varepsilon\right)\,dx .
\end{equation*}
If $q$ corresponds to the index $i$, then $\left(-\Delta-\lambda\right)\left(\partial_q\mathcal W_{\mu,\xi}-\mathcal Z_{\mu,\xi}^i\right)=\lambda\mathcal Z_{\mu,\xi}^i$. By \eqref{projpsi0} and \eqref{projpsi}, $\left\|\mathcal Z_{\mu,\xi}^i\right\|_{L^{6/5}\left(\Omega\right)}\lesssim\mu^{-1/2}$ and hence $\left\|\partial_q\mathcal W_{\mu,\xi}-\mathcal Z_{\mu,\xi}^i\right\|\lesssim\mu^{-1/2}$. Recalling that $\left\|\partial_q\phi_\varepsilon\right\|\lesssim\mu$, we deduce from \eqref{prodh1} that the coefficient matrix multiplied by $\mu^2$ converges to a positive diagonal matrix. Thus, $\mathfrak c_1^h=0$ for all $h$ and $u_\varepsilon$ solves \eqref{bn}.

Finally, expanding $g_{\lambda,\Omega}\left(\xi_\varepsilon\right)$ in $\lambda$ at $\lambda_*$ and using $g_{\lambda_*,\Omega}\left(\xi_\varepsilon\right)=o\left(\varepsilon\right)$ in \eqref{one-scale}, we have
\begin{equation*}
 \mu_\varepsilon\left(\xi_\varepsilon\right)
 =-\frac{4\varepsilon}{\lambda_*}\left.\partial_\lambda g_{\lambda,\Omega}\left(\xi_\varepsilon\right)\right|_{\lambda=\lambda_*}
 +o\left(\varepsilon\right).
\end{equation*}
Since $K$ is compact and $\operatorname{dist}\left(\xi_\varepsilon,K\right)\to0$, up to a subsequence, $\xi_\varepsilon\to\xi_0\in K$. Along each such subsequence the last equality holds with $\xi_0$ in place of $\xi_\varepsilon$ on the right. For $\lambda_*>\lambda_1$, testing \eqref{bn} with $e_{1,1}$ as in $\left(i\right)$, we see that $u_\varepsilon$ changes sign.
\end{proof}

\begin{proof}[Proof of Corollary~\ref{thm3}]
Recall from~\cite{CP2025} that $\lambda_1<\lambda_{1,*}<\lambda_2$. Since $g_{\lambda,\Omega}\left(x\right)\to+\infty$ as $x\to\partial\Omega$ uniformly for $\lambda$ near $\lambda_{1,*}$, by continuity in $\lambda$ and the definition of $\lambda_{1,*}$, we have
\begin{equation*}
 \min_\Omega g_{\lambda_{1,*},\Omega}=0
 \quad\text{and}\quad K_{1,*}\Subset\Omega .
\end{equation*}
Let $U_\rho$ be the $\rho$-neighborhood of $K_{1,*}$. For all sufficiently small $\rho>0$, we have
\begin{equation*}
 0=\min_{K_{1,*}} g_{\lambda_{1,*},\Omega}
 <\min_{\partial U_\rho}g_{\lambda_{1,*},\Omega}.
\end{equation*}
It follows that every sufficiently small $C^1$ perturbation of $g_{\lambda_{1,*},\Omega}$ attains a minimum in $U_\rho$. Thus, $K_{1,*}$ is $C^1$-stable in the sense of~\cite[Definition~0.1]{L1997}. Applying Theorem~\ref{thm1}$\left(ii\right)$ and Lemma~\ref{lem61} with $k=1$, we obtain the conclusion.
\end{proof}

\subsection{The resonant case}
Let $\lambda=\lambda_\kappa+\varepsilon$. With the variables in \eqref{equ6001}, we consider
\begin{equation}\label{res-energy}
 \begin{aligned}
 \widehat{\mathcal F}_\lambda\left(\boldsymbol\xi,\boldsymbol r,\boldsymbol\tau\right)
 &=\boldsymbol r^TM_\lambda^\perp\boldsymbol r+\frac{\lambda}{8}\sum_{j=1}^kr_j^4
 -\frac1{\lambda_\kappa}\left|E\boldsymbol r\right|^2\\
 &\quad-\frac{\lambda}{2\pi\alpha_3\lambda_\kappa}\boldsymbol\tau^TE\boldsymbol r
 -\frac{\varepsilon\lambda}{16\sqrt3\pi^2\lambda_\kappa}\left|\boldsymbol\tau\right|^2 .
 \end{aligned}
\end{equation}
Here $M_\lambda^\perp$ and $E$ are evaluated at $\boldsymbol\xi$. By \eqref{A-res} and $\lambda=\lambda_\kappa+\varepsilon$, we have
\begin{equation*}
 \begin{aligned}
 8\sqrt3\pi^2\partial_{\mu_n}\widehat{\mathcal F}_\lambda
 &=-\frac{2\pi\alpha_3}{r_n}A_{\varepsilon,n}+2\sqrt3\pi^2\lambda\mu_n\\
 &\quad-\frac{2\pi\alpha_3}{\lambda_\kappa r_n}
 \left[E^T\left(\varepsilon\boldsymbol\tau+4\pi\alpha_3 E\boldsymbol r\right)\right]_n
 \end{aligned}
\end{equation*}
and
\begin{equation*}
 \begin{aligned}
 \partial_{\xi_{n,h}}\widehat{\mathcal F}_\lambda
=\boldsymbol r^T\left(\partial_{\xi_{n,h}}M_\lambda^\perp\right)\boldsymbol r-\frac{\left(\lambda\boldsymbol\tau+4\pi\alpha_3 E\boldsymbol r\right)^T}
 {2\pi\alpha_3\lambda_\kappa}\left(\partial_{\xi_{n,h}}E\right)\boldsymbol r .
 \end{aligned}
\end{equation*}
Thus, by Lemmas~\ref{cs}, \ref{c21} and~\ref{c31}, the system \eqref{c1} becomes
\begin{equation}\label{red2}
 \left\{\begin{aligned}
  &0=8\sqrt3\pi^2\partial_{\mu_n}\widehat{\mathcal F}_\lambda
 +\mathcal O\left(\varepsilon^{1/2}\left|A_\varepsilon\right|+\varepsilon^{2-\iota}+\left\|\phi_\varepsilon\right\|\right),\\
  &0=8\sqrt3\pi^2\partial_{\xi_{n,h}}\widehat{\mathcal F}_\lambda
 +\mathcal O\left(\varepsilon^{2-\iota}+\varepsilon^{-1}\left\|\phi_\varepsilon\right\|^2\right)\\
  &\qquad+\mathcal O\left(\left(\varepsilon+\varepsilon^{-1/2}\left|A_{\varepsilon,n}\right|\right)\left\|\phi_\varepsilon\right\|\right),\\
  &0=-4\pi\alpha_3\left(E\boldsymbol r\right)_\ell-\varepsilon\tau_\ell
 -15\pi^2\sum_{j=1}^k\mu_j e_{\kappa,\ell}\left(\xi_j\right)A_{\varepsilon,j}\\
  &\qquad+\mathcal O\left(\varepsilon^{5/2}\left|\log\varepsilon\right|+\varepsilon^{1/2}\left\|\phi_\varepsilon\right\|\right),
 \end{aligned}\right.
\end{equation}
where $1\leq n\leq k$, $1\leq h\leq3$ and $1\leq\ell\leq m_\kappa$. In the last equation we have used the boundedness of the eigenfunctions.

\medskip
\noindent\textit{Cancellation of the projections onto $\Xi_\kappa$.}
Let $\boldsymbol\xi_\varepsilon\to\boldsymbol\xi_*$ and assume that the parameters in \eqref{tau+mu} solve \eqref{red2}. Since $A_\varepsilon=\mathcal O\left(\sqrt\varepsilon\right)$ and $\left\|\phi_\varepsilon\right\|=\mathcal O\left(\varepsilon\right)$, we deduce from the last equation of \eqref{red2} that
\begin{equation*}
 4\pi\alpha_3 E\left(\boldsymbol\xi_\varepsilon\right)\boldsymbol r
 =\mathcal O\left(\varepsilon^{3/2}\right).
\end{equation*}
Each summand on the left is $\mathcal O\left(\sqrt\varepsilon\right)$. Dividing by $\sqrt\varepsilon$ and letting $\varepsilon\to0^+$, we obtain
\begin{equation*}
 E_* \left(\sqrt{\mu_{1,0}},\ldots,\sqrt{\mu_{k,0}}\right)^T=0 .
\end{equation*}
In particular, $\ker E_*$ contains a positive vector. It now follows from the first equation of \eqref{red2} that $A_{\varepsilon,n}/r_n=\mathcal O\left(\varepsilon\right)$ for all $n$. Thus, by \eqref{A-res},
\begin{equation*}
 \begin{pmatrix}
 M_{\lambda_\kappa}^\perp\left(\boldsymbol\xi_*\right)&-E_*^T\\
 -E_*&0
 \end{pmatrix}
 \begin{pmatrix}
 \left(\sqrt{\mu_{1,0}},\ldots,\sqrt{\mu_{k,0}}\right)^T\\
 \boldsymbol\tau_0/\left(4\pi\alpha_3\right)
 \end{pmatrix}=0,
\end{equation*}
where $\boldsymbol\tau_0=\left(\tau_{1,0},\ldots,\tau_{m_\kappa,0}\right)^T$.
Let $\left(a,b/\left(4\pi\alpha_3\right)\right)$ belong to the kernel of the above matrix. Since $E_*a=0$, we can write $a=Z\left(\boldsymbol\xi_*\right)p$. Multiplying the first equation by $Z\left(\boldsymbol\xi_*\right)^T$ and $E_*$, respectively, and using $\operatorname{rank}E_*=m_\kappa$, we obtain
\begin{equation*}
 Q_{\lambda_\kappa}\left(\boldsymbol\xi_*\right)p=0\quad\text{and}\quad
 b=4\pi\alpha_3\left(E_*E_*^T\right)^{-1}E_*M_{\lambda_\kappa}^\perp\left(\boldsymbol\xi_*\right)a.
\end{equation*}
Conversely, these two equalities imply the first equation, since the columns of $Z\left(\boldsymbol\xi_*\right)$ and $E_*^T$ span $\mathbb R^k$. Hence, the kernel is isomorphic to $\ker Q_{\lambda_\kappa}\left(\boldsymbol\xi_*\right)$ and is one-dimensional by the simplicity assumption in Theorem~\ref{thm2}. It follows that $\left(\sqrt{\mu_{1,0}},\ldots,\sqrt{\mu_{k,0}}\right)^T$ is a positive multiple of $a_{\lambda_\kappa}\left(\boldsymbol\xi_*\right)$ in \eqref{Wu02} and $\boldsymbol\tau_0$ is the same multiple of $b_{\lambda_\kappa}\left(\boldsymbol\xi_*\right)$.

To determine this multiple, we first consider the critical points of \eqref{res-energy}. We have
\begin{equation*}
 8\sqrt3\pi^2 D_{\boldsymbol\tau}\widehat{\mathcal F}_\lambda
 =-\frac{\lambda}{\lambda_\kappa}\left(4\pi\alpha_3 E\boldsymbol r+\varepsilon\boldsymbol\tau\right).
\end{equation*}
In particular, at a critical point we have
\begin{equation}\label{equ6099}
 \boldsymbol\tau=-\frac{4\pi\alpha_3}{\varepsilon}E\boldsymbol r .
\end{equation}
On the other hand, completing the square in \eqref{res-energy} and using \eqref{Wu03}, we obtain
\begin{equation}\label{equ6100}
 \widehat{\mathcal F}_\lambda\left(\boldsymbol\xi,\boldsymbol r,\boldsymbol\tau\right)
 =\mathcal F_\lambda\left(\boldsymbol\xi,\boldsymbol r\right)
 -\frac{\varepsilon\lambda}{16\sqrt3\pi^2\lambda_\kappa}
   \left|\boldsymbol\tau+\frac{4\pi\alpha_3}{\varepsilon}E\boldsymbol r\right|^2.
\end{equation}
Indeed, the coefficient of $\left|E\boldsymbol r\right|^2$ on the right is $1/\varepsilon-\lambda/\left(\varepsilon\lambda_\kappa\right)=-1/\lambda_\kappa$.
For fixed $\varepsilon>0$, the change of variables $\boldsymbol\tau\mapsto\boldsymbol\tau+4\pi\alpha_3 E\boldsymbol r/\varepsilon$ is invertible. By \eqref{equ6100}, the critical points of $\widehat{\mathcal F}_\lambda$ correspond to those of $\mathcal F_\lambda$ through \eqref{equ6099}. At these points,
\begin{equation*}
 D^2\widehat{\mathcal F}_\lambda\cong
 \operatorname{diag}\left(D^2\mathcal F_\lambda,
                    -\frac{\varepsilon\lambda}{8\sqrt3\pi^2\lambda_\kappa}I_{m_\kappa}\right),
\end{equation*}
where $\cong$ denotes congruence. In \eqref{red2} we shall still take $\boldsymbol\tau$ as an independent variable, since the last equation also involves $A_\varepsilon$ and $\phi_\varepsilon$.

\begin{proof}[Proof of Theorem~\ref{thm2}]
Fix $\boldsymbol\xi$ near $\boldsymbol\xi_*$. By \eqref{Wu03}, we can apply Kato's perturbation theory~\cite{Kato1995} to
\begin{equation*}
 T\left(\varepsilon\right)=\varepsilon M_{\lambda_\kappa+\varepsilon}\left(\boldsymbol\xi\right)
 =E\left(\boldsymbol\xi\right)^TE\left(\boldsymbol\xi\right)
 +\varepsilon M_{\lambda_\kappa+\varepsilon}^\perp\left(\boldsymbol\xi\right).
\end{equation*}
Then $T\left(\varepsilon\right)$ extends smoothly to $\varepsilon=0$, with $\ker T\left(0\right)=\ker E\left(\boldsymbol\xi\right)$ and
\begin{equation*}
 Z\left(\boldsymbol\xi\right)^TT'\left(0\right)Z\left(\boldsymbol\xi\right)
 =Z\left(\boldsymbol\xi\right)^TM_{\lambda_\kappa}^\perp\left(\boldsymbol\xi\right)Z\left(\boldsymbol\xi\right)
 =Q_{\lambda_\kappa}\left(\boldsymbol\xi\right).
\end{equation*}
It follows that, as $\lambda\downarrow\lambda_\kappa$, $k-m_\kappa$ eigenvalues of $M_\lambda\left(\boldsymbol\xi\right)$ converge to those of $Q_{\lambda_\kappa}\left(\boldsymbol\xi\right)$ and the other $m_\kappa$ tend to $+\infty$.

To compute the first-order term of the eigenvalue tending to zero at $\boldsymbol\xi_*$, we use in \eqref{Wu03} the orthogonal decomposition $\mathbb R^k=\ker E\oplus\operatorname{Im}E^T$.
Let $Z$ be as in Theorem~\ref{thm2}. Since $\operatorname{rank}E=m_\kappa$ near $\boldsymbol\xi_*$, we can take $W=E^T\left(EE^T\right)^{-1/2}$. Then $W^TW=I$ and $Z^TW=0$. With the orthogonal matrix $\left(Z,W\right)$, we write
\begin{equation}\label{equ6104}
 \left(Z,W\right)^TM_\lambda^\perp\left(Z,W\right)
 =
 \begin{pmatrix}
 Q_\lambda & \mathsf B_\lambda\\
 \mathsf B_\lambda^T & T_\lambda
 \end{pmatrix}.
\end{equation}
Since $E_*E_*^T>0$, the matrix $C_\varepsilon=EE^T+\varepsilon T_\lambda$ is positive definite for $\left(\varepsilon,\boldsymbol\xi\right)$ near $\left(0,\boldsymbol\xi_*\right)$. We set
\begin{equation}\label{equ6105}
 \mathscr S_\varepsilon
 =Q_\lambda-\varepsilon\mathsf B_\lambda C_\varepsilon^{-1}\mathsf B_\lambda^T
 \quad\text{and}\quad
 L_\varepsilon=Z-\varepsilon W C_\varepsilon^{-1}\mathsf B_\lambda^T.
\end{equation}
By $EZ=0$, $EW=\left(EE^T\right)^{1/2}$ and \eqref{Wu03}, we have
\begin{equation*}
 \left(Z,W\right)^TM_\lambda\left(Z,W\right)=
 \begin{pmatrix} Q_\lambda&\mathsf B_\lambda\\
                 \mathsf B_\lambda^T&\varepsilon^{-1}C_\varepsilon\end{pmatrix}.
\end{equation*}
Thus, $W^TM_\lambda L_\varepsilon=0$ and $Z^TM_\lambda L_\varepsilon=\mathscr S_\varepsilon$. For $u\in\mathbb R^{k-m_\kappa}$ and $q\in\mathbb R^{m_\kappa}$, we obtain
\begin{equation}\label{equ6106}
 \left(L_\varepsilon u+Wq\right)^TM_\lambda\left(L_\varepsilon u+Wq\right)
 =u^T\mathscr S_\varepsilon u+\varepsilon^{-1}q^TC_\varepsilon q .
\end{equation}
The Schur complement $\mathscr S_\varepsilon$ extends smoothly to $\varepsilon=0$ and $\mathscr S_0\left(\boldsymbol\xi\right)=Q_{\lambda_\kappa}\left(\boldsymbol\xi\right)$. In the calculations below, a subscript $*$ on $p,a,b,\gamma$ indicates evaluation at $\left(\lambda_\kappa,\boldsymbol\xi_*\right)$ as in Theorem~\ref{thm2}. By simplicity, $\mathscr S_\varepsilon$ has a smooth eigenpair $\left(\varpi,p_\varepsilon\right)$ with $p_*^Tp_\varepsilon=\left|p_*\right|^2$ and
\begin{equation}\label{equ6107}
 \varpi\left(0,\boldsymbol\xi\right)=\sigma_{\lambda_\kappa}\left(\boldsymbol\xi\right),\quad
 p_0\left(\boldsymbol\xi_*\right)=p_*,\qquad
 \sigma_{\lambda_\kappa}\left(\boldsymbol\xi_*\right)=0\quad\text{and}\quad D_{\boldsymbol\xi}\sigma_{\lambda_\kappa}\left(\boldsymbol\xi_*\right)=0.
\end{equation}
By \eqref{equ6104} and the formula for $b_*$, we have
\begin{equation*}
 \left(E_*E_*^T\right)^{-1/2}\mathsf B_{\lambda_\kappa}\left(\boldsymbol\xi_*\right)^Tp_*=
 \left(E_*E_*^T\right)^{-1}E_*M_{\lambda_\kappa}^{\perp}\left(\boldsymbol\xi_*\right)a_*=\frac{b_*}{4\pi\alpha_3}.
\end{equation*}
Arguing as in the proof of Lemma~\ref{lem61} on $\Xi_\kappa^\perp$, we obtain
\begin{equation*}
 \gamma_*=\int_\Omega\left(\sum_{j=1}^ka_{*,j}G_{\lambda_\kappa,\Omega}^\perp\left(x,\xi_{j,*}\right)\right)^2\,dx>0 .
\end{equation*}
We set
\begin{equation}\label{equ6108}
 \omega_*=
 \frac{\gamma_*+\left|b_*\right|^2/\left(4\pi\alpha_3\right)^2}{\left|p_*\right|^2}.
\end{equation}
Noticing that $Z$ is independent of $\varepsilon$, we deduce from \eqref{equ6105} that
\begin{equation}\label{equ6109}
 \begin{aligned}
 \partial_\varepsilon\varpi\left(0,\boldsymbol\xi_*\right)
 &=\frac{p_*^T\left(\partial_\varepsilon\mathscr S_\varepsilon\right)_*p_*}{\left|p_*\right|^2}\\
 &=\frac{a_*^T\left.\partial_\lambda M_\lambda^\perp\left(\boldsymbol\xi_*\right)\right|_{\lambda=\lambda_\kappa}a_*
     -\left|b_*\right|^2/\left(4\pi\alpha_3\right)^2}{\left|p_*\right|^2}\\
     &=-\omega_*<0 .
 \end{aligned}
\end{equation}

Let $\sigma^\sharp\left(\varepsilon\right)$ be the eigenvalue of $M_{\lambda_\kappa+\varepsilon}\left(\boldsymbol\xi_*\right)$ tending to zero. Since congruence in \eqref{equ6106} need not preserve eigenvalues, we compare $\sigma^\sharp\left(\varepsilon\right)$ with $\varpi\left(\varepsilon,\boldsymbol\xi_*\right)$. For $\boldsymbol\xi=\boldsymbol\xi_*$ and $\varepsilon>0$ small, $C_\varepsilon-\varepsilon\sigma^\sharp I$ is invertible. Eliminating the last $m_\kappa$ components of the eigenvector, we obtain
\begin{equation*}
 \det\left(Q_\lambda-\varepsilon\mathsf B_\lambda\left(C_\varepsilon-\varepsilon\sigma^\sharp I\right)^{-1}
 \mathsf B_\lambda^T-\sigma^\sharp I\right)=0.
\end{equation*}
At $\varepsilon=0$ the determinant is $\det\left(Q_{\lambda_\kappa}\left(\boldsymbol\xi_*\right)-\sigma^\sharp I\right)$, which has a simple zero at $\sigma^\sharp=0$. By the implicit function theorem, $\sigma^\sharp\left(\varepsilon\right)$ is the unique smooth root near zero and $\sigma^\sharp\left(\varepsilon\right)=\mathcal O\left(\varepsilon\right)$. Moreover, by the resolvent identity,
\begin{equation*}
 \varepsilon\mathsf B_\lambda\left[\left(C_\varepsilon-\varepsilon\sigma^\sharp I\right)^{-1}-C_\varepsilon^{-1}\right]\mathsf B_\lambda^T
 =\mathcal O\left(\varepsilon^2\left|\sigma^\sharp\right|\right).
\end{equation*}
Applying the perturbation estimate for the eigenvalues of symmetric matrices and using \eqref{equ6109}, we have
\begin{equation*}
 \sigma^\sharp\left(\varepsilon\right)=\varpi\left(\varepsilon,\boldsymbol\xi_*\right)+\mathcal O\left(\varepsilon^3\right)
 =-\frac{\gamma_*+\left|b_*\right|^2/\left(4\pi\alpha_3\right)^2}{\left|p_*\right|^2}\varepsilon
 +\mathcal O\left(\varepsilon^2\right).
\end{equation*}

Since $\mathscr S_\varepsilon$ is nondegenerate on $p_\varepsilon^\perp$ near $\left(0,\boldsymbol\xi_*\right)$, we project an eigenbasis of $\left.\mathscr S_0\left(\boldsymbol\xi_*\right)\right|_{p_*^\perp}$ onto $p_\varepsilon^\perp$ and orthogonalize it with respect to $\mathscr S_\varepsilon$. After normalization we obtain a smooth basis $P_\varepsilon$ of $p_\varepsilon^\perp$ such that
\begin{equation}\label{equ6110}
 \mathsf H:=P_\varepsilon^T\mathscr S_\varepsilon P_\varepsilon
 =\operatorname{diag}\left(\eta_1,\ldots,\eta_{k-m_\kappa-1}\right)
 \qquad\text{with}\qquad \eta_i\in\left\{-1,1\right\}.
\end{equation}
If $k=m_\kappa+1$, then $p_\varepsilon^\perp=\left\{0\right\}$ and we omit all terms involving $P_\varepsilon$ and $\bar v'$.

\medskip
In view of the factor $\varepsilon^{-1}$ in front of $q^TC_\varepsilon q$ in \eqref{equ6106}, we take $q=\varepsilon w$. For $\varpi<0$, let
\begin{equation}\label{equ6111}
 u=p_\varepsilon\bar v_1+P_\varepsilon\bar v',\qquad
 X=L_\varepsilon u+\varepsilon Ww\quad\text{and}\quad \boldsymbol r=\sqrt{-\varpi}\,X .
\end{equation}
Here $\bar v_1\in\mathbb R$, $\bar v'\in\mathbb R^{k-m_\kappa-1}$ and $w\in\mathbb R^{m_\kappa}$. Since $\mathscr S_\varepsilon p_\varepsilon=\varpi p_\varepsilon$ and $p_\varepsilon^TP_\varepsilon=0$, it follows from \eqref{equ6106} that
\begin{equation}\label{equ6112}
 \mathcal F_\lambda\left(\boldsymbol\xi,\sqrt{-\varpi}\,X\right)
 =-\varpi\left(\left(\bar v'\right)^T\mathsf H\bar v' +\varepsilon w^TC_\varepsilon w\right)+\varpi^2\Phi,
\end{equation}
where
\begin{equation*}
 \Phi=-\left|p_\varepsilon\right|^2\bar v_1^2
             +\frac{\lambda}{8}\sum_{j=1}^k X_j^4 .
\end{equation*}
We first differentiate \eqref{equ6112} in $\bar v'$ and $w$. Taking the scalar products with $\bar v'$ and $w$, respectively, we have at any critical point
\begin{equation*}
 \left(\bar v'\right)^T\mathsf H\bar v'+\varepsilon w^TC_\varepsilon w
 =\frac{\varpi}{2}\left(\bar v'\cdot D_{\bar v'}\Phi+w\cdot D_w\Phi\right).
\end{equation*}
Substituting this equality into the equation for $\boldsymbol\xi$ and dividing by $\varpi$, we see that for $\varepsilon>0$ and $\varpi<0$ the critical point equations are equivalent to
\begin{empheq}[left=\empheqlbrace]{align}
 &0=\left(2\Phi-\frac12\bar v'\cdot D_{\bar v'}\Phi
                 -\frac12 w\cdot D_w\Phi\right)D_{\boldsymbol\xi}\varpi
       +\varpi D_{\boldsymbol\xi}\Phi -\varepsilon w^T\left(D_{\boldsymbol\xi}C_\varepsilon\right)w, \label{equ6113}\\
 &0=-2\left|p_\varepsilon\right|^2\bar v_1 +\frac{\lambda}{2} \sum_{j=1}^k \left(L_\varepsilon p_\varepsilon\right)_j X_j^3 , \label{equ6114}\\
 &0=-2\mathsf H\bar v'
       +\frac{\lambda}{2}\varpi\left(L_\varepsilon P_\varepsilon\right)^T\left(X_1^3,\ldots,X_k^3\right)^T, \label{equ6115}\\
 &0=C_\varepsilon w-\frac{\lambda}{4}
                          \varpi W^T \left(X_1^3,\ldots,X_k^3\right)^T. \label{res-joint-w}
\end{empheq}
These equations are smooth also at $\varepsilon=0$. By \eqref{equ6107}, $\varpi=0$ and $D_{\boldsymbol\xi}\varpi=0$ at $\left(0,\boldsymbol\xi_*\right)$. Since $\mathsf H$ is invertible and $C_0\left(\boldsymbol\xi_*\right)=E_*E_*^T>0$, we deduce from \eqref{equ6115} and \eqref{res-joint-w} that $\bar v_*'=0$ and $w_*=0$. Thus, $X=\bar v_{1,*}a_*$ and \eqref{equ6114} becomes
\begin{equation}\label{equ6116}
 -2\left|p_*\right|^2\bar v_{1,*}
 +\frac{\lambda_\kappa}{2}
   \left(\sum_{j=1}^k a_{*,j}^4\right)\bar v_{1,*}^3=0 .
\end{equation}
Since $\left|a_*\right|=\left|p_*\right|$, the solution with all $X_j>0$ is given by
\begin{equation}\label{equ6117}
 \bar v_{1,*}=\frac{2\left|a_*\right|}{\sqrt{\lambda_\kappa\sum_{j=1}^k a_{*,j}^4}},
 \qquad \bar v_*'=0\quad\text{and}\quad w_*=0 .
\end{equation}
By \eqref{equ6116}, $2\Phi_*=-\left|p_*\right|^2\bar v_{1,*}^2\ne0$. Ordering the equations and the variables as $\left(\boldsymbol\xi,\bar v',w,\bar v_1\right)$, we obtain at this solution a block triangular Jacobian with diagonal blocks
\begin{equation*}
 2\Phi_*D_{\boldsymbol\xi}^2\sigma_{\lambda_\kappa}\left(\boldsymbol\xi_*\right),\qquad
 -2\mathsf H,\qquad E_*E_*^T
 \quad\text{and}\quad 4\left|p_*\right|^2 .
\end{equation*}
By the assumptions in Theorem~\ref{thm2}, each of these blocks is invertible.

We now solve \eqref{red2}. To estimate $\phi_\varepsilon$ we first determine $\boldsymbol\tau$ in terms of the projection of $A_\varepsilon$ onto $\operatorname{Im}E^T$. With $X$ as in \eqref{equ6111}, let
\begin{equation*}
 \boldsymbol\zeta=\frac{W^TA_\varepsilon}{\sqrt{-\varpi}}.
\end{equation*}
Since $W^TE^T=\left(EE^T\right)^{1/2}$, it follows from \eqref{A-res} that
\begin{equation}\label{eq:sec5tau}
 \frac{\boldsymbol\tau}{\sqrt{-\varpi}}=\left(EE^T\right)^{-1/2}\left(\boldsymbol\zeta+4\pi\alpha_3 W^TM_\lambda^\perp X\right).
\end{equation}
For $0<\iota<1/4$, we consider the set
\begin{equation*}
 \mathcal B =\left\{\left(\boldsymbol\xi,\bar v,w,\boldsymbol\zeta\right)\mid
   \left|\left(\boldsymbol\xi-\boldsymbol\xi_*,\bar v',w,\boldsymbol\zeta\right)\right|<\varepsilon^{\frac34}
   \quad\text{and}\quad \left|\bar v_1-\bar v_{1,*}\right|<\varepsilon^{\frac14}\right\}.
\end{equation*}
By \eqref{equ6107}, \eqref{equ6109} and Taylor's formula, we have $\varpi\left(\varepsilon,\boldsymbol\xi\right)=-\omega_*\varepsilon+\mathcal O\left(\varepsilon^{3/2}\right)$ uniformly on $\overline{\mathcal B}$. Thus, $\sqrt{-\varpi}\sim\sqrt\varepsilon$. Since $X\to\bar v_{1,*}a_*>0$ and $\boldsymbol\tau/\sqrt{-\varpi}\to\bar v_{1,*}b_*$ uniformly on this set, the parameters satisfy \eqref{tau+mu}. By $Z^TE^T=0$ and \eqref{equ6104}--\eqref{equ6105}, we obtain
\begin{equation}\label{res-bg}
 \frac{A_\varepsilon}{\sqrt{-\varpi}}  =-4\pi\alpha_3 Z \left(\mathscr S_\varepsilon u
   +\varepsilon\mathsf B_\lambda w\right)+W\boldsymbol\zeta .
\end{equation}
Since $\mathscr S_\varepsilon p_\varepsilon=\varpi p_\varepsilon$, we deduce from \eqref{res-bg}, Lemma~\ref{errore} and Propositions~\ref{lininv} and~\ref{fixedpoint} that
\begin{equation*}
 \frac{\left|A_\varepsilon\right|}{\sqrt\varepsilon}\lesssim\varepsilon+\left|\bar v'\right|+\left|\boldsymbol\zeta\right|
 \quad\text{and}\quad
 \left\|\phi_\varepsilon\right\|\lesssim\varepsilon\left(\varepsilon+\left|\bar v'\right|+\left|\boldsymbol\zeta\right|\right).
\end{equation*}
As $\left|\bar v'\right|+\left|\boldsymbol\zeta\right|\leq2\varepsilon^{3/4}$ on $\overline{\mathcal B}$, the terms involving $\phi_\varepsilon$ in the equations for the centers are bounded by $C\varepsilon^{5/2}$. Thus, the remainders in the first two equations of \eqref{red2} are, respectively,
\begin{equation*}
 \mathcal O\left(\varepsilon^{2-\iota}+\varepsilon\left|\bar v'\right|+\varepsilon\left|\boldsymbol\zeta\right|\right)
 \quad\text{and}\quad \mathcal O\left(\varepsilon^{2-\iota}\right).
\end{equation*}

Consider first the last equation of \eqref{red2}. Since
\begin{equation*}
 \frac{\left|\sum_{j=1}^k\mu_j e_{\kappa,\ell}\left(\xi_j\right)A_{\varepsilon,j}\right|}{\varepsilon\sqrt{-\varpi}}
 \lesssim\frac{\left|A_\varepsilon\right|}{\sqrt{-\varpi}}\lesssim\varepsilon+\left|\bar v'\right|+\left|\boldsymbol\zeta\right|,
\end{equation*}
dividing by $\varepsilon\sqrt{-\varpi}$, we obtain
\begin{equation*}
 0=\frac{\boldsymbol\tau}{\sqrt{-\varpi}}+\frac{4\pi\alpha_3}{\varepsilon}EX
 +\mathcal O\left(\varepsilon\left|\log\varepsilon\right|+\left|\bar v'\right|+\left|\boldsymbol\zeta\right|\right).
\end{equation*}
By \eqref{Wu03}, \eqref{equ6111}, \eqref{eq:sec5tau} and $W^TM_\lambda L_\varepsilon=0$, we have
\begin{equation*}
 \left(EE^T\right)^{1/2}\left(\frac{\boldsymbol\tau}{\sqrt{-\varpi}}+\frac{4\pi\alpha_3}{\varepsilon}EX\right)
 =\boldsymbol\zeta+4\pi\alpha_3 W^TM_\lambda X
 =\boldsymbol\zeta+4\pi\alpha_3 C_\varepsilon w.
\end{equation*}
Since $EE^T$ is uniformly positive definite, the expression in parentheses is bounded on $\overline{\mathcal B}$. Noticing that $C_\varepsilon-E_*E_*^T=\mathcal O\left(\varepsilon^{3/4}\right)$, we have
\begin{equation*}
 0=4\pi\alpha_3E_*E_*^Tw+\mathcal O\left(\varepsilon^{1-\iota}+\left|\bar v'\right|+\left|\boldsymbol\zeta\right|\right).
\end{equation*}

Next, multiplying the $n$-th scale equation by $r_n/\left(2\pi\alpha_3\sqrt{-\varpi}\right)$, we obtain
\begin{equation*}
 \begin{aligned}
 0&=-\frac{A_\varepsilon}{\sqrt{-\varpi}}-\pi\alpha_3\lambda\varpi\left(X_1^3,\ldots,X_k^3\right)^T\\
 &\quad-\frac{\varepsilon}{\lambda_\kappa}E^T\left(\frac{\boldsymbol\tau}{\sqrt{-\varpi}}+\frac{4\pi\alpha_3}{\varepsilon}EX\right)
 +\mathcal O\left(\varepsilon^{2-\iota}+\varepsilon\left|\bar v'\right|+\varepsilon\left|\boldsymbol\zeta\right|\right).
 \end{aligned}
\end{equation*}
Multiplication by $W^T$ gives $\boldsymbol\zeta+\mathcal O\left(\varepsilon\right)=0$. By \eqref{res-bg}, multiplying by $Z^T/\left(4\pi\alpha_3\right)$, we have
\begin{equation*}
 \begin{aligned}
 0&=\mathscr S_\varepsilon u+\varepsilon\mathsf B_\lambda w
     -\frac{\lambda}{4}\varpi Z^T\left(X_1^3,\ldots,X_k^3\right)^T\\
 &\quad+\mathcal O\left(\varepsilon^{2-\iota}+\varepsilon\left|\bar v'\right|+\varepsilon\left|\boldsymbol\zeta\right|\right).
 \end{aligned}
\end{equation*}
The components along $P_\varepsilon$ and $p_\varepsilon$, after division of the latter by $-\varpi\left|p_\varepsilon\right|^2$, satisfy
\begin{equation*}
 0=\mathsf H\bar v'+\mathcal O\left(\varepsilon\right)
\end{equation*}
and
\begin{equation*}
 0=-\bar v_1+\frac{\lambda}{4\left|p_\varepsilon\right|^2}\sum_{j=1}^k\left(Zp_\varepsilon\right)_j X_j^3
 +\mathcal O\left(\varepsilon^{1-\iota}+\left|\bar v'\right|+\left|\boldsymbol\zeta\right|+\left|w\right|\right).
\end{equation*}
Here we have used $\varepsilon/\left|\varpi\right|\lesssim1$. By \eqref{equ6116} and \eqref{equ6117}, the derivative of the limiting scalar equation at $\bar v_{1,*}$ is $2$. Since $\left|\bar v_1-\bar v_{1,*}\right|^2\leq\varepsilon^{1/2}$, the second equation becomes $2\left(\bar v_1-\bar v_{1,*}\right)+\mathcal O\left(\varepsilon^{1/2}\right)=0$.

Finally, for $\partial=\partial_{\xi_{n,h}}$, dividing the position equations by $-8\sqrt3\pi^2\varpi$ and using the boundedness of $\boldsymbol\tau/\sqrt{-\varpi}+4\pi\alpha_3 EX/\varepsilon$, we obtain
\begin{equation*}
 0=X^T\left(\partial M_\lambda^\perp\right)X
   -\frac{1}{2\pi\alpha_3}\frac{\boldsymbol\tau^T}{\sqrt{-\varpi}}
            \left(\partial E\right)X+\mathcal O\left(\varepsilon^{1-\iota}\right).
\end{equation*}
To identify the term involving $\partial E$, we recall that $\ker E$ depends on $\boldsymbol\xi$. For $\boldsymbol\xi$ near $\boldsymbol\xi_*$, let
\begin{equation*}
 a_{\lambda_\kappa}\left(\boldsymbol\xi\right)=Zp_0\left(\boldsymbol\xi\right)\quad\text{and}\quad
 b_{\lambda_\kappa}\left(\boldsymbol\xi\right)=4\pi\alpha_3\left(EE^T\right)^{-1}EM_{\lambda_\kappa}^\perp a_{\lambda_\kappa}\left(\boldsymbol\xi\right).
\end{equation*}
Since $Z^TM_{\lambda_\kappa}^\perp Zp_0=\sigma_{\lambda_\kappa}p_0$, we have
\begin{equation*}
 M_{\lambda_\kappa}^\perp a_{\lambda_\kappa}
 =\sigma_{\lambda_\kappa} a_{\lambda_\kappa}+\frac1{4\pi\alpha_3}E^Tb_{\lambda_\kappa}.
\end{equation*}
Differentiating $a_{\lambda_\kappa}^TM_{\lambda_\kappa}^\perp a_{\lambda_\kappa}=\sigma_{\lambda_\kappa}\left|a_{\lambda_\kappa}\right|^2$ and using $E\partial a_{\lambda_\kappa}=-\left(\partial E\right)a_{\lambda_\kappa}$, we obtain
\begin{equation*}
 \left|p_0\right|^2\partial\sigma_{\lambda_\kappa}
 =a_{\lambda_\kappa}^T\left(\partial M_{\lambda_\kappa}^\perp\right)a_{\lambda_\kappa}
 -\frac{1}{2\pi\alpha_3}b_{\lambda_\kappa}^T\left(\partial E\right)a_{\lambda_\kappa} .
\end{equation*}
By \eqref{equ6111} and \eqref{eq:sec5tau},
\begin{samepage}
\begin{equation*}
 X=\bar v_1a_{\lambda_\kappa}\left(\boldsymbol\xi\right)+\mathcal O\left(\varepsilon+\left|\bar v'\right|\right)
\end{equation*}
and
\begin{equation*}
 \frac{\boldsymbol\tau}{\sqrt{-\varpi}}=\bar v_1b_{\lambda_\kappa}\left(\boldsymbol\xi\right)+\mathcal O\left(\varepsilon+\left|\bar v'\right|+\left|\boldsymbol\zeta\right|\right).
\end{equation*}
\end{samepage}
Thus, the position equations become
\begin{equation*}
 0=\bar v_1^2\left|p_0\right|^2D_{\boldsymbol\xi}\sigma_{\lambda_\kappa}
 +\mathcal O\left(\varepsilon^{1-\iota}+\left|\bar v'\right|+\left|\boldsymbol\zeta\right|\right).
\end{equation*}
Recalling that $D_{\boldsymbol\xi}\sigma_{\lambda_\kappa}\left(\boldsymbol\xi_*\right)=0$ and $\left|\bar v_1-\bar v_{1,*}\right|\left|\boldsymbol\xi-\boldsymbol\xi_*\right|\leq\varepsilon$ on $\overline{\mathcal B}$, by Taylor's formula, we can write \eqref{red2} as
\begin{equation}\label{res-full-expansion}
 \left\{\begin{aligned}
  &0=\mathsf H\bar v'+\mathcal O\left(\varepsilon\right),\\
  &0=\boldsymbol\zeta+\mathcal O\left(\varepsilon\right),\\
  &0=4\pi\alpha_3E_*E_*^Tw+ \mathcal O \left(\varepsilon^{1-\iota}+\left|\bar v'\right|+\left|\boldsymbol\zeta\right|\right),\\
  &0=\bar v_{1,*}^2\left|p_*\right|^2D_{\boldsymbol\xi}^2\sigma_{\lambda_\kappa}\left(\boldsymbol\xi_*\right)  \left(\boldsymbol\xi-\boldsymbol\xi_*\right)\\
 &\qquad       +\mathcal O \left(\varepsilon^{1-\iota}+\left|\bar v'\right|+\left|\boldsymbol\zeta\right|\right),\\
  &0=2\left(\bar v_1-\bar v_{1,*}\right)+\mathcal O\left(\varepsilon^{1/2}\right).
 \end{aligned}\right.
\end{equation}
As in the proof of Theorem~\ref{thm1}$\left(i\right)$, we multiply the remainders in \eqref{res-full-expansion} by $t\in\left[0,1\right]$. If the resulting system has a solution in $\overline{\mathcal B}$, then $\left|\bar v'\right|+\left|\boldsymbol\zeta\right|=\mathcal O\left(\varepsilon\right)$ by the first two equations. Since $E_*E_*^T$ and $D_{\boldsymbol\xi}^2\sigma_{\lambda_\kappa}\left(\boldsymbol\xi_*\right)$ are invertible, it follows from the remaining equations that
\begin{equation*}
 \left|\left(\boldsymbol\xi-\boldsymbol\xi_*,\bar v',w,\boldsymbol\zeta\right)\right|  =\mathcal O\left(\varepsilon^{1-\iota}\right)=o\left(\varepsilon^{\frac34}\right)
 \quad\text{and}\quad
 \left|\bar v_1-\bar v_{1,*}\right|=\mathcal O\left(\varepsilon^{\frac12}\right)=o\left(\varepsilon^{\frac14}\right).
\end{equation*}
Thus, for every $t\in\left[0,1\right]$ there is no solution on $\partial\mathcal B$. By homotopy invariance, the Brouwer degree in $\mathcal B$ is that of the invertible linear part and hence is nonzero. It follows that \eqref{red2} has a solution in $\mathcal B$ and all the Lagrange multipliers vanish by Lemma~\ref{cs}.

For this solution, by \eqref{equ6111} and \eqref{eq:sec5tau}, we have
\begin{equation*}
 X=\bar v_{1,*}a_*+\mathcal O\left(\varepsilon^{1/2}\right)
 \quad\text{and}\quad
 \frac{\boldsymbol\tau}{\sqrt{-\varpi}}=\bar v_{1,*}b_*+\mathcal O\left(\varepsilon^{1/2}\right).
\end{equation*}
By \eqref{equ6108} and \eqref{equ6117}, $\sqrt{\omega_*}\,\bar v_{1,*}=\varsigma_{\lambda_\kappa}\left(\boldsymbol\xi_*\right)$. Recalling that $\mu_j=-\varpi X_j^2$ and $\varpi=-\omega_*\varepsilon+\mathcal O\left(\varepsilon^{3/2}\right)$, we obtain \eqref{Wu01}, namely,
\begin{equation*}
 \mu_j=\varepsilon \varsigma_{\lambda_\kappa}\left(\boldsymbol\xi_*\right)^2 a_{\lambda_\kappa,j}\left(\boldsymbol\xi_*\right)^2+\mathcal O\left(\varepsilon^{3/2}\right)
\end{equation*}
and
\begin{equation*}
 \boldsymbol\tau=\varepsilon^{1/2}\varsigma_{\lambda_\kappa}\left(\boldsymbol\xi_*\right)b_{\lambda_\kappa}\left(\boldsymbol\xi_*\right)+\mathcal O\left(\varepsilon\right).
\end{equation*}
As in the proof of Theorem~\ref{thm1}, the solution $u_\varepsilon$ of \eqref{bn} changes sign since $\lambda>\lambda_\kappa>\lambda_1$. This proves Theorem~\ref{thm2}.
\end{proof}

\begin{remark}
If $\operatorname{rank}E\left(\boldsymbol\xi_*\right)<\min\left\{m_\kappa,k\right\}$, then $E_*E_*^T$ is singular and the dimension of $\ker E\left(\boldsymbol\xi\right)$ may vary near $\boldsymbol\xi_*$. In particular, the construction of $W$ in the proof of Theorem~\ref{thm2} is no longer available.

For instance, if $k=m_\kappa=1$, the cancellation condition at the limiting point $P$ reads $e_{\kappa,1}\left(P\right)=0$. Suppose that $\nabla e_{\kappa,1}\left(P\right)\ne0$. Then $\mathcal N_\kappa=\left\{e_{\kappa,1}=0\right\}$ is a smooth surface near $P$. By \eqref{equ6099}, $\varepsilon\tau_1+4\pi\alpha_3 r_1e_{\kappa,1}\left(\xi_1\right)=0$ at a critical point of \eqref{res-energy}. Passing to the limit in the equations for the scale and the center, we obtain $g_{\lambda_\kappa,\Omega}^\perp\left(P\right)=0$ and
\begin{equation*}
 \nabla g_{\lambda_\kappa,\Omega}^\perp\left(P\right)
 =\frac{\tau_{1,0}}{2\pi\alpha_3\sqrt{\mu_{1,0}}}\nabla e_{\kappa,1}\left(P\right).
\end{equation*}
In particular, under \eqref{tau+mu}, a necessary condition for the limiting equations is
\begin{equation}\label{res-assumption}
  g_{\lambda_\kappa,\Omega}^{\perp}\left(P\right)=0\quad\text{and}\quad
 \nabla_{\mathcal N_\kappa}g_{\lambda_\kappa,\Omega}^{\perp}\left(P\right)=0.
\end{equation}
Even if the restriction of $g_{\lambda_\kappa,\Omega}^\perp$ to $\mathcal N_\kappa$ has a nondegenerate critical point, its critical value need not be zero. Once the domain is fixed, we cannot vary the eigenvalue $\lambda_\kappa$ to make this value zero.

For $k\geq2$, we shall use the interaction of the bubbles in Section~\ref{sec:res-holes} to obtain a negative eigenvalue of the restricted matrix and then remove small balls to make it zero. For $k=1$ there is no such interaction. Moreover, when $\lambda_\kappa$ is simple, a single nonzero entry of $E\left(\boldsymbol P^0\right)$ suffices to preserve full row rank under small perturbations. To preserve rank zero, however, we need
\begin{equation*}
 e_{\kappa,s}\left(\xi_{j,s}\right)=0\quad\text{for}\quad 1\leq j\leq k,
\end{equation*}
where $e_{\kappa,s}$ is the eigenfunction on the perforated domain. Even if all the initial points lie on the nodal surface of $e_{\kappa,1}$, the centers determined by the scale and position equations need not belong to the nodal surface of $e_{\kappa,s}$. These $k$ additional conditions do not follow from the argument in Section~\ref{sec:res-holes}.
\end{remark}

\section{Nonresonant concentration on perforated domains}\label{sec:nonres-holes}
\subsection{One hole and the Robin function}
Suppose first that $P$ is a regular zero of $g_{\lambda_*,\Omega}$. For $x=P+\eta z$, the linear term in the expansion of $g_{\lambda_*,\Omega}\left(x\right)$ is $\eta\nabla g_{\lambda_*,\Omega}\left(P\right)\cdot z$. On removing $B_\delta\left(P\right)$, we have a further term of order $\delta/\eta^2$ for $z\ne0$ and $\delta=o\left(\eta\right)$. Taking $\eta=\delta^{1/3}$ and varying $\lambda$ by the same order, we obtain the following result.

\begin{lemma}\label{saddle-point}
Suppose that $\lambda_*\notin\sigma\left(-\Delta_\Omega\right)$ and $P\in\Omega$ satisfies
\begin{equation*}
 g_{\lambda_*,\Omega}\left(P\right)=0\quad\text{and}\quad p:=\nabla g_{\lambda_*,\Omega}\left(P\right)\ne0.
\end{equation*}
For every sufficiently small $\delta>0$, there exist $\lambda_\delta\notin\sigma\left(-\Delta_{\Omega_{\delta,P}}\right)$ and $\xi_\delta\in\Omega_{\delta,P}=\Omega\setminus\overline{B_\delta\left(P\right)}$ such that
\begin{equation*}
 g_{\lambda_\delta,\Omega_{\delta,P}}\left(\xi_\delta\right)=0\quad\text{and}\quad
 \nabla g_{\lambda_\delta,\Omega_{\delta,P}}\left(\xi_\delta\right)=0.
\end{equation*}
Moreover, with $\eta=\delta^{1/3}$, we have
\begin{equation*}
 \xi_\delta=P+\eta z_*+\mathcal O\left(\eta^2\right)\quad\text{and}\quad
 \lambda_\delta=\lambda_*+\eta\ell_*+\mathcal O\left(\eta^2\right),
\end{equation*}
where
\begin{equation*}
 \varrho_*=\left(2\pi\left|p\right|\right)^{-1/3},\qquad z_*=\varrho_*\frac p{\left|p\right|}
 \quad\text{and}\quad \ell_*=-\frac{3\left|p\right|\varrho_*}{2c_*}
\end{equation*}
with $c_*=\left.\partial_\lambda g_{\lambda,\Omega}\left(P\right)\right|_{\lambda=\lambda_*}
=-\int_\Omega G_{\lambda_*,\Omega}\left(P,y\right)^2\,dy<0$.
The Hessian of $g_{\lambda_\delta,\Omega_{\delta,P}}$ at $\xi_\delta$ has one positive and two negative eigenvalues.
\end{lemma}

\begin{proof}
Let $I$ be a compact interval containing $\lambda_*$ in its interior and disjoint from $\sigma\left(-\Delta_\Omega\right)$.
By Lemma~\ref{B1}$\left(i\right)$, $I\cap\sigma\left(-\Delta_{\Omega_{\delta,P}}\right)=\varnothing$ for $\delta>0$ sufficiently small.
For $\left|\ell\right|\leq M$ and $z$ in a compact set $K\subset\mathbb R^3\setminus\left\{0\right\}$, we set $\lambda=\lambda_*+\eta\ell$ and $x=P+\eta z$.
Since $\delta/\eta=\eta^2\to0$, we have $\lambda\in I$, $x\in\Omega_{\delta,P}$ and $d_{\delta,P}\left(x\right)\sim\eta$ uniformly in $\ell$ and $z$ for small $\delta$.
By Lemma~\ref{lemB2}, we obtain
\begin{equation*}
\begin{aligned}
 \mathcal E_\delta\left(\ell,z\right)
 &:=\eta^{-1}g_{\lambda_*+\eta\ell,\Omega_{\delta,P}}\left(P+\eta z\right)\\
 &=\eta^{-1}g_{\lambda_*+\eta\ell,\Omega}\left(P+\eta z\right)
   +\frac{\delta/\eta^3}{4\pi\left(\left|z\right|^2-\left(\delta/\eta\right)^2\right)}
   +\eta^{-1}\vartheta_{\lambda_*+\eta\ell,\delta,P}\left(P+\eta z\right).
\end{aligned}
\end{equation*}
Recalling that $g_{\lambda_*,\Omega}\left(P\right)=0$ and using Taylor's formula, we have
\begin{equation*}
 \eta^{-1}g_{\lambda_*+\eta\ell,\Omega}\left(P+\eta z\right)
 =c_*\ell+p\cdot z+S_\eta\left(\ell,z\right)
\end{equation*}
with $\left\|S_\eta\left(\ell,\cdot\right)\right\|_{C^2\left(K\right)}+\left\|\partial_\ell S_\eta\left(\ell,\cdot\right)\right\|_{C^1\left(K\right)}\lesssim\eta$.
On the other hand, by $\delta=\eta^3$,
\begin{equation*}
 \frac{\delta/\eta^3}{4\pi\left(\left|z\right|^2-\left(\delta/\eta\right)^2\right)}
 =\frac{1}{4\pi\left(\left|z\right|^2-\eta^4\right)}
 =\frac{1}{4\pi\left|z\right|^2}+\mathcal O\left(\eta^4\right)
 \quad\text{in }C^2\left(K\right).
\end{equation*}
Applying Lemma~\ref{lemB2} with $\nabla_z=\eta\nabla_x$ and $\partial_\ell=\eta\partial_\lambda$, we obtain
\begin{equation*}
 \left\|\eta^{-1}\vartheta_{\lambda_*+\eta\ell,\delta,P}\left(P+\eta\,\cdot\right)\right\|_{C^2\left(K\right)}
 \lesssim\delta/\eta^2=\eta
\end{equation*}
and
\begin{equation*}
 \left\|\partial_\ell\left[\eta^{-1}\vartheta_{\lambda_*+\eta\ell,\delta,P}\left(P+\eta\,\cdot\right)\right]\right\|_{C^1\left(K\right)}
 \lesssim\delta/\eta=\eta^2.
\end{equation*}
Let
\begin{equation*}
 \mathcal E_0\left(\ell,z\right)=c_*\ell+p\cdot z+\frac{1}{4\pi\left|z\right|^2}.
\end{equation*}
Combining the above estimates, we have, uniformly for $\left|\ell\right|\leq M$,
\begin{equation*}
 \left\|\mathcal E_\delta-\mathcal E_0\right\|_{C^2\left(K\right)}
 +\left\|\partial_\ell\left(\mathcal E_\delta-\mathcal E_0\right)\right\|_{C^1\left(K\right)}
 \lesssim\eta.
\end{equation*}

Clearly, $\nabla_z\mathcal E_0=p-z/\left(2\pi\left|z\right|^4\right)=0$ if and only if $z=z_*=\varrho_*p/\left|p\right|$.
Since $1/\left(4\pi \varrho_*^2\right)=\left|p\right|\varrho_*/2$, we obtain
\begin{equation*}
 \mathcal E_0\left(\ell,z_*\right)=c_*\ell+\frac32\left|p\right|\varrho_*=0
 \quad\text{if and only if}\quad \ell=\ell_*.
\end{equation*}
Differentiating once more in $z$, we have
\begin{equation}\label{saddle-hessian}
 D_z^2\mathcal E_0\left(\ell_*,z_*\right)
 =\frac{1}{2\pi \varrho_*^4}\left(4\frac{pp^T}{\left|p\right|^2}-I_3\right).
\end{equation}
The eigenvalues of this matrix are $3/\left(2\pi\varrho_*^4\right)$ on $\mathbb R p$ and $-1/\left(2\pi\varrho_*^4\right)$ on $p^\perp$.

We now take $M>\left|\ell_*\right|$ and $K$ to be a closed ball centered at $z_*$ with $0\notin K$.
Setting $\mathcal G_\delta=\left(\mathcal E_\delta,\nabla_z\mathcal E_\delta\right)$ for $\delta\geq0$, we have $\left\|\mathcal G_\delta-\mathcal G_0\right\|_{C^1\left(\left[-M,M\right]\times K\right)}\lesssim\eta$.
Since
\begin{equation*}
 \mathcal G_0\left(\ell_*,z_*\right)=0\quad\text{and}\quad
 D\mathcal G_0\left(\ell_*,z_*\right)=
 \begin{pmatrix}c_*&0\\0&D_z^2\mathcal E_0\left(\ell_*,z_*\right)\end{pmatrix}
\end{equation*}
with $c_*<0$, it follows from \eqref{saddle-hessian} and the implicit function theorem, with $\mathcal G_\delta-\mathcal G_0$ as the parameter in $C^1$, that $\mathcal G_\delta$ has a zero $\left(\ell_\delta,z_\delta\right)$ near $\left(\ell_*,z_*\right)$ for $\delta>0$ sufficiently small.
Moreover, by the inverse function theorem applied to $\mathcal G_0$,
\begin{equation*}
 \left|\ell_\delta-\ell_*\right|+\left|z_\delta-z_*\right|
 \lesssim\left|\mathcal G_0\left(\ell_\delta,z_\delta\right)\right|
 =\left|\left(\mathcal G_0-\mathcal G_\delta\right)\left(\ell_\delta,z_\delta\right)\right|
 \lesssim\eta.
\end{equation*}
Taking $\xi_\delta=P+\eta z_\delta$ and $\lambda_\delta=\lambda_*+\eta\ell_\delta$, we obtain the desired expansions.
Since $\eta D_x^2g_{\lambda_\delta,\Omega_{\delta,P}}\left(\xi_\delta\right)=D_z^2\mathcal E_\delta\left(\ell_\delta,z_\delta\right)\to D_z^2\mathcal E_0\left(\ell_*,z_*\right)$,
the last assertion follows from \eqref{saddle-hessian}.
\end{proof}

If $\nabla g_{\lambda_*,\Omega}\left(P\right)=0$, the term $p\cdot z$ in $\mathcal E_0$ vanishes and $\nabla_z\mathcal E_0\ne0$ for every $z\ne0$.
We first perturb $\lambda_*$ to obtain a regular zero near $P$.

\begin{lemma}\label{move-hole}
Let $\Omega\subset\mathbb R^3$ be a smooth bounded connected domain.
Suppose that $\lambda_*\notin\sigma\left(-\Delta_\Omega\right)$ and $P\in\Omega$ satisfies $g_{\lambda_*,\Omega}\left(P\right)=0$ and $\nabla_x g_{\lambda_*,\Omega}\left(P\right)=0$.
There exist an integer $m\geq2$, a homogeneous polynomial $\mathcal P_m$ of degree $m$, a unit vector $\omega\in\mathbb S^2$ with $\mathcal P_m\left(\omega\right)\ne0$ and $t_0>0$ such that for every $0<t<t_0$, there is a $\bar\lambda\left(t\right)\notin\sigma\left(-\Delta_\Omega\right)$ for which $Q\left(t\right)=P+t\omega$ satisfies
\begin{equation*}
 g_{\bar\lambda\left(t\right),\Omega}\left(Q\left(t\right)\right)=0\quad\text{and}\quad
 \nabla_xg_{\bar\lambda\left(t\right),\Omega}\left(Q\left(t\right)\right)\ne0.
\end{equation*}
Moreover, as $t\to0^+$, we have
\begin{equation*}
 \bar\lambda\left(t\right)-\lambda_*=-\frac{\mathcal P_m\left(\omega\right)}{c_*}t^m+\mathcal O\left(t^{m+1}\right)
\end{equation*}
and
\begin{equation*}
 \nabla_xg_{\bar\lambda\left(t\right),\Omega}\left(Q\left(t\right)\right)=t^{m-1}\nabla\mathcal P_m\left(\omega\right)+\mathcal O\left(t^m\right),
\end{equation*}
where $c_*=\left.\partial_\lambda g_{\lambda,\Omega}\left(P\right)\right|_{\lambda=\lambda_*}
=-\int_\Omega G_{\lambda_*,\Omega}\left(P,y\right)^2\,dy<0$.
\end{lemma}

\begin{proof}
Arguing as in the proof of Lemma~\ref{lemA2}, with the sum over the eigenspace omitted, we see that $g_{\lambda_*,\Omega}$ is real analytic in $\Omega$.
Since $g_{\lambda_*,\Omega}$ tends to $+\infty$ at $\partial\Omega$ and $\Omega$ is connected, it cannot vanish to infinite order at $P$.
We denote by $m\geq2$ the least order of a nonzero derivative at $P$ and by
\begin{equation*}
 \mathcal P_m\left(h\right)=\sum_{\left|\alpha\right|=m}\frac{D^\alpha g_{\lambda_*,\Omega}\left(P\right)}{\alpha!}h^\alpha
\end{equation*}
the corresponding homogeneous polynomial.
Taking $\omega\in\mathbb S^2$ such that $\mathcal P_m\left(\omega\right)\ne0$, we have by Euler's identity
\begin{equation}\label{equ7001}
 \omega\cdot\nabla\mathcal P_m\left(\omega\right)=m\mathcal P_m\left(\omega\right)\ne0.
\end{equation}
Expanding at $P$ along $Q\left(t\right)=P+t\omega$, we obtain
\begin{equation}\label{equ7002}
 g_{\lambda_*,\Omega}\left(Q\left(t\right)\right)=t^m\mathcal P_m\left(\omega\right)+\mathcal O\left(t^{m+1}\right)
\end{equation}
and
\begin{equation}\label{equ7003}
 \nabla_xg_{\lambda_*,\Omega}\left(Q\left(t\right)\right)=t^{m-1}\nabla\mathcal P_m\left(\omega\right)+\mathcal O\left(t^m\right).
\end{equation}
In view of $g_{\lambda_*,\Omega}\left(P\right)=0$ and $\left.\partial_\lambda g_{\lambda,\Omega}\left(P\right)\right|_{\lambda=\lambda_*}=c_*<0$, by the implicit function theorem there exists a smooth function $\bar\lambda\left(t\right)$ such that $\bar\lambda\left(0\right)=\lambda_*$ and
\begin{equation*}
 g_{\bar\lambda\left(t\right),\Omega}\left(Q\left(t\right)\right)=0
\end{equation*}
for $\left|t\right|<t_0$, where $t_0>0$ is so small that $\bar\lambda\left(t\right)\notin\sigma\left(-\Delta_\Omega\right)$. Applying the mean value theorem in $\lambda$ and using $\bar\lambda\left(t\right)-\lambda_*=\mathcal O\left(t\right)$ and \eqref{equ7002}, we have
\begin{equation*}
\begin{aligned}
 0&=g_{\lambda_*,\Omega}\left(Q\left(t\right)\right)
   +\left(\bar\lambda\left(t\right)-\lambda_*\right)\left(c_*+\mathcal O\left(t\right)\right)\\
 &=t^m\mathcal P_m\left(\omega\right)+\mathcal O\left(t^{m+1}\right)
   +\left(\bar\lambda\left(t\right)-\lambda_*\right)\left(c_*+\mathcal O\left(t\right)\right).
\end{aligned}
\end{equation*}
Hence,
\begin{equation}\label{equ7004}
 \bar\lambda\left(t\right)-\lambda_*=-\frac{\mathcal P_m\left(\omega\right)}{c_*}t^m+\mathcal O\left(t^{m+1}\right).
\end{equation}
In particular, $\bar\lambda\left(t\right)\ne\lambda_*$ for $0<t<t_0$ after decreasing $t_0$ if necessary.
By \eqref{equ7003} and \eqref{equ7004}, we obtain
\begin{equation*}
 \begin{aligned}
 \nabla_xg_{\bar\lambda\left(t\right),\Omega}\left(Q\left(t\right)\right)
 &=\nabla_xg_{\lambda_*,\Omega}\left(Q\left(t\right)\right)+\mathcal O\left(\left|\bar\lambda\left(t\right)-\lambda_*\right|\right)\\
 &=t^{m-1}\nabla\mathcal P_m\left(\omega\right)+\mathcal O\left(t^m\right).
 \end{aligned}
\end{equation*}
It follows from \eqref{equ7001} that $\left|\nabla_xg_{\bar\lambda\left(t\right),\Omega}\left(Q\left(t\right)\right)\right|\geq t^{m-1}\left|\nabla\mathcal P_m\left(\omega\right)\right|/2>0$ for all sufficiently small $t>0$, as required.
\end{proof}

\begin{proof}[Proof of Corollary~\ref{corollary1}]
If $\nabla g_{\lambda_*,\Omega}\left(P\right)\ne0$, we take $Q=P$ and $\bar\lambda=\lambda_*$. Otherwise, by Lemma~\ref{move-hole}, we can fix $t>0$ so small that $Q=Q\left(t\right)\in U\setminus\left\{P\right\}$ and $\bar\lambda=\bar\lambda\left(t\right)\in I$. In both cases, $Q$ is a regular zero of $g_{\bar\lambda,\Omega}$.
Applying Lemma~\ref{saddle-point} at $\left(\bar\lambda,Q\right)$, we obtain
\begin{equation*}
 \lambda_\delta=\bar\lambda+\mathcal O\left(\delta^{1/3}\right)
 \quad\text{and}\quad \xi_\delta=Q+\mathcal O\left(\delta^{1/3}\right)
\end{equation*}
such that $\xi_\delta$ is a nondegenerate critical point of $g_{\lambda_\delta,\Omega_{\delta,Q}}$ at level zero.
Since the local degree of $\nabla g_{\lambda_\delta,\Omega_{\delta,Q}}$ at $\xi_\delta$ is nonzero, $\left\{\xi_\delta\right\}$ is $C^1$-stable. By Lemma~\ref{B1}, $\lambda_\delta\notin\sigma\left(-\Delta_{\Omega_{\delta,Q}}\right)$ and $\lambda_1\left[\Omega_{\delta,Q}\right]\to\lambda_1\left[\Omega\right]<\bar\lambda$. Fixing $\delta>0$ sufficiently small and applying Theorem~\ref{thm1}$\left(ii\right)$, we obtain a family of solutions concentrating at $\xi_\delta$ as $\lambda\downarrow\lambda_\delta$. Since $\lambda>\lambda_1\left[\Omega_{\delta,Q}\right]$, these solutions change sign, as is seen by testing \eqref{bn} with the first eigenfunction.
\end{proof}

For $i\geq2$ and $\lambda_*\in\left(\lambda_{i,*},\lambda_{i+1}\right)$, it follows from the definition of $\lambda_{i,*}$ and the strict monotonicity in Lemma~\ref{lem61} that $\min_\Omega g_{\lambda_*,\Omega}<0$. Since $g_{\lambda_*,\Omega}\to+\infty$ at $\partial\Omega$ by Lemma~\ref{lemC1}, we have $\mathcal N_{\lambda_*}\ne\varnothing$.
The following proposition shows that, for almost every such $\lambda_*$, we can take $Q=P$ and $\bar\lambda=\lambda_*$ in Corollary~\ref{corollary1} for any $P\in\mathcal N_{\lambda_*}$.

\begin{proposition}\label{prop-sard}
Let $i\geq1$. Then
\begin{equation*}
 \Sigma_{i,\Omega}=\left\{\lambda\in \left(\lambda_{i,*},\lambda_{i+1}\right)\mid
  \nabla_\xi g_{\lambda,\Omega}\left(\xi\right)=0\ \text{for some }\xi\in\mathcal N_\lambda\right\}
\end{equation*}
is a relatively closed subset of $\left(\lambda_{i,*},\lambda_{i+1}\right)$ of Lebesgue measure zero.
\end{proposition}

\begin{proof}
For $\left(\lambda,\xi\right)\in\left(\lambda_i,\lambda_{i+1}\right)\times\Omega$, the function $g_{\lambda,\Omega}\left(\xi\right)$ is smooth and, by Lemma~\ref{lem61},
\begin{equation*}
 \partial_\lambda g_{\lambda,\Omega}\left(\xi\right)
 =-\int_\Omega G_{\lambda,\Omega}\left(\xi,y\right)^2\,dy<0.
\end{equation*}
Hence, $g_{\lambda,\Omega}\left(\xi\right)=0$ defines a smooth three-dimensional manifold in $\left(\lambda_{i,*},\lambda_{i+1}\right)\times\Omega$. Writing locally $\lambda=\Upsilon\left(\xi\right)$ and differentiating $g_{\Upsilon\left(\xi\right),\Omega}\left(\xi\right)=0$, we have
\begin{equation*}
 \nabla\Upsilon\left(\xi\right)
 =-\frac{\nabla_\xi g_{\Upsilon\left(\xi\right),\Omega}\left(\xi\right)}
 {\left.\partial_\lambda g_{\lambda,\Omega}\left(\xi\right)\right|_{\lambda=\Upsilon\left(\xi\right)}}.
\end{equation*}
In the numerator we differentiate in $\xi$ with $\lambda$ fixed. Thus, $\Sigma_{i,\Omega}$ consists of the critical values of the projection $\left(\lambda,\xi\right)\mapsto\lambda$ on this manifold. By Sard's theorem, $\Sigma_{i,\Omega}$ has measure zero.

Let $\left\{\lambda_n\right\}\subset\Sigma_{i,\Omega}$ with $\lambda_n\to\lambda\in\left(\lambda_{i,*},\lambda_{i+1}\right)$. Take $\xi_n\in\mathcal N_{\lambda_n}$ such that $\nabla_\xi g_{\lambda_n,\Omega}\left(\xi_n\right)=0$. Fix $b\in\left(\lambda,\lambda_{i+1}\right)$. For $n$ sufficiently large, $g_{b,\Omega}\left(\xi_n\right)\leq g_{\lambda_n,\Omega}\left(\xi_n\right)=0$. As $g_{b,\Omega}\to+\infty$ at $\partial\Omega$, we may assume, up to a subsequence, that $\xi_n\to\xi\in\Omega$. Passing to the limit, we have $g_{\lambda,\Omega}\left(\xi\right)=0$ and $\nabla_\xi g_{\lambda,\Omega}\left(\xi\right)=0$, i.e., $\lambda\in\Sigma_{i,\Omega}$.
\end{proof}

\subsection{Two examples on spherical shells}
Let $\Omega_a=B_1\left(0\right)\setminus\overline{B_a\left(0\right)}\subset\mathbb R^3$. We give an example for each of the two cases in Corollary~\ref{corollary1} with $\lambda_*>\lambda_2\left[\Omega_a\right]$. To estimate $\lambda_2\left[\Omega_a\right]$, we take a spherical harmonic of degree one multiplied by $v\left(r\right)/r$. This function is orthogonal to the first eigenfunction, and the corresponding radial operator is $-d^2/dr^2+2/r^2$ on $\left(a,1\right)$. Taking $v\left(r\right)=t^2\left(1-t\right)$ with $t=\left(r-a\right)/\left(1-a\right)$ and using $r\geq\left(1-a\right)t$, we obtain
\begin{equation*}
 \lambda_2\left[\Omega_a\right]\leq
 \frac{\int_0^1\left[\left(2t-3t^2\right)^2+2t^2\left(1-t\right)^2\right]\,dt}
 {\left(1-a\right)^2\int_0^1t^4\left(1-t\right)^2\,dt}
 =\frac{21}{\left(1-a\right)^2}<25
\end{equation*}
for $0<a\leq0.06$.

\begin{example}\label{ex-regular}
Let $\lambda_*=25$.
For every sufficiently small $a>0$, the Robin function $g_{\lambda_*,\Omega_a}$ has a regular zero $P_a=r_ae_1$, where
\begin{equation*}
 r_a=\sqrt{\frac{a}{-5\cot5}}+\mathcal O\left(a\right)\quad\text{as }a\to0^+.
\end{equation*}
Consequently, we can take $Q=P_a$ and $\bar\lambda=25$ in Corollary~\ref{corollary1}.
\end{example}

\begin{proof}
We claim that $25\notin\sigma\left(-\Delta_{B_1\left(0\right)}\right)$.
Indeed, since $3\pi/2<5<7\pi/4$, for the spherical Bessel functions $j_\ell$ we have
\begin{equation*}
 j_0\left(5\right)<0,\qquad j_1\left(5\right)<0\quad\text{and}\quad
 j_2\left(5\right)=\frac{-22\sin5-15\cos5}{125}>0.
\end{equation*}
By the recurrence relation, $j_3\left(5\right)=j_2\left(5\right)-j_1\left(5\right)>0$.
For $\ell\geq4$, applying the Poincar\'e inequality on $\left(0,1\right)$, we see that the first eigenvalue of $-d^2/dr^2+\ell\left(\ell+1\right)/r^2$ is at least $\pi^2+\ell\left(\ell+1\right)>25$.
This proves the claim. By Lemma~\ref{B1}$\left(i\right)$, $25\notin\sigma\left(-\Delta_{\Omega_a}\right)$ for $a>0$ sufficiently small.

On the other hand, we have
\begin{equation*}
 G_{25,B_1\left(0\right)}\left(x,0\right)
 =\frac{\sin\left(5\left(1-\left|x\right|\right)\right)}{4\pi\left|x\right|\sin5}.
\end{equation*}
Expanding the sine at $x=0$, we obtain $4\pi g_{25,B_1\left(0\right)}\left(0\right)=5\cot5<0$. Moreover, $\nabla g_{25,B_1\left(0\right)}\left(0\right)=0$ by symmetry.
Taking $\delta=a$ and $\eta=\sqrt a$ in Lemma~\ref{lemB3}, we have, for any compact interval $K\subset\left(0,+\infty\right)$,
\begin{equation*}
 4\pi g_{25,\Omega_a}\left(\sqrt a\,s e_1\right)=5\cot5+\frac{1}{s^2-a}+\mathcal O\left(\sqrt a\right)
 \quad\text{in }C^2\left(K\right).
\end{equation*}
Let $s_*=\left(-5\cot5\right)^{-1/2}$. Since $5\cot5+s^{-2}$ vanishes at $s_*$ with derivative $-2/s_*^3<0$, we can choose $s_a=s_*+\mathcal O\left(\sqrt a\right)$ such that $g_{25,\Omega_a}\left(\sqrt a\,s_ae_1\right)=0$.
Differentiating with respect to $s$ and setting $r_a=\sqrt a\,s_a$, we obtain
\begin{equation*}
 g_{25,\Omega_a}\left(r_ae_1\right)=0\quad\text{and}\quad
 \left.\frac{d}{dr}g_{25,\Omega_a}\left(re_1\right)\right|_{r=r_a}
 =-\frac{1}{2\pi s_*^3\sqrt a}+\mathcal O\left(1\right)<0.
\end{equation*}
In particular, $P_a=r_ae_1$ is a regular zero and $\min_{\Omega_a}g_{25,\Omega_a}<0$. Thus, $\lambda_{i,*}<25$ in the gap containing $25$. Applying Corollary~\ref{corollary1} with $Q=P_a$ and $\bar\lambda=25$, we obtain one-bubble sign-changing solutions in $\Omega_a\setminus\overline{B_\delta\left(P_a\right)}$ for $\delta>0$ sufficiently small.
\end{proof}

In the next example, the Robin function changes sign across a sphere on which its first two radial derivatives vanish. In this case we shall vary both $Q$ and $\bar\lambda$ in Corollary~\ref{corollary1}.

\begin{example}\label{ex-critical}
For some $a_*\in\left(0,1\right)$ and $\lambda_*>\lambda_2\left[\Omega_{a_*}\right]$ outside the Dirichlet spectrum of $\Omega_{a_*}$, the only critical points of $g_{\lambda_*,\Omega_{a_*}}$ at level zero form a sphere $K=\left\{x\mid \left|x\right|=r_0\right\}$. More precisely, for every $P\in K$ the radial derivatives satisfy
\begin{equation*}
 \partial_r g_{\lambda_*,\Omega_{a_*}}\left(P\right)
 =\partial_r^2 g_{\lambda_*,\Omega_{a_*}}\left(P\right)=0
 \quad\text{and}\quad \partial_r^3 g_{\lambda_*,\Omega_{a_*}}\left(P\right)<0.
\end{equation*}
No nonempty compact subset of $K$ is $C^1$-stable in the sense of~\cite[Definition~0.1]{L1997}.
\end{example}

\begin{proof}
By the radial symmetry of $g_{\lambda,\Omega_a}$, we need to find a common zero of $F$, $F_r$ and $F_{rr}$, where $F\left(a,\lambda,r\right)=4\pi g_{\lambda,\Omega_a}\left(r e_1\right)$. To determine the sign of $F_r$ near this zero, we also estimate the remainder in the expansion of $F$ up to its third derivative in $r$.

For $\ell\geq0$ and $m\in\left\{\ell,-\ell-1\right\}$, the radial equation in the spherical harmonics of degree $\ell$ has the solutions
\begin{equation*}
 R_m\left(r\right)=r^m\sum_{n=0}^\infty c_{m,n}r^{2n},\quad
 c_{m,0}=1\quad\text{and}\quad
 c_{m,n}=\frac{-\lambda c_{m,n-1}}{2n\left(2m+2n+1\right)}\quad\text{for}\quad n\geq1.
\end{equation*}
By the power series for the spherical Bessel functions $j_\ell$ and $y_\ell$ of the first and second kinds, respectively,
\begin{equation*}
 R_\ell\left(r\right)=\left(2\ell+1\right)!!\,\lambda^{-\ell/2}j_\ell\left(\sqrt\lambda\,r\right)
\end{equation*}
and
\begin{equation*}
 R_{-\ell-1}\left(r\right)=-\frac{\lambda^{\left(\ell+1\right)/2}}{\left(2\ell-1\right)!!}y_\ell\left(\sqrt\lambda\,r\right).
\end{equation*}
For $r=\left|x\right|<s=\left|y\right|$, by the addition formula the coefficient of the Legendre polynomial of degree $\ell$ in the expansion of $\cos\left(\sqrt\lambda\left|x-y\right|\right)/\left|x-y\right|$ is $R_\ell\left(r\right)R_{-\ell-1}\left(s\right)$. Setting
\begin{equation*}
 A_\ell=\frac{R_\ell\left(a\right)}{R_{-\ell-1}\left(a\right)}
 \quad\text{and}\quad
 B_\ell=\frac{R_{-\ell-1}\left(1\right)}{R_\ell\left(1\right)},
\end{equation*}
we see that $R_\ell-A_\ell R_{-\ell-1}$ vanishes at $a$ and $R_{-\ell-1}-B_\ell R_\ell$ vanishes at $1$. Thus, the corresponding coefficient in $4\pi G_{\lambda,\Omega_a}\left(x,y\right)$ is
\begin{equation*}
 \frac{\left(R_\ell\left(r\right)-A_\ell R_{-\ell-1}\left(r\right)\right)
       \left(R_{-\ell-1}\left(s\right)-B_\ell R_\ell\left(s\right)\right)}{1-A_\ell B_\ell}.
\end{equation*}
Here $1-A_\ell B_\ell$ is the ratio of the two Wronskians. We shall verify below that the denominators do not vanish. Subtracting the two expansions and letting $y\to x$, we obtain
\begin{equation*}
 F=\sum_{\ell=0}^\infty T_\ell\qquad\text{with}\qquad
 T_\ell=\frac{B_\ell R_\ell^2+A_\ell R_{-\ell-1}^2-2A_\ell B_\ell R_\ell R_{-\ell-1}}{1-A_\ell B_\ell}.
\end{equation*}
Here we used $\cos\left(\sqrt\lambda\left|x-y\right|\right)=1+\mathcal O\left(\left|x-y\right|^2\right)$.

We consider the closed box $X$ with center $x_0$ and half-lengths $d$ given by
\begin{equation*}
 x_0=\left(0.05300724627,28.47700747667,0.25972345615\right)
\end{equation*}
and
\begin{equation*}
 d=\left(10^{-7},2.5\cdot10^{-6},10^{-5}\right).
\end{equation*}
In the estimates below, $\left(a,\lambda\right)$ varies over the first two intervals of $X$. For $\ell\geq50$, the ratio of successive absolute coefficients in $R_m/r^m$ is at most $29/\left(2\ell\right)$, since $n\left|2m+2n+1\right|\geq\ell$ for $n\geq1$. Thus, for $a\leq r\leq1$ and $0\leq j\leq3$,
\begin{equation*}
 \frac12<r^{-m}R_m\left(r\right)<\frac32\quad\text{and}\quad
 \left|R_m^{\left(j\right)}\left(r\right)\right|\leq2\left(\ell+3\right)^j r^{m-j}.
\end{equation*}
For the second estimate, the $n$th term after differentiation is bounded by $r^{m-j}\left(\ell+3+2n\right)^j\left(29/\left(2\ell\right)\right)^n$, and the ratio of these bounds is less than $1/3$. Hence, $0<A_\ell<3a^{2\ell+1}$, $0<B_\ell<3$ and $A_\ell B_\ell<1/2$. In particular, $T_\ell\geq0$, since we have
\begin{equation*}
 T_\ell=\frac{B_\ell}{1-A_\ell B_\ell}
 \left(R_\ell-A_\ell R_{-\ell-1}\right)^2+A_\ell R_{-\ell-1}^2.
\end{equation*}
By the product rule, with $q=\max\left\{r,a/r\right\}$, we have
\begin{equation*}
 \begin{aligned}
 \left|T_\ell^{\left(j\right)}\left(r\right)\right|
 &\leq 8\left(\frac{2\ell+6}{r}\right)^j
 \left(3r^{2\ell}+\frac{3a}{r^2}\left(\frac ar\right)^{2\ell}
       +\frac{18a}r a^{2\ell}\right)\\
 &\leq700\left(\frac{2\ell+6}{r}\right)^j q^{2\ell}.
 \end{aligned}
\end{equation*}
In particular, we may take $y\to x$ in the difference of the two expansions on compact subannuli. Let $F_N=\sum_{\ell=0}^{N-1}T_\ell$. For $\ell\geq N$, the ratio of successive bounds is at most $q^2\left(1+1/\left(N+3\right)\right)^j$. Using $q\leq0.32$ for $0.20\leq r\leq0.32$ and $q\leq0.90$ for $0.32\leq r\leq0.90$, we obtain by summation
\begin{equation*}
 \left|\partial_r^j\left(F-F_{50}\right)\right|<10^{-22}\quad\text{for}\quad 0.20\leq r\leq0.32\quad\text{and}\quad 0\leq j\leq3
\end{equation*}
and
\begin{equation*}
 \left|\partial_r^j\left(F-F_{128}\right)\right|<10^{-4}\quad\text{for}\quad 0.32\leq r\leq0.90\quad\text{and}\quad 0\leq j\leq1.
\end{equation*}

In the accompanying file \texttt{verify\_shell.py}, we use the terms $0\leq n\leq100$ in the series for $r^{j-m}R_m^{\left(j\right)}$, $\ell<128$. By $\left|c_{m,n}\right|\leq\left(29/2\right)^n/n!$, the remainder and its first derivatives with respect to $\lambda$ and, at $r=a$, to $a$ are bounded by
\begin{equation*}
  2\cdot334^4\frac{\left(29/2\right)^{101}}{101!}<10^{-29}.
\end{equation*}
Indeed, after differentiation the additional factor is at most $\left(132+2n\right)^4$ and the ratio of successive bounds is less than $1/2$ for $n\geq101$. In $T_\ell$ and its derivatives we collect the powers of $a$ and $r$ before evaluating the series. For instance, we write $a^{2\ell+1}r^{-2\ell-2}=\left(a/r\right)^{2\ell}a/r^2$. Rounding the endpoints of the intervals outwards to multiples of $2^{-120}$, we find that none of the intervals for $R_{-\ell-1}\left(a\right)$, $R_\ell\left(1\right)$ and $1-A_\ell B_\ell$ contains zero for $\ell<128$. Together with the estimates for $\ell\geq50$, this proves that $\lambda\notin\sigma\left(-\Delta_{\Omega_a}\right)$ for all $\left(a,\lambda,r\right)\in X$.

For $f\in\left\{\partial_r F_{50},F_{50},\partial_r^2 F_{50}\right\}$, we use the enclosure $f\left(x_0\right)+\nabla f\left(X\right)\cdot\left(x-x_0\right)$ on each face, with the corresponding coordinate of $x-x_0$ fixed at $\pm d_i$. Including the above tail bounds, we obtain
\begin{equation*}
 \begin{array}{c|cc}
 & x_i=x_{0,i}-d_i & x_i=x_{0,i}+d_i\\ \hline
 F_r\ \left(i=1\right)&>5\cdot10^{-6}&<-5\cdot10^{-6}\\
 F\ \left(i=2\right)&>5\cdot10^{-7}&<-5\cdot10^{-7}\\
 F_{rr}\ \left(i=3\right)&>10^{-2}&<-10^{-2}.
 \end{array}
\end{equation*}
By the Poincar\'e--Miranda theorem, there exists $\left(a_*,\lambda_*,r_0\right)\in X$ such that $F_r=F=F_{rr}=0$. Moreover, $\lambda_1\left[\Omega_{a_*}\right]=\pi^2/\left(1-a_*\right)^2<12<\lambda_*$.

It remains to exclude other critical zeros. Bisecting each of the following intervals, starting at $0.053<a$ for the first one, we obtain the bounds in the second column. The last column records the number of subintervals used. On the first and last intervals it suffices to estimate $F_{50}$, since $F\geq F_{50}$.
\begin{equation*}
 \begin{array}{c|c|r}
 r&\text{bound}&\text{number}\\ \hline
 \left(a,0.20\right]& F_{50}>0.05&11\\
 {}\left[0.20,0.32\right]& F_{rrr}<-500&4\\
 {}\left[0.32,0.80\right]& F<-0.03&40\\
 {}\left[0.80,0.90\right]& F_r>10&5\\
 {}\left[0.90,1\right)& F_{50}>0.1&5.
 \end{array}
\end{equation*}
Since $F\left(a_*,\lambda_*,1/2\right)<0$, we have $\lambda_{i,*}<\lambda_*$ in the gap containing $\lambda_*$, with $i\geq2$ by the estimate of $\lambda_2\left[\Omega_{a_*}\right]$. By the above estimates, $F=F_r=0$ implies $r\in\left[0.20,0.32\right]$. On this interval $F_r\left(a_*,\lambda_*,\cdot\right)$ is strictly concave. Recalling that $F_r=F_{rr}=0$ at $r_0$, we have $F_r\left(a_*,\lambda_*,r\right)<0$ for $r\ne r_0$ in this interval.

For $s>0$, let
\begin{equation*}
 V_s\left(x\right)=g_{\lambda_*,\Omega_{a_*}}\left(x\right)-s\left(\left|x\right|-r_0\right).
\end{equation*}
Then $V_s\to g_{\lambda_*,\Omega_{a_*}}$ in $C^1$ near $K$ as $s\to0^+$ and $\partial_r V_s\leq-s<0$ for $0.20<\left|x\right|<0.32$. Hence, no nonempty compact subset of $K$ is $C^1$-stable.
\end{proof}

In Example~\ref{ex-critical}, we cannot apply Theorem~\ref{thm1}$\left(ii\right)$ to $\Omega_{a_*}$ at $\lambda_*$. For $P=r_0\omega\in K$, let $Q_t=\left(r_0+t\right)\omega$. Since $\partial_\lambda g_{\lambda_*,\Omega_{a_*}}\left(P\right)<0$, by the implicit function theorem there exists $\bar\lambda\left(t\right)=\lambda_*+\mathcal O\left(t^3\right)$ such that $g_{\bar\lambda\left(t\right),\Omega_{a_*}}\left(Q_t\right)=0$. Moreover,
\begin{equation*}
 \partial_r g_{\bar\lambda\left(t\right),\Omega_{a_*}}\left(Q_t\right)
 =\tfrac12\partial_r^3g_{\lambda_*,\Omega_{a_*}}\left(P\right)t^2+o\left(t^2\right)<0
\end{equation*}
for $t>0$ sufficiently small. Fixing such a $t$ and applying Corollary~\ref{corollary1} at the regular zero $Q_t$ of $g_{\bar\lambda\left(t\right),\Omega_{a_*}}$, we obtain, for $\delta>0$ sufficiently small, one-bubble sign-changing solutions in $\Omega_{a_*}\setminus\overline{B_\delta\left(Q_t\right)}$ concentrating at $\xi_{t,\delta}=Q_t+\mathcal O_t\left(\delta^{1/3}\right)$ as $\lambda\downarrow\lambda_{t,\delta}$, where $\lambda_{t,\delta}=\bar\lambda\left(t\right)+\mathcal O_t\left(\delta^{1/3}\right)$.

\subsection{The Green matrix with several holes}
In Lemma~\ref{saddle-point}, we varied $\lambda$ to make the critical value zero.
For $k\geq2$, we fix $\bar\lambda$ and move the centers of the holes in the same direction.
To choose this direction, we follow Musso and Pistoia~\cite{MP2003} and consider a regular polygon in $\mathbb H$ parallel to $\partial\mathbb H$. We first vary its height and then apply Lemma~\ref{lemB5}, whose proof is motivated by the work of Gladiali, Grossi, Luo and Yan~\cite{GGLY2025,GGLY2026}.

\begin{lemma}\label{lem:transverse-configuration}
Under the assumptions of Theorem~\ref{thm10}, let $b\in\partial\Omega$ and let $\nu$ be the inward unit normal at $b$.
There exists $\boldsymbol P^0=\left(P_1^0,\ldots,P_k^0\right)\in\Omega_k^*$ such that the smallest eigenvalue of $M_{\bar\lambda,\Omega}\left(\boldsymbol P^0\right)$ is simple, has a strictly positive unit eigenvector $v$ and satisfies
\begin{equation}\label{Wu04}
 \sigma_1\left(\bar\lambda,\Omega,\boldsymbol P^0\right)=0\quad\text{and}\quad
 D_{P_i}\sigma_1\left(\bar\lambda,\Omega,\boldsymbol P^0\right)\cdot\nu<0
 \quad\text{for}\quad 1\leq i\leq k.
\end{equation}
\end{lemma}

\begin{proof}
For $\mathbb H=\left\{X\in\mathbb R^3\mid X_3>0\right\}$ and $Y^*=\left(Y_1,Y_2,-Y_3\right)$, the Green and Robin functions of the Dirichlet Laplacian are given by
\begin{equation*}
 G_{\mathbb H}\left(X,Y\right)=\frac1{4\pi}\left(\frac1{\left|X-Y\right|}-\frac1{\left|X-Y^*\right|}\right)
 \quad\text{and}\quad g_{\mathbb H}\left(X\right)=\frac1{8\pi X_3}.
\end{equation*}
We denote the corresponding Green matrix by $M_{\mathbb H}\left(\boldsymbol X\right)$ and its smallest eigenvalue by $\sigma_{\mathbb H}\left(\boldsymbol X\right)$.
For $h>0$, we consider $\boldsymbol X\left(h\right)=\left(X_1\left(h\right),\ldots,X_k\left(h\right)\right)$ with
\begin{equation*}
 X_i\left(h\right)=\left(\cos\frac{2\pi\left(i-1\right)}k,\sin\frac{2\pi\left(i-1\right)}k,h\right).
\end{equation*}
For $i\ne j$, the distance $r_{ij}=\left|X_i\left(h\right)-X_j\left(h\right)\right|$ is independent of $h$.
The diagonal entries of $M_{\mathbb H}\left(\boldsymbol X\left(h\right)\right)$ are $1/\left(8\pi h\right)$ and its off-diagonal entries are $-w_{ij}\left(h\right)$, where
\begin{equation*}
 w_{ij}\left(h\right)=\frac1{4\pi}\left(\frac1{r_{ij}}-\frac1{\sqrt{r_{ij}^2+4h^2}}\right)>0.
\end{equation*}
By symmetry, the sum $f_k\left(h\right)=1/\left(8\pi h\right)-\sum_{j\ne i}w_{ij}\left(h\right)$ is independent of $i$.
Moreover,
\begin{equation*}
 u^T\left(M_{\mathbb H}\left(\boldsymbol X\left(h\right)\right)-f_k\left(h\right)I_k\right)u
 =\sum_{i<j}w_{ij}\left(h\right)\left(u_i-u_j\right)^2\geq0
 \quad\text{for}\quad u\in\mathbb R^k
\end{equation*}
with equality if and only if $u_1=\cdots=u_k$. Thus, $f_k\left(h\right)=\sigma_{\mathbb H}\left(\boldsymbol X\left(h\right)\right)$ is simple and $\boldsymbol 1/\sqrt k$ is a corresponding unit eigenvector, where $\boldsymbol 1=\left(1,\ldots,1\right)^T$. By the definition of $w_{ij}$, we have
\begin{equation}\label{equ7005}
 f_k'\left(h\right)=-\frac1{8\pi h^2}-\sum_{j\ne i}\frac{h}{\pi\left(r_{ij}^2+4h^2\right)^{3/2}}<0.
\end{equation}
Since $f_k\left(0^+\right)=+\infty$ and $f_k\left(+\infty\right)=-\sum_{j\ne i}\left(4\pi r_{ij}\right)^{-1}<0$, there exists a unique $h_k>0$ such that $f_k\left(h_k\right)=0$. On the other hand, differentiating with respect to $X_{i,3}$ and evaluating at $\boldsymbol X\left(h\right)$, we obtain
\begin{equation*}
 \partial_{X_{i,3}}g_{\mathbb H}\left(X_i\right)=-\frac1{8\pi h^2}
 \quad\text{and}\quad
 \partial_{X_{i,3}}G_{\mathbb H}\left(X_i,X_j\right)=\frac{h}{2\pi\left(r_{ij}^2+4h^2\right)^{3/2}}.
\end{equation*}
Noticing that both the $i$-th row and the $i$-th column depend on $X_{i,3}$, we have by the simplicity of $f_k\left(h_k\right)$
\begin{align}
 \partial_{X_{i,3}}\sigma_{\mathbb H}\left(\boldsymbol X\left(h_k\right)\right)
 &=\frac1k\boldsymbol 1^T\left(\partial_{X_{i,3}}M_{\mathbb H}\left(\boldsymbol X\left(h_k\right)\right)\right)\boldsymbol 1\notag\\
 &=-\frac1{8\pi kh_k^2}-\frac1k\sum_{j\ne i}\frac{h_k}{\pi\left(r_{ij}^2+4h_k^2\right)^{3/2}}
 =\frac{f_k'\left(h_k\right)}k<0.\label{equ7006}
\end{align}

As in~\cite{MP2003}, we choose an orthogonal matrix $\mathcal R$ with $\mathcal R e_3=\nu$ and write $T_sX=b+s\mathcal RX$ for $s>0$.
Then $T_s^{-1}\left(\Omega\right)$ converges locally to $\mathbb H$ as $s\to0$.
The smallest eigenvalue of $\widehat M_s\left(\boldsymbol X\right)=sM_{\bar\lambda,\Omega}\left(T_s\boldsymbol X\right)$ is
\begin{equation*}
 \widehat\sigma_s\left(\boldsymbol X\right)=s\sigma_1\left(\bar\lambda,\Omega,T_s\boldsymbol X\right).
\end{equation*}
Let $\mathcal I_k$ be a small closed interval centered at $h_k$. By Lemma~\ref{lemC2} and the simplicity of $f_k\left(h\right)$, $\widehat\sigma_s\left(\boldsymbol X\left(h\right)\right)\to f_k\left(h\right)$ in $C^1\left(\mathcal I_k\right)$.
In view of \eqref{equ7005}, for $s>0$ sufficiently small, $\widehat\sigma_s\left(\boldsymbol X\left(h\right)\right)$ is strictly decreasing in $h$ on $\mathcal I_k$ and takes opposite signs at the endpoints.
Hence, there exists a unique $h_s\in\mathcal I_k$ such that $\widehat\sigma_s\left(\boldsymbol X\left(h_s\right)\right)=0$, and $h_s\to h_k$.
The corresponding unit eigenvector can be chosen to converge to $\boldsymbol 1/\sqrt k$, so all its components are positive for small $s$.
By the chain rule, Lemma~\ref{lemC2} and \eqref{equ7006}, we obtain
\begin{equation*}
 s^2D_{P_i}\sigma_1\left(\bar\lambda,\Omega,T_s\boldsymbol X\left(h_s\right)\right)\cdot\nu
 =\partial_{X_{i,3}}\widehat\sigma_s\left(\boldsymbol X\left(h_s\right)\right)
 \to\frac{f_k'\left(h_k\right)}k<0.
\end{equation*}
Fixing $s>0$ sufficiently small and taking $P_i^0=T_sX_i\left(h_s\right)$, we obtain \eqref{Wu04}.
\end{proof}

\begin{proof}[Proof of Theorem~\ref{thm10}]
Let $\boldsymbol P^0$, $\nu$ and the positive unit eigenvector $v$ be as in Lemma~\ref{lem:transverse-configuration}. By \eqref{Wu04}, we have $M_{\bar\lambda,\Omega}\left(\boldsymbol P^0\right)v=0$ and
\begin{equation*}
 p_i=D_{P_i}\sigma_1\left(\bar\lambda,\Omega,\boldsymbol P^0\right)
 \quad\text{and}\quad
 \beta=\sum_{i=1}^k p_i\cdot\nu<0.
\end{equation*}
We first determine the order of $\left|\xi_i-P_i\right|$. Recall that $p_i\ne0$ for $1\leq i\leq k$.
For $\xi_i=P_i+\eta z_i$ with $\boldsymbol z$ in a compact subset of $\left(\mathbb R^3\setminus\left\{0\right\}\right)^k$ and $\delta=o\left(\eta\right)$, the correction in Lemma~\ref{lemB5} satisfies
\begin{equation*}
 \left|\nabla_{\xi_i}\frac{\delta}{4\pi\left(\left|\xi_i-P_i\right|^2-\delta^2\right)}\right|
 =\frac{\delta\left|\xi_i-P_i\right|}{2\pi\left(\left|\xi_i-P_i\right|^2-\delta^2\right)^2}
 \sim\frac{\delta}{\eta^3}.
\end{equation*}
Since the above term is multiplied by $v_i^2>0$ in the derivative of the smallest eigenvalue, we take $\eta=\delta^{1/3}$ to balance $p_i$. The resulting correction to the eigenvalue is of order $\eta$. On the other hand, translating all the $P_i^0$ by $h\nu$ changes the eigenvalue by $\beta h$ to first order. We therefore take $h=\eta q$ and set
\begin{equation*}
 P_i\left(q\right)=P_i^0+\eta q\nu,\qquad
 \xi_i\left(q,z_i\right)=P_i\left(q\right)+\eta z_i\quad\text{and}\quad
 \Omega_{\delta,q}=\Omega\setminus\bigcup_{i=1}^k\overline{B_\delta\left(P_i\left(q\right)\right)}.
\end{equation*}
Let $q$ vary in a compact interval and $\boldsymbol z$ in a compact subset $K$ of $\left(\mathbb R^3\setminus\left\{0\right\}\right)^k$.
Since the $P_i^0$ are distinct interior points and $\left|\xi_i\left(q,z_i\right)-P_i\left(q\right)\right|=\eta\left|z_i\right|>\delta$ for small $\delta$, the $\xi_i\left(q,z_i\right)$ are distinct points of $\Omega_{\delta,q}$.
By Lemma~\ref{B1}, we also have
\begin{equation}\label{equ7007}
 \bar\lambda>\lambda_1\left[\Omega_{\delta,q}\right]
 \quad\text{and}\quad
 \bar\lambda\notin\sigma\left(-\Delta_{\Omega_{\delta,q}}\right).
\end{equation}
Applying Lemma~\ref{lemB5} and using $h^2+\eta^2+\delta/\eta=\mathcal O\left(\eta^2\right)$, we obtain
\begin{align}
M_{\bar\lambda,\Omega_{\delta,q}}\left(\boldsymbol\xi\left(q,\boldsymbol z\right)\right)
 &=M_{\bar\lambda,\Omega}\left(\boldsymbol\xi\left(q,\boldsymbol z\right)\right)
 +\eta\operatorname{diag}\left(\frac1{4\pi\left|z_1\right|^2},\ldots,\frac1{4\pi\left|z_k\right|^2}\right)+\mathcal O\left(\eta^2\right)\notag\\
 &=M_{\bar\lambda,\Omega}\left(\boldsymbol P^0\right)+\eta D_{\boldsymbol P}M_{\bar\lambda,\Omega}\left(\boldsymbol P^0\right)\left[q\nu+z_1,\ldots,q\nu+z_k\right]\notag\\
 &\quad+\eta\operatorname{diag}\left(\frac1{4\pi\left|z_1\right|^2},\ldots,\frac1{4\pi\left|z_k\right|^2}\right)+\mathcal O\left(\eta^2\right)
 \label{equ7008}
\end{align}
in $C^2\left(K\right)$ uniformly in $q$. Since $0$ is a simple eigenvalue of $M_{\bar\lambda,\Omega}\left(\boldsymbol P^0\right)$ with unit eigenvector $v$, the smallest eigenvalue is smooth near this matrix and its derivative in any symmetric direction $B$ is $v^TBv$. In particular, the diagonal term in \eqref{equ7008} yields $\eta\sum_i v_i^2/\left(4\pi\left|z_i\right|^2\right)$. Let
\begin{equation}\label{equ7009}
 \mathcal E_\delta\left(q,\boldsymbol z\right)
 =\eta^{-1}\sigma_1\left(\bar\lambda,\Omega_{\delta,q},\boldsymbol\xi\left(q,\boldsymbol z\right)\right).
\end{equation}
It follows from \eqref{equ7008}, Taylor's formula and $\sigma_1\left(\bar\lambda,\Omega,\boldsymbol P^0\right)=0$ that
\begin{equation}\label{equ7010}
 \left\|\mathcal E_\delta\left(q,\cdot\right)-\mathcal E_0\left(q,\cdot\right)\right\|_{C^2\left(K\right)}\lesssim\eta
\end{equation}
uniformly in $q$, where
\begin{equation}\label{equ7011}
 \mathcal E_0\left(q,\boldsymbol z\right)
 =\beta q+\sum_{i=1}^k\left(p_i\cdot z_i+\frac{v_i^2}{4\pi\left|z_i\right|^2}\right).
\end{equation}
Since the term $\beta q$ is independent of $\boldsymbol z$, we first solve
\begin{equation}\label{equ7012}
 D_{z_i}\mathcal E_0\left(q,\boldsymbol z\right)=p_i-\frac{v_i^2z_i}{2\pi\left|z_i\right|^4}=0
 \quad\text{for}\quad 1\leq i\leq k.
\end{equation}
Since $p_i\ne0$, the unique solution $\boldsymbol z^*=\left(z_1^*,\ldots,z_k^*\right)$ of \eqref{equ7012} is given by
\begin{equation}\label{equ7013}
 \varrho_i=\left(\frac{v_i^2}{2\pi\left|p_i\right|}\right)^{1/3}
 \quad\text{and}\quad z_i^*=\varrho_i\frac{p_i}{\left|p_i\right|}.
\end{equation}
Substituting \eqref{equ7013} into \eqref{equ7011} and using $v_i^2/\left(4\pi\varrho_i^2\right)=\left|p_i\right|\varrho_i/2$, we obtain $\mathcal E_0\left(q,\boldsymbol z^*\right)=\beta q+\frac32\sum_i\left|p_i\right|\varrho_i$.
Thus, $\mathcal E_0\left(q,\boldsymbol z^*\right)=0$ if and only if $q=q_*$, where
\begin{equation}\label{equ7014}
 q_*=-\frac3{2\beta}\sum_{i=1}^k\left|p_i\right|\varrho_i>0.
\end{equation}
Moreover, by \eqref{equ7012} and \eqref{equ7013},
\begin{equation*}
 D_{\boldsymbol z}^2\mathcal E_0\left(q_*,\boldsymbol z^*\right)=\operatorname{diag}\left(H_1,\ldots,H_k\right)
 \qquad\text{with}\qquad
 H_i=\frac{v_i^2}{2\pi \varrho_i^4}\left(4\frac{z_i^*\left(z_i^*\right)^T}{\varrho_i^2}-I_3\right).
\end{equation*}
As in \eqref{saddle-hessian}, $H_i$ has eigenvalue $3v_i^2/\left(2\pi\varrho_i^4\right)$ in the direction of $z_i^*$ and $-v_i^2/\left(2\pi\varrho_i^4\right)$ on $\left(z_i^*\right)^\perp$. In particular, $\det H_i>0$ for every $i$.

For fixed $\delta>0$ sufficiently small and $q$ near $q_*$, we translate a neighborhood of each hole, leaving the domain unchanged away from the $P_i^0$. By this smooth change of variables and \eqref{equ7007}, the resolvent on the fixed domain depends continuously on $q$. Subtracting the fundamental solution at each pole and using interior estimates, we obtain the continuity of $q\mapsto\mathcal E_\delta\left(q,\cdot\right)$ in $C^2\left(K\right)$.

Take $K$ to be a small closed ball centered at $\boldsymbol z^*$. By \eqref{equ7010}, the above continuity holds also at $\delta=0$. Since $D_{\boldsymbol z}^2\mathcal E_0\left(q_*,\boldsymbol z^*\right)$ is invertible, applying the implicit function theorem in $\boldsymbol z$ with continuous parameters $\delta$ and $q$, we obtain a unique $\boldsymbol z_\delta\left(q\right)$ near $\boldsymbol z^*$ such that
\begin{equation*}
 D_{\boldsymbol z}\mathcal E_\delta\left(q,\boldsymbol z_\delta\left(q\right)\right)=0.
\end{equation*}
Here $\boldsymbol z_\delta\left(q\right)$ is continuous in $q$ and $\boldsymbol z_\delta\left(q\right)\to\boldsymbol z^*$ uniformly for $\left|q-q_*\right|\leq c$ with $c>0$ sufficiently small. In view of \eqref{equ7010} and \eqref{equ7014},
\begin{equation*}
 \mathcal E_\delta\left(q,\boldsymbol z_\delta\left(q\right)\right)
 =\beta\left(q-q_*\right)+o\left(1\right)
\end{equation*}
uniformly for $\left|q-q_*\right|\leq c$. Since $\beta<0$, the left-hand side is positive at $q_*-c$ and negative at $q_*+c$. By continuity it vanishes at some $q_\delta$ between these two points. It follows that $q_\delta\to q_*$ and $\boldsymbol z_\delta:=\boldsymbol z_\delta\left(q_\delta\right)\to\boldsymbol z^*$.

Let $\boldsymbol\xi_\delta=\boldsymbol\xi\left(q_\delta,\boldsymbol z_\delta\right)$. Differentiating \eqref{equ7009} with $q=q_\delta$ fixed and using \eqref{equ7010}, we have $D_{\boldsymbol\xi}\sigma_1\left(\bar\lambda,\Omega_{\delta,q_\delta},\boldsymbol\xi_\delta\right)=D_{\boldsymbol z}\mathcal E_\delta\left(q_\delta,\boldsymbol z_\delta\right)=0$ and
\begin{equation*}
 \eta D_{\boldsymbol\xi}^2\sigma_1\left(\bar\lambda,\Omega_{\delta,q_\delta},\boldsymbol\xi_\delta\right)
 =D_{\boldsymbol z}^2\mathcal E_\delta\left(q_\delta,\boldsymbol z_\delta\right)
 \to D_{\boldsymbol z}^2\mathcal E_0\left(q_*,\boldsymbol z^*\right).
\end{equation*}
Thus, $\boldsymbol\xi_\delta$ is nondegenerate. By \eqref{equ7008}, the smallest eigenvalue is simple and its unit eigenvector $v_\delta$ can be chosen so that $v_\delta\to v>0$. Together with \eqref{equ7007}, this proves Theorem~\ref{thm10}.
\end{proof}

\begin{proof}[Proof of Corollary~\ref{coro-k-holes}]
Fix $\delta>0$ sufficiently small. By Theorem~\ref{thm10}, we can take $\lambda_*=\bar\lambda$ and $\boldsymbol\xi_0=\boldsymbol\xi_\delta$ in Theorem~\ref{thm1}$\left(i\right)$ on $\Omega_{\delta,q_\delta}$. Since $\bar\lambda>\lambda_1\left[\Omega_{\delta,q_\delta}\right]$, the resulting solutions change sign and concentrate at $\xi_{1,\delta},\ldots,\xi_{k,\delta}$ as $\lambda\downarrow\bar\lambda$.
\end{proof}

\section{Resonant concentration on perforated domains}\label{sec:res-holes}
Throughout this section, we assume that $k,\kappa\geq2$ and that $\lambda_\kappa\left[\Omega\right]$ is simple. Let $e_{\kappa,1}\left[\Omega\right]$ be an $L^2$-normalized eigenfunction. By Lemma~\ref{B1}$\left(ii\right)$, for small holes the perforated domain has a unique eigenvalue in $J$ given by \eqref{def-J}, and this eigenvalue is simple. In proving Theorem~\ref{thm11}, we shall vary the common radius of the holes to obtain a nondegenerate critical point at level zero.

\subsection{The configuration near a nodal set}
By the simplicity of $\lambda_\kappa\left[\Omega\right]$, we can write \eqref{Wu02} as
\begin{equation*}
 \sum_{i=1}^k a_i e_{\kappa,1}\left[\Omega\right]\left(P_i\right)=0.
\end{equation*}
For $\kappa=1$, this is impossible if $a_i>0$ for $1\leq i\leq k$. For $\kappa\geq2$, we take the vertices of a small regular polygon centered at a regular zero of $e_{\kappa,1}\left[\Omega\right]$. We choose the plane of the polygon so that, after rescaling, the row in \eqref{mixed-term} tends to a nonzero vector orthogonal to $\left(1,\ldots,1\right)$, the first eigenvector of the limiting matrix.

\begin{lemma}\label{lem-res}
There is a configuration $\boldsymbol P^0\in\Omega_k^*$ at which $\operatorname{rank}E\left(\boldsymbol P^0\right)=1$ and the smallest eigenvalue $\sigma_0$ of $Q_{\lambda_\kappa}\left(\boldsymbol P^0\right)$ is negative and simple.
The corresponding unit eigenvector $p_0$ can be chosen so that $Z\left(\boldsymbol P^0\right)p_0\in\left(0,\infty\right)^k$.
\end{lemma}

\begin{proof}
Since $\kappa\geq2$, $e_{\kappa,1}\left[\Omega\right]$ changes sign. Take a point in a positive nodal domain sufficiently close to an interior point of its nodal boundary. The largest open ball centered at this point and contained in the nodal domain has closure in $\Omega$. At a point $x_0$ where the ball touches the nodal set, we have $\nabla e_{\kappa,1}\left[\Omega\right]\left(x_0\right)\ne0$ by Hopf's lemma.
We take $n=\nabla e_{\kappa,1}\left[\Omega\right]\left(x_0\right)/\left|\nabla e_{\kappa,1}\left[\Omega\right]\left(x_0\right)\right|$ and a unit vector $w\perp n$.
For $1\leq i\leq k$, we set
\begin{equation*}
 \theta_i=\frac{2\pi\left(i-1\right)}k,\qquad X_i=n\cos\theta_i+w\sin\theta_i
 \quad\text{and}\quad P_i\left(r\right)=x_0+rX_i.
\end{equation*}
It follows from Taylor's formula that $r^{-1}E\left(\boldsymbol P\left(r\right)\right)\to\beta^T$, where
$\beta_i=\nabla e_{\kappa,1}\left[\Omega\right]\left(x_0\right)\cdot X_i=\left|\nabla e_{\kappa,1}\left[\Omega\right]\left(x_0\right)\right|\cos\theta_i$.
In particular, $\beta_1>0$ and $\sum_i\beta_i=0$.
Since the regular part of $G^\perp_{\lambda_\kappa\left[\Omega\right],\Omega}$ is bounded near $\left(x_0,x_0\right)$ and $\left|P_i\left(r\right)-P_j\left(r\right)\right|=r\left|X_i-X_j\right|$, we obtain
\begin{equation}\label{equ-res1}
 rM^\perp_{\lambda_\kappa\left[\Omega\right],\Omega}\left(\boldsymbol P\left(r\right)\right)\to M_{\boldsymbol X},
\end{equation}
where $\boldsymbol X=\left(X_1,\ldots,X_k\right)$ and
\begin{equation*}
 \left(M_{\boldsymbol X}\right)_{ii}=0
 \quad\text{and}\quad
 \left(M_{\boldsymbol X}\right)_{ij}=-w_{ij}=-\frac{1}{4\pi\left|X_i-X_j\right|}\quad\text{for}\quad i\ne j.
\end{equation*}
By symmetry, $c=-\sum_{j\ne i}w_{ij}<0$ is independent of $i$.
As in the proof of Lemma~\ref{lem:transverse-configuration}, we have
\begin{equation*}
 u^T\left(M_{\boldsymbol X}-cI_k\right)u=\sum_{i<j}w_{ij}\left(u_i-u_j\right)^2
 \quad\text{for}\quad u\in\mathbb R^k.
\end{equation*}
Thus, $c$ is the simple smallest eigenvalue of $M_{\boldsymbol X}$. The corresponding unit eigenvector $\boldsymbol 1/\sqrt k$ belongs to $\ker\beta^T$ since $\sum_i\beta_i=0$. Let the columns of $Z_{\mathrm{lim}}$ form an orthonormal basis of $\ker\beta^T$. Then
\begin{equation*}
 \lambda_{\min}\left(Z_{\mathrm{lim}}^TM_{\boldsymbol X}Z_{\mathrm{lim}}\right)
 =\min_{\substack{u\in\ker \beta^T\\ \left|u\right|=1}}u^TM_{\boldsymbol X}u=c
\end{equation*}
and the minimum is attained only at $u=\pm\boldsymbol 1/\sqrt k$. In particular, $c$ remains simple on $\ker\beta^T$.

Let $\beta_r=r^{-1}E\left(\boldsymbol P\left(r\right)\right)^T$. Since $\beta_r\to\beta\ne0$, we have $\operatorname{rank}E\left(\boldsymbol P\left(r\right)\right)=1$ for $r>0$ sufficiently small. For the orthogonal projection $\Pi_r$ onto $\ker E\left(\boldsymbol P\left(r\right)\right)$, we have
\begin{equation*}
 \Pi_r=I_k-\frac{\beta_r\beta_r^T}{\left|\beta_r\right|^2}\to\Pi_0=I_k-\frac{\beta\beta^T}{\left|\beta\right|^2}.
\end{equation*}
Orthonormalizing the columns of $\Pi_rZ_{\mathrm{lim}}$, we obtain $Z_r\to Z_{\mathrm{lim}}$ since $\Pi_0Z_{\mathrm{lim}}=Z_{\mathrm{lim}}$. By \eqref{equ-res1},
\begin{equation*}
 rQ_{\lambda_\kappa}\left(\boldsymbol P\left(r\right)\right)=Z_r^T\left[rM^\perp_{\lambda_\kappa\left[\Omega\right],\Omega}\left(\boldsymbol P\left(r\right)\right)\right]Z_r
 \to Z_{\mathrm{lim}}^TM_{\boldsymbol X}Z_{\mathrm{lim}}.
\end{equation*}
It follows that the smallest eigenvalue of $rQ_{\lambda_\kappa}\left(\boldsymbol P\left(r\right)\right)$ is negative and simple for $r>0$ small. Choosing the sign of the corresponding unit eigenvector $p_r$ suitably, we have
\begin{equation*}
 p_r\to Z_{\mathrm{lim}}^T\frac{\boldsymbol 1}{\sqrt k}
 \quad\text{and}\quad Z_rp_r\to\frac{\boldsymbol 1}{\sqrt k}.
\end{equation*}
Fix $r>0$ sufficiently small and take $\boldsymbol P^0=\boldsymbol P\left(r\right)$, $Z\left(\boldsymbol P^0\right)=Z_r$ and $p_0=p_r$. Since the columns of $Z_r$ belong to $\ker E\left(\boldsymbol P^0\right)$ and $Z_rp_r\to\boldsymbol 1/\sqrt k$, we have
\begin{equation*}
 E\left(\boldsymbol P^0\right)Z\left(\boldsymbol P^0\right)p_0=0
 \quad\text{and}\quad Z\left(\boldsymbol P^0\right)p_0\in\left(0,\infty\right)^k.
\end{equation*}
In particular, the chosen points and weights satisfy \eqref{Wu02}.
\end{proof}

\subsection{The restricted matrix on the perforated domain}
\begin{proof}[Proof of Theorem~\ref{thm11}]
Fix $\boldsymbol P^0$ as in Lemma~\ref{lem-res} and a unit vector $\nu\in\mathbb R^3$. We remove two balls of radius $\delta$ centered at $P_{i,\pm}=P_i^0\pm s\nu$ for each $i$. Taking $\xi_i=P_i^0+s z_i$ in Lemma~\ref{lemB7}, we see that the two Kelvin terms in the $i$-th diagonal entry add up to
\begin{equation*}
 \frac{\delta}{4\pi s^2}\left(
 \frac1{\left|z_i-\nu\right|^2-\left(\delta/s\right)^2}
 +\frac1{\left|z_i+\nu\right|^2-\left(\delta/s\right)^2}\right).
\end{equation*}
By symmetry, at $z_i=0$ the gradients cancel and the sum is $\delta/\left(2\pi\left(s^2-\delta^2\right)\right)$ for every $i$. Thus, at $\boldsymbol z=0$ these terms yield a multiple of the identity even after restriction to the kernel.
Taking $\delta=ts^2$, we have $\delta/\left(2\pi\left(s^2-\delta^2\right)\right)=t/\left(2\pi\left(1-t^2s^2\right)\right)\to t/\left(2\pi\right)$. Since $\sigma_0<0$, we choose $t_*=-2\pi\sigma_0>0$ so that $\sigma_0+t_*/\left(2\pi\right)=0$.

Let $\boldsymbol z\in K_0=\left(\overline{B_{1/4}\left(0\right)}\right)^k$ and let $t$ vary in a compact neighborhood of $t_*$ in $\left(0,+\infty\right)$.
We write $E_s\left(t,\boldsymbol\xi\right)$, $Z_s\left(t,\boldsymbol\xi\right)$, $Q_s\left(t,\boldsymbol\xi\right)$ and $\sigma_s\left(t,\boldsymbol\xi\right)$ to indicate the dependence on $t$ in Theorem~\ref{thm11}.
By Lemma~\ref{B1}$\left(ii\right)$, the unique eigenvalue $\lambda_\delta\left(s\right)$ of $\Omega_{\delta,s}$ in $J$ is simple and $\lambda_\delta\left(s\right)=\lambda_\kappa\left[\Omega\right]+\mathcal O\left(s^2\right)$ uniformly in $t$. This proves $\left(a\right)$.
Since $\left|\xi_i-P_{i,\pm}\right|=s\left|z_i\mp\nu\right|\geq3s/4$, we have $d_{K_0}\left(s,s\right)\geq3s/4$ in Lemma~\ref{lemB7}.
Using \eqref{error-hole1} and the smooth dependence of the regular part of $G^\perp_{\lambda,\Omega}$ on $\lambda$, we obtain
\begin{equation*}
 \begin{aligned}
 M^\perp_{\lambda_\delta\left(s\right),\Omega_{\delta,s}}\left(\boldsymbol\xi\right)=M^\perp_{\lambda_\kappa\left[\Omega\right],\Omega}\left(\boldsymbol P^0\right)+t\operatorname{diag}\left(\mathfrak h\left(z_1\right),\ldots,\mathfrak h\left(z_k\right)\right)+\mathcal O\left(s\right)
 \end{aligned}
\end{equation*}
in $C^2\left(K_0\right)$, where
\begin{equation*}
 \mathfrak h\left(z\right)=\frac1{4\pi}\left(\frac1{\left|z-\nu\right|^2}+\frac1{\left|z+\nu\right|^2}\right).
\end{equation*}
Indeed, omitting $\left(\delta/s\right)^2=t^2s^2$ in the denominators introduces an error of order $s^2$ in $C^2\left(K_0\right)$, while the first variation of the entries on $\Omega$ is of order $s$.

We extend the normalized eigenfunction $e_s$ by zero to $\Omega$ and choose its sign so that $c_s=\left\langle e_s,e_{\kappa,1}\left[\Omega\right]\right\rangle_{L^2\left(\Omega\right)}>0$. Let $A_s=e_s-c_s e_{\kappa,1}\left[\Omega\right]$. Applying \eqref{eigproj-est} to the $2k$ centers as in the proof of Lemma~\ref{lemB7}, we obtain
\begin{samepage}
\begin{equation*}
 \left\|A_s\right\|_{L^2\left(\Omega\right)}\lesssim\delta\quad\text{and}\quad
 s^{\left|\alpha\right|}\left|D^\alpha A_s\left(\xi_i\right)\right|\lesssim
 s^{\left|\alpha\right|}\frac{\delta}{s^{1+\left|\alpha\right|}}\lesssim s
\end{equation*}
for $\left|\alpha\right|\leq2$.
\end{samepage}
Since $1-c_s^2=\left\|A_s\right\|_{L^2\left(\Omega\right)}^2$, we have $c_s\to1$. Thus,
\begin{equation*}
 E_s\left(t,\boldsymbol P^0+s\boldsymbol z\right)\to E\left(\boldsymbol P^0\right)\ne0
 \quad\text{in }C^2\left(K_0\right)
\end{equation*}
uniformly in $t$, which proves $\left(b\right)$.
As in the proof of Lemma~\ref{lem-res}, we project the columns of $Z\left(\boldsymbol P^0\right)$ onto $\ker E_s\left(t,\boldsymbol P^0+s\boldsymbol z\right)$ and orthonormalize them. Since the resulting basis depends smoothly on the row near $E\left(\boldsymbol P^0\right)$, we have $Z_s\left(t,\boldsymbol P^0+s\boldsymbol z\right)\to Z\left(\boldsymbol P^0\right)$ and
\begin{equation*}
 Q_s\left(t,\boldsymbol P^0+s\boldsymbol z\right)\to Q^0\left(t,\boldsymbol z\right)
 \quad\text{in }C^2\left(K_0\right)
\end{equation*}
uniformly in $t$, where
\begin{equation*}
 \begin{aligned}
 Q^0\left(t,\boldsymbol z\right)=Q_{\lambda_\kappa}\left(\boldsymbol P^0\right)+t Z\left(\boldsymbol P^0\right)^T\operatorname{diag}\left(\mathfrak h\left(z_1\right),\ldots,\mathfrak h\left(z_k\right)\right)Z\left(\boldsymbol P^0\right).
 \end{aligned}
\end{equation*}
By Lemma~\ref{lem-res}, the smallest eigenvalue of $Q^0\left(t,0\right)=Q_{\lambda_\kappa}\left(\boldsymbol P^0\right)+tI_{k-1}/\left(2\pi\right)$ is simple with unit eigenvector $p_0$. It follows that, for $\left(t,\boldsymbol z\right)$ near $\left(t_*,0\right)$,
\begin{equation*}
 \sigma_s\left(t,\boldsymbol P^0+s\boldsymbol z\right)\to
 \sigma^0\left(t,\boldsymbol z\right):=\lambda_{\min}\left(Q^0\left(t,\boldsymbol z\right)\right)
\end{equation*}
in $C^2$ with respect to $\boldsymbol z$, uniformly in $t$. Since $Z\left(\boldsymbol P^0\right)p_0>0$, the unit eigenvector $p_s$ can be chosen so that $Z_s\left(t,\boldsymbol P^0+s\boldsymbol z\right)p_s>0$ in this neighborhood.

By the definition of $\mathfrak h$, we have
\begin{equation*}
 \mathfrak h\left(0\right)=\frac1{2\pi},\qquad
 D\mathfrak h\left(0\right)=0\quad\text{and}\quad
 D^2\mathfrak h\left(0\right)=\frac{4\nu\nu^T-I_3}{\pi}.
\end{equation*}
In particular, $D_{\boldsymbol z}Q^0\left(t,0\right)=0$. Let $p$ be a smooth unit eigenvector corresponding to $\sigma^0$ with $p\left(t,0\right)=p_0$. Differentiating $D_{\boldsymbol z}\sigma^0=p^T\left(D_{\boldsymbol z}Q^0\right)p$ at $\boldsymbol z=0$, we see that the terms containing $D_{\boldsymbol z}p$ vanish. Thus, setting $a_0=Z\left(\boldsymbol P^0\right)p_0$, we obtain
\begin{equation*}
 \sigma^0\left(t,0\right)=\sigma_0+\frac{t}{2\pi},\qquad D_{\boldsymbol z}\sigma^0\left(t,0\right)=0
\end{equation*}
and
\begin{equation*}
 D_{z_i z_j}^2\sigma^0\left(t,0\right)
 =\frac{t}{\pi}\,\delta_{ij}\,a_{0,i}^2\left(4\nu\nu^T-I_3\right)
 \quad\text{for}\quad 1\leq i,j\leq k.
\end{equation*}
The $i$-th diagonal block has eigenvalue $3ta_{0,i}^2/\pi$ in the direction of $\nu$ and $-ta_{0,i}^2/\pi$ on $\nu^\perp$. Since $t_*>0$ and $a_{0,i}>0$ for all $i$, $D_{\boldsymbol z}^2\sigma^0\left(t_*,0\right)$ is invertible.

For fixed $s>0$, we make a change of variables to a fixed domain as in the proof of Theorem~\ref{thm10}. Since the radii $ts^2$ vary smoothly with $t$, the simple eigenvalue in $J$, its spectral projection and the resolvent on the orthogonal complement depend continuously on $t$. By interior estimates, the same holds for $\sigma_s\left(t,\boldsymbol P^0+s\boldsymbol z\right)$ and its first two derivatives in $\boldsymbol z$. In view of the uniform $C^2$ convergence in $\boldsymbol z$ as $s\to0$, the implicit function theorem with continuous parameters $s$ and $t$ yields a unique $\boldsymbol z_s\left(t\right)$ near $0$ such that
\begin{equation*}
 \left.D_{\boldsymbol z}\left[\sigma_s\left(t,\boldsymbol P^0+s\boldsymbol z\right)\right]\right|_{\boldsymbol z=\boldsymbol z_s\left(t\right)}=0.
\end{equation*}
Here $\boldsymbol z_s\left(t\right)$ is continuous in $t$ and $\boldsymbol z_s\left(t\right)\to0$ uniformly for $\left|t-t_*\right|\leq c$, where $c>0$ is sufficiently small. Recalling that $t_*=-2\pi\sigma_0$, we obtain
\begin{equation*}
 \sigma_s\left(t,\boldsymbol P^0+s\boldsymbol z_s\left(t\right)\right)
 =\sigma_0+\frac{t}{2\pi}+o\left(1\right)
 =\frac{t-t_*}{2\pi}+o\left(1\right)
\end{equation*}
uniformly for $\left|t-t_*\right|\leq c$. The left-hand side takes opposite signs at $t_*-c$ and $t_*+c$. Hence, it vanishes at some $t_s\to t_*$. Fixing $\delta=t_s s^2$, we return to the notation of Theorem~\ref{thm11}. Let $\boldsymbol z_s=\boldsymbol z_s\left(t_s\right)$ and $\boldsymbol\xi_s=\boldsymbol P^0+s\boldsymbol z_s$. Then $\sigma_s\left(\boldsymbol\xi_s\right)=0$, $D_{\boldsymbol\xi}\sigma_s\left(\boldsymbol\xi_s\right)=0$ and
\begin{equation*}
 s^2D_{\boldsymbol\xi}^2\sigma_s\left(\boldsymbol\xi_s\right)
 =\left.D_{\boldsymbol z}^2\left[\sigma_s\left(t_s,\boldsymbol P^0+s\boldsymbol z\right)\right]\right|_{\boldsymbol z=\boldsymbol z_s}
 \to D_{\boldsymbol z}^2\sigma^0\left(t_*,0\right).
\end{equation*}
The limit is invertible. This proves $\left(c\right)$ and completes the proof.
\end{proof}

\begin{proof}[Proof of Corollary~\ref{coro-res-k-holes}]
Applying Lemma~\ref{B1}$\left(ii\right)$ to the first $\kappa$ eigenvalues of $\Omega$ and using \eqref{equ-b1} and the simplicity of the spectrum, we obtain $\lambda_\delta\left(s\right)=\lambda_\kappa\left[\Omega_{\delta,s}\right]$ for $s>0$ sufficiently small. Fix such an $s$. By Theorem~\ref{thm11}, $\operatorname{rank}E_s\left(\boldsymbol\xi_s\right)=1$, the zero eigenvalue of $Q_s\left(\boldsymbol\xi_s\right)$ is simple with $Z_s\left(\boldsymbol\xi_s\right)p_s>0$ and $\boldsymbol\xi_s$ is a nondegenerate critical point of $\sigma_s$. Since $k\geq2$, the conclusion follows from Theorem~\ref{thm2} on $\Omega_{\delta,s}$ as $\lambda\downarrow\lambda_\kappa\left[\Omega_{\delta,s}\right]$.
\end{proof}

\begin{remark}
For a multiple eigenvalue, two points in the above proof need further consideration.
First, by Lemma~\ref{B1}$\left(ii\right)$, the total multiplicity in $J$ is preserved, whereas the eigenvalue itself may split.
For example, suppose that a double eigenvalue splits into two simple eigenvalues $\rho_-<\rho_+$ with normalized eigenfunctions $e_-$ and $e_+$.
At $\lambda=\rho_-$, we denote by $G^{\mathrm{cl}}$ the Hilbert--Green function on the orthogonal complement of $\operatorname{span}\left\{e_-,e_+\right\}$, as in Lemma~\ref{lemB7}.
The Hilbert--Green function in Theorem~\ref{thm2} is then
\begin{equation*}
 G^{\mathrm{cl}}\left(x,y\right)+\frac{e_+\left(x\right)e_+\left(y\right)}{\rho_+-\rho_-}.
\end{equation*}
If we use $G^{\mathrm{cl}}$ in the reduction, we have to solve one more equation for the coefficient of $e_+$.
As the factor $\rho_+-\rho_-$ in this equation tends to zero, we need a further estimate to bound this coefficient uniformly.

Second, even if the eigenvalue does not split, the smallest eigenvalue of the restricted matrix has to be negative and simple, with weights $a_i>0$ satisfying
\begin{equation*}
 \sum_{i=1}^k a_i e_{\kappa,\ell}\left[\Omega\right]\left(P_i^0\right)=0
 \quad\text{for}\quad 1\leq\ell\leq m_\kappa.
\end{equation*}
In Lemma~\ref{lem-res}, we chose the points near a regular zero of one eigenfunction.
If another eigenfunction in $\Xi_\kappa$ is nonzero there, it has a fixed strict sign in a neighborhood of this point.
Hence, the corresponding sum cannot vanish for $a_i>0$ when all $P_i^0$ lie in this neighborhood.
The choice of $\boldsymbol P^0$ therefore requires a different argument.
\end{remark}

\noindent\textbf{Acknowledgements.}
Giusi Vaira was partially supported by the MUR-PRIN-P2022YFAJH “Linear and Nonlinear PDE’s: New directions
and Applications”, by the MUR-PRIN-2022AKNSE “Variational and Analytic aspects of Geometric PDEs”, by
the INdAM-GNAMPA project “Fenomeni non lineari: problemi locali e non locali e loro applicazioni”, CUP
E5324001950001.  Juncheng Wei was supported by the China National Key R\&D Program of China (No.~2022YFA1005602), National Natural Science Foundation of China (No.~12631008) and the Hong Kong General Research Fund (projects ``New frontier in singular limits of nonlinear partial differential equations" and ``On Fujita equations in the critical or supercritical regime").  Yuanze Wu was supported by National Natural Science Foundation of China (No.~12631008, No.~12671144), Yunnan Fundamental Research Projects (No.~202601CJ070001) and Yunnan Revitalization Talent Support Program.

\appendix
\section{The Hilbert--Green function}\label{sec:hilbert-app}
In Lemmas~\ref{lemA1}--\ref{lemA3}, let $\lambda$ vary in a compact interval containing $\lambda_\kappa$ but no other Dirichlet eigenvalue. By the orthogonality condition in \eqref{hilbert-green}, $G^\perp_{\lambda,\Omega}$ is uniquely determined even for $\lambda=\lambda_\kappa$. In the proof of Theorem~\ref{thm2} we need $H^\perp_{\lambda,\Omega}$ and $\partial_\lambda H^\perp_{\lambda,\Omega}$ at $\lambda=\lambda_\kappa$. We first recall the following result of Cheikh Ali and Premoselli~\cite[Proposition~C.2]{CP2025}.
\begin{lemma}\label{lemA1}
For $x,y\in\Omega$ with $x\ne y$, we have
\begin{equation*}
 \left|G_{\lambda,\Omega}^\perp\left(x,y\right)\right|\lesssim\frac{1}{\left|x-y\right|}
 \quad\text{and}\quad
 \left|\nabla_x G_{\lambda,\Omega}^\perp\left(x,y\right)\right|+\left|\nabla_y G_{\lambda,\Omega}^\perp\left(x,y\right)\right|
 \lesssim\frac{1}{\left|x-y\right|^2}.
\end{equation*}
In particular, $\left\|G_{\lambda,\Omega}^\perp\left(x,\cdot\right)\right\|_{W_0^{1,p}\left(\Omega\right)}\leq C_p$ for $1\leq p<3/2$, uniformly in $x\in\Omega$.
Moreover, for each $x\in\Omega$, we have
\begin{equation*}
 G_{\lambda,\Omega}^\perp\left(x,y\right)=\frac{1}{4\pi\left|x-y\right|}-g_{\lambda,\Omega}^\perp\left(x\right)+\mathcal O\left(\left|x-y\right|\right)
 \qquad\text{as }y\to x.
\end{equation*}
\end{lemma}
As in~\cite[Lemma~A.1]{DDM2004}, we subtract $\lambda\left|x-y\right|/\left(8\pi\right)$ from $H_{\lambda,\Omega}^\perp\left(x,y\right)$ before taking derivatives at $y=x$.
\begin{lemma}\label{lemA2}
The function $g_{\lambda,\Omega}^\perp$ is real analytic in $\Omega$. For $x\in\Omega$ and $y\to x$, we have
\begin{equation}\label{equ6118}
  H_{\lambda,\Omega}^\perp\left(x,y\right)=g_{\lambda,\Omega}^\perp\left(x\right) +\frac{\lambda}{8\pi}\left|y-x\right|+\frac{1}{2}\nabla g_{\lambda,\Omega}^\perp\left(x\right)\cdot \left(y-x\right)+\mathcal O\left(\left|y-x\right|^2\right).
\end{equation}
\end{lemma}
\begin{proof}
For $\lambda>0$, the fundamental solution $\Phi_\lambda\left(z\right)=\cos\left(\sqrt\lambda\left|z\right|\right)/\left(4\pi\left|z\right|\right)$ of $-\Delta-\lambda$ has the expansion
  \begin{equation}\label{equ6119}
    \Phi_{\lambda}\left(z\right)=\frac{1}{4\pi\left|z\right|}\sum_{n=0}^{\infty}\frac{\left(-1\right)^n\lambda^n\left|z\right|^{2n}}{\left(2n\right)!}.
  \end{equation}
For $\lambda\leq0$, we still define $\Phi_\lambda$ by \eqref{equ6119}. Let $K_\lambda\left(x,y\right)=\Phi_\lambda\left(x-y\right)-G_{\lambda,\Omega}^\perp\left(x,y\right)$. Subtracting \eqref{hilbert-green} from the equation for $\Phi_\lambda$, we obtain
  \begin{equation*}
    \left\{\begin{aligned}
  &\left(-\Delta_y-\lambda\right)K_{\lambda}\left(x,y\right)=\sum_{\ell=1}^{m_\kappa}e_{\kappa,\ell}\left(x\right)e_{\kappa,\ell}\left(y\right)\quad\text{in }\Omega,\\
  &K_{\lambda}\left(x,y\right)=\Phi_{\lambda}\left(x-y\right)\quad\text{on }\partial \Omega.
 \end{aligned}\right.
  \end{equation*}
Interchanging $x$ and $y$, adding the two equations and using the symmetry of $K_\lambda$, we have
\begin{equation*}
 \left(-\Delta_x-\Delta_y-2\lambda\right)K_\lambda\left(x,y\right)
 =2\sum_{\ell=1}^{m_\kappa}e_{\kappa,\ell}\left(x\right)e_{\kappa,\ell}\left(y\right)
 \qquad\text{in }\Omega\times\Omega.
\end{equation*}
By the analyticity of $e_{\kappa,\ell}$ in $\Omega$ and~\cite[Theorem~6.6.1]{Morrey1966}, $K_\lambda$ is real analytic in $\Omega\times\Omega$. On the other hand, by \eqref{equ6119}, we have
\begin{equation*}
  H_{\lambda,\Omega}^\perp \left(x,y\right)=K_{\lambda} \left(x,y\right)+\frac{\lambda}{8\pi}\left|y-x\right|-\frac{\lambda^2}{96\pi}\left|y-x\right|^3+\mathcal O\left(\left|y-x\right|^5\right).
\end{equation*}
In particular, $g_{\lambda,\Omega}^\perp\left(x\right)=K_\lambda\left(x,x\right)$ is real analytic and $H_{\lambda,\Omega}^\perp\left(x,y\right)-\lambda\left|y-x\right|/\left(8\pi\right)$ is of class $C^2$ across the diagonal.
By symmetry,
\begin{equation*}
 \nabla g_{\lambda,\Omega}^\perp\left(x\right)
 =\nabla_xK_\lambda\left(x,x\right)+\nabla_yK_\lambda\left(x,x\right)
 =2\nabla_yK_\lambda\left(x,x\right).
\end{equation*}
Expanding $K_\lambda\left(x,y\right)$ at $y=x$, we obtain \eqref{equ6118}.
\end{proof}
\begin{lemma}\label{lemA3}
We have $\partial_\lambda g_{\lambda,\Omega}^\perp\in C^\infty\left(\Omega\right)$ and $\partial_\lambda g_{\lambda,\Omega}^\perp<0$ in $\Omega$. Moreover, all the spatial derivatives of $\partial_\lambda g_{\lambda,\Omega}^\perp$ depend continuously on $\lambda$ and
  \begin{equation}\label{equ6120}
    \partial_\lambda g_{\lambda,\Omega}^\perp\left(x\right)=-\int_\Omega \left(G_{\lambda,\Omega}^\perp\left(x,y\right)\right)^2 \,dy.
  \end{equation}
\end{lemma}
\begin{proof}
Fix $x\in\Omega$. By \eqref{hilbert-green} and Lemma~\ref{lemA1}, $G_{\lambda,\Omega}^\perp\left(x,\cdot\right)\in L^2\left(\Omega\right)\cap\Xi_\kappa^\perp$. Since $-\Delta-\lambda$ is invertible on $\Xi_\kappa^\perp$, we can define $F_\lambda$ as in~\cite[Lemma~A.2]{DDM2004} by
  \begin{equation*}
    \left\{\begin{aligned}
  &\left(-\Delta_y-\lambda\right)F_\lambda\left(y\right)=G_{\lambda,\Omega}^\perp\left(x,y\right)\quad\text{in }\Omega,\\
  &F_\lambda =0\quad\text{on }\partial\Omega,\\
  &F_\lambda\perp \Xi_\kappa.
 \end{aligned}\right.
  \end{equation*}
Subtracting the equations in \eqref{hilbert-green} for $\lambda+h$ and $\lambda$, we obtain
\begin{equation*}
 \frac{G_{\lambda+h,\Omega}^\perp\left(x,\cdot\right)-G_{\lambda,\Omega}^\perp\left(x,\cdot\right)}{h}
 =\left(-\Delta-\lambda-h\right)^{-1}_{\Xi_\kappa^\perp}G_{\lambda,\Omega}^\perp\left(x,\cdot\right).
\end{equation*}
Here the inverse is taken with zero Dirichlet data. By the resolvent identity, as $h\to0$ the right-hand side tends to $F_\lambda$ in $H^2\left(\Omega\right)$ and hence uniformly on $\overline\Omega$. Since $\Gamma$ is independent of $\lambda$, we obtain
\begin{equation*}
 -\partial_\lambda H_{\lambda,\Omega}^\perp\left(x,y\right)
 =F_\lambda\left(y\right)
 =\int_\Omega G_{\lambda,\Omega}^\perp\left(y,z\right)G_{\lambda,\Omega}^\perp\left(x,z\right)\,dz.
\end{equation*}
Taking $y=x$, we obtain \eqref{equ6120}. Since $G_{\lambda,\Omega}^\perp\left(x,\cdot\right)$ has a singularity at $x$, $\partial_\lambda g_{\lambda,\Omega}^\perp\left(x\right)<0$.

Differentiating the equation for $K_\lambda$ in the proof of Lemma~\ref{lemA2}, we have
\begin{equation*}
 \left(-\Delta_x-\Delta_y-2\lambda\right)\partial_\lambda K_\lambda=2K_\lambda
 \quad\text{in }\Omega\times\Omega.
\end{equation*}
Since $\partial_\lambda g_{\lambda,\Omega}^\perp\left(x\right)=\partial_\lambda K_\lambda\left(x,x\right)$, the conclusion follows from the resolvent identity and the interior elliptic estimates.
\end{proof}

For \eqref{Wu03} we need the following identity (see also~\cite[Proposition~C.2, (C.6)--(C.7)]{CP2025}).
\begin{lemma}\label{lemA4}
Let $\lambda_\kappa\left[\Omega\right]<\lambda<\lambda_{\kappa+1}\left[\Omega\right]$. Then for $x,y\in\Omega$ with $x\ne y$,
\begin{equation*}
  G_{\lambda,\Omega}\left(x,y\right)=G_{\lambda,\Omega}^\perp\left(x,y\right)-\frac{1}{\lambda-\lambda_\kappa\left[\Omega\right]}\sum_{\ell=1}^{m_{\kappa}}e_{\kappa,\ell}\left(x\right)e_{\kappa,\ell}\left(y\right).
\end{equation*}
\end{lemma}
\begin{proof}
Decompose $L^2\left(\Omega\right)=\Xi_\kappa\oplus\Xi_\kappa^\perp$. On $\Xi_\kappa$, $\left(-\Delta_\Omega-\lambda\right)^{-1}$ is multiplication by $\left(\lambda_\kappa\left[\Omega\right]-\lambda\right)^{-1}$. On $\Xi_\kappa^\perp$ it has kernel $G_{\lambda,\Omega}^\perp$, which proves the identity.
\end{proof}

\begin{remark}
We also have $\Lambda_m\notin\sigma\left(-\Delta_{B_1}\right)$. Indeed, the square roots of the Dirichlet eigenvalues of $B_1$ are the positive zeros of the spherical Bessel functions $j_\ell$. Let $z=\sqrt{\Lambda_m}$. Since $\cos z=0$, we have $j_0\left(z\right)=\sin z/z$ and $j_1\left(z\right)=\sin z/z^2$. By the recurrence relation $j_{\ell+1}\left(z\right)=\left(2\ell+1\right)j_\ell\left(z\right)/z-j_{\ell-1}\left(z\right)$, we obtain $j_\ell\left(z\right)=\sin z\,P_\ell\left(1/z\right)$, where $P_\ell$ is a polynomial of degree $\ell+1$ with integer coefficients. Thus, $j_\ell\left(z\right)\ne0$ for all $\ell$ by the transcendence of $1/z$.
\end{remark}

\section{Green and Robin functions in perforated domains}\label{sec:holes-app}
In Theorem~\ref{thm10}, $\bar\lambda$ is outside the spectrum and the centers of the holes stay apart. In Theorem~\ref{thm11}, the limiting parameter is an eigenvalue of the perforated domain and two centers approach each $P_i^0$. We first estimate the eigenvalues independently of the distances between the centers.

\subsection{The Dirichlet spectrum}

Let $\Omega$ be a smooth bounded domain in $\mathbb R^3$ and $\boldsymbol P=\left(P_1,\ldots,P_k\right)\in\Omega_k^*$, $k\geq1$. For $\delta>0$, we set
\begin{equation*}
 \Omega_{\delta,\boldsymbol P}
 =\Omega\setminus\bigcup_{j=1}^k\overline{B_\delta\left(P_j\right)},
\end{equation*}
where the closed balls $\overline{B_\delta\left(P_j\right)}$ are pairwise disjoint and contained in $\Omega$. Let $I\subset\mathbb R\setminus\sigma\left(-\Delta_\Omega\right)$ be a nonempty compact interval.
\begin{lemma}\label{B1}
Let $K\subset\Omega$ be compact and $P_1,\ldots,P_k\in K$.
\begin{enumerate}
\item[(i)] Set $d=\operatorname{dist}\left(I,\sigma\left(-\Delta_\Omega\right)\right)$. Then for some $\delta_0>0$ we have
  \begin{equation}\label{sp-gap}
    \inf_{\substack{0<\delta<\delta_0\\\lambda\in I}} \operatorname{dist}\left(\lambda,\sigma\left(-\Delta_{\Omega_{\delta,\boldsymbol P}}\right)\right)\geq \frac d2.
  \end{equation}
Moreover,
\begin{equation}\label{resol-bound}
  \left\|\left(-\Delta_{\Omega_{\delta,\boldsymbol P}}-\lambda\right)^{-1}\right\|_{L^2\to L^\infty}\leq C
\end{equation}
for $0<\delta<\delta_0$ and $\lambda\in I$.

\item[(ii)] Let $\lambda_\kappa\left[\Omega\right]$ have multiplicity $m_\kappa$. Take $\gamma_J>0$ such that
\begin{equation*}
 \left[\lambda_\kappa\left[\Omega\right]-3\gamma_J,\lambda_\kappa\left[\Omega\right]+3\gamma_J\right]\cap\sigma\left(-\Delta_\Omega\right)=\left\{\lambda_\kappa\left[\Omega\right]\right\}.
\end{equation*}
and set
\begin{equation}\label{def-J}
  J=\left[\lambda_\kappa\left[\Omega\right]-\gamma_J,\lambda_\kappa\left[\Omega\right]+\gamma_J\right].
\end{equation}
Then there exist $\delta_0,C>0$ such that, for $0<\delta<\delta_0$, $-\Delta_{\Omega_{\delta,\boldsymbol P}}$ has exactly $m_\kappa$ eigenvalues in $J$, counted with multiplicity. For each such eigenvalue $\rho$ we have $0\leq\rho-\lambda_\kappa\left[\Omega\right]\leq C\delta$. Moreover,
\begin{equation*}
 \operatorname{dist}\left(J,\sigma\left(-\Delta_{\Omega_{\delta,\boldsymbol P}}\right)\setminus J\right)\geq\gamma_J.
\end{equation*}
\end{enumerate}
In both cases, $\delta_0$ and $C$ are independent of $\boldsymbol P\in K^k$ as long as the closed balls are pairwise disjoint.
\end{lemma}
\begin{proof}
In this proof we denote by $\Lambda_j\left[D\right]$ the $j$-th Dirichlet eigenvalue of $D$, counted with multiplicity. Let $2\delta<\operatorname{dist}\left(K,\partial\Omega\right)$. For each $\ell$, take a cutoff function $\chi_\ell\in C_c^\infty\left(B_{2\delta}\left(P_\ell\right)\right)$ such that $0\leq\chi_\ell\leq1$, $\chi_\ell=1$ on $\overline{B_\delta\left(P_\ell\right)}$ and $\left|\nabla\chi_\ell\right|\lesssim1/\delta$. Since $\int_\Omega\left|\nabla\chi_\ell\right|^2\,dx\lesssim\delta$, by the subadditivity of capacity, we have
\begin{equation*}
  \operatorname{Cap}_\Omega \left( \bigcup_{\ell=1}^k\overline{B_\delta\left(P_\ell\right)}\right)
  \leq \sum_{\ell=1}^k \operatorname{Cap}_\Omega\left(\overline{B_\delta\left(P_\ell\right)}\right)
  \leq Ck\delta.
\end{equation*}
It follows from~\cite[Theorem~1.2]{Courtois1995} that, for each fixed $j$,
\begin{equation}\label{equ-b1}
 \Lambda_j\left[\Omega_{\delta,\boldsymbol P}\right]\to\Lambda_j\left[\Omega\right]\qquad\text{as }\delta\to0
\end{equation}
uniformly for $\boldsymbol P\in K^k$. More precisely,
\begin{equation*}
 0\leq\Lambda_j\left[\Omega_{\delta,\boldsymbol P}\right]-\Lambda_j\left[\Omega\right]\leq C_j\delta.
\end{equation*}
The lower bound follows from domain monotonicity~\cite[Theorem~3.2.1]{LMP2023}. For the upper bound, let $\chi=\max_{1\leq\ell\leq k}\chi_\ell$ and take $v$ in the space spanned by the first $j$ eigenfunctions on $\Omega$. Then $\left\|v\right\|_{C^1\left(\overline\Omega\right)}\leq C_j\left\|v\right\|_{L^2\left(\Omega\right)}$. Noticing that $\left|\operatorname{supp}\chi\right|\lesssim\delta^3$ and $\int_\Omega\left|\nabla\chi\right|^2\,dx\lesssim\delta$, we obtain
\begin{equation*}
 \int_\Omega \left|\left(1-\chi\right)v\right|^2\,dx\geq\left(1-C_j\delta^3\right)\int_\Omega v^2\,dx
\end{equation*}
and
\begin{equation*}
 \int_\Omega \left|\nabla\left(\left(1-\chi\right)v\right)\right|^2\,dx
 \leq\int_\Omega\left|\nabla v\right|^2\,dx+C_j\delta\int_\Omega v^2\,dx.
\end{equation*}
Applying the min--max principle to the functions $\left(1-\chi\right)v$, we obtain the upper bound.

To prove $\left(i\right)$, notice that there are only finitely many $j$ such that $\Lambda_j\left[\Omega\right]<\max I$. For these $j$ and $\delta>0$ sufficiently small,
\begin{equation*}
 \operatorname{dist}\left(\Lambda_j\left[\Omega_{\delta,\boldsymbol P}\right],I\right)
 \geq\operatorname{dist}\left(\Lambda_j\left[\Omega\right],I\right)-C_j\delta\geq d/2.
\end{equation*}
For the remaining $j$, we have $\Lambda_j\left[\Omega_{\delta,\boldsymbol P}\right]\geq\Lambda_j\left[\Omega\right]\geq\max I+d$. This proves \eqref{sp-gap}. In particular, the $L^2$ norm of the resolvent is bounded by $2/d$.

For any smooth domain $D\subset\Omega$, by $0\leq G_{0,D}\left(x,y\right)\leq 1/\left(4\pi\left|x-y\right|\right)$ and the Cauchy--Schwarz inequality, we have
\begin{equation*}
 \left\|\left(-\Delta_D\right)^{-1}\right\|_{L^2\to L^\infty}
 \leq\frac{1}{4\pi}\sup_{x\in\Omega}\left(\int_\Omega \left|x-y\right|^{-2}\,dy\right)^{1/2}\leq C_\Omega.
\end{equation*}
Taking $D=\Omega_{\delta,\boldsymbol P}$ in the identity
\begin{equation*}
 \left(-\Delta_D-\lambda\right)^{-1}
 =\left(-\Delta_D\right)^{-1}+\lambda\left(-\Delta_D\right)^{-1}\left(-\Delta_D-\lambda\right)^{-1}
\end{equation*}
and using the $L^2$ bound $2/d$, we obtain \eqref{resol-bound} with $C=C_\Omega\left(1+2\max_{\lambda\in I}\left|\lambda\right|/d\right)$.

For $\left(ii\right)$, choose $\delta_0>0$ such that $C_j\delta_0<\gamma_J$ for all $j$ with $\Lambda_j\left[\Omega\right]\leq\lambda_\kappa\left[\Omega\right]$. Thus, the $m_\kappa$ eigenvalues corresponding to $\Lambda_j\left[\Omega\right]=\lambda_\kappa\left[\Omega\right]$ lie in $J$. If $\Lambda_j\left[\Omega\right]<\lambda_\kappa\left[\Omega\right]$, then $\Lambda_j\left[\Omega_{\delta,\boldsymbol P}\right]\leq\lambda_\kappa\left[\Omega\right]-2\gamma_J$. If $\Lambda_j\left[\Omega\right]>\lambda_\kappa\left[\Omega\right]$, then $\Lambda_j\left[\Omega_{\delta,\boldsymbol P}\right]\geq\lambda_\kappa\left[\Omega\right]+3\gamma_J$ by domain monotonicity. This proves $\left(ii\right)$.
\end{proof}

\subsection{The nonresonant case}
We first consider the case of one hole.

\begin{lemma}\label{lemB4}
Let $k=1$, $P_1=P$ and $\delta_0$ be as in Lemma~\ref{B1}$\left(i\right)$. For $\lambda\in I$ and $0<\delta<\delta_0$, let $u\in H^1\left(\Omega_{\delta,P}\right)$ be a weak solution of
\begin{equation*}
\left\{\begin{aligned}
  &\left(-\Delta-\lambda\right)u=f\quad\text{in }\Omega_{\delta,P},\\
  &u=a\quad\text{on }\partial B_\delta\left(P\right),\\
  &u=b\quad\text{on }\partial\Omega,
 \end{aligned}\right.
\end{equation*}
where $f\in L^2\left(\Omega_{\delta,P}\right)$, $a\in H^{1/2}\left(\partial B_\delta\left(P\right)\right)\cap L^\infty\left(\partial B_\delta\left(P\right)\right)$ and $b\in H^{1/2}\left(\partial\Omega\right)\cap L^\infty\left(\partial\Omega\right)$. Then there exists a constant $C>0$, independent of $\delta,\lambda,f,a$ and $b$, such that
\begin{equation*}
\left|u\left(x\right)\right| \leq C\left( \frac{\delta }{\left|x-P\right|}\left\|a\right\|_{L^\infty\left(\partial B_\delta\left(P\right) \right)} +\left\|b\right\|_{L^\infty\left(\partial\Omega\right)}
+\left\|f\right\|_{L^2\left(\Omega_{\delta,P}\right)}\right)
\end{equation*}
for $x\in\Omega_{\delta,P}$.
\end{lemma}
\begin{proof}
Since $\lambda$ may be larger than $\lambda_1\left[\Omega_{\delta,P}\right]$, we first extend $a$ and $b$ harmonically. Let $a_0,b_0\in H^1\left(\Omega_{\delta,P}\right)$ satisfy
\begin{equation*}
\left\{\begin{aligned}
  &-\Delta a_0=0\quad\text{in }\Omega_{\delta,P},\\
  &a_0=a\quad\text{on }\partial B_\delta\left(P\right),\\
  &a_0=0\quad\text{on }\partial\Omega,
 \end{aligned}\right. \quad\text{and}\quad \left\{\begin{aligned}
  &-\Delta b_0=0\quad\text{in }\Omega_{\delta,P},\\
  &b_0=0\quad\text{on }\partial B_\delta\left(P\right),\\
  &b_0=b\quad\text{on }\partial\Omega.
 \end{aligned}\right.
\end{equation*}
Comparing $a_0$ with multiples of $\delta/\left|x-P\right|$ and $b_0$ with constants, as in~\cite[Lemma~1]{MM2007}, we obtain by the maximum principle
\begin{equation*}
 \left|a_0\left(x\right)\right|\leq\frac{\delta}{\left|x-P\right|}\left\|a\right\|_{L^\infty\left(\partial B_\delta\left(P\right)\right)}
 \quad\text{and}\quad
 \left|b_0\left(x\right)\right|\leq\left\|b\right\|_{L^\infty\left(\partial\Omega\right)}.
\end{equation*}
Since $\int_\Omega\left|x-P\right|^{-2}\,dx\leq4\pi\operatorname{diam}\Omega$, we have
\begin{equation*}
 \left\|a_0\right\|_{L^2\left(\Omega_{\delta,P}\right)}
 \lesssim\delta\left\|a\right\|_{L^\infty\left(\partial B_\delta\left(P\right)\right)}
\end{equation*}
and
\begin{equation*}
 \left\|b_0\right\|_{L^2\left(\Omega_{\delta,P}\right)}
 \lesssim\left\|b\right\|_{L^\infty\left(\partial\Omega\right)}.
\end{equation*}

On the other hand, $u-a_0-b_0\in H_0^1\left(\Omega_{\delta,P}\right)$ and
\begin{equation*}
 \left(-\Delta-\lambda\right)\left(u-a_0-b_0\right)=f+\lambda\left(a_0+b_0\right).
\end{equation*}
It follows from \eqref{resol-bound} that
\begin{equation*}
 \left\|u-a_0-b_0\right\|_{L^\infty\left(\Omega_{\delta,P}\right)}
 \lesssim\left\|a_0\right\|_{L^2\left(\Omega_{\delta,P}\right)}+\left\|b_0\right\|_{L^2\left(\Omega_{\delta,P}\right)}+\left\|f\right\|_{L^2\left(\Omega_{\delta,P}\right)}.
\end{equation*}
Combining the above estimates and using $\left|x-P\right|\leq\operatorname{diam}\Omega$, we obtain the desired result.
\end{proof}

We now apply Lemma~\ref{lemB4} to the difference of the two Green functions after subtracting the Kelvin transforms.

\begin{lemma}\label{lemB2}
Let $I$ be as above and $\boldsymbol P\in\Omega_k^*$. Take $\delta_0>0$ so small that, for $0<\delta<\delta_0$, the closed balls $\overline{B_\delta\left(P_i\right)}$ are pairwise disjoint and contained in $\Omega$. Then for $\lambda\in I$ and $x,y\in\Omega_{\delta,\boldsymbol P}$ with $x\ne y$, we have
\begin{equation*}
 G_{\lambda,\Omega_{\delta,\boldsymbol P}}\left(x,y\right)
 =G_{\lambda,\Omega}\left(x,y\right)-\sum_{\ell=1}^k\Gamma^*_{\delta,\ell}\left(x,y\right)-\Theta_{\lambda,\delta,\boldsymbol P}\left(x,y\right),
\end{equation*}
where $\Gamma^*_{\delta,\ell}\left(x,\cdot\right)$ is the Kelvin transform of $\Gamma\left(x-\cdot\right)$ with respect to $\partial B_\delta\left(P_\ell\right)$, namely
\begin{equation*}
  \Gamma^*_{\delta,\ell}\left(x,y\right)
 :=\frac{\delta}{\left|y-P_\ell\right|}\Gamma\left(x-y_\ell^*\right)
 \qquad\text{with}\qquad y_\ell^*=P_\ell+\frac{\delta^2\left(y-P_\ell\right)}{\left|y-P_\ell\right|^2}.
\end{equation*}
For $j\in\left\{0,1\right\}$ and multi-indices $\alpha,\beta$ with $\left|\alpha\right|+\left|\beta\right|\leq2$, the remainder satisfies
\begin{equation*}
  d_{\delta,\boldsymbol P}\left(x\right)^{\left|\alpha\right|} d_{\delta,\boldsymbol P}\left(y\right)^{\left|\beta\right|}
  \left|  D_x^\alpha D_y^\beta \partial_\lambda^j \Theta_{\lambda,\delta,\boldsymbol P}\left(x,y\right)
  \right|\lesssim \frac{\delta}{r_{\boldsymbol P}\left(x\right)}+\frac{\delta}{r_{\boldsymbol P}\left(y\right)}
\end{equation*}
for $x,y\in\Omega_{\delta,\boldsymbol P}$, where $r_{\boldsymbol P}\left(x\right)=\min_{1\leq\ell\leq k}\left|x-P_\ell\right|$ and
\begin{equation*}
 d_{\delta,\boldsymbol P}\left(x\right)
 =\min\left\{1,\operatorname{dist}\left(x,\partial\Omega\right),r_{\boldsymbol P}\left(x\right)-\delta\right\}.
\end{equation*}
In particular,
\begin{equation*}
 g_{\lambda,\Omega_{\delta,\boldsymbol P}}\left(x\right) =
 g_{\lambda,\Omega}\left(x\right) +\sum_{i=1}^k\frac{\delta}
      {4\pi\left(\left|x-P_i\right|^2-\delta^2\right)} + \vartheta_{\lambda,\delta,\boldsymbol P}\left(x\right),
\end{equation*}
where $\vartheta_{\lambda,\delta,\boldsymbol P}\left(x\right)=\Theta_{\lambda,\delta,\boldsymbol P}\left(x,x\right)$. For $j\in\left\{0,1\right\}$, we have
\begin{equation*}
 \left|\partial_\lambda^j\vartheta_{\lambda,\delta,\boldsymbol P}\left(x\right)\right|
 \lesssim\frac{\delta}{r_{\boldsymbol P}\left(x\right)}
 \quad\text{and}\quad
 \left|\nabla_x\partial_\lambda^j\vartheta_{\lambda,\delta,\boldsymbol P}\left(x\right)\right|
 \lesssim\frac{\delta}{r_{\boldsymbol P}\left(x\right)^2},
\end{equation*}
as well as
\begin{equation*}
 \left|D_x^2\partial_\lambda^j\vartheta_{\lambda,\delta,\boldsymbol P}\left(x\right)\right|
 \lesssim\frac{\delta}{r_{\boldsymbol P}\left(x\right)^2d_{\delta,\boldsymbol P}\left(x\right)}.
\end{equation*}
All estimates are uniform for $\lambda\in I$ and $\boldsymbol P$ in compact subsets of $\Omega_k^*$.
\end{lemma}
\begin{proof}
Let $k=1$. Without loss of generality, we may assume that $P=0$. As in~\cite{GGLY2025}, for $y\in\Omega_{\delta,0}$ we have
\begin{equation}\label{kelvin}
 y_1^*=\frac{\delta^2y}{\left|y\right|^2}\quad\text{and}\quad
 \Gamma^*_{\delta,1} \left(x,y\right)=\frac{\delta }{\left|y\right|}\Gamma\left(x-y_1^*\right)
 =\frac{\delta }{4\pi\sqrt{\left|x\right|^2\left|y\right|^2-2\delta ^2x\cdot y+\delta ^4}}.
\end{equation}
Thus, $\Gamma^*_{\delta,1}$ is symmetric and harmonic in each variable outside $\overline{B_\delta\left(0\right)}$. Moreover, $\Gamma^*_{\delta,1}\left(x,y\right)=\Gamma\left(x-y\right)$ for $\left|x\right|=\delta$. Let
\begin{equation*}
 \Theta_{\lambda,\delta,0}\left(x,y\right) =G_{\lambda,\Omega}\left(x,y\right)-G_{\lambda,\Omega_{\delta,0}}\left(x,y\right)-\Gamma^*_{\delta,1} \left(x,y\right).
\end{equation*}
Since the two Green functions have the same singular part $\Phi_\lambda\left(x-y\right)$, $\Theta_{\lambda,\delta,0}$ is smooth across the diagonal. Fixing $y\in\Omega_{\delta,0}$, we have
\begin{equation}\label{eq-Theta}
 \left\{\begin{aligned}
  &\left(-\Delta-\lambda\right) \Theta_{\lambda,\delta,0}\left(\cdot,y\right)=\lambda \Gamma^*_{\delta,1} \left(\cdot,y\right)\quad\text{in }\Omega_{\delta,0},\\
  &\Theta_{\lambda,\delta,0}\left(\cdot,y\right)=-\Gamma^*_{\delta,1} \left(\cdot,y\right)\quad\text{on }\partial\Omega,\\
  &\Theta_{\lambda,\delta,0}\left(\cdot,y\right)=-H_{\lambda,\Omega}\left(\cdot,y\right)\quad\text{on }\partial B_\delta\left(0\right).
 \end{aligned}\right.
\end{equation}
For $1<p<3$, by $\left|y_1^*\right|<\delta$ and the local integrability of $\left|z\right|^{-p}$, we obtain
\begin{align*}
  \left\|\Gamma^*_{\delta,1}\left(\cdot,y\right)\right\|_{L^p\left(\Omega_{\delta,0}\right)}^p=
  \left(\frac{\delta}{4\pi\left|y\right|}\right)^p\int_{\Omega_{\delta,0}}\left|x-y_1^*\right|^{-p}\,dx
  \lesssim \left(\frac{\delta}{\left|y\right|}\right)^p,
\end{align*}
and $\left\|\Gamma^*_{\delta,1}\left(\cdot,y\right)\right\|_{L^\infty\left(\partial\Omega\right)}\lesssim\delta/\left|y\right|$. Moreover, arguing as in the proof of Lemma~\ref{lemA2} for the ordinary Green function, we have
$\sup_{\left|x\right|=\delta}\left|\partial_\lambda^jH_{\lambda,\Omega}\left(x,y\right)\right|\leq C$ for $j\in\left\{0,1\right\}$. Hence, with $p=2$, we deduce from Lemma~\ref{lemB4} that
\begin{equation*}
 \left|\Theta_{\lambda,\delta,0}\left(x,y\right)\right|\lesssim\delta\left(\frac1{\left|x\right|}+\frac1{\left|y\right|}\right)
 \quad\text{and}\quad
 \left|\vartheta_{\lambda,\delta,0}\left(x\right)\right|=\left|\Theta_{\lambda,\delta,0}\left(x,x\right)\right|\lesssim\frac{\delta}{\left|x\right|}.
\end{equation*}

To apply Lemma~\ref{lemB4} directly to the derivative of \eqref{eq-Theta} in $y_i$, we would need to bound $\partial_{y_i}\Gamma^*_{\delta,1}\left(\cdot,y\right)$ in $L^2$ uniformly as $\left|y\right|\downarrow\delta$. We therefore subtract the Kelvin transform of $\psi_\lambda=\Phi_\lambda-\Gamma$ before differentiating. By \eqref{equ6119}, for $j\in\left\{0,1\right\}$ and $0<\left|z\right|\leq2\operatorname{diam}\Omega$, we have
\begin{equation*}
 \left|\partial_\lambda^j\psi_\lambda\left(z\right)\right|\lesssim\left|z\right|,\qquad
 \left|\nabla_z\partial_\lambda^j\psi_\lambda\left(z\right)\right|\lesssim1
 \quad\text{and}\quad
 \left|D_z^2\partial_\lambda^j\psi_\lambda\left(z\right)\right|\lesssim \left|z\right|^{-1}.
\end{equation*}
Let
\begin{equation*}
 \Psi_1\left(x,y\right)=\frac{\delta}{\left|y\right|}\psi_\lambda\left(x-y_1^*\right)
 \quad\text{and}\quad \widehat\Theta_{\lambda,\delta,0}=\Theta_{\lambda,\delta,0}-\Psi_1.
\end{equation*}
Since $\left(-\Delta_x-\lambda\right)\Psi_1=\lambda\Gamma^*_{\delta,1}$ in $\Omega_{\delta,0}$, it follows from \eqref{eq-Theta} that
\begin{equation}\label{eq-Theta1}
\left\{\begin{aligned}
  &\left(-\Delta-\lambda\right) \partial_{y_i}\widehat\Theta_{\lambda,\delta,0}\left(\cdot,y\right)=0\quad\text{in }\Omega_{\delta,0},\\
  &\partial_{y_i}\widehat\Theta_{\lambda,\delta,0}=-\partial_{y_i} \Gamma^*_{\delta,1}-\partial_{y_i}\Psi_1\quad\text{on }\partial\Omega,\\
  &\partial_{y_i}\widehat\Theta_{\lambda,\delta,0}=-\partial_{y_i} H_{\lambda,\Omega}-\partial_{y_i}\Psi_1\quad\text{on }\partial B_\delta\left(0\right).
 \end{aligned}\right.
\end{equation}
By $\left|D_y y_1^*\right|\lesssim\delta^2/\left|y\right|^2$ and $\delta^2/\left|y\right|\leq\delta\leq1$, we obtain
\begin{equation}\label{eq-psi*}
  \left|\partial_{y_i}\partial_\lambda^j\Psi_1\right|\lesssim \frac{\delta}{\left|y\right|^2}\left|x-y_1^*\right|+\frac{\delta^3}{\left|y\right|^3}\lesssim \frac{\delta}{\left|y\right|^2}\quad\text{for}\quad j\in\left\{0,1\right\}.
\end{equation}
Since $\left|x-y_1^*\right|\geq c>0$ on $\partial\Omega$, by \eqref{kelvin} we have
\begin{equation*}
\left|\partial_{y_i} \Gamma^*_{\delta,1}\left(x,y\right)\right| \lesssim \frac{\delta}{\left|y\right|^2\left|x-y_1^*\right|}+\frac{\delta^3}{\left|y\right|^3\left|x-y_1^*\right|^2}\lesssim \frac{\delta}{\left|y\right|^2}
\end{equation*}
for $x\in\partial\Omega$. On the other hand, by the expansion of $H_{\lambda,\Omega}$,
\begin{equation*}
 \sup_{\left|x\right|=\delta}\left|\partial_{y_i}\partial_\lambda^j H_{\lambda,\Omega}\left(x,y\right)\right|\leq C
 \quad\text{for}\quad j\in\left\{0,1\right\}.
\end{equation*}
It follows from Lemma~\ref{lemB4} that
\begin{equation*}
\left|\partial_{y_i}\widehat\Theta_{\lambda,\delta,0}\left(x,y\right)\right|\lesssim \frac{\delta}{\left|x\right|}\left(1+\frac{\delta}{\left|y\right|^2}\right)+\frac{\delta}{\left|y\right|^2}.
\end{equation*}
By \eqref{eq-psi*}, the same estimate holds for $\partial_{y_i}\Theta_{\lambda,\delta,0}$. Taking $y=x$ and using the symmetry of $\Theta_{\lambda,\delta,0}$, we obtain
\begin{equation*}
 \left|\partial_i\vartheta_{\lambda,\delta,0}\left(x\right)\right|=2\left|\left(\partial_{y_i}\Theta_{\lambda,\delta,0}\right)\left(x,x\right)\right|
 \lesssim\frac{\delta}{\left|x\right|^2}.
\end{equation*}

For the mixed derivatives, recall that
\begin{equation*}
 d_{\delta,0}\left(y\right)=\min\left\{1,\left|y\right|-\delta,\operatorname{dist}\left(y,\partial\Omega\right)\right\}.
\end{equation*}
Since $\left|y\right|/2\leq \left|x\right|\leq 3\left|y\right|/2$ for $x\in B_{d_{\delta,0}\left(y\right)/2}\left(y\right)$, we obtain
\begin{equation*}
\left\|\partial_{y_j}\widehat\Theta_{\lambda,\delta,0}\left(\cdot,y\right)\right\|_{L^\infty\left(B_{d_{\delta,0}\left(y\right)/2}\left(y\right)\right)}
\lesssim \frac{\delta}{\left|y\right|}\left(1+\frac{\delta}{\left|y\right|^2}\right)+\frac{\delta}{\left|y\right|^2} \lesssim \frac{\delta}{\left|y\right|^2}.
\end{equation*}
By \eqref{eq-Theta1} and the interior gradient estimate~\cite[Theorem~3.9]{GT}, for $x\in B_{d_{\delta,0}\left(y\right)/4}\left(y\right)$ we have
\begin{equation*}
\left| \nabla_x\partial_{y_j} \widehat\Theta_{\lambda,\delta,0}\left(x,y\right) \right|
\lesssim \frac{\left\|\partial_{y_j}\widehat\Theta_{\lambda,\delta,0}\left(\cdot,y\right)\right\|_{L^\infty\left(B_{d_{\delta,0}\left(y\right)/2}\left(y\right)\right)}}{d_{\delta,0}\left(y\right)}
\lesssim \frac{\delta}{\left|y\right|^2d_{\delta,0}\left(y\right)}.
\end{equation*}
Differentiating $\Psi_1$ in $x$ and $y$ and using the estimates of $\nabla_z\psi_\lambda$ and $D_z^2\psi_\lambda$, we obtain
\begin{equation*}
\left|D_xD_y\Psi_1\left(x,y\right)\right| \lesssim \frac{\delta}{\left|y\right|^2}+\frac{\delta^3}{\left|y\right|^3\left|x-y_1^*\right|}.
\end{equation*}
For such $x$, by $\left|y_1^*\right|\leq\delta$ we have
\begin{equation*}
\left|x-y_1^*\right|\geq \left|y-y_1^*\right|-\left|x-y\right| \geq \left|y\right|-\delta-\frac14d_{\delta,0}\left(y\right)\geq \frac34d_{\delta,0}\left(y\right),
\end{equation*}
which, together with $\delta^2/\left|y\right|\leq1$, implies $\left|D_xD_y\Psi_1\left(x,y\right)\right|\lesssim\delta/\left(\left|y\right|^2d_{\delta,0}\left(y\right)\right)$. Recalling that $\Theta_{\lambda,\delta,0}=\widehat\Theta_{\lambda,\delta,0}+\Psi_1$, we obtain
\begin{equation*}
 \left|\nabla_x\partial_{y_j}\Theta_{\lambda,\delta,0}\left(x,y\right)\right|
 \lesssim\frac{\delta}{\left|y\right|^2d_{\delta,0}\left(y\right)}.
\end{equation*}

Next we estimate the second derivatives in $y$. On $\left|x\right|=\delta$, we have $\delta\left(\left|y\right|-\delta\right)/\left|y\right|\leq\left|x-y_1^*\right|\leq2\delta$. By the chain rule and $\left|D_y^2 y_1^*\right|\lesssim\delta^2/\left|y\right|^3$, we obtain
\begin{gather*}
\left\|D_y^2\left(H_{\lambda,\Omega}+\Psi_1\right)\left(\cdot,y\right)\right\|_{L^\infty\left(\partial B_\delta\left(0\right)\right)} \lesssim 1+\frac{1}{\left|y\right|-\delta},\\
\left\|D_y^2\left(\Gamma^*_{\delta,1}+\Psi_1\right)\left(\cdot,y\right)\right\| _{L^\infty\left(\partial\Omega\right)} \lesssim \frac{\delta}{\left|y\right|^3},
\end{gather*}
and
\begin{equation*}
\left|D_y^2\Psi_1\left(x,y\right)\right| \lesssim \frac{\delta}{\left|y\right|^3} +\frac{\delta^5}{\left|y\right|^5\left|x-y_1^*\right|}.
\end{equation*}
By $\left|x-y_1^*\right|\geq \left|x\right|\left(\left|y\right|-\delta\right)/\left|y\right|$, the last term is bounded by $\delta/\left(\left|x\right|\left(\left|y\right|-\delta\right)\right)$. Applying Lemma~\ref{lemB4} to $D_y^2\widehat\Theta_{\lambda,\delta,0}$ and adding $D_y^2\Psi_1$, we obtain
\begin{equation*}
\left|D_y^2\Theta_{\lambda,\delta,0}\left(x,y\right)\right| \lesssim \frac{\delta}{\left|x\right|} \left(1+\frac{1}{\left|y\right|-\delta}\right)
+\frac{\delta}{\left|y\right|^3}
\end{equation*}
for $x,y\in\Omega_{\delta,0}$.
By symmetry and the chain rule,
\begin{equation*}
\partial_{ij}\vartheta_{\lambda,\delta,0}\left(x\right)=2\left.\left(
\partial_{y_i y_j}\Theta_{\lambda,\delta,0}\left(x,y\right)
+\partial_{x_j y_i}\Theta_{\lambda,\delta,0}\left(x,y\right)\right)\right|_{y=x}.
\end{equation*}
Substituting the preceding two estimates, we obtain
\begin{equation*}
\left|\partial_{ij}\vartheta_{\lambda,\delta,0}\left(x\right)\right|\lesssim\frac{\delta}{\left|x\right|^2 d_{\delta,0}\left(x\right)}.
\end{equation*}
For arbitrary $x,y\in\Omega_{\delta,0}$ we apply the interior gradient estimate to $D_y\widehat\Theta_{\lambda,\delta,0}\left(\cdot,y\right)$ in $B_{d_{\delta,0}\left(x\right)/2}\left(x\right)$. Since $\left|z\right|\geq\left|x\right|/2$ in this ball, we have
\begin{align*}
  \left|D_xD_y\widehat\Theta_{\lambda,\delta,0}\left(x,y\right)\right|\lesssim
  \frac{1}{d_{\delta,0}\left(x\right)}\left(\frac{\delta}{\left|x\right|}
  +\frac{\delta}{\left|y\right|^2}\right).
\end{align*}
Using $\left|x-y_1^*\right|\geq d_{\delta,0}\left(x\right)$ in the estimate for the mixed derivatives of $\Psi_1$, we obtain
\begin{equation*}
  \left|D_xD_y\Theta_{\lambda,\delta,0}\left(x,y\right)\right|\lesssim\frac{1}{d_{\delta,0}\left(x\right)}
  \left(\frac{\delta}{\left|x\right|}+\frac{\delta}{\left|y\right|^2}\right)
\end{equation*}
for $x,y\in\Omega_{\delta,0}$.
Multiplying by $d_{\delta,0}\left(x\right)d_{\delta,0}\left(y\right)$ and noticing that $d_{\delta,0}\left(y\right)\leq\min\left\{1,\left|y\right|-\delta\right\}$, we obtain the desired estimate. Those for the pure derivatives in $x$ follow by symmetry. This proves the lemma for $k=1$ and $j=0$.

For $k\geq2$, we subtract the contributions of all the holes. More precisely, let
\begin{equation*}
  \widehat\Theta_{\lambda,\delta,\boldsymbol P}:=\Theta_{\lambda,\delta,\boldsymbol P}-\sum_{\ell=1}^k\Psi_\ell
\end{equation*}
where
\begin{equation*}
 \Theta_{\lambda,\delta,\boldsymbol P}\left(x,y\right)=G_{\lambda,\Omega}\left(x,y\right)-G_{\lambda,\Omega_{\delta,\boldsymbol P}}\left(x,y\right)-\sum_{\ell=1}^k\Gamma^*_{\delta,\ell}\left(x,y\right)
\end{equation*}
and
\begin{equation*}
\Psi_\ell\left(x,y\right) :=\frac{\delta}{\left|y-P_\ell\right|}\,\psi_\lambda\left(x-y_\ell^*\right).
\end{equation*}

Since $\Gamma^*_{\delta,i}\left(x,y\right)=\Gamma\left(x-y\right)$ for $x\in\partial B_\delta\left(P_i\right)$, for fixed $y\in\Omega_{\delta,\boldsymbol P}$ we have
\begin{equation*}
\left\{\begin{aligned}
  &\left(-\Delta_x-\lambda\right)\widehat\Theta_{\lambda,\delta,\boldsymbol P}=0\quad\text{in }\Omega_{\delta,\boldsymbol P},\\
  &\widehat\Theta_{\lambda,\delta,\boldsymbol P}=-\sum_{\ell=1}^k\left(\Gamma^*_{\delta,\ell}+\Psi_\ell\right)\quad\text{on }\partial\Omega,\\
  &\widehat\Theta_{\lambda,\delta,\boldsymbol P}=-H_{\lambda,\Omega}-\Psi_i -\sum_{\ell\ne i}\left(\Gamma^*_{\delta,\ell}+\Psi_\ell\right)\quad\text{on }\partial B_\delta\left(P_i\right).
 \end{aligned}\right.
\end{equation*}
For $\boldsymbol P$ in a compact subset of $\Omega_k^*$, $\left|x-y_\ell^*\right|\geq c>0$ on $\partial\Omega$ and on $\partial B_\delta\left(P_i\right)$ if $i\ne\ell$. On $\partial B_\delta\left(P_i\right)$, we estimate $H_{\lambda,\Omega}+\Psi_i$ as in the case $k=1$. Thus, for $m\in\left\{0,1,2\right\}$ and $j\in\left\{0,1\right\}$, we obtain
\begin{equation}\label{equb21}
\left\{\begin{aligned}
&\sup_{x\in\partial\Omega} \left| D_y^m\partial_\lambda^j
 \left(\Gamma^*_{\delta,\ell}+\Psi_\ell\right)\left(x,y\right) \right|
 \lesssim \frac{\delta}{\left|y-P_\ell\right|^{m+1}},\\
&\sup_{x\in\partial B_\delta\left(P_i\right)} \left| D_y^m\partial_\lambda^j \left(\Gamma^*_{\delta,\ell}+\Psi_\ell\right)\left(x,y\right) \right|
 \lesssim \frac{\delta}{\left|y-P_\ell\right|^{m+1}}\quad\text{for}\quad \ell\ne i,\\
&\sup_{x\in\partial B_\delta\left(P_i\right)}  \left| D_y^m\partial_\lambda^j \left(H_{\lambda,\Omega}+\Psi_i\right)\left(x,y\right) \right|
 \lesssim 1+\frac{\mathbf 1_{\left\{m=2\right\}}}{\left|y-P_i\right|-\delta}
 \end{aligned}\right.
\end{equation}
uniformly in $\lambda\in I$. For boundary values bounded by one in absolute value on the spheres and vanishing on $\partial\Omega$, we compare the harmonic extension with $\pm\sum_{\ell=1}^k\delta/\left|x-P_\ell\right|$ as in Lemma~\ref{lemB4}. Its $L^2$ norm is therefore $\mathcal O\left(\delta\right)$. Taking $j=0$ in \eqref{equb21} and using \eqref{resol-bound}, we obtain
\begin{equation*}
  \left|D_y^m\widehat\Theta_{\lambda,\delta,\boldsymbol P}\left(x,y\right)\right| \leq C\left[
    \frac{\delta}{r_{\boldsymbol P}\left(x\right)} \left(1+\frac{\mathbf 1_{\left\{m=2\right\}}}{r_{\boldsymbol P}\left(y\right)-\delta}\right)
    +\frac{\delta}{r_{\boldsymbol P}\left(y\right)^{m+1}} \right]
\end{equation*}
for $m\in\left\{0,1,2\right\}$.
On the other hand, by the definition of $\Psi_\ell$,
\begin{equation*}
  \left|D_y^m\Psi_\ell\left(x,y\right)\right| \lesssim  \frac{\delta}{\left|y-P_\ell\right|^{m+1}}\quad\text{for}\quad m\in\left\{0,1\right\}
\end{equation*}
and
\begin{equation*}
  \left|D_y^2\Psi_\ell\left(x,y\right)\right| \lesssim \left( \frac{\delta}{\left|y-P_\ell\right|^3}
      +\frac{\delta^5}{\left|y-P_\ell\right|^5\left|x-y_\ell^*\right|} \right).
\end{equation*}
Since
\begin{equation*}
 \left|x-y_\ell^*\right|\geq \left|x-P_\ell\right|-\frac{\delta^2}{\left|y-P_\ell\right|}\geq\frac{\left|x-P_\ell\right|\left(\left|y-P_\ell\right|-\delta\right)}{\left|y-P_\ell\right|}
\end{equation*}
and $\delta\leq\left|y-P_\ell\right|$, we have
\begin{equation*}
 \frac{\delta^5}{\left|y-P_\ell\right|^5\left|x-y_\ell^*\right|}\leq \frac{\delta}{\left|x-P_\ell\right|\left(\left|y-P_\ell\right|-\delta\right)}\leq
   \frac{\delta}{r_{\boldsymbol P}\left(x\right)\left(r_{\boldsymbol P}\left(y\right)-\delta\right)}.
\end{equation*}
Adding $\sum_{\ell=1}^k D_y^m\Psi_\ell$ to $D_y^m\widehat\Theta_{\lambda,\delta,\boldsymbol P}$ for $m=0,1,2$, respectively, we obtain
\begin{samepage}
\begin{gather*}
  \left|\Theta_{\lambda,\delta,\boldsymbol P}\left(x,y\right)\right|
  \lesssim \left(\frac{\delta}{r_{\boldsymbol P}\left(x\right)}+\frac{\delta}{r_{\boldsymbol P}\left(y\right)}\right),\\
  \left|D_y\Theta_{\lambda,\delta,\boldsymbol P}\left(x,y\right)\right|
  \lesssim  \left(\frac{\delta}{r_{\boldsymbol P}\left(x\right)}+\frac{\delta}{r_{\boldsymbol P}\left(y\right)^2}\right)
\end{gather*}
and
\begin{equation*}
  \left|D_y^2\Theta_{\lambda,\delta,\boldsymbol P}\left(x,y\right)\right| \lesssim \left[ \frac{\delta}{r_{\boldsymbol P}\left(x\right)}
  \left(1+\frac{1}{r_{\boldsymbol P}\left(y\right)-\delta}\right) +\frac{\delta}{r_{\boldsymbol P}\left(y\right)^3} \right].
\end{equation*}
\end{samepage}
Since $r_{\boldsymbol P}\left(z\right)\geq r_{\boldsymbol P}\left(x\right)/2$ for $z\in B_{d_{\delta,\boldsymbol P}\left(x\right)/2}\left(x\right)$, by the interior gradient estimate for $D_y\widehat\Theta_{\lambda,\delta,\boldsymbol P}\left(\cdot,y\right)$, we have
\begin{equation*}
 d_{\delta,\boldsymbol P}\left(x\right)\left|D_xD_y\widehat\Theta_{\lambda,\delta,\boldsymbol P}\left(x,y\right)\right|
 \lesssim \frac{\delta}{r_{\boldsymbol P}\left(x\right)}+\frac{\delta}{r_{\boldsymbol P}\left(y\right)^2}.
\end{equation*}
Moreover, by direct calculation,
\begin{equation*}
  \left|D_xD_y\Psi_\ell\left(x,y\right)\right| \lesssim
  \left( \frac{\delta}{\left|y-P_\ell\right|^2} +\frac{\delta^3}{\left|y-P_\ell\right|^3\left|x-y_\ell^*\right|}\right).
\end{equation*}
Using $\left|x-y_\ell^*\right|\geq d_{\delta,\boldsymbol P}\left(x\right)$, we deduce that
\begin{equation*}
  \left|D_xD_y\Theta_{\lambda,\delta,\boldsymbol P}\left(x,y\right)\right| \lesssim \frac{1}{d_{\delta,\boldsymbol P}\left(x\right)}
  \left(\frac{\delta}{r_{\boldsymbol P}\left(x\right)}+\frac{\delta}{r_{\boldsymbol P}\left(y\right)^2}\right)
\end{equation*}
for $x,y\in\Omega_{\delta,\boldsymbol P}$.
By symmetry, we also have the estimates for $D_x\Theta_{\lambda,\delta,\boldsymbol P}$ and $D_x^2\Theta_{\lambda,\delta,\boldsymbol P}$. Taking $y=x$ and applying the chain rule as for $k=1$, we obtain the estimates for $\vartheta_{\lambda,\delta,\boldsymbol P}$.

It remains to consider $j=1$. For any $k\geq1$, differentiating the equation for $\widehat\Theta_{\lambda,\delta,\boldsymbol P}$ with respect to $\lambda$ and $y$, we have
\begin{equation*}
 \left(-\Delta_x-\lambda\right)D_y^m\partial_\lambda\widehat\Theta_{\lambda,\delta,\boldsymbol P}
 =D_y^m\widehat\Theta_{\lambda,\delta,\boldsymbol P}\quad\text{for}\quad m\in\left\{0,1,2\right\}.
\end{equation*}
By $\int_\Omega r_{\boldsymbol P}\left(x\right)^{-2}\,dx\leq4\pi k\operatorname{diam}\Omega$ and the estimate just obtained for $D_y^m\widehat\Theta_{\lambda,\delta,\boldsymbol P}$,
\begin{equation*}
 \left\|D_y^m\widehat\Theta_{\lambda,\delta,\boldsymbol P}\left(\cdot,y\right)\right\|_{L^2\left(\Omega_{\delta,\boldsymbol P}\right)}
 \lesssim\delta\left(1+\frac{\mathbf1_{\left\{m=2\right\}}}{r_{\boldsymbol P}\left(y\right)-\delta}\right)
 +\frac{\delta}{r_{\boldsymbol P}\left(y\right)^{m+1}}.
\end{equation*}
Since $r_{\boldsymbol P}\left(x\right)\leq\operatorname{diam}\Omega$, we can argue as in Lemma~\ref{lemB4} for $k$ holes. Using \eqref{equb21} with $j=1$, we obtain the same estimates for $D_y^m\partial_\lambda\widehat\Theta_{\lambda,\delta,\boldsymbol P}$ as for $D_y^m\widehat\Theta_{\lambda,\delta,\boldsymbol P}$. For $m=1$, the equation now has a nonzero right-hand side. Thus, in the interior gradient estimate for $d_{\delta,\boldsymbol P}\left(x\right)\left|D_xD_y\partial_\lambda\widehat\Theta_{\lambda,\delta,\boldsymbol P}\left(x,y\right)\right|$ we have the additional term
\begin{equation*}
 d_{\delta,\boldsymbol P}\left(x\right)^2\sup_{B_{d_{\delta,\boldsymbol P}\left(x\right)/2}\left(x\right)}\left|D_y\widehat\Theta_{\lambda,\delta,\boldsymbol P}\left(\cdot,y\right)\right|,
\end{equation*}
which is $\mathcal O\left(\delta/r_{\boldsymbol P}\left(x\right)+\delta/r_{\boldsymbol P}\left(y\right)^2\right)$ since $d_{\delta,\boldsymbol P}\left(x\right)\leq1$. By \eqref{equ6119}, $\partial_\lambda\Psi_\ell$ satisfies the same estimates as $\Psi_\ell$. This completes the proof.
\end{proof}

For the applications in Section~\ref{sec:nonres-holes}, we take $x=P+\eta z$ in Lemma~\ref{lemB2}.
\begin{lemma}\label{lemB3}
Let $P\in\Omega$ and $I$ be as in Lemma~\ref{lemB2}. For a nonempty compact set $K\subset\mathbb R^3\setminus\left\{0\right\}$, set $\bar z=\min_{z\in K}\left|z\right|$. Then for $\lambda\in I$, $z\in K$ and $\delta,\eta>0$ sufficiently small with $\delta\leq\bar z\eta/2$, we have
  \begin{equation}
    g_{\lambda,\Omega_{\delta,P}}\left(P+\eta z\right)-g_{\lambda,\Omega}\left(P\right)=\eta \nabla g_{\lambda,\Omega} \left(P\right)\cdot z +\frac{\delta}{4\pi\left(\eta^2\left|z\right|^2-\delta^2\right)}
    +\widetilde\vartheta_{\lambda,\delta,\eta}\left(z\right),
  \end{equation}
where $\left\|\widetilde\vartheta_{\lambda,\delta,\eta}\right\|_{C^2\left(K\right)}\lesssim\eta^2+\delta/\eta$ uniformly in $\lambda,\delta$ and $\eta$.
\end{lemma}
\begin{proof}
Let $x=P+\eta z$. Since $\left|x-P\right|\geq\bar z\eta$ and $d_{\delta,P}\left(x\right)\geq c_K\eta$, by Lemma~\ref{lemB2} we have
\begin{equation*}
 \sum_{m=0}^2\eta^m\left|D_x^m\vartheta_{\lambda,\delta,P}\left(P+\eta z\right)\right|
 \lesssim\frac{\delta}{\eta}.
\end{equation*}
By Taylor's formula at $P$, the remainder after the linear term in $g_{\lambda,\Omega}\left(P+\eta z\right)$ is $\mathcal O\left(\eta^2\right)$ in $C^2\left(K\right)$. This and the formula for the Robin function in Lemma~\ref{lemB2} prove the result.
\end{proof}

\begin{lemma}\label{lemB5}
Let $I$ be as in Lemma~\ref{lemB2}. Fix $\left(P_1^0,\ldots,P_k^0\right)\in\Omega_k^*$ and a unit vector $\nu\in\mathbb R^3$. Given a nonempty compact set $K\subset\left(\mathbb R^3\setminus\left\{0\right\}\right)^k$, we write $\bar z=\min_{\boldsymbol z\in K}\min_{1\leq i\leq k}\left|z_i\right|>0$. For $h\in\mathbb R$ and $\delta,\eta>0$, we set
\begin{equation*}
  P_i=P_i^0+h\nu,\qquad \xi_i=P_i+\eta z_i\quad\text{and}\quad
  \Omega_{\delta,h}:=\Omega\setminus\bigcup_{\ell=1}^k\overline{B_\delta\left(P_\ell\right)}.
\end{equation*}
Then there exist $h_0,\eta_0,\delta_0>0$ such that, for $\lambda\in I$, $\boldsymbol z\in K$, $\left|h\right|<h_0$, $0<\eta<\eta_0$ and $0<\delta<\delta_0$ with $\delta\leq\bar z\eta/2$, we have
\begin{equation*}
\begin{aligned}
 g_{\lambda,\Omega_{\delta,h}}\left(\xi_i\right)-g_{\lambda,\Omega}\left(P_i^0\right)=\nabla g_{\lambda,\Omega}\left(P_i^0\right)\cdot\left(h\nu+\eta z_i\right)+\frac{\delta}{4\pi\left(\eta^2\left|z_i\right|^2-\delta^2\right)}+\overline\vartheta^{ii}\left(\boldsymbol z\right),
\end{aligned}
\end{equation*}
for $1\leq i\leq k$, and for $i\ne j$,
\begin{equation*}
\begin{aligned}
  G_{\lambda,\Omega_{\delta,h}}\left(\xi_i,\xi_j\right)  -G_{\lambda,\Omega}\left(P_i^0,P_j^0\right)
  &=\nabla_x G_{\lambda,\Omega}\left(P_i^0,P_j^0\right)  \cdot\left(h\nu+\eta z_i\right)\\
  &\quad+\nabla_y G_{\lambda,\Omega}\left(P_i^0,P_j^0\right) \cdot\left(h\nu+\eta z_j\right)
   +\overline\vartheta^{ij}\left(\boldsymbol z\right),
\end{aligned}
\end{equation*}
where
\begin{equation*}
  \left\|\overline\vartheta^{ij}\right\|_{C^2\left(K\right)} \lesssim \left(h^2+\eta^2+\frac{\delta}{\eta}\right)
   \quad\text{for}\quad 1\leq i,j\leq k,
\end{equation*}
uniformly in $\lambda,\delta,h$ and $\eta$.
\end{lemma}
\begin{proof}
For $\left|h\right|$ small, the points $P_i$ stay apart and away from $\partial\Omega$. As in the proof of Lemma~\ref{lemB3}, $r_{\boldsymbol P}\left(\xi_i\right)\geq\bar z\eta$ and $d_{\delta,\boldsymbol P}\left(\xi_i\right)\geq c_K\eta$. Since each derivative with respect to $z_i$ contributes a factor $\eta$, by Lemma~\ref{lemB2} we obtain
\begin{equation*}
 \left\|\Theta_{\lambda,\delta,\boldsymbol P}\left(\xi_i,\xi_j\right)\right\|_{C^2\left(K\right)}
 \lesssim\frac{\delta}{\eta}
\end{equation*}
for all $1\leq i,j\leq k$. For $i=j$, we keep $\Gamma^*_{\delta,i}\left(\xi_i,\xi_i\right)$ since all the other Kelvin terms are $\mathcal O\left(\delta\right)$ in $C^2\left(K\right)$.

Let $i\ne j$. For each $\ell$, by symmetry we may assume that $\left|\xi_i-P_\ell\right|\geq c>0$. Then $\left|\xi_i-\left(\xi_j\right)_\ell^*\right|\geq c/2$. Differentiating the formula for $\Gamma^*_{\delta,\ell}$ with respect to $\boldsymbol z$ up to order two, we obtain
\begin{equation*}
 \left\|\Gamma^*_{\delta,\ell}\left(\xi_i,\xi_j\right)\right\|_{C^2\left(K\right)}\lesssim\frac{\delta}{\eta}.
\end{equation*}
Finally, we expand $g_{\lambda,\Omega}$ at $P_i^0$ and $G_{\lambda,\Omega}$ at $\left(P_i^0,P_j^0\right)$, respectively. Both Taylor remainders are $\mathcal O\left(h^2+\eta^2\right)$ in $C^2\left(K\right)$, which completes the proof.
\end{proof}

\subsection{The resonant case}
The eigenvalue $\lambda_\kappa\left[\Omega\right]$ may split when we remove the balls. By Lemma~\ref{B1}$\left(ii\right)$, the sum of the eigenspaces corresponding to all eigenvalues in $J$ has dimension $m_\kappa$. For $\lambda\in J$, we denote by $G^\perp_{\lambda,\Omega_{\delta,\boldsymbol P}}$ the Green function of $-\Delta-\lambda$ on the orthogonal complement of this sum in $L^2\left(\Omega_{\delta,\boldsymbol P}\right)$ and by $g^\perp_{\lambda,\Omega_{\delta,\boldsymbol P}}$ the restriction of $\Gamma\left(x-y\right)-G^\perp_{\lambda,\Omega_{\delta,\boldsymbol P}}\left(x,y\right)$ to the diagonal.

\begin{lemma}\label{lemB6}
Let $J$ be given by \eqref{def-J}. For $\delta>0$ sufficiently small, $\lambda\in J$ and $x,y\in\Omega_{\delta,\boldsymbol P}$ with $x\ne y$, we have
\begin{equation}\label{exp-resgreen}
 G^\perp_{\lambda,\Omega_{\delta,\boldsymbol P}}\left(x,y\right) =
 G^\perp_{\lambda,\Omega}\left(x,y\right)  -\sum_{\ell=1}^k\Gamma^*_{\delta,\ell}\left(x,y\right) -\Theta^\perp_{\lambda,\delta,\boldsymbol P}\left(x,y\right),
\end{equation}
where $\Gamma^*_{\delta,\ell}$ is as in Lemma~\ref{lemB2}. For $j\in\left\{0,1\right\}$ and $\left|\alpha\right|+\left|\beta\right|\leq2$, the remainder satisfies
\begin{equation}\label{exp-resgreen1}
 d_{\delta,\boldsymbol P}\left(x\right)^{\left|\alpha\right|}  d_{\delta,\boldsymbol P}\left(y\right)^{\left|\beta\right|}
  \left|D_x^\alpha D_y^\beta\partial_\lambda^j  \Theta^\perp_{\lambda,\delta,\boldsymbol P}\left(x,y\right)\right| \lesssim
  \frac{\delta}{r_{\boldsymbol P}\left(x\right)} +\frac{\delta}{r_{\boldsymbol P}\left(y\right)},
\end{equation}
for all $x,y\in\Omega_{\delta,\boldsymbol P}$, where $r_{\boldsymbol P}$ and $d_{\delta,\boldsymbol P}$ are given in Lemma~\ref{lemB2}.

In particular, for $x\in\Omega_{\delta,\boldsymbol P}$,
\begin{equation}\label{exp-resrobin}
 g^\perp_{\lambda,\Omega_{\delta,\boldsymbol P}}\left(x\right) = g^\perp_{\lambda,\Omega}\left(x\right)
 +\sum_{\ell=1}^k \frac{\delta}{4\pi\left(\left|x-P_\ell\right|^2-\delta^2\right)} +\vartheta^\perp_{\lambda,\delta,\boldsymbol P}\left(x\right),
\end{equation}
where
$\vartheta^\perp_{\lambda,\delta,\boldsymbol P}\left(x\right)  =\Theta^\perp_{\lambda,\delta,\boldsymbol P}\left(x,x\right)$.
For $j\in\left\{0,1\right\}$, we have
\begin{equation*}
 \left|\partial_\lambda^j  \vartheta^\perp_{\lambda,\delta,\boldsymbol P}\left(x\right)\right|
 \lesssim \frac{\delta}{r_{\boldsymbol P}\left(x\right)}\quad\text{and}\quad
 \left|\nabla_x\partial_\lambda^j \vartheta^\perp_{\lambda,\delta,\boldsymbol P}\left(x\right)\right|
  \lesssim \frac{\delta}{r_{\boldsymbol P}\left(x\right)^2}
\end{equation*}
and
\begin{equation*}
  \left|D_x^2\partial_\lambda^j \vartheta^\perp_{\lambda,\delta,\boldsymbol P}\left(x\right)\right|
  \lesssim \frac{\delta}{r_{\boldsymbol P}\left(x\right)^2d_{\delta,\boldsymbol P}\left(x\right)}.
\end{equation*}
These estimates hold uniformly for $\lambda\in J$, $\boldsymbol P$ in any compact subset of $\Omega_k^*$ and $\delta>0$ sufficiently small.
\end{lemma}
\begin{proof}
Let $\rho_1,\ldots,\rho_{m_\kappa}$ be the eigenvalues of $-\Delta_{\Omega_{\delta,\boldsymbol P}}$ in $J$, counted with multiplicity, and $u_1,\ldots,u_{m_\kappa}$ the corresponding $L^2$-orthonormal eigenfunctions. Denote by $\Pi_{\delta,\boldsymbol P}$ the orthogonal projection onto $\operatorname{span}\left\{u_1,\ldots,u_{m_\kappa}\right\}$ in the $x$ variable.

For $y\in\Omega_{\delta,\boldsymbol P}$, it follows from \eqref{hilbert-green} and \eqref{exp-resgreen} that
\begin{equation*}
\left\{\begin{aligned}
  &\left(-\Delta_x-\lambda\right)\Theta^\perp_{\lambda,\delta,\boldsymbol P}\left(x,y\right)
 =\lambda\sum_{j=1}^k\Gamma^*_{\delta,j}\left(x,y\right)+\mathfrak R_{\delta,\boldsymbol P}\left(x,y\right)
\quad\text{in }\Omega_{\delta,\boldsymbol P},\\
  &\Theta^\perp_{\lambda,\delta,\boldsymbol P}\left(x,y\right)=-\sum_{j=1}^k\Gamma^*_{\delta,j}\left(x,y\right)\quad\text{on }\partial\Omega,\\
  &\Theta^\perp_{\lambda,\delta,\boldsymbol P}\left(x,y\right)=-H^\perp_{\lambda,\Omega}\left(x,y\right)-\sum_{j\ne i}\Gamma^*_{\delta,j}\left(x,y\right)
\quad\text{on }\partial B_\delta\left(P_i\right).
 \end{aligned}\right.
\end{equation*}
Here
\begin{equation*}
 \mathfrak R_{\delta,\boldsymbol P}\left(x,y\right)
 :=\sum_{i=1}^{m_\kappa}u_i\left(x\right)u_i\left(y\right)-\sum_{\ell=1}^{m_\kappa}e_{\kappa,\ell}\left(x\right)e_{\kappa,\ell}\left(y\right)
\end{equation*}
is the difference of the two spectral projection kernels and is independent of $\lambda\in J$. We write $\Theta^\perp_{\lambda,\delta,\boldsymbol P}=\Theta_1^\perp+\Theta_2^\perp$ with
\begin{samepage}
\begin{equation*}
 \Theta_1^\perp =\left(1-\Pi_{\delta,\boldsymbol P}\right)\Theta^\perp_{\lambda,\delta,\boldsymbol P}
\end{equation*}
and
\begin{equation*}
 \Theta_2^\perp\left(x,y\right)=\sum_{i=1}^{m_\kappa}u_i\left(x\right)\int_{\Omega_{\delta,\boldsymbol P}}\Theta^\perp_{\lambda,\delta,\boldsymbol P}\left(z,y\right)u_i\left(z\right)\,dz.
\end{equation*}
\end{samepage}

We first estimate $\mathfrak R_{\delta,\boldsymbol P}$. Extend $u_i$ by zero to $\Omega$ and let $c_{i,\ell}=\int_\Omega u_i e_{\kappa,\ell}\,dx$. Applying Green's formula to $u_i$ and $G^\perp_{\rho_i,\Omega}\left(\cdot,y\right)$, also when $\rho_i=\lambda_\kappa\left[\Omega\right]$, we obtain for $y\in\Omega_{\delta,\boldsymbol P}$
\begin{equation*}
 \begin{aligned}
 A_i\left(y\right):=u_i\left(y\right)-\sum_{\ell=1}^{m_\kappa}c_{i,\ell}e_{\kappa,\ell}\left(y\right)=\sum_{j=1}^k\int_{\partial B_\delta\left(P_j\right)}
 G^\perp_{\rho_i,\Omega}\left(x,y\right)\,\partial_{\mathbf n} u_i\left(x\right)\,dS_x,
 \end{aligned}
\end{equation*}
where $\mathbf n$ is the outward unit normal to $\Omega_{\delta,\boldsymbol P}$. As in the proof of Lemma~\ref{B1}, by the $L^2$--$L^\infty$ estimate for $\left(-\Delta_{\Omega_{\delta,\boldsymbol P}}\right)^{-1}$, we have
$\left\|u_i\right\|_{L^\infty\left(\Omega_{\delta,\boldsymbol P}\right)}\leq C\rho_i\left\|u_i\right\|_{L^2\left(\Omega_{\delta,\boldsymbol P}\right)}\leq C$.
Let $v\left(z\right)=u_i\left(P_j+\delta z\right)$. Since $-\Delta v=\delta^2\rho_i v$ in $1<\left|z\right|<3$ and $v=0$ on $\left|z\right|=1$, it follows from the boundary estimates that
\begin{equation*}
 \left\|v\right\|_{C^2\left(\left\{1\leq \left|z\right|\leq2\right\}\right)}\leq C
 \quad\text{and}\quad
 \sup_{\partial B_\delta\left(P_j\right)}\left|\partial_{\mathbf n} u_i\right|\leq C/\delta.
\end{equation*}
For $y\ne x$, it follows from Lemma~\ref{lemA1} and the interior and boundary estimates that $\left|D_y^\beta G^\perp_{\rho_i,\Omega}\left(x,y\right)\right|\lesssim\left|x-y\right|^{-1-\left|\beta\right|}$ for $\left|\beta\right|\leq2$. If $r_{\boldsymbol P}\left(y\right)\geq2\delta$, then $\left|x-y\right|\geq\left|y-P_j\right|/2$ for $x\in\partial B_\delta\left(P_j\right)$. Hence,
\begin{equation*}
 \left|D_y^\beta A_i\right|  \lesssim \frac{1}{\delta}\sum_{j=1}^k
 \int_{\partial B_\delta\left(P_j\right)}\frac{dS_x}{\left|x-y\right|^{1+\left|\beta\right|}}
 \lesssim \sum_{j=1}^k\frac{\delta}{\left|y-P_j\right|^{1+\left|\beta\right|}}
 \lesssim \frac{\delta}{r_{\boldsymbol P}\left(y\right)^{1+\left|\beta\right|}}.
\end{equation*}
For $\delta<r_{\boldsymbol P}\left(y\right)<2\delta$, by the $C^2$ estimate for $v$ and the smoothness of $e_{\kappa,\ell}$, we have
\begin{equation*}
 \left|D_y^\beta A_i\right|  \lesssim \delta^{-\left|\beta\right|}+1 \lesssim \frac{\delta}{r_{\boldsymbol P}\left(y\right)^{1+\left|\beta\right|}}.
\end{equation*}
Since $A_i$ is bounded in the balls $B_\delta\left(P_j\right)$, we also have
\begin{equation*}
 \left\|A_i\right\|_{L^2\left(\Omega\right)}^2
 \lesssim\delta^3+\delta^2\sum_{j=1}^k\int_\Omega\frac{dy}{\left|y-P_j\right|^2}
 \lesssim\delta^2.
\end{equation*}
We have therefore proved that
\begin{samepage}
\begin{equation}\label{eigproj-est}
 \left\|A_i\right\|_{L^2\left(\Omega\right)}\lesssim \delta
 \quad\text{and}\quad
 \left|D_y^\beta A_i\left(y\right)\right|\lesssim
 \frac{\delta}{r_{\boldsymbol P}\left(y\right)^{1+\left|\beta\right|}}
\end{equation}
for $\left|\beta\right|\leq 2$ and $y\in\Omega_{\delta,\boldsymbol P}$.
\end{samepage}
The matrix $C=\left(c_{i,\ell}\right)$ is square by Lemma~\ref{B1}$\left(ii\right)$. By orthogonality,
\begin{equation*}
 CC^T=\operatorname{Id}-
 \left(\int_\Omega A_i A_{i'}\,dx\right)_{i,i'}
 =\operatorname{Id}+\mathcal O\left(\delta^2\right).
\end{equation*}
As $C^TC$ and $CC^T$ have the same eigenvalues, $C^TC=\operatorname{Id}+\mathcal O\left(\delta^2\right)$. Substituting $u_i=A_i+\sum_\ell c_{i,\ell}e_{\kappa,\ell}$ first in $y$ and then in $x$, we obtain
\begin{equation*}
 \begin{aligned}
 D_y^\beta\mathfrak R_{\delta,\boldsymbol P}\left(x,y\right)
 &=\sum_{i=1}^{m_\kappa}u_i\left(x\right)D_y^\beta A_i\left(y\right)
 +\sum_{i,\ell=1}^{m_\kappa}A_i\left(x\right)c_{i,\ell}D_y^\beta e_{\kappa,\ell}\left(y\right)\\
 &\quad+\sum_{t,\ell=1}^{m_\kappa}
 \left(C^TC-\operatorname{Id}\right)_{t\ell}e_{\kappa,t}\left(x\right)D_y^\beta e_{\kappa,\ell}\left(y\right).
 \end{aligned}
\end{equation*}
Thus, by \eqref{eigproj-est}, for $\left|\beta\right|\leq2$,
\begin{equation*}
 \left|D_y^\beta \mathfrak R_{\delta,\boldsymbol P} \right|
 \lesssim \frac{\delta}{r_{\boldsymbol P}\left(x\right)} +\frac{\delta}{r_{\boldsymbol P}\left(y\right)^{1+\left|\beta\right|}}.
\end{equation*}

\medskip
Let $W=\Theta_1^\perp-\sum_\ell\Psi_\ell$ with $\Psi_\ell$ as in the proof of Lemma~\ref{lemB2}. Then
\begin{equation*}
 \left(1-\Pi_{\delta,\boldsymbol P}\right)\left(-\Delta_x-\lambda\right)W
=\left(1-\Pi_{\delta,\boldsymbol P}\right)\mathfrak R_{\delta,\boldsymbol P}
\end{equation*}
and
\begin{equation*}
 \Pi_{\delta,\boldsymbol P} W=-\Pi_{\delta,\boldsymbol P}\sum_{\ell=1}^k\Psi_\ell.
\end{equation*}
Since $\Theta_2^\perp$ vanishes on $\partial\Omega_{\delta,\boldsymbol P}$, $W$ has the same boundary values as $\widehat\Theta_{\lambda,\delta,\boldsymbol P}$ with $H^\perp_{\lambda,\Omega}$ in place of $H_{\lambda,\Omega}$. Thus, \eqref{equb21} still holds by Lemma~\ref{lemA2}. For $m=\left|\beta\right|\leq2$, let $h_\beta$ be harmonic in $\Omega_{\delta,\boldsymbol P}$ with $h_\beta=D_y^\beta W$ on $\partial\Omega_{\delta,\boldsymbol P}$. As in the proof of Lemma~\ref{lemB2},
\begin{equation*}
 \left|h_\beta\left(x\right)\right|\lesssim
 \frac{\delta}{r_{\boldsymbol P}\left(x\right)}
 \left(1+\frac{\mathbf1_{\left\{m=2\right\}}}{r_{\boldsymbol P}\left(y\right)-\delta}\right)
 +\frac{\delta}{r_{\boldsymbol P}\left(y\right)^{m+1}}.
\end{equation*}
Since $D_y^\beta W-h_\beta=0$ on $\partial\Omega_{\delta,\boldsymbol P}$, we have
\begin{equation*}
 \left(-\Delta_x-\lambda\right)\left(1-\Pi_{\delta,\boldsymbol P}\right)\left(D_y^\beta W-h_\beta\right)
 =\left(1-\Pi_{\delta,\boldsymbol P}\right)\left(D_y^\beta\mathfrak R_{\delta,\boldsymbol P}+\lambda h_\beta\right).
\end{equation*}
By the spectral gap in Lemma~\ref{B1}$\left(ii\right)$ and the resolvent identity in the proof of $\left(i\right)$, we obtain on $\ker\Pi_{\delta,\boldsymbol P}$ the same $L^2$--$L^\infty$ estimate as in \eqref{resol-bound}. Hence,
\begin{equation*}
 \left\|\left(1-\Pi_{\delta,\boldsymbol P}\right)\left(D_y^\beta W-h_\beta\right)\right\|_{L^\infty\left(\Omega_{\delta,\boldsymbol P}\right)}
 \lesssim \left\|D_y^\beta\mathfrak R_{\delta,\boldsymbol P}\left(\cdot,y\right)\right\|_{L^2\left(\Omega_{\delta,\boldsymbol P}\right)}
 +\left\|h_\beta\right\|_{L^2\left(\Omega_{\delta,\boldsymbol P}\right)}.
\end{equation*}
Since $r_{\boldsymbol P}^{-1}$ is bounded in $L^2\left(\Omega\right)$, both norms on the right satisfy the estimate for $h_\beta$ with $\delta$ in place of $\delta/r_{\boldsymbol P}\left(x\right)$. On the other hand, $\left\|\Pi_{\delta,\boldsymbol P}f\right\|_\infty\lesssim\left\|f\right\|_2$ by the uniform bound for $u_i$. Using the estimates for $D_y^\beta\Psi_\ell$ in the proof of Lemma~\ref{lemB2} and the uniform $L^2$ bound for $\left|x-y_\ell^*\right|^{-1}$, we obtain
\begin{equation*}
 \left\|\Pi_{\delta,\boldsymbol P} D_y^\beta W\right\|_\infty
 \lesssim\sum_{\ell=1}^k\left\|D_y^\beta\Psi_\ell\left(\cdot,y\right)\right\|_2
 \lesssim\frac{\delta}{r_{\boldsymbol P}\left(y\right)^{m+1}}.
\end{equation*}
Since
\begin{equation*}
 D_y^\beta W
 =\left(1-\Pi_{\delta,\boldsymbol P}\right)\left(D_y^\beta W-h_\beta\right)
  +h_\beta-\Pi_{\delta,\boldsymbol P}h_\beta+\Pi_{\delta,\boldsymbol P}D_y^\beta W,
\end{equation*}
$D_y^\beta W$ satisfies the same pointwise estimate as $h_\beta$.
Differentiating the projected equation for $W$ in $\lambda$, we replace $\mathfrak R_{\delta,\boldsymbol P}$ by $W$, while \eqref{equb21} still holds for the boundary data. Applying the preceding argument to $\partial_\lambda W$ and using the estimates for $D_y^\beta W$ and $D_y^\beta\partial_\lambda^j\Psi_\ell$, we obtain
\begin{samepage}
\begin{equation*}
 \left|D_y^\beta\partial_\lambda^j\Theta_1^\perp\left(x,y\right)\right|
 \lesssim
 \frac{\delta}{r_{\boldsymbol P}\left(x\right)}
 \left(1+
 \frac{\mathbf{1}_{\left\{\left|\beta\right|=2\right\}}}{r_{\boldsymbol P}\left(y\right)-\delta}\right)
 +\frac{\delta}{r_{\boldsymbol P}\left(y\right)^{1+\left|\beta\right|}}
\end{equation*}
for $\left|\beta\right|\leq 2$ and $j\in\left\{0,1\right\}$.
\end{samepage}

\medskip
It remains to estimate $\Theta_2^\perp$. Multiplying \eqref{exp-resgreen} by $u_i$ and integrating in $x$, we obtain by orthogonality
{\small\begin{equation}
 \begin{aligned}
 \int_{\Omega_{\delta,\boldsymbol P}}\Theta^\perp_{\lambda,\delta,\boldsymbol P}\left(x,y\right)u_i\left(x\right)\,dx
=\int_{\Omega_{\delta,\boldsymbol P}} G^\perp_{\lambda,\Omega}\left(x,y\right)u_i\left(x\right)\,dx-\sum_{\ell=1}^k\int_{\Omega_{\delta,\boldsymbol P}}\Gamma^*_{\delta,\ell}\left(x,y\right)u_i\left(x\right)\,dx.
 \end{aligned}
\end{equation}}
The first integral on the right is $F_i\left(y\right)=\int_\Omega G^\perp_{\lambda,\Omega}\left(x,y\right)A_i\left(x\right)\,dx$ since $G^\perp_{\lambda,\Omega}\left(\cdot,y\right)\perp\Xi_\kappa$.
By Lemma~\ref{lemA1} and \eqref{eigproj-est}, $\left\|F_i\right\|_\infty\lesssim\left\|A_i\right\|_{L^2\left(\Omega\right)}\lesssim\delta$. Since $A_i\perp\Xi_\kappa$, we have
\begin{equation*}
 \left(-\Delta-\lambda\right)F_i=A_i
 \quad\text{and}\quad
 \left(-\Delta-\lambda\right)\partial_\lambda F_i=F_i
 \qquad\text{in }\Omega,
\end{equation*}
with zero Dirichlet boundary conditions. Applying Lemma~\ref{lemA1} once more, we have $\left\|\partial_\lambda F_i\right\|_\infty\lesssim\left\|F_i\right\|_2\lesssim\delta$ since $F_i,\partial_\lambda F_i\perp\Xi_\kappa$. Since $u_i$ has zero trace on the holes, its extension has weak gradient zero there. Thus, by \eqref{eigproj-est} and the definition of $A_i$,
\begin{equation*}
 \left\|A_i\right\|_{L^\infty\left(B_{r_{\boldsymbol P}\left(y\right)/4}\left(y\right)\cap\Omega\right)}
 +r_{\boldsymbol P}\left(y\right)\left\|\nabla A_i\right\|_{L^\infty\left(B_{r_{\boldsymbol P}\left(y\right)/4}\left(y\right)\cap\Omega\right)}
 \lesssim\delta/r_{\boldsymbol P}\left(y\right).
\end{equation*}
Rescaling about $y$ by $r_{\boldsymbol P}\left(y\right)$ and applying the interior or boundary Schauder estimates first to $F_i$ and then to $\partial_\lambda F_i$, we obtain
\begin{equation*}
 \left|D_y^\beta\partial_\lambda^j F_i\left(y\right)\right|\lesssim \delta r_{\boldsymbol P}\left(y\right)^{-\left|\beta\right|}
\quad\text{for}\quad\left|\beta\right|\leq2\quad\text{and}\quad j\in\left\{0,1\right\}.
\end{equation*}

For the integrals involving $\Gamma^*_{\delta,\ell}$, let $V_i\left(q\right)=\int_{\Omega_{\delta,\boldsymbol P}}\Gamma\left(x-q\right)u_i\left(x\right)\,dx$. Since $\Gamma,\nabla\Gamma\in L^1_{\mathrm{loc}}\left(\mathbb R^3\right)$, $\left|V_i\left(q\right)\right|+\left|\nabla V_i\left(q\right)\right|\leq C$ for $q\in\Omega$. Moreover, $\left\|\nabla u_i\right\|_\infty\lesssim\delta^{-1}$ by the boundary estimates on the rescaled annuli and the usual estimates away from the holes. Integrating by parts and using $u_i=0$ on $\partial\Omega_{\delta,\boldsymbol P}$, we obtain
\begin{equation*}
 \left|D^2V_i\left(q\right)\right|\lesssim\int_{\Omega_{\delta,\boldsymbol P}}\left|x-q\right|^{-2}\left|\nabla u_i\left(x\right)\right|\,dx\lesssim\delta^{-1}.
\end{equation*}
Recalling that $\left|D_y^a y_\ell^*\right|\lesssim\delta^2/\left|y-P_\ell\right|^{1+a}$ for $a\in\left\{1,2\right\}$, we have
\begin{equation*}
 \left|D_y^\beta\left(\frac{\delta}{\left|y-P_\ell\right|}V_i\left(y_\ell^*\right)\right)\right|
 \lesssim\frac{\delta}{\left|y-P_\ell\right|^{1+\left|\beta\right|}}\quad\text{for}\quad\left|\beta\right|\leq2.
\end{equation*}
Indeed, the term containing $D^2V_i$ is bounded by $C\delta^4/\left|y-P_\ell\right|^5\lesssim\delta/\left|y-P_\ell\right|^3$ since $\left|y-P_\ell\right|\geq\delta$. As $\Gamma^*_{\delta,\ell}$ is independent of $\lambda$, it follows from the estimates for $F_i$ and $V_i$ that
\begin{equation*}
 \left|D_y^\beta\partial_\lambda^j\Theta_2^\perp\left(x,y\right)\right|
 \lesssim\frac{\delta}{r_{\boldsymbol P}\left(y\right)^{1+\left|\beta\right|}}
\quad\text{for}\quad\left|\beta\right|\leq2\quad\text{and}\quad j\in\left\{0,1\right\}.
\end{equation*}
This, together with the estimate for $\Theta_1^\perp$, implies that
\begin{equation*}
 \left|D_y^\beta\partial_\lambda^j\Theta^\perp_{\lambda,\delta,\boldsymbol P}\left(x,y\right)\right|
 \lesssim\frac{\delta}{r_{\boldsymbol P}\left(x\right)}
 \left(1+\frac{\mathbf 1_{\left\{\left|\beta\right|=2\right\}}}{r_{\boldsymbol P}\left(y\right)-\delta}\right)
 +\frac{\delta}{r_{\boldsymbol P}\left(y\right)^{1+\left|\beta\right|}}.
\end{equation*}

\medskip
For the mixed derivatives, we use $\left(-\Delta_x-\lambda\right)\left(\Theta^\perp_{\lambda,\delta,\boldsymbol P}-\sum_\ell\Psi_\ell\right)=\mathfrak R_{\delta,\boldsymbol P}$. Differentiating in $y$ and applying the interior gradient estimate on $B_{d_{\delta,\boldsymbol P}\left(x\right)/2}\left(x\right)$ as in Lemma~\ref{lemB2}, we obtain
\begin{equation*}
 d_{\delta,\boldsymbol P}\left(x\right)\left|D_xD_y\partial_\lambda^j\Theta^\perp_{\lambda,\delta,\boldsymbol P}\left(x,y\right)\right|
 \lesssim \frac{\delta}{r_{\boldsymbol P}\left(x\right)}+\frac{\delta}{r_{\boldsymbol P}\left(y\right)^2}.
\end{equation*}
Here, for $j=1$, we used the fact that $D_y\left(\Theta^\perp_{\lambda,\delta,\boldsymbol P}-\sum_\ell\Psi_\ell\right)$ satisfies the same estimate as $D_y\mathfrak R_{\delta,\boldsymbol P}$. By symmetry, \eqref{exp-resgreen1} follows. Taking $y=x$ in the regular parts and applying the chain rule as in the proof of Lemma~\ref{lemB2}, we obtain \eqref{exp-resrobin} and the estimates for $\vartheta^\perp_{\lambda,\delta,\boldsymbol P}$.
\end{proof}

In Section~\ref{sec:res-holes}, we remove two balls near each $P_i^0$. As the distance between their centers tends to zero, we need to estimate the constant in the second inequality of \eqref{equb21} in terms of this distance.

\begin{lemma}\label{lemB7}
Let $\left(P_1^0,\ldots,P_k^0\right)\in\Omega_k^*$ and let $\nu\in\mathbb R^3$ be a unit vector. For a nonempty compact set $K\subset\left(\mathbb R^3\right)^k$, $s,\delta,\eta>0$ and $\boldsymbol z\in K$, let
\begin{equation*}
 P_{i,+}=P_i^0+s\nu,\qquad P_{i,-}=P_i^0-s\nu\quad\text{and}\quad \xi_i=P_{i}^0+\eta z_i\quad\text{for}\quad 1\leq i\leq k,
\end{equation*}
and set
\begin{equation*}
 \Omega_{\delta,s}
 :=\Omega\setminus
 \bigcup_{i=1}^k
 \left(
   \overline{B_\delta\left(P_{i,+}\right)}
   \cup
   \overline{B_\delta\left(P_{i,-}\right)}
 \right)
\end{equation*}
and
\begin{equation*}
 d_K\left(s,\eta\right) :=\min_{\boldsymbol z\in K,1\leq i\leq k} \left\{\left|\eta z_i-s\nu\right|,\ \left|\eta z_i+s\nu\right|\right\}.
\end{equation*}
There exist $s_0,\eta_0>0$ such that, for $0<s<s_0$, $0<\eta<\eta_0$, $0<\delta\leq\min\left\{s,d_K\left(s,\eta\right)\right\}/4$, $\lambda\in J$ and $\boldsymbol z\in K$, we have
\begin{equation*}
\begin{aligned}
 g^\perp_{\lambda,\Omega_{\delta,s}}\left(\xi_i\right)-g^\perp_{\lambda,\Omega}\left(P_i^0\right)
 &=\eta\nabla g^\perp_{\lambda,\Omega}\left(P_i^0\right)\cdot z_i
 +\frac{\delta}{4\pi\left(\left|\eta z_i-s\nu\right|^2-\delta^2\right)}\\
 &\quad+\frac{\delta}{4\pi\left(\left|\eta z_i+s\nu\right|^2-\delta^2\right)}
 +\mathcal R^{ii}\left(\boldsymbol z\right)
\end{aligned}
\end{equation*}
for $1\leq i\leq k$ and
\begin{equation*}
\begin{aligned}
 G^\perp_{\lambda,\Omega_{\delta,s}}\left(\xi_i,\xi_j\right)-G^\perp_{\lambda,\Omega}\left(P_i^0,P_j^0\right)
 &=\eta\nabla_xG^\perp_{\lambda,\Omega}\left(P_i^0,P_j^0\right)\cdot z_i\\
 &\quad+\eta\nabla_yG^\perp_{\lambda,\Omega}\left(P_i^0,P_j^0\right)\cdot z_j
 +\mathcal R^{ij}\left(\boldsymbol z\right)
\end{aligned}
\end{equation*}
for $i\ne j$, where
\begin{equation}\label{error-hole}
\left\|\mathcal R^{ij}\right\|_{C^2\left(K\right)}\lesssim \eta^2+ \left(1+\frac{\eta}{d_K\left(s,\eta\right)}\right)^2
   \left(\frac{\delta}{d_K\left(s,\eta\right)}+\frac{\delta^2}{s d_K\left(s,\eta\right)^2}\right)
\end{equation}
for $1\leq i,j\leq k$, uniformly in $\lambda,\delta,s$ and $\eta$.

In particular, if $\eta\sim s\sim \delta^{\frac12}$ and $d_K\left(s,\eta\right)\gtrsim s$, then
\begin{equation}\label{error-hole1}
 \left\|\mathcal R^{ij}\right\|_{C^2\left(K\right)} \lesssim s\quad\text{for}\quad 1\leq i,j\leq k.
\end{equation}
\end{lemma}
\begin{proof}
Take $\boldsymbol P=\left(P_{1,+},P_{1,-},\ldots,P_{k,+},P_{k,-}\right)$ in the proof of Lemma~\ref{lemB6}. By Lemma~\ref{B1}$\left(ii\right)$ the lower bound for the spectral gap is independent of $s$. Since $2s\geq8\delta$, the annuli $\delta<\left|x-P_{i,\pm}\right|<3\delta$ are pairwise disjoint. Thus, \eqref{eigproj-est} and the estimates for $\mathfrak R_{\delta,\boldsymbol P}$ and $\Theta_2^\perp$ still hold uniformly in $s$. For $\Theta_1^\perp-\sum_{\ell,\pm}\Psi_{\ell,\pm}$, we need only estimate $\Gamma^*_{\delta,P_{i,\mp}}+\Psi_{i,\mp}$ on $\partial B_\delta\left(P_{i,\pm}\right)$.

Indeed, for $y\in B_{d_K\left(s,\eta\right)/4}\left(\xi_j\right)$ and $x\in\partial B_\delta\left(P_{i,\pm}\right)$, we have $\left|y-P_{i,\mp}\right|\geq3d_K\left(s,\eta\right)/4$ and $\left|x-y_{i,\mp}^*\right|\geq2s-2\delta\geq s$ for all $i,j$ and $s,\eta>0$ small. Hence,
\begin{equation*}
\left|\Gamma^*_{\delta,P_{i,\mp}}\left(x,y\right)+\Psi_{i,\mp}\left(x,y\right)\right|
=\frac{\delta}{\left|y-P_{i,\mp}\right|} \left|\Phi_\lambda\left(x-y_{i,\mp}^*\right)\right|
\lesssim \frac{\delta}{s d_K\left(s,\eta\right)}.
\end{equation*}
As in Lemma~\ref{lemB4}, let the boundary values be zero on the other components of $\partial\Omega_{\delta,s}$. By comparison with $\delta/\left|x-P_{i,\pm}\right|$, the harmonic extension is bounded in absolute value by a constant times
\begin{equation*}
 \frac{\delta}{s d_K\left(s,\eta\right)}\times\frac{\delta}{\left|x-P_{i,\pm}\right|} \lesssim \frac{\delta^2}{s\,d_K\left(s,\eta\right)^2}
\end{equation*}
for $x\in B_{d_K\left(s,\eta\right)/4}\left(\xi_i\right)$.
The $L^2$ norm of the extension is bounded by $C\delta^2/\left(s d_K\left(s,\eta\right)\right)$, and so is the corresponding resolvent term in $L^\infty$. Estimating the remaining boundary data and the inhomogeneous term as in the proof of Lemma~\ref{lemB6}, we obtain
\begin{equation*}
 \sup_{B_{d_K\left(s,\eta\right)/4}\left(\xi_i\right)\times B_{d_K\left(s,\eta\right)/4}\left(\xi_j\right)} \left|\Theta^\perp_{\lambda,\delta,\boldsymbol P}\right|
 \lesssim \frac{\delta}{d_K\left(s,\eta\right)}+\frac{\delta^2}{s d_K\left(s,\eta\right)^2}.
\end{equation*}
By symmetry, on the same product of balls we have
\begin{equation*}
 \left(-\Delta_x-\Delta_y-2\lambda\right)\Theta^\perp_{\lambda,\delta,\boldsymbol P}
 =2\lambda\sum_{\ell,\pm}\Gamma^*_{\delta,P_{\ell,\pm}}+2\mathfrak R_{\delta,\boldsymbol P}.
\end{equation*}
After rescaling both variables by $d_K\left(s,\eta\right)$, we use the inequalities $\left|x-y_{\ell,\pm}^*\right|\geq d_K\left(s,\eta\right)/2$ and $\left|y-P_{\ell,\pm}\right|\geq3d_K\left(s,\eta\right)/4$ to see that the $C^1$ norm of $\Gamma^*_{\delta,P_{\ell,\pm}}$ in the new variables is bounded by $C\delta/d_K\left(s,\eta\right)^2$. By \eqref{eigproj-est} the corresponding bound for $\mathfrak R_{\delta,\boldsymbol P}$ is $C\delta/d_K\left(s,\eta\right)$. Multiplying by $d_K\left(s,\eta\right)^2$, we see that the right-hand side of the rescaled equation is $\mathcal O\left(\delta\right)$ in $C^1$. It follows from the interior estimates on the product of balls of radius $d_K\left(s,\eta\right)/8$ that
\begin{equation*}
 d_K\left(s,\eta\right)^{\left|\alpha\right|+\left|\beta\right|}\left|D_x^\alpha D_y^\beta\Theta^\perp_{\lambda,\delta,\boldsymbol P}\left(\xi_i,\xi_j\right)\right|
 \lesssim\frac{\delta}{d_K\left(s,\eta\right)}+\frac{\delta^2}{s d_K\left(s,\eta\right)^2}
\end{equation*}
for $\left|\alpha\right|+\left|\beta\right|\leq2$.
This holds also for $i=j$ since the singularities of the two Green functions cancel. Recalling that $\xi_i=P_i^0+\eta z_i$, we obtain
\begin{equation*}
 \left\|\Theta^\perp_{\lambda,\delta,\boldsymbol P}\left(\xi_i,\xi_j\right)\right\|_{C^2\left(K\right)} \lesssim
 \left(1+\frac{\eta}{d_K\left(s,\eta\right)}\right)^2
 \left(\frac{\delta}{d_K\left(s,\eta\right)} +\frac{\delta^2}{s d_K\left(s,\eta\right)^2}\right).
\end{equation*}
Taking $x=\xi_i$ in \eqref{exp-resrobin}, we keep the two terms corresponding to $P_{i,+}$ and $P_{i,-}$. In every other Kelvin term, including those with $i\ne j$, at least one argument stays a fixed distance from the center of the hole. As in Lemma~\ref{lemB5}, the $C^2\left(K\right)$ norm of each such term is bounded by $C\left(1+\eta/d_K\left(s,\eta\right)\right)^2\delta/d_K\left(s,\eta\right)$. Expanding $g^\perp_{\lambda,\Omega}$ at $P_i^0$ and $G^\perp_{\lambda,\Omega}$ at $\left(P_i^0,P_j^0\right)$ for $i\ne j$, we obtain \eqref{error-hole} since both Taylor remainders are $\mathcal O\left(\eta^2\right)$ in $C^2\left(K\right)$. Finally, for $\eta\sim s\sim\sqrt\delta$ and $d_K\left(s,\eta\right)\gtrsim s$, we have $\eta/d_K\left(s,\eta\right)\lesssim1$ and $\delta/d_K\left(s,\eta\right)+\delta^2/\left(s d_K\left(s,\eta\right)^2\right)\lesssim s$, which proves \eqref{error-hole1}.
\end{proof}

\section{The half-space limit}\label{sec:half-app}
We establish the $C^2$ convergence of the rescaled Green matrix and its smallest eigenvalue needed in Theorem~\ref{thm10}.

Let $b\in\partial\Omega$ and let $\mathcal R$ be an orthogonal matrix such that $\mathcal R e_3=\nu\left(b\right)$, the inward unit normal at $b$. For $s>0$, set $T_sX=b+s\mathcal RX$ and $\Omega_s=T_s^{-1}\left(\Omega\right)$. Since $\partial\Omega$ is smooth, $\partial\Omega_s$ converges locally to the plane $X_3=0$. In particular, any compact subset of $\mathbb H=\left\{X\in\mathbb R^3\mid X_3>0\right\}$ is contained in $\Omega_s$ for $s>0$ small.

For $Y=\left(Y',Y_3\right)\in\mathbb H$, let $Y^*=\left(Y',-Y_3\right)$. Then the Dirichlet Green function of $-\Delta$ in $\mathbb H$ and its regular part are given by
\begin{equation*}
 G_{\mathbb H}\left(X,Y\right)=\Gamma\left(X-Y\right)-\Gamma\left(X-Y^*\right)
 \quad\text{and}\quad H_{\mathbb H}\left(X,Y\right)=\Gamma\left(X-Y^*\right).
\end{equation*}
In particular, $g_{\mathbb H}\left(X\right)=H_{\mathbb H}\left(X,X\right)=1/\left(8\pi X_3\right)$.

For $\lambda\notin\sigma\left(-\Delta_\Omega\right)$, let
\begin{equation*}
 G_s^\lambda\left(X,Y\right)=sG_{\lambda,\Omega}\left(T_sX,T_sY\right)
 \quad\text{and}\quad
 g_s^\lambda\left(X\right)=s g_{\lambda,\Omega}\left(T_sX\right).
\end{equation*}
To differentiate on the diagonal, we use $\Phi_{\lambda s^2}$ given by \eqref{equ6119} as in Lemma~\ref{lemA2} and set
\begin{equation*}
 K_s^\lambda\left(X,Y\right)=\Phi_{\lambda s^2}\left(X-Y\right)-G_s^\lambda\left(X,Y\right).
\end{equation*}
\begin{lemma}\label{lemC1}
As $s\to0$, we have $K_s^\lambda\to H_{\mathbb H}$ in $C^2_{\mathrm{loc}}\left(\mathbb H\times\mathbb H\right)$ and $g_s^\lambda\to g_{\mathbb H}$ in $C^2_{\mathrm{loc}}\left(\mathbb H\right)$.
Moreover,
\begin{equation*}
 G_s^\lambda\to G_{\mathbb H}\quad\text{in }
 C^2_{\mathrm{loc}}\left(\left(\mathbb H\times\mathbb H\right)\setminus\left\{\left(X,X\right)\mid X\in\mathbb H\right\}\right).
\end{equation*}
\end{lemma}
\begin{proof}
By the definition of $K_s^\lambda$, we have
\begin{equation*}
 K_s^\lambda\left(X,Y\right)=K_s^0\left(X,Y\right)+\left(\Phi_{\lambda s^2}-\Gamma\right)\left(X-Y\right)
 -\left(G_s^\lambda-G_s^0\right)\left(X,Y\right).
\end{equation*}
Following Musso and Pistoia~\cite[Lemma~A.1]{MP2003}, we apply the maximum principle to $K_s^0\left(\cdot,Y\right)$ to obtain
$0\leq K_s^0\left(X,Y\right)\leq\left(4\pi\operatorname{dist}\left(Y,\partial\Omega_s\right)\right)^{-1}$.
Since $0\leq G_{0,\Omega}\left(x,z\right)\leq\Gamma\left(x-z\right)$, $\left\|G_{0,\Omega}\left(x,\cdot\right)\right\|_{L^2\left(\Omega\right)}\leq C$ uniformly in $x\in\Omega$. By the resolvent identity,
\begin{equation*}
 G_{\lambda,\Omega}\left(x,\cdot\right)
 =G_{0,\Omega}\left(x,\cdot\right)+\lambda\left(-\Delta_\Omega-\lambda\right)^{-1}G_{0,\Omega}\left(x,\cdot\right).
\end{equation*}
Thus, $\left\|G_{\lambda,\Omega}\left(x,\cdot\right)\right\|_{L^2\left(\Omega\right)}\leq C$ and, by H\"older's inequality,
\begin{equation*}
 \left|G_{\lambda,\Omega}\left(x,y\right)-G_{0,\Omega}\left(x,y\right)\right|
 =\left|\lambda\right|\left|\int_\Omega G_{\lambda,\Omega}\left(x,z\right)G_{0,\Omega}\left(z,y\right)\,dz\right|\leq C.
\end{equation*}
Consequently, $G_s^\lambda-G_s^0=\mathcal O\left(s\right)$. On the other hand, by \eqref{equ6119} and $s\left|X-Y\right|\leq\operatorname{diam}\Omega$,
$\left|\left(\Phi_{\lambda s^2}-\Gamma\right)\left(X-Y\right)\right|\lesssim s^2\left|X-Y\right|\lesssim s$.
We have therefore proved that for $Y\in\mathbb H$ and $s>0$ sufficiently small,
\begin{equation}\label{equC1}
\sup_{X\in\Omega_s}\left|K_s^\lambda\left(X,Y\right)\right|\leq C_Y.
\end{equation}
Here $C_Y$ is bounded for $Y$ in any compact subset of $\mathbb H$. Cancelling the two Dirac masses at $Y$, we obtain
\begin{equation*}
 \left\{\begin{aligned}
  &\left(-\Delta_X-\lambda s^2\right)K_s^\lambda\left(X,Y\right)=0\quad\text{in }\Omega_s,\\
  &K_s^\lambda\left(X,Y\right)=\Phi_{\lambda s^2}\left(X-Y\right)\quad\text{on }\partial\Omega_s.
 \end{aligned}\right.
\end{equation*}
Interchanging $X$ and $Y$ and adding the two equations, we have
\begin{equation*}
 \left(-\Delta_X-\Delta_Y-2\lambda s^2\right)K_s^\lambda=0
 \qquad\text{in }\Omega_s\times\Omega_s.
\end{equation*}
This equation holds also for $X=Y$. By \eqref{equC1} and the interior estimates in $\mathbb R^6$, we may assume, up to a subsequence, that $K_s^\lambda\to K_\infty$ in $C^2_{\mathrm{loc}}\left(\mathbb H\times\mathbb H\right)$.

Fix $Y\in\mathbb H$. By the local boundary estimates on $\Omega_s$, $K_\infty\left(X,Y\right)=\Gamma\left(X-Y\right)$ for $X_3=0$. Thus, by \eqref{equC1}, $K_\infty\left(\cdot,Y\right)-H_{\mathbb H}\left(\cdot,Y\right)$ is bounded and harmonic in $\mathbb H$ and vanishes on $\partial\mathbb H$. Its odd extension to $\mathbb R^3$ is constant by Liouville's theorem and hence is zero. It follows that $K_s^\lambda\to H_{\mathbb H}$ without passing to a subsequence.

Since $\left(\Phi_{\lambda s^2}-\Gamma\right)\left(0\right)=0$ by continuity, we have $g_s^\lambda\left(X\right)=K_s^\lambda\left(X,X\right)$. Taking $Y=X$ yields the conclusion for $g_s^\lambda$. For $G_s^\lambda$ we use $\Phi_{\lambda s^2}\to\Gamma$ in $C^2_{\mathrm{loc}}\left(\mathbb R^3\setminus\left\{0\right\}\right)$. By the smoothness and compactness of $\partial\Omega$ and the resolvent estimate, the convergence is uniform in $b\in\partial\Omega$ and for $\lambda$ in any compact interval disjoint from $\sigma\left(-\Delta_\Omega\right)$.
\end{proof}

For $x$ close to $\partial\Omega$, take $b\in\partial\Omega$ and $s=\operatorname{dist}\left(x,\partial\Omega\right)$ such that $x=b+s\nu\left(b\right)$. Taking $X=e_3$ in Lemma~\ref{lemC1}, we obtain the limit used in Section~\ref{sec:nonres-holes},
\begin{equation*}
 \operatorname{dist}\left(x,\partial\Omega\right)g_{\lambda,\Omega}\left(x\right)\to \frac{1}{8\pi}
 \qquad\text{as }x\to\partial\Omega.
\end{equation*}
For $k\geq2$, we set
\begin{equation*}
\mathcal F_k\left(\mathbb H\right)=\left\{\left(X_1,\ldots,X_k\right)\in\mathbb H^k\mid X_i\ne X_j\text{ if }i\ne j\right\}
\end{equation*}
and define $M_{\mathbb H}$ as in \eqref{green-matrix} by
\begin{equation*}
 \left(M_{\mathbb H}\right)_{ii}=g_{\mathbb H}\left(X_i\right)\quad\text{and}\quad \left(M_{\mathbb H}\right)_{ij}=-G_{\mathbb H}\left(X_i,X_j\right)\quad\text{for}\quad i\ne j.
\end{equation*}
Let $\sigma_{\mathbb H}$ be the smallest eigenvalue of $M_{\mathbb H}$.
\begin{lemma}\label{lemC2}
Let $\mathcal C$ be a compact subset of $\mathcal F_k\left(\mathbb H\right)$ and $M_{\lambda,\Omega}$ be as in \eqref{green-matrix}. As $s\to0$, we have $\widehat M_s\left(\boldsymbol X\right):=sM_{\lambda,\Omega}\left(T_s\boldsymbol X\right)
 \to M_{\mathbb H}\left(\boldsymbol X\right)$ in $C^2\left(\mathcal C\right)$.
If $\sigma_{\mathbb H}$ is simple near $\mathcal C$, then for $s>0$ sufficiently small the smallest eigenvalue of $\widehat M_s$ is simple in a fixed, possibly smaller neighborhood of $\mathcal C$ and
\begin{equation*}
 \widehat\sigma_s\left(\boldsymbol X\right) :=s\,\sigma_1\left(\lambda,\Omega, T_s\boldsymbol X\right)
 \to\sigma_{\mathbb H}\left(\boldsymbol X\right) \quad\text{in }C^2\left(\mathcal C\right).
\end{equation*}
\end{lemma}
\begin{proof}
Since $\mathcal C$ is compact in $\mathcal F_k\left(\mathbb H\right)$, $\min_i\left(X_i\right)_3$ and $\min_{i\ne j}\left|X_i-X_j\right|$ are bounded away from zero on $\mathcal C$. Applying Lemma~\ref{lemC1} to each entry of $\widehat M_s$, we obtain the first assertion.

Suppose that $\sigma_{\mathbb H}$ is simple near $\mathcal C$. On a compact neighborhood of $\mathcal C$ the first two eigenvalues of $M_{\mathbb H}$ differ by at least some $c>0$. By the first assertion, the corresponding difference for $\widehat M_s$ is at least $c/2$ for $s>0$ small. As in~\cite[Section~6]{MS2018}, applying the implicit function theorem to $\det\left(M-\sigma\operatorname{Id}\right)=0$, we see that the smallest eigenvalue is a smooth function of the entries of $M$ near each $M_{\mathbb H}\left(\boldsymbol X\right)$ with $\boldsymbol X\in\mathcal C$. The conclusion follows from the chain rule and a finite covering of $\mathcal C$.
\end{proof}

\medskip
\noindent\textbf{AI declaration.}
We began this work in January 2025. After several revisions, we completed a first draft based on the gluing method in May 2026. Yuanze Wu presented part of the results at the International Workshop on Frontiers in Nonlinear Partial Differential Equations and Their Applications, held in Xi'an, China, on May 23--24, 2026. We then used AI tools to check the draft. They pointed out that in our construction the gluing method is equivalent to projecting the bubbles on the whole domain. We used these tools to rewrite the paper and simplify the proofs. We also discussed with them how to extend the perturbation results of Gladiali, Grossi, Luo and Yan~\cite{GGLY2025,GGLY2026} for the Robin and Kirchhoff--Routh functions to the restricted matrix in domains with small holes. We found Example~\ref{ex-critical} with the help of ChatGPT. The AI tools also drew our attention to the construction of Musso and Pistoia~\cite{MP2003} and to Kato's perturbation theory~\cite{Kato1995}.

\hyphenpenalty=10000
\rightskip=0pt plus 6em
\end{document}